\documentclass[10pt,reqno]{amsart}

\usepackage{amssymb, mathrsfs, enumerate}
\usepackage[T1]{fontenc}
\usepackage{xurl, colonequals, bbold}
\usepackage{stmaryrd}

\usepackage{tikz-cd}
\usepackage[mathlines]{lineno}
\usepackage{microtype}

\usepackage{xcolor}
\definecolor{offblack}{HTML}{222529}
\definecolor{offblack-darker}{HTML}{1A1C1F}

\makeatletter
\newcommand{\globalcolor}[1]{%
    \color{#1}\global\let\default@color\current@color
}
\makeatother

\AtBeginDocument{\globalcolor{offblack}}

\makeatletter
\def\l@subsection{\@tocline{2}{0pt}{3pc}{5pc}{}}
\makeatother
\usepackage[all]{xy}
\usepackage[colorlinks=true,bookmarksnumbered=true,pdfpagemode=UseNone,extension=pdf]{hyperref}
\usepackage{aliascnt}
\usepackage[capitalise,nameinlink]{cleveref}
\definecolor{linkblue}{HTML}{12337A}
\hypersetup{
    colorlinks,
    linkcolor=linkblue,
    citecolor=linkblue,
    urlcolor=linkblue,
    filecolor=linkblue,
    anchorcolor=linkblue
}
\hypersetup{pdfauthor={Ayan Nath}}

\newtheorem{theorem}{Theorem}[subsection]
\renewcommand\thetheorem{%
    \ifnum\value{subsection}>0
        \thesubsection.\arabic{theorem}%
    \else
        \thesection.\arabic{theorem}%
    \fi
}

\newtheorem{introtheorem}{Theorem}

\crefname{introtheorem}{Theorem}{Theorems}

\newcommand{\myaliasnewtheorem}[3]{%
    \newaliascnt{#1}{theorem}%
    \newtheorem{#1}[#1]{#2}%
    \aliascntresetthe{#1}%
    \crefname{#1}{#2}{#3}%
}

\myaliasnewtheorem{proposition}{Proposition}{Propositions}
\myaliasnewtheorem{lemma}{Lemma}{Lemmas}
\myaliasnewtheorem{corollary}{Corollary}{Corollaries}
\myaliasnewtheorem{conjecture}{Conjecture}{Conjectures}
\myaliasnewtheorem{claim}{Claim}{Claims}
\newtheoremstyle{nonitalic}
{9pt plus 2pt minus 2pt}
{9pt plus 2pt minus 2pt}
{\normalfont}
{}
{\bfseries}
{.}
{5pt plus 1pt minus 1pt}
{}

\theoremstyle{nonitalic}
\myaliasnewtheorem{definition}{Definition}{Definitions}
\myaliasnewtheorem{example}{Example}{Examples}
\myaliasnewtheorem{remark}{Remark}{Remarks}
\myaliasnewtheorem{expectation}{Expectation}{Expectations}
\myaliasnewtheorem{guess}{Guess}{Guesses}
\myaliasnewtheorem{assumption}{Assumption}{Assumptions}
\myaliasnewtheorem{question}{Question}{Questions}
\myaliasnewtheorem{setup}{Setup}{Setups}
\myaliasnewtheorem{notation}{Notation}{Notations}
\myaliasnewtheorem{terminology}{Terminology}{Terminologies}
\myaliasnewtheorem{construction}{Construction}{Constructions}
\myaliasnewtheorem{recollection}{Recollection}{Recollections}

\newcommand{\given}{\, \, \colon \, \,}

\DeclareMathAlphabet{\smallchanc}{OT1}{pzc}%
{m}{it}
\DeclareFontFamily{OT1}{pzc}{}
\DeclareFontShape{OT1}{pzc}{m}{it}%
{<-> s * [1.100] pzcmi7t}{}
\DeclareMathAlphabet{\mathchanc}{OT1}{pzc}%
{m}{it}

\DeclareMathOperator{\Coker}{Coker}

\DeclareMathOperator{\Gal}{Gal}
\DeclareMathOperator{\GL}{GL}

\DeclareMathOperator{\Hom}{Hom}

\DeclareMathOperator{\Ker}{Ker}
\DeclareMathOperator{\Lie}{Lie}

\DeclareMathOperator{\PGL}{PGL}

\DeclareMathOperator{\plim}{\varprojlim}%

\DeclareMathOperator{\rank}{rank}
\DeclareMathOperator{\Res}{Res}
\DeclareMathOperator{\Sh}{Sh}

\DeclareMathOperator{\Spec}{Spec}

\DeclareMathOperator{\Spf}{Spf}
\DeclareMathOperator{\Spa}{Spa}

\DeclareMathOperator{\diag}{diag}

\DeclareMathOperator{\Ha}{Ha}
\DeclareMathOperator{\ad}{ad}
\DeclareMathOperator{\BT}{BT}
\DeclareMathOperator{\Vect}{Vect}

\newcommand{\dR}{\mathrm{dR}}
\newcommand{\conj}{\mathrm{conj}}
\newcommand{\cris}{\mathrm{cris}}

\newcommand{\isoto}{\xrightarrow{\sim}}

\renewcommand{\ge}{\geqslant}
\renewcommand{\geq}{\geqslant}
\renewcommand{\le}{\leqslant}
\renewcommand{\leq}{\leqslant}

\newcommand{\ii}{\item}
\newcommand{\mf}{\mathfrak}
\newcommand{\inj}{\hookrightarrow}

\newcommand{\ol}{\overline}
\newcommand{\ul}{\underline}

\DeclareSymbolFont{arrows}{OMS}{cmsy}{m}{n}
\DeclareMathSymbol{\leftrightarrow}{\mathrel}{arrows}{"24}
\DeclareMathSymbol{\leftarrow}{\mathrel}{arrows}{"20}

\DeclareMathSymbol{\rightarrow}{\mathrel}{arrows}{"21}
\let\to=\rightarrow
\DeclareMathSymbol{\mapstochar}{\mathrel}{arrows}{"37}
\DeclareMathSymbol{\relbardash}{\mathbin}{arrows}{"00}

\newcommand{\OO}{\mathcal O}
\newcommand{\GG}{\mathbf G}

\newcommand{\ZZ}{\mathbb Z}
\renewcommand{\AA}{\mathbb A}

\newcommand{\FF}{\mathbb F}
\newcommand{\CC}{\mathbb C}
\newcommand{\RR}{\mathbb R}
\newcommand{\QQ}{\mathbb Q}
\newcommand{\Qp}{\mathbb{Q}_p}
\newcommand{\Fp}{\mathbb F_p}

\newcommand{\Zp}{\mathbb Z_p}
\newcommand{\HH}{\mathrm H}
\newcommand{\Gm}{\mathbf{G}_{\mathrm m}}
\newcommand{\e}{\varepsilon}

\newcommand{\syn}{\mathrm{syn}}
\newcommand{\ord}{\mathrm{ord}}

\newcommand{\et}{\mathrm{\acute{e}t}}

\newcommand{\tensor}{\otimes}

\usepackage{relsize}
\usepackage[bbgreekl]{mathbbol}
\usepackage{amsfonts}
\DeclareSymbolFontAlphabet{\mathbb}{AMSb}
\DeclareSymbolFontAlphabet{\mathbbl}{bbold}
\newcommand{\Prism}{{\mathlarger{\mathbbl{\Delta}}}}

\renewcommand{\O}{\mathcal O}
\renewcommand{\P}{\mathcal P}
\newcommand{\Q}{\mathcal Q}
\newcommand{\E}{\mathcal E}

\usepackage[perpage]{footmisc}
\renewcommand{\mathbb}{\mathbf}
\renewcommand{\phi}{\varphi}
\renewcommand{\tilde}{\widetilde}
\newcommand{\G}{\ensuremath{\mathcal G}}
\newcommand{\M}{\ensuremath{\mathcal M}}
\newcommand{\Z}{\ensuremath{\mathbf Z}}
\newcommand{\U}{\ensuremath{\mathcal U}}

\newcommand{\Gr}{\ensuremath{\mathrm{Gr}}}

\newcommand{\Ainf}{\mathrm A_{\mathrm{inf}}}
\newcommand{\Gzip}{\ensuremath{\G\text{-}\mathrm{zip}_\mu}}

\newcommand{\T}{\mathcal{T}}
\newcommand{\B}{\mathcal{B}}
\newcommand{\XX}{\mathbb{X}}

\newcommand{\perf}{\mathrm{perf}}
\newcommand{\Fil}{\mathrm{Fil}}

\newcommand{\Zpcycl}{\mathbf Z_p^{\mathrm{cycl}}}
\newcommand{\Qpcycl}{\mathbf Q_p^{\mathrm{cycl}}}
\newcommand{\Sformal}{\widehat{\mathscr S}}
\newcommand{\Sad}{\ensuremath{\mathcal S}}
\newcommand{\anti}{\mathrm{anti}}
\newcommand{\an}{\mathrm{an}}
\usepackage[english]{datetime2}
\DTMsettimestyle{englishampm}
\renewcommand{\diamond}{\lozenge}
\usepackage[paper=letterpaper,textwidth=6.1in,textheight=8.6in,centering]{geometry}

\makeatletter
\renewcommand{\@cite}[2]{[{#1\if@tempswa, #2\fi\@}]}
\let\@cite@ofmt\@firstofone
\newcommand{\citelabel}[1]{\begingroup\def\@cite##1##2{##1}\cite{#1}\endgroup}
\newcommand{\bibauthor}[1]{\sfcode`\.=1002 #1\sfcode`\.=1006 }
\newcommand{\bibtitle}[1]{\textit{#1}}
\newcommand{\arxiv}[1]{arXiv: \href{https://arxiv.org/abs/#1}{\nolinkurl{https://arxiv.org/abs/#1}}}
\renewenvironment{thebibliography}[1]{%
    \section*{\refname}%
    \vspace{0pt}%
    \begingroup
    \interlinepenalty=5000
    \widowpenalty=10000
    \clubpenalty=10000
    \raggedbottom
    \frenchspacing
    \count@=`\A \loop\sfcode\count@=1000 \ifnum\count@<`\Z \advance\count@ by 1 \repeat
    \sfcode`\,=1003 \sfcode`\:=1005 \sfcode`\.=1006
    \Urlmuskip=0mu plus 3mu\relax
    \mathchardef\UrlBigBreakPenalty=100
    \mathchardef\UrlBreakPenalty=200
    \footnotesize
    \list{}{%
        \settowidth{\labelwidth}{[#1]}%
        \setlength{\leftmargin}{\labelwidth}%
        \setlength{\labelsep}{2\labelsep}%
        \addtolength{\leftmargin}{\labelsep}%
        \setlength{\itemsep}{\bibskip}%
        \setlength{\parsep}{0pt}%
        }%
}{%
    \endlist
    \endgroup
}
\newlength{\bibskip}
\makeatother

\begin{document}

\title{Canonical Subgroups and Perfectoid Shimura Varieties}

\begin{abstract}
    We develop a group-theoretic analogue of the theory of canonical subgroups which works uniformly for integral canonical models of Shimura varieties with hyperspecial level, with bounds on the radius of overconvergence in terms of group-theoretic Hasse invariants. This is achieved using prismatic Dieudonn\'e theory.
    We apply this to prove that all minimally compactified Shimura varieties at infinite level are perfectoid spaces for sufficiently large primes, including those of exceptional type.
\end{abstract}

\author{Ayan Nath}
\address{Massachusetts Institute of Technology, Cambridge, MA, USA}
\email{ayannath@mit.edu}

\date{October 19, 2026}

\maketitle

\setcounter{tocdepth}{2}
\begingroup
\fontsize{9.5}{10.8}\selectfont
\setlength{\parskip}{0pt}
\setlength{\baselineskip}{10.8pt}
\setlength{\topsep}{0pt}
\vspace{-1.5em}
\tableofcontents
\vspace{-0.5em}
\endgroup

\section{Introduction}

\subsection{Main results}
Since Scholze's breakthrough \cite{torsion} establishing that Shimura varieties of Hodge type at infinite level are perfectoid spaces, there has been a concerted effort to extend this result to all Shimura varieties, as conjectured in \cite[Conjecture 2.1]{japan}. Subsequent works extended it to Shimura varieties of abelian type \cite{xu} and of pre-abelian type \cite{hansen-johansson}, essentially by reducing to the Hodge type case.
More recently, He \cite{perfectoidness-via-sen} proved pointwise perfectoidness at infinite level for arbitrary Shimura varieties using Sen theory. However, the global perfectoidness of Shimura varieties of exceptional type has remained out of reach due to there being no reasonable way to relate these Shimura varieties with abelian varieties. What allows us to approach this problem is the recent work of Bakker, Shankar, and Tsimerman \cite{bst} establishing the existence of integral canonical models for general Shimura varieties for sufficiently large primes, together with the prismatic Dieudonn\'e theory of Gardner and Madapusi \cite{gm}. In this paper, we use these tools to establish the global perfectoidness of Shimura varieties at infinite level, including those of exceptional type, for sufficiently large primes.

\begin{introtheorem}\label{thm:perfectoid-shimura-varieties}
    Let $(G, X)$ be a Shimura datum with reflex field $E$.
    For all sufficiently large primes $p$, the following holds.
    Fix an embedding $E\hookrightarrow\ol{\QQ}_p$ and a complete algebraically closed field $C/\QQ_p$ containing $\ol{\QQ}_p$.
    Fix any open compact subgroup $K^p \subset G(\AA_f^p)$.
    For any open compact subgroup $K_p \subset G(\QQ_p)$, let $\mathcal{S}^*_{K^pK_p}$ denote the adic space over $\Spa C$ associated with the base change of the minimal compactification $\Sh^*_{K^pK_p}(G,X)$ along $E \hookrightarrow C$.
    Then there is a perfectoid space $\mathcal{S}^*_{K^p}$ such that
    \[
        \mathcal{S}^*_{K^p} \sim \varprojlim_{K_p \subset G(\QQ_p)} \mathcal{S}^*_{K^pK_p}
    \]
    as diamonds over $\mathrm{Spd}\, C$.
    Moreover, there is a canonical $G(\QQ_p)$-equivariant Hodge--Tate period map
    \[
        \pi_{\mathrm{HT}} \colon \mathcal{S}^*_{K^p} \to \mathscr{F}\!\ell_{G,\mu}
    \]
    of adic spaces over $\Spa C$ which is functorial in the tame level.
    Here $\mu$ is a cocharacter of $G_C$ in the conjugacy class of the inverses of the Hodge cocharacters of $(G,X)$ (\cref{set:shimura}), $P^-_\mu\subset G_C$ is the parabolic subgroup on whose Lie algebra $\mu$ acts with nonpositive weights, and $\mathscr{F}\!\ell_{G,\mu}$ is the adic space attached to $G_C/P^-_\mu$.
    Finally, the boundary of $\mathcal{S}^*_{K^p}$ is Zariski-closed.
\end{introtheorem}

\begin{remark}[The restriction on $p$]\label{rem:extension-to-small-primes}
    The restriction to sufficiently large primes in
    \cref{thm:perfectoid-shimura-varieties} comes from the existence of integral
    canonical models, established by Bakker--Shankar--Tsimerman \cite{bst}.
    We also need $p$ to be large in \cref{subsec:boundary-ordinary-rational},
    to have good compactifications and to apply Fontaine--Laffaille theory to
    the canonical local system at the boundary.
    So an extension to small primes would require both integral canonical
    models and a different argument at the boundary.
\end{remark}

\begin{remark}[B\"ultel's meta-unitary Shimura varieties]
    B\"ultel \cite{bultel} constructs a class of Shimura varieties that he calls
    meta-unitary Shimura varieties.  This class includes, in particular,
    certain Shimura varieties of exceptional type.  A remarkable feature of
    these varieties is that they admit embeddings into Siegel Shimura
    varieties which do not arise from maps of Shimura data.  Using this embedding,
    \cite{hedayatzadeh-partofard} prove their perfectoidness at
    infinite level.
    B\"ultel also constructs a versal display over his integral models \cite[Corollary~4.8 and \S\S8.2.2--8.2.3]{bultel}. It should induce a versal aperture, since on the adjoint-nilpotent locus, Witt-vector realization identifies apertures with such displays \cite[Remarks~9.1.3 and~9.3.6]{gm}, and the method of this paper would then give another proof of their infinite-level perfectoidness. However, we have not verified this.
\end{remark}

\begin{remark}
    Our proof of infinite-level perfectoidness of minimally compactified Shimura varieties is uniform and group-theoretic. For adjoint $G$, it applies whenever (i) the Shimura variety admits an integral canonical model at a hyperspecial level at $p$ whose minimal compactification is as in \cref{cons:minimal-compactification}, (ii) the codimension of the boundary of the minimal compactification is at least $2$, and (iii) the boundary argument of \cref{subsec:boundary-ordinary-rational} is available (\cref{rem:extension-to-small-primes}). At the end of \cref{sec:perfectoid-shimura-varieties}, we remove condition (ii) by passing to a restriction of scalars, and we reduce the general case to that of adjoint groups.
\end{remark}

\begin{remark}
    During the typesetting of this manuscript, Partofard announced \cite{partofard}, where the author considers proper Shimura varieties.
\end{remark}

Scholze's method relies on the theory of canonical subgroups of abelian varieties.
To extend this method to general Shimura varieties, we replace Barsotti--Tate groups with group-theoretic analogues.
For Shimura data of Hodge type, this is usually done by considering `$p$-divisible groups with $G$-structure'.
Such an interpretation is not known for arbitrary Shimura data, even in the general abelian-type case.
The theory of ($n$-truncated) $(\G,\mu)$-apertures developed by Gardner and Madapusi \cite{gm} serves as a replacement for ($n$-truncated) Barsotti--Tate groups which makes sense even when $G$ is of exceptional type.
Let $\G$ be a reductive group scheme over $\Zp$ and $\mu \colon \GG_{\mathrm m} \to \G$ a minuscule cocharacter.
In brief, over a $p$-complete ring $R$, an $n$-truncated $(\G,\mu)$-aperture is the data of a $\G$-torsor over the mod-$p^n$ syntomification $R^\syn \tensor \ZZ/p^n\ZZ$ that is ``bounded by $\mu$''.

When reduced modulo $p$, any such aperture naturally induces an $F$-zip with $\G$-structure, also called a $\G$-zip, over $R/pR$ in the sense of Pink, Wedhorn, and Ziegler \cite{gzip}. In the classical setting of de Rham cohomology of a smooth projective variety in characteristic $p$, an $F$-zip encodes the decreasing Hodge filtration and the increasing conjugate filtration together with the semilinear Cartier isomorphism of their associated gradeds. In the group-theoretic framework, a $\G$-zip consists of a $\G$-torsor equipped with two parabolic reductions: a reduction to the negative parabolic $\P^-_\mu$ (the Hodge filtration) and a reduction to the positive parabolic $\P^+_\mu$ (the conjugate filtration) together with a semilinear isomorphism between the induced Levi torsors (the Cartier isomorphism).
The work of Goldring and Koskivirta \cite{strata} explains how to attach Hasse invariants to any $\G$-zip, which they call group-theoretic Hasse invariants, measuring failure of ordinariness.

Our main local result is a uniform \textit{integral} theory of canonical subgroups for these group-theoretic analogues of Barsotti--Tate groups.

Put $\mathscr R_p=\{1/e:e\ge2,\ e\mid(p-1)p^a\text{ for some }a\ge0\}$.

\begin{introtheorem}[Overconvergent canonical quasi-isogeny, \cref{thm:canonical-subgroup-for-1-truncated-apertures}]\label{thm:intro-canonical-subgroup}
    Let $\O$ be the ring of integers of a finite unramified extension of $\Qp$, of degree $f$, and put $q=p^f$ and $\O^{\mathrm{cycl}}=\O\otimes_{\Zp}\Zpcycl$.
    Let $\G/\Zp$ be a reductive group scheme, let $\mu\colon\Gm\to\G_\O$ be a minuscule cocharacter, dominant with respect to a maximal torus and a Borel subgroup of $\G$ defined over $\Zp$ (\cref{set:dominant}), and let $\nu=\sum_{i<f}\varphi^i(\mu)$, a cocharacter of $\G$ defined over $\Zp$.
    Let $0<c<1$. There is $\e_c>0$, with $\e_c=1-c$ if $f=1$, such that the following holds for every $\e\in\mathscr R_p$ with $\e\le\e_c$ and $c\in\e\ZZ[1/p]$.
    Let $\mathcal A$ be a $(\G,\mu)$-aperture over a flat $p$-adic formal scheme $\mf X$ over $\O^{\mathrm{cycl}}$, and suppose a local lift of the Hasse invariant of its $1$-truncation divides $p^\e$.
    Then there are a canonical aperture $\mathcal A'$ and a quasi-isogeny bounded by $\nu$
    \[
        \mathrm{can}_{\mathcal A}\colon\mathcal A\dasharrow\mathcal A'.
    \]
    Modulo $(p^c)$, the target identifies canonically with the $q$-Frobenius pullback of $\mathcal A$, and the quasi-isogeny identifies with relative $q$-Frobenius.
    The construction commutes with base change.
\end{introtheorem}

The restriction to radii in $\mathscr R_p$, which include $1/(2p^a)$ for every $a\ge0$, comes from the descent argument. Over perfectoid rings, the construction works in a larger range; for instance, when $f=1$, it works for all $0\le\e<p/(p+1)$. For general $f$, we have not tried to make $\e_c$ explicit.

\begin{remark}[Reflex fields bigger than $\QQ$]\label{rem:intro-reflex-fields}
    The case $f>1$ of \cref{thm:intro-canonical-subgroup} cannot be avoided in the proof of \cref{thm:perfectoid-shimura-varieties}. By \cite[Proposition~5.18]{hansen-johansson}, perfectoidness at infinite level passes from the adjoint datum to the Shimura datum, so one could try to embed a given Shimura datum into a central extension of a Shimura datum with reflex field $\QQ$, and use only the case $f=1$.
    This is impossible in general: there are Shimura data of type $E_7$ with real quadratic reflex field $F$ such that, for $p$ inert in $F$, the adjoint datum of every Shimura datum containing them has $f>1$ (\cref{rem:e7-embeddings}).
    So Scholze's method really needs a theory of canonical subgroups for Shimura varieties whose reflex field is bigger than $\QQ$.
\end{remark}

By iterating the construction of \cref{thm:intro-canonical-subgroup}, we obtain analogues of higher-level canonical subgroups as well (\cref{thm:level-n-frobenius-lifts}).
Specializing to the case of $\G=\GL_h$,
we deduce a parallel statement for Barsotti--Tate groups:

\begin{corollary}[Canonical subgroup for $1$-truncated Barsotti--Tate groups, \cref{thm:canonical-subgroup-for-1-truncated-barsotti-tate-groups}]\label{cor:intro-bt}
    Let $G$ be a $1$-truncated Barsotti--Tate group over a $p$-complete flat $\Zpcycl$-algebra $R$ with $G_0\colonequals G|_{R/pR}$ its reduction modulo $p$. If a local lift of its Hasse invariant divides $p^\e$, where $\e\in\mathscr R_p$, then $G$ admits a canonical finite locally free subgroup scheme which agrees with the kernel of relative Frobenius $\Ker(G_0 \to G_0^{(p)})$ modulo $p^{1-\e}$.
\end{corollary}

\begin{corollary}[Level-$n$ canonical subgroup for $p$-divisible groups, \cref{thm:level-n-canonical-subgroup-for-p-divisible-groups}]\label{cor:intro-p-divisible}
    Let $n \ge 1$ be an integer, and let $G$ be a $p$-divisible group over a $p$-complete flat $\Zpcycl$-algebra $R$ with $G_0\colonequals G|_{R/pR}$ its reduction modulo $p$. Choose $\e_0\in\mathscr R_p$ and put $\e=\e_0/p^{n-1}$. If a local lift of its Hasse invariant divides $p^\e$, then $G[p^n]$ admits a canonical finite locally free subgroup scheme which agrees with the kernel $\Ker(G_0 \to G_0^{(p^n)})$ of the $n$-fold relative Frobenius modulo $p^{1-\e_0}$.
\end{corollary}

The theory of overconvergent canonical subgroups has a long history. The case of elliptic curves was completely resolved by Katz \cite{Kat73} and Lubin \cite{Lubin79}. For abelian varieties of general dimension, Abbes and Mokrane \cite{AM04} resolved the level-$1$ case (that is, for $p$-torsion points) by coupling the description given by Bloch and Kato of $p$-adic vanishing cycles on smooth projective varieties having good reduction with the ramification theory developed by Abbes and Saito. Andreatta and Gasbarri \cite{AG06} subsequently recovered the result of Abbes--Mokrane via alternative global methods involving abelian schemes. Tian \cite{Tia10} then extended the result of Abbes--Mokrane to truncated Barsotti--Tate groups of level $1$ by using resolutions of such groups by abelian schemes and Bloch--Kato results on the associated vanishing cycles. For higher levels, Conrad \cite{conrad} established overconvergence in general for $p^n$-torsion points of abelian schemes for all $n$, though with inexplicit bounds.
A theory of canonical subgroups of arbitrary level $n \ge 1$ for Barsotti--Tate groups was established by Fargues \cite{Far11} using Harder--Narasimhan filtrations, while Rabinoff \cite{rabinoff} investigated arbitrary level canonical subgroups via completely different methods.
Hattori \cite{Hattori} constructed level-$n$ canonical subgroups for $n$-truncated Barsotti--Tate groups over complete discrete valuation rings using Breuil--Kisin modules.

Compared to this literature, our approach is linear-algebraic, via prismatic Dieudonn\'e theory, and it works uniformly over flat $p$-adic formal schemes and for arbitrary reductive groups.
Over perfectoid rings, our bound on the Hasse invariant is the same as Hattori's \cite{Hattori}, but over general bases the descent argument forces us to use the smaller radii in $\mathscr R_p$; these suffice for the application to Shimura varieties.
Rabinoff \cite{rabinoff} and Fargues \cite{Far11} characterize canonical subgroups differently, by metric properties of the rigid generic fiber and as steps of Harder--Narasimhan filtrations, respectively, rather than as lifts of the kernel of Frobenius; see \cref{sec:comparison} for a comparison.

All of these works concern the case $f=1$. When $f>1$, the ordinary locus in the special fiber of the Shimura variety is empty, and its role is played by the $\mu$-ordinary locus.
For PEL-type Shimura varieties, the closest analogue of our construction is due to Hernandez \cite{hernandez}, who constructs a canonical filtration of the torsion of a $p$-divisible $\O$-module whose $\mu$-ordinary Hasse invariant is small.
His filtration is built from Harder--Narasimhan filtrations for suitably modified degree functions, and comes with partial Hasse invariants indexed by the embeddings of $\O$.
In \cref{sec:comparison}, we show that, whenever both are defined, our canonical reduction at level one is given by Hernandez's filtration, and that his partial Hasse invariants agree with ours for a suitable choice of representations; at level $f$, we get the same comparison near the $\mu$-ordinary locus.
Hernandez shows that a subgroup of the $p^f$-torsion built from his filtration lifts the kernel of the $f$-fold relative Frobenius over the special fiber, and suggests that the congruence should hold modulo a power of $p$ determined by the partial Hasse invariants \cite[Proposition~9.2 and Remark~9.3]{hernandez}.
Our construction gives such a congruence, although not with the exponent he suggests (\cref{rem:hernandez-exponent}).

\subsection{Overview of proofs}
Let $(G, X)$ be a Shimura datum with reflex field $E$, let $v$ be a place of $E$ above $p$, and let $\G$ be a reductive model of $G$ over $\Zp$; then $E_v$ is unramified over $\Qp$, say of degree $f$, with ring of integers $\O$. The Shimura datum determines a minuscule cocharacter $\mu \colon \GG_{\mathrm{m}, \O} \to \G^c_\O$, where $\G^c$ is the \textit{cuspidal quotient} of $\G$ (cf.\ \cref{set:shimura}). For each integer $n \ge 1$, we can then attach the smooth $p$-adic formal Artin stack $\BT_n^{\G^c, -\mu}$ over $\Spf\O$ of $n$-truncated $(\G^c, -\mu)$-apertures constructed in \cite{gm}. Let $\BT_\infty^{\G^c, -\mu} \colonequals \varprojlim_n \BT_n^{\G^c, -\mu}$ denote their inverse limit. These stacks generalize the formal stacks of (truncated) polarized $p$-divisible groups of height $2g$ in the case of the Siegel Shimura datum, and they give a meaning to ``$p$-divisible groups with $\G^c$-structure'' which does not involve $p$-divisible groups.

Following the construction of integral canonical models $\mathscr{S}_K$ over $\OO_{E,(v)}$ by Bakker, Shankar, and Tsimerman \cite{bst}, recent work of Madapusi and Youcis \cite{my} provides an alternative characterization of these models via a Serre--Tate property: there is a canonical, formally \'etale \textit{syntomic realization} map of $p$-adic formal stacks over $\Spf \O$,
\[
    \varpi \colon \widehat{\mathscr{S}}_K \to \BT_\infty^{\G^c, -\mu},
\]
such that the induced $\G^c(\Zp)$-local system on the generic fiber recovers the canonical \'etale local system $\mathbf{Et}_{K,p}$ (\cref{thm:syntomic-realization}). In the Siegel case, this is the map classifying the universal polarized $p$-divisible group over the $p$-adic completion of the integral canonical model of the Siegel modular variety. Once we have an analogue of a universal $p$-divisible group over integral canonical models of Shimura varieties of exceptional type, it is conceivable that a theory of canonical subgroups can be used to prove infinite-level perfectoidness, just as in Scholze's work \cite{torsion}. We develop a theory of canonical subgroups for minuscule cocharacters defined over $\O$. Since such a cocharacter $\mu$ need not be defined over $\Zp$, the canonical subgroup of a $(\G,\mu)$-aperture is a reduction to the parabolic subgroup $\P^+_{\nu}$ attached to $\nu=\sum_{i<f}\varphi^i(\mu)$, and the resulting quasi-isogeny lifts relative $p^f$-Frobenius.

Let us now explain the proof of \cref{thm:intro-canonical-subgroup}, starting with the case $f=1$.
By quasisyntomic descent over the stack of apertures, it is enough to construct the canonical quasi-isogeny over perfectoid rings, compatibly with base change.
So let $R$ be a $p$-torsion free perfectoid $\O^{\mathrm{cycl}}$-algebra, let $t\in R^\flat$ be the reduction of a generator of $\Ker\theta$, and let $\sigma$ be the Frobenius of $R^\flat$. A $1$-truncated $(\G,\mu)$-aperture over $R$ is then the same as a $\G$-torsor $\mathcal T$ over $R^\flat$ together with a modification $m\colon\sigma^*\mathcal T[1/t]\isoto \mathcal T[1/t]$ of type $-\mu$ (\cref{rem:windows-unramified}); when $\G = \GL_h$, this is a $1$-truncated Breuil--Kisin--Fargues module (\cref{example:bkf-modules}).
The modification $m$ determines a reduction of $\mathcal T$ modulo $t$ to the parabolic subgroup $\P^+_\mu$, whose Frobenius pullback is the conjugate filtration (\cref{rem:computing-gzip-realization}), and the canonical subgroup should be an $m$-stable reduction of $\mathcal T$ to $\P^+_\mu$ lifting it.
Locally, we can write $m=\mu(t)^{-1}M$, and then the Hasse invariant is represented by $\Delta(M)\bmod t$ for a suitable function $\Delta$ on $\G$.
Starting from any lift of the conjugate reduction and applying $m$ repeatedly, we get a sequence of reductions which converges $t$-adically, as long as $\Delta(M)$ divides $t^\e$ for some $\e<p/(p+1)$; this is a contraction argument on a flag variety. The limit is the unique $m$-stable reduction which agrees with the conjugate reduction modulo $t^{1-\e}$.
Modifying the window along it gives a new aperture together with a quasi-isogeny bounded by $\mu$, which lifts relative Frobenius modulo $p^{1-\e}$.
To descend this construction, we work over the neighbourhoods of radius $\e=1/e$ of the ordinary locus in the stack of apertures, which admit quasisyntomic covers by perfectoid rings. On overlaps, the two constructions agree, since their \'etale realizations do, and the \'etale realization is fully faithful on quasi-isogenies (\cref{lem:generic-fiber-functor}).

For general $f$, Frobenius permutes the parabolic subgroups $\P^+_{\varphi^i(\mu)}$, and the canonical subgroup should be a reduction to their intersection $\P^+_\nu$. The same contraction argument, applied to the $f$-fold iterate of $m$, gives a reduction to $\P^+_\mu$, as long as the partial Hasse invariants of \cref{subsec:hasse-invariants} are not too divisible. Over valuation rings, transporting this reduction along Frobenius gives a reduction to $\P^+_\nu$.
Since $\nu$ is not minuscule, the modification of type $\nu$ along a reduction to $\P^+_\nu$ depends on more than its reduction modulo $p$, so we also construct lifts to higher truncations, by a similar contraction argument over Witt vectors.
We then compare the resulting quasi-isogeny with relative $q$-Frobenius modulo $p^c$, and descend it, first along products of valuation rings and then along quasisyntomic covers.

\cref{thm:intro-canonical-subgroup} is the main local input in the proof of \cref{thm:perfectoid-shimura-varieties}, which otherwise essentially follows Scholze's method \cite{torsion}. An additional ingredient is a relative perfectness result for the reduction modulo $p$ of the syntomic realization map (\cref{cor:mod-p-syntomic-realization-is-relatively-perfect}). This also gives a formal explanation for the existence of canonical Frobenius lifts over the $\mu$-ordinary locus of Shimura varieties, which we record in \cref{thm:canonical-frobenius-lift-mu-ordinary}.

\subsection{Structure of the paper}
In \cref{sec:prismatic-dieudonne}, we quickly review some basic facts about prismatic $F$-gauges, $(\G,\mu)$-apertures, and the theory of group-theoretic Hasse invariants via $\G$-zips, and we introduce partial Hasse invariants.
In \cref{sec:shimura}, we recall integral canonical models, Shimura data of exceptional type and $p$-Hecke correspondences, establish the relative perfectness of syntomic realization modulo $p$, and discuss the $\mu$-ordinary locus and minimal compactifications.
In \cref{sec:canonical-subgroups}, we prove our main local result \cref{thm:intro-canonical-subgroup}, which provides lifts of relative Frobenius.
Finally, in \cref{sec:perfectoid-shimura-varieties}, we apply our result on canonical subgroups to prove \cref{thm:perfectoid-shimura-varieties} by following Scholze's method \cite{torsion}.

\subsection{Notations and conventions}
\begin{itemize}
    \item Throughout this article, $p$ denotes a prime number.
          \ii (Cyclotomic extensions) We denote by $\Zpcycl$ the $p$-adic completion of $\Zp[\mu_{p^\infty}]$, and by $\Qpcycl \colonequals \Zpcycl[1/p]$ the cyclotomic extension of $\Qp$.
          \ii (Completions) For an ideal $I$ of a commutative ring $A$ and an $A$-module $M$, we write $\widehat{M} \colonequals \varprojlim_{n} M/I^n M$ for the classical $I$-adic completion of $M$. Whenever we refer to a ``$p$-complete'' ring, module, formal scheme, or stack, we always mean \emph{derived} $p$-completeness.
          \ii (Witt vectors and $\Ainf$) For any commutative ring $R$, we write $W(R)$ for the ring of $p$-typical Witt vectors with coefficients in $R$, and $W_n(R) \colonequals W(R)/V^n W(R)$ for the ring of $n$-truncated Witt vectors of length $n \ge 1$, equipped with the canonical Frobenius $\varphi$ and Verschiebung $V$ operators. For a perfectoid ring $R$, let $R^\flat \colonequals \varprojlim_{\varphi} R/p$ denote its tilt, which is a perfect $\Fp$-algebra of characteristic $p$. We denote by $\Ainf(R) \colonequals W(R^\flat)$ the associated infinitesimal period ring of Fontaine, equipped with its canonical Frobenius $\varphi$ and Fontaine's map $\theta \colon \Ainf(R) \to R$.
          The kernel of $\theta \colon \Ainf(R) \to R$ is a principal ideal generated by a nonzerodivisor $\xi$.
          \ii (Reductive groups)
          For us, reductive group schemes have geometrically connected fibers.
          For a reductive group scheme $\G$ over a base ring $S$ (such as $\Zp$, $\Fp$, or an unramified ring of integers $\OO$), we denote by $\B \subset \G$ a Borel subgroup scheme and by $\T \subset \B$ a maximal torus. Let $\XX_\bullet(\T) \colonequals \Hom_S(\Gm, \T)$ and $\XX^\bullet(\T) \colonequals \Hom_S(\T, \Gm)$ denote the groups of cocharacters and characters of $\T$, respectively. For a cocharacter $\mu \colon \Gm \to \G$, we denote by $\P_\mu^+ \subset \G$ and $\P_\mu^- \subset \G$ the associated positive and negative parabolic subgroup schemes, on whose Lie algebras $\mu$ acts with nonnegative and nonpositive weights, respectively, with common Levi factor $\M_\mu \colonequals \P_\mu^+ \cap \P_\mu^-$.
          We write $-\mu$ for the cocharacter $z\mapsto\mu(z)^{-1}$, so that $\P^+_{-\mu}=\P^-_\mu$; we only pass to the dominant representative $-w_0\mu$ of its conjugacy class (for $\mu$ dominant) when we talk about Schubert cells.
          With our conventions, the Frobenius of a $(\G,\mu)$-window is locally of the form $g\mu(d)^{-1}h$ (\cref{rem:alternate-description-via-modifications}). In particular, the Hodge reduction is a $\P^-_\mu$-reduction, and the conjugate reduction is a $\P^+_\mu$-reduction when $\mu$ is defined over $\Zp$. The signs in \cite[\S4.9 and Remark~5.5.9]{gm} and in \cite[\S3]{my} are opposite to ours: their $P^\pm_\mu$ is our $\P^\mp_\mu$, and the $(\G,\mu)$-windows of \cite[Remark~5.5.9]{gm} and the $(\G,\mu)$-apertures of \cite[\S3]{my} are our $(\G,-\mu)$-windows and apertures.
          \ii (Adic spaces)
          For a $p$-adic field $K/\Qp$, we write $\Spa K$ for $\Spa(K, \OO_K)$. We use script font $\Sformal, \mf X, \dots$ to denote $p$-adic formal schemes over $\Spf\OO_K$, and calligraphic font $\Sad, \mathcal{X}, \dots$ to denote their generic fibers as analytic adic spaces over $\Spa K$.
          For an adic space $\mathcal X/K$, we denote by $\mathcal X^\diamond$ its diamond over $\operatorname{Spd} K$.
          Finally, for an adic space or a diamond $X$, we denote by $|X|$ its underlying topological space.
\end{itemize}

\subsection{Acknowledgements}
I thank Keerthi Madapusi for introducing me to this topic and for many helpful conversations, corrections, and suggestions.
I am further grateful to Bjorn Poonen for his continued support.
I also thank Apoorva Agarwal for listening to my ideas at early stages.
This work was supported in part by National Science Foundation grant DMS-2101040 and by Simons Foundation grant \#402472 to Bjorn Poonen.

\subsection{AI usage}
Most of the mathematical work in this paper was done in a first draft, written between Fall 2025 and Spring 2026.
That draft only developed canonical subgroups when $\mu$ is defined over $\Zp$, which corresponds to Shimura varieties with reflex field $\QQ$, and aimed to deduce the perfectoidness of all Shimura varieties by embedding them into ones with reflex field $\QQ$.
The author later found a critical mistake in this argument, and realized that there is no way around developing canonical subgroups for Shimura varieties with larger reflex fields (see \cref{rem:intro-reflex-fields}).
The results were first announced at a conference at the University of Utah in August 2026.

Generative AI tools (mainly Gemini 3.1 Pro and ChatGPT 5.6 Sol) were used in preparing the paper: for proofreading and correcting, for improving the exposition, for locating and checking references, and to help with the author's own understanding of the background material in early stages.
In particular, they informed the author of the contents of several technical remarks, such as \cref{rem:exceptional-shimura-data,rem:e7-embeddings}, and suggested arguments for some of them.
The argument in the proof of \cref{prop:boundary-ordinary-rational} was suggested by ChatGPT 5.6 Sol.

\section{Prismatic Dieudonn\'e theory}\label{sec:prismatic-dieudonne}

\subsection{Prismatic \texorpdfstring{$F$}{F}-gauges}
We briefly recall some basic facts about cohomological stacks of Bhatt--Lurie and Drinfeld.

\begin{definition}[Quasisyntomic morphisms]
    A map $R \to S$ of $p$-complete rings is called \textbf{$p$-quasisyntomic} (or simply \textbf{quasisyntomic}) if it is $p$-completely flat (meaning $S /^{\mathbb{L}} p$ is flat over $R /^{\mathbb{L}} p$), and if the cotangent complex $\mathbb{L}_{S/R}$ has $p$-complete Tor amplitude in $[-1, 0]$ (meaning $\mathbb{L}_{S/R} \otimes^{\mathbb{L}} \mathbb{F}_p$ has Tor amplitude in $[-1, 0]$ over $S /^{\mathbb{L}} p$).
    It is a \textbf{quasisyntomic cover} if moreover $S /^{\mathbb{L}} p$ is faithfully flat over $R /^{\mathbb{L}} p$.
    These properties are stable under base change along arbitrary morphisms of $p$-complete rings.
\end{definition}

\begin{example}
    The prototypical example of a quasisyntomic cover is $\Zp\langle T\rangle \to \Zp\langle T^{1/p^\infty}\rangle$.
\end{example}

\begin{definition}[Quasisyntomic formal schemes]
    A $p$-complete ring $R$ with bounded $p^\infty$-torsion is \textbf{quasisyntomic} if the cotangent complex $\mathbb{L}_{R/\Zp}$ has $p$-complete Tor amplitude in $[-1,0]$ \cite[Definition~4.10]{bms}; we do not require $R$ to be flat over $\Zp$. A $p$-adic formal scheme $X$ is \textbf{quasisyntomic} if it admits an open cover by affine formal schemes $\Spf R$ where each $R$ is a quasisyntomic ring.
\end{definition}

\begin{remark}
    In the $p$-complete context, this definition extends the notions of local complete intersection (lci) rings and of syntomic (that is, flat and lci) morphisms to rings that are not Noetherian and maps that are not of finite type.
\end{remark}

\begin{definition}[Quasiregular semiperfectoid rings]
    A ring $R$ is called \textbf{quasiregular semiperfectoid (qrsp)} if it is quasisyntomic and admits a surjection $S \twoheadrightarrow R$ from a perfectoid ring $S$.
\end{definition}

\begin{example}
    Let $R$ be the quotient of a perfectoid ring by a finite regular sequence. If $R$ is $p$-complete with bounded $p^\infty$-torsion, then it is quasiregular semiperfectoid.
\end{example}

\begin{proposition}
    Let $R$ be a quasisyntomic ring. There exists a quasisyntomic cover $R \to R'$ such that $R'$ is quasiregular semiperfectoid. Moreover, every term in the associated \v{C}ech nerve $R'^\bullet$ is a quasiregular semiperfectoid ring.
\end{proposition}

\begin{proof}
    See \cite[Lemmas 4.28 and 4.30]{bms}.
\end{proof}

\begin{example}\label{example:perfectoid-covers-of-smooth-rings}
    Let $R$ be a $p$-completely smooth $\Zp$-algebra. After localizing, there is a $p$-completely \'etale map $\Zp\langle T_1, \dots, T_n \rangle \to R$, and then $R\to R \widehat{\otimes}_{\Zp\langle T_1, \dots, T_n \rangle} \Zpcycl\langle T_1^{1/p^\infty}, \dots, T_n^{1/p^\infty} \rangle$ is a quasisyntomic cover of $R$ by a perfectoid ring.
\end{example}

To any (derived) $p$-adic formal scheme $\mf X$, one can canonically attach three $p$-adic formal stacks: the \textbf{prismatization} $\mf X^\Prism$, the \textbf{(Nygaard) filtered prismatization} $\mf X^{\mathcal{N}}$, and the \textbf{syntomification} $\mf X^{\syn}$. When $\mf X = \Spf R$, we often denote these by $R^\Prism, R^{\mathcal{N}}$, and $R^\syn$. These stacks are not classical in general: they are derived stacks with flat covers by formal spectra of animated rings.

\begin{recollection}[Absolute prismatization]\label{rem:prisms_and_prismatization}
    For a ring $B$ in which $p$ is nilpotent, the $B$-points of the prismatization $\mf X^{\Prism}$ are the Cartier--Witt divisors $J\to W(B)$ together with a map $\Spec(W(B)/^{\mathbb{L}}J)\to\mf X$.
    For an object $(A,I,\Spf A/I \to \mf X)$ of the absolute prismatic site $\mf X_{\Prism}$, there is a natural map $\iota_{(A,I)}\colon\Spf A\to \mf X^{\Prism}$. As explained in \cite[Construction 3.10]{bhatt2022prismatization}, this map sends an $A$-algebra $B$ in which the ideal $(p,I)$ is nilpotent to the Cartier--Witt divisor $I\otimes_A W(B)\to W(B)$, where $A\to W(B)$ is the unique $\delta$-ring homomorphism lifting the structure map $A\to B$, together with the map to $\mf X$ induced by $\Spf A/I\to\mf X$.
\end{recollection}

\begin{recollection}[Nygaard filtration]\label{rem:nygaard_filtered_cohomology}
    As shown by Bhatt and Lurie, if $\mf X=\Spf R$ with $R$ qrsp, then these stacks are described by Nygaard-filtered absolute prismatic cohomology. For a qrsp ring $R$, its \textbf{absolute prismatic cohomology} is given by the initial prism $(\Prism_R,I_R)$.
    The \textbf{Nygaard filtration} $\Fil^\bullet_{\mathcal{N}}\Prism_R$ on $\Prism_R$ is given by
    \[ \Fil^i_{\mathcal{N}}\Prism_R = \{x\in \Prism_R \given \varphi(x)\in \Fil^i_{I_R}\Prism_R\}, \]
    with $\Fil^\bullet_{I_R}\Prism_R$ denoting the $I_R$-adic filtration.
\end{recollection}

\begin{recollection}[Filtered prismatization and syntomification]\label{rem:filtered-prismatization-syntomification}
    The stack $\mf X^{\mathcal{N}}$ is a \textit{filtered stack}, meaning it sits over the formal Artin stack $\mathbb{A}^1/\Gm$ which classifies pairs of a line bundle $\mathcal L$ and a cosection $\mathcal L\to C$ on $p$-complete test rings $C$.
    The fiber over the open substack $\Spf \Zp \times \Gm/\Gm \subset \Spf \Zp\times\mathbb{A}^1/\Gm$ is canonically identified with $\mf X^{\Prism}$. We denote its inclusion by $j_{\dR}\colon \mf X^\Prism\to \mf X^{\mathcal{N}}$ and call it the \textbf{de Rham embedding}.
    There is a second open immersion $j_{\mathrm{HT}}\colon \mf X^\Prism\to \mf X^{\mathcal{N}}$, called the \textbf{Hodge--Tate embedding}. The \textbf{syntomification} $\mf X^{\syn}$ is constructed as the coequalizer of $j_{\dR}$ and $j_{\mathrm{HT}}$. We denote the resulting map by $j_{\Prism}\colon \mf X^\Prism\to \mf X^{\syn}$.

    If $R$ is qrsp, then $R^{\mathcal N}$ is the formal Rees stack of the \textbf{Nygaard filtered absolute prismatic cohomology} $\Fil^\bullet_{\mathcal{N}}\Prism_R$; see \cite[Theorem 6.11.7]{gm}.
    In this description, $j_{\dR}$ corresponds to forgetting the filtration, and $j_{\mathrm{HT}}$ is induced by the divided Frobenius map $\Fil^\bullet_{\mathcal{N}}\Prism_R\to \Fil^\bullet_{I_R}\Prism_R$.
\end{recollection}

\begin{recollection}[The de Rham point and its filtered version]\label{rem:de_rham_point}
    There exist canonical morphisms
    \[ x^{\mathcal{N}}_{\dR}\colon\mathbb{A}^1/\Gm\times \mf X\to \mf X^{\mathcal{N}} \quad \text{and} \quad x_{\dR}\colon \mf X \to \mf X^{\Prism}, \]
    where the latter is the restriction of the former to the open point $\Gm/\Gm$. If $\mf X=\Spf R$ with $R$ qrsp, then $x^{\mathcal{N}}_{\dR}$ is induced by the filtered map $\Fil^\bullet_{\mathcal{N}}\Prism_R\to R$, where $R$ has the trivial filtration. Composing with the canonical map $\mf X^{\mathcal N}\to \mf X^\syn$, we get maps $\AA^1/\Gm \times \mf X \to \mf X^\syn$ and $\mf X \to \mf X^\syn$ which we also denote by $x_\dR^{\mathcal N}$ and $x_\dR$ respectively. These are called \textbf{(filtered) de Rham points}.
\end{recollection}

\begin{example}[The case of perfectoid rings]\label{ex:perfectoid-frames}
    For a perfectoid ring $R$, its prismatization is affine with underlying ring isomorphic to $\Ainf(R)$.
    We normalize this identification so that the Nygaard filtration is the $\xi$-adic filtration, where $\xi$ generates $\Ker\theta$, and the de Rham point is $\theta\colon\Ainf(R)\to R$; the ideal of the prism is then $\varphi(\Ker\theta)$.
    With this normalization, for $i\ge0$ we have $\Fil^i_{\mathcal N}\Ainf(R)=\xi^i\Ainf(R)$, and
    \[
        R^{\mathcal N}\simeq[\Spf\Ainf(R)\{u,v\}/(uv-\xi)/\Gm],
    \]
    with $u$ and $v$ of degrees $-1$ and $1$, respectively; see \cite[Example 5.4.21, Remark 6.10.6]{gm}.
    This differs by a Frobenius twist from the usual normalization, in which the ideal of the prism is $(\xi)$, the Nygaard filtration is generated by $\varphi^{-1}(\xi)$, and the de Rham point is $\theta\circ\varphi$; pullback along $\varphi^{-1}$ translates between the two.
    We describe windows over $\Ainf(R)$ with this normalization in \cref{rem:alternate-description-via-modifications}.
\end{example}

\begin{proposition}\label{prop:gm-etale-descent}
    For any $p$-completely \'etale map $R \to S$ of $p$-complete rings, the induced maps
    \[S^{\mathcal{N}} \to R^{\mathcal{N}},\qquad S^\Prism \to R^\Prism\]
    are $(p, I)$-completely \'etale.
\end{proposition}

\begin{proof}
    See, for instance, \cite[Proposition 6.12.1]{gm}.
\end{proof}

\begin{theorem}[Quasisyntomic descent]\label{thm:pentland-quasisyntomic-descent}
    Let $X \to Y$ be a quasisyntomic cover of quasisyntomic $p$-adic formal schemes. Then the induced morphisms of formal stacks
    \[X^\Prism \to Y^\Prism,\quad X^{\mathcal{N}} \to Y^{\mathcal{N}}, \quad \text{and} \quad X^\syn \to Y^\syn \]
    are surjective in the flat topology.
\end{theorem}

\begin{proof}
    See \cite[Proposition 2.19, Corollary 2.21]{pentland}.
\end{proof}

\begin{definition}[Vector bundle $F$-gauges]
    A \textbf{vector bundle $F$-gauge} on $\mf X$ is a vector bundle on the syntomification $\mf X^{\syn}$. The category of such objects is denoted by $\Vect \mf X^{\syn} $.
\end{definition}

\begin{recollection}[Prismatic $F$-crystals]\label{rem:prismatic_f-crystals}
    Let us recall the definitions of \textit{prismatic crystals} and \textit{prismatic $F$-crystals} on $\mf X$.
    Consider the structure sheaf $\mathcal{O}_{\Prism}$ and the generalized Cartier divisor $\mathcal{I}_{\Prism}\to \mathcal{O}_{\Prism}$, which on an object $(A,I,\Spf A/I \to \mf X)$ evaluate to $A$ and $I\to A$, respectively.
    A \textbf{prismatic crystal} of vector bundles on $\mf X$ is a locally free $\mathcal{O}_{\Prism}$-module $\mathcal{E}$ of finite rank satisfying the crystal condition, that is, a finite locally free $A$-module $\mathcal{E}(A,I)$ for each prism $(A,I)$ over $\mf X$, compatible with base change.
    A \textbf{prismatic $F$-crystal} consists of a prismatic crystal $\mathcal{E}$ together with an isomorphism
    \[ \varphi_{\mathcal{E}}\colon \varphi^*\mathcal{E}[1/\mathcal{I}_{\Prism}]\isoto \mathcal{E}[1/\mathcal{I}_{\Prism}]. \]
    The category of prismatic $F$-crystals is denoted by $\Vect^{\varphi}(\mf X_{\Prism},\mathcal{O}_{\Prism})$.
    Similarly, a \textbf{mod $p^n$ prismatic $F$-crystal} is a vector bundle $\mathcal{E}$ on the ringed site $(\mf X_{\Prism}, \mathcal{O}_{\Prism}/p^n)$ together with an isomorphism $\varphi_{\mathcal{E}}\colon \varphi^*\mathcal{E}[1/\mathcal{I}_{\Prism}]\isoto \mathcal{E}[1/\mathcal{I}_{\Prism}]$. We denote the category of mod $p^n$ prismatic $F$-crystals by $\Vect^{\varphi}(\mf X_{\Prism},\mathcal{O}_{\Prism}/p^n)$.
\end{recollection}

\begin{recollection}[From prismatic $F$-gauges to prismatic $F$-crystals]\label{rem:f-gauges-prismatic}
    If a vector bundle on $\mf X^\Prism$ is the pullback of a vector bundle $F$-gauge along $j_{\Prism}\colon \mf X^\Prism\to \mf X^{\syn}$, the gluing gives it the structure of a prismatic $F$-crystal. So we have a functor
    \[
        \Vect(\mf X^{\syn})\longrightarrow
        \Vect^\varphi(\mf X_{\Prism},\mathcal{O}_{\Prism}).
    \]
    This functor is fully faithful when $\mf X$ is quasisyntomic by \cite[Corollary 3.53]{guo2025}.
    The same construction after reduction modulo $p^n$ gives a functor
    \[
        \Vect(\mf X^{\syn}\tensor\ZZ/p^n\ZZ)\longrightarrow
        \Vect^\varphi(\mf X_{\Prism},\mathcal{O}_{\Prism}/p^n).
    \]
\end{recollection}

\begin{recollection}[Tannakian formalism]\label{rem:tannakian-formalism}
    Let $\mathcal{G}$ be a smooth affine group scheme over $\mathbb{Z}_p$. Following \cite{iky2024}, a \textbf{prismatic $\mathcal{G}$-torsor with $F$-structure} on $\mf X$ is a pair $(\mathcal{P}, \varphi_{\mathcal{P}})$, where $\mathcal{P}$ is a $\mathcal{G}$-torsor on the absolute prismatic site $\mf X_{\Prism}$ and $\varphi_{\mathcal{P}}\colon (\varphi^*\mathcal{P})[1/\mathcal{I}_{\Prism}] \isoto \mathcal{P}[1/\mathcal{I}_{\Prism}]$ is an isomorphism of $\mathcal{G}$-torsors. The category of such objects is denoted by $\mathbf{Tors}_{\mathcal{G}}^\varphi(\mf X_{\Prism})$.

    A \textbf{$\mathcal{G}$-bundle in prismatic $F$-crystals} on $\mf X$ is an exact $\mathbb{Z}_p$-linear $\otimes$-functor from the category $\mathrm{Rep}_{\mathbb{Z}_p}(\mathcal{G})$ of representations of $\mathcal{G}$ on finite free $\mathbb{Z}_p$-modules to the category $\Vect^{\varphi}(\mf X_{\Prism}, \mathcal{O}_{\Prism})$ of prismatic $F$-crystals on $\mf X$. We denote the category of such $\mathcal{G}$-objects by $\mathcal{G}\text{-}\Vect^\varphi(\mf X_{\Prism})$.

    By \cite[Proposition~1.29]{iky2024}, there is a canonical equivalence
    \[
        \mathbf{Tors}_{\mathcal{G}}^\varphi(\mf X_{\Prism})
        \isoto
        \mathcal{G}\text{-}\Vect^\varphi(\mf X_{\Prism}).
    \]
    The mod $p^n$ versions $\mathbf{Tors}_{\mathcal{G}}^\varphi(\mf X_{\Prism}, \mathcal{O}_{\Prism}/p^n)$ and $\mathcal{G}\text{-}\Vect^\varphi(\mf X_{\Prism}, \mathcal{O}_{\Prism}/p^n)$ of these categories are defined analogously, and they are equivalent by the same proof.

    The pullback of a $\mathcal{G}$-torsor on $\mf X^\syn$ to $\mf X^\Prism$ is a prismatic $\mathcal{G}$-torsor with $F$-structure (\cref{rem:f-gauges-prismatic}), which we call its \textbf{associated prismatic $F$-crystal}.
\end{recollection}

\begin{definition}[$\G(\Zp)$-local systems]\label{def:local-systems-group-schemes}
    Let $\mathcal{G}$ be a smooth affine group scheme defined over $\mathbb{Z}_p$, and let $X$ be a locally Noetherian scheme or adic space over $\mathbb{Z}_p$. A \textbf{$\mathcal{G}(\mathbb{Z}_p)$-local system} over $X$ is a $\mathcal{G}(\mathbb{Z}_p)$-torsor on the pro\'etale site of $X$. We denote by $\operatorname{Loc}_{\mathcal{G}(\mathbb{Z}_p)}(X)$ the groupoid of such local systems on $X$. When $X$ is affine (or affinoid) with ring of global sections $R$, we also write $\operatorname{Loc}_{\mathcal{G}(\mathbb{Z}_p)}(R)$. We define $\operatorname{Loc}_{\mathcal{G}(\mathbb{Z}/p^n\mathbb{Z})}(X)$ similarly.
\end{definition}

\begin{remark}\label{rem:tannakian-local-systems}
    By Tannakian duality, giving a $\mathcal{G}(\mathbb{Z}_p)$-local system $\mathcal{P}$ over $X$ is equivalent to giving an exact $\mathbb{Z}_p$-linear symmetric monoidal functor $V \mapsto (V)_{\mathcal{P}}$ from the category $\mathrm{Rep}_{\mathbb{Z}_p}(\mathcal{G})$ of algebraic representations $\mathcal{G} \to \GL(V)$ on finite free $\mathbb{Z}_p$-modules to the category $\operatorname{Loc}_{\mathbb{Z}_p}(X)$ of finite locally free $\mathbb{Z}_p$-local systems on $X$; see \cite[Propositions~2.3 and~2.7]{iky2024}. Similarly, giving a $\mathcal{G}(\mathbb{Z}/p^n\mathbb{Z})$-local system $\mathcal{P}_n$ over $X$ is equivalent to giving an exact $\mathbb{Z}_p$-linear symmetric monoidal functor $\mathrm{Rep}_{\mathbb{Z}_p}(\mathcal{G}) \to \operatorname{Loc}_{\mathbb{Z}/p^n\mathbb{Z}}(X)$.
\end{remark}

\begin{recollection}[\'Etale realization]\label{rem:etale-realization}
    Let $\mf X$ be a flat quasisyntomic $p$-adic formal scheme, and let $\mathcal{G}$ be a smooth affine group scheme over $\mathbb{Z}_p$. By \cref{rem:f-gauges-prismatic,rem:tannakian-formalism}, pulling back to $\mf X^\Prism\tensor\ZZ/p^n\ZZ$ gives a functor
    \[ \mathbf{Tors}_{\mathcal{G}}(\mf X^{\syn} \otimes \mathbb{Z}/p^n\mathbb{Z}) \to \mathbf{Tors}_{\mathcal{G}}^\varphi(\mf X_{\Prism}, \mathcal{O}_{\Prism}/p^n), \]
    where the Frobenius comes from the gluing.

    Reducing modulo $p^n$ the equivalence of \cite[Corollary 3.7]{MR4600546} between Laurent $F$-crystals and local systems on the generic fiber, we get the composition
    \begin{multline*}
        \mathbf{Tors}_{\mathcal{G}}(\mf X^{\syn} \otimes \mathbb{Z}/p^n\mathbb{Z}) \longrightarrow \mathbf{Tors}_{\mathcal{G}}^\varphi(\mf X_{\Prism}, \mathcal{O}_{\Prism}/p^n) \\
        \xrightarrow{(-)[1/\mathcal{I}_{\Prism}]} \mathbf{Tors}_{\mathcal{G}}(\mf X_{\Prism}, \mathcal{O}_{\Prism}[1/\mathcal{I}_{\Prism}]/p^n)^{\varphi^*=1} \simeq \operatorname{Loc}_{\G(\mathbb{Z}/p^n\mathbb{Z})}(\mf X^{\ad}),
    \end{multline*}
    where the last equivalence follows from \cref{rem:tannakian-formalism,rem:tannakian-local-systems}. This agrees with the direct construction of \cite[Construction 3.8.1]{my}. We call it the \textbf{\'etale realization} $T_{\text{\'et}} \colon \mathbf{Tors}_{\mathcal{G}}(\mf X^{\syn} \otimes \mathbb{Z}/p^n\mathbb{Z}) \to \operatorname{Loc}_{\G(\mathbb{Z}/p^n\mathbb{Z})}(\mf X^{\ad})$. Taking the inverse limit over $n$, we obtain the \'etale realization functor for $\mathcal{G}$-torsors on $\mf X^{\syn}$:
    \[ T_{\text{\'et}} \colon \mathbf{Tors}_{\mathcal{G}}(\mf X^{\syn}) \to \operatorname{Loc}_{\G(\mathbb{Z}_p)}(\mf X^{\ad}). \]
\end{recollection}

\begin{remark}\label{rem:modification-of-syntomic-torsors}
    Since we cannot invert $p$ on $\mf X^\syn$, some care is needed to define modifications of $\G$-torsors over $\mf X^\syn$ along $p=0$.
    One option is to evaluate on prisms: by \cref{rem:tannakian-formalism}, a $\G$-torsor $\mathcal P$ over $\mf X^\syn$ gives a $\G$-torsor $\mathcal P(A)$ over $A$ for every prism $(A,I)$ in $\mf X_\Prism$, and we can define a modification $\mathcal P_1\dasharrow\mathcal P_2$ as a compatible system of isomorphisms $\mathcal P_1(A)[1/p]\isoto\mathcal P_2(A)[1/p]$, for all $p$-torsion free prisms $(A,I)$, which commute with the Frobenius isomorphisms of \cref{rem:f-gauges-prismatic}.
    When $\mf X$ is flat and quasisyntomic, such a modification induces an isomorphism of the associated $\G(\Qp)$-local systems over $\mf X^{\ad}$, by the construction of the \'etale realization.
    To bound the relative position of a modification, we will instead use the Vinberg monoid; see \cref{subsec:quasi-isogenies}.
\end{remark}

\subsection{\texorpdfstring{$(\G,\mu)$}{(G,μ)}-apertures}
We recall the main results of \cite{gm}. For more details, see {\em loc. cit.} or \cite[\S3]{my}.

\begin{setup}\label{set:main}
    Let $\G$ be a smooth connected affine group scheme over $\Zp$, let $\O$ be the ring of integers of a finite unramified extension of $\Qp$ of degree $f$, put $q=p^f$, and let $\mu \colon \GG_{\mathrm m,\O} \to \G_\O$ be a 1-bounded cocharacter. This means that the weights on $\Lie \G$ via the adjoint action are bounded above by $1$, where $\mu(z)$ acts by $z^i$ on the weight-$i$ space.
    Let $\P_\mu^-\subset \G$ (resp. $\P_\mu^+\subset \G$) be the smooth subgroup scheme whose Lie algebra is identified with the sum of the weight-$i$ spaces in $\Lie \G_\O$ for $i\le 0$ (resp. $i\ge 0$).
    In practice, $\G$ will be reductive in which case this is the same as saying that $\mu$ is minuscule and $\P^{\pm}_\mu$ is a pair of opposite parabolic subgroups associated with $\mu$.
\end{setup}

\begin{definition}[$(\G,\mu)$-apertures]
    For any $p$-complete (animated) $\O$-algebra $R$, an \textbf{$n$-truncated $(\G,\mu)$-aperture} over $R$ is a $\G$-torsor $\E$ over $R^\syn \tensor \ZZ/p^n\ZZ$ satisfying the following condition: for every
    geometric point $R \to \kappa$, the restriction of $(x_{\dR}^{\mathcal N})^* \E$ over $B\Gm \times \Spec \kappa$ is isomorphic to that of $\mathcal Q_\mu$, where $\mathcal Q_\mu$ is the $\G$-torsor over $B\GG_{\mathrm m, \O}$ classified by $B\mu\colon B\GG_{\mathrm m, \O} \to B\G_\O$.
    Degrees will be normalized following \cref{ex:perfectoid-frames}. Namely, if $u$ is a coordinate on $\mathbb{A}^1$, then it has degree $-1$. If $V$ is a representation of $\G_\O$, then the weight-$i$ space of $\mu$ in $V$ has degree $-i$ in the graded vector bundle attached to $\mathcal Q_\mu$. In particular, $(x_{\dR}^{\mathcal N})^*\E$ gives a reduction of $x_{\dR}^*\E$ to $\P^-_\mu$ (\cref{rem:filtered-de-rham-realization}), the \textbf{Hodge reduction} of the aperture.
    The $\infty$-groupoid of $n$-truncated apertures over $R$ is denoted $\BT_n^{\G,\mu}(R)$, and the assignment $R \mapsto \BT_n^{\G,\mu}(R)$ is a (derived) $p$-adic formal prestack.
    We put
    \[\BT_\infty^{\G,\mu}\colonequals \plim_n \BT_n^{\G,\mu}.\]
    Objects in $\BT_\infty^{\G,\mu}(R)$ are called \textbf{($\infty$-truncated) $(\G,\mu)$-apertures} over $R.$
\end{definition}

\begin{theorem}\label{thm:gm:main}
    The $p$-adic formal prestack $\BT_n^{\G,\mu}$ is represented by a 0-dimensional quasi-compact smooth $p$-adic formal Artin stack over $\O$ with affine diagonal. The natural map $\BT_{n+1}^{\G,\mu} \to \BT_n^{\G,\mu}$ is smooth and surjective.
\end{theorem}

\begin{proof}
    See \cite[Theorem D]{gm}.
\end{proof}

\begin{example}\label{example:BT-for-GLn}
    Consider the case when $(\G,\mu)=(\GL_h,\mu_d)$ where $d \le h$ and $\mu_d$ is the minuscule cocharacter defined over $\Zp$ given by the diagonal matrix
    \[\mu_d(z) = \diag(\underbrace{z,z,\ldots,z}_d,\underbrace{1,\ldots,1}_{h-d}).\]
    It is shown in \cite[Theorem 11.2.7]{gm} that $\BT^{\GL_h,\mu_d}_n$ is canonically isomorphic to the moduli stack of $n$-truncated Barsotti--Tate groups of height $h$ and dimension $d$; the sign convention plays no role here, since the automorphism $g\mapsto(g^{\top})^{-1}$ of $\GL_h$ exchanges $\mu_d$ and $-\mu_d$. Hence, \cref{thm:gm:main} recovers a classical result of Grothendieck.
\end{example}

\begin{definition}[Breuil--Kisin frames]\label{def:breuil-kisin-frames}
    Let $R$ be a $p$-complete ring. A \textbf{Breuil--Kisin frame} for $R$ is a prism $\ul A= (A, I)$ such that $A$ is $p$-complete and $p$-torsion free and $R=A/I$.
    Its filtration is given by $\Fil^i A=I^i$ for $i\ge0$, so that the Frobenius of a window over it has poles along $\varphi(I)$ rather than $I$ (\cref{rem:alternate-description-via-modifications}).
    This is the Breuil--Kisin frame associated with $(A,I)$ in \cite[Example 5.4.14]{gm}.
\end{definition}

\begin{assumption}
    From now on, the underlying ideal $I$ for Breuil--Kisin frames $\ul A = (A,I)$ we consider is going to be principal.
    This is a harmless assumption because any prism admits a faithfully flat cover by an orientable prism.
\end{assumption}

\begin{example}
    For a $p$-torsion free perfectoid ring $R$, the prism $(\Ainf(R),\Ker\theta)$ is a Breuil--Kisin frame for $R$, which we call the \textbf{$\Ainf$ frame}.
\end{example}

\begin{example}\label{example:classical-breuil-kisin-frames}
    Let $K$ be a finite totally ramified extension of an unramified field $K_0/\mathbb{Q}_p$.
    Let $\pi$ be a uniformizer of $\mathcal{O}_K$ with minimal polynomial $E(u) \in \mathcal{O}_{K_0}[u]$ over $K_0$. The classical Breuil--Kisin frame for $\mathcal{O}_K$ is the prism $\ul{\mathfrak{S}} = (\mathfrak{S}, (E(u)))$, where $\mathfrak{S} \colonequals \mathcal{O}_{K_0}\llbracket u \rrbracket$ is equipped with the Frobenius $\varphi$ acting as the natural Frobenius on $\mathcal{O}_{K_0}$ and satisfying $\varphi(u) = u^p$. The structure map $\mathfrak{S} \to \mathcal{O}_K$ evaluates $u$ at $\pi$.
\end{example}

\begin{remark}[Dilatations]\label{rem:dilatations}
    Let $R$ be a ring and $d\in R$ a nonzerodivisor.  Let $\mathcal G$ be a flat affine group scheme over
    $R$, and let
    $ H_N\hookrightarrow \mathcal G_{R/d^NR}$
    be a closed subgroup scheme, $N \ge 1$.  The dilatation of $\mathcal G$ along
    $H_N$ is the flat affine $R$-group scheme
    $\mathcal G^{[H_N]}$ characterized by the following universal property:
    for every flat $R$-algebra $A$,
    \[
        \mathcal G^{[H_N]}(A)
        =
        \{\,g\in \mathcal G(A)\mid
        g\bmod d^N\in H_N(A/d^N A)\,\}.
    \]
    The map
    $\mathcal G^{[H_N]}\longrightarrow \mathcal G$
    is an isomorphism over $\Spec R[1/d]$.
    This is the N\'eron blow-up, or dilatation, of $\mathcal G$ along $H_N$; see
    \cite[\S 3.2]{blr}.
\end{remark}

\begin{remark}\label{rem:modification}
    Let $\mathcal G$ be a reductive
    group scheme over $R$ and $d \in R$ a nonzerodivisor.  A \textbf{modification} of \G-torsors is a
    triple
    $ (\mathcal T_1,\mathcal T_2,m),$
    where $\mathcal T_1$ and $\mathcal T_2$ are $\mathcal G$-torsors on
    $\Spec R$ and $m:\mathcal T_1|_{d\ne 0} \xrightarrow{\sim} \mathcal T_2|_{d\ne 0}$ is an isomorphism of \G-torsors.
    Given $\mathcal T_1$, a pair $(\mathcal T_2,m)$ is the same as a section of
    $\mathcal T_1\times^{\mathcal G}\Gr_{\mathcal G}$, where $\Gr_{\mathcal G}=L\mathcal G/L^+\mathcal G$ with $L\mathcal G(A)=\mathcal G(A[1/d])$ and
    $L^+\mathcal G(A)=\mathcal G(A)$.  If $\lambda$ is a dominant
    cocharacter for which the Schubert variety
    $\Gr_{\mathcal G,\leq \lambda}\subset \Gr_{\mathcal G}$ is defined, then
    we say that the modification is bounded by $\lambda$ if this
    section factors through
    $
        \mathcal T_1\times^{\mathcal G}\Gr_{\mathcal G,\leq \lambda}.
    $

    Suppose that $\lambda:\mathbb G_{m,R}\to \mathcal G$ is defined
    over $R$, so that $\lambda(d)\in\mathcal G(R[1/d])$.  Let
    $\mathcal H_\lambda$ be the flat group scheme over $R$ with
    \[
        \mathcal H_\lambda(A)
        =
        \{\,h\in \mathcal G(A)\mid
        \lambda(d)h\lambda(d)^{-1}\in \mathcal G(A)\,\}
    \]
    for every flat $R$-algebra $A$.
    Then the inclusion
    $
        i:\mathcal H_\lambda\hookrightarrow \mathcal G
    $
    and the conjugation morphism
    \[
        c_\lambda=\operatorname{Int} \lambda(d) :
        \mathcal H_\lambda\longrightarrow \mathcal G
    \]
    are homomorphisms of $R$-group schemes.  If $\mathcal P$ is a right
    $\mathcal H_\lambda$-torsor, then
    \[
        \mathcal T_1=\mathcal P\times^{\mathcal H_\lambda,i}\mathcal G,
        \qquad
        \mathcal T_2=\mathcal P\times^{\mathcal H_\lambda,c_\lambda}\mathcal G
    \]
    are $\mathcal G$-torsors, and over $\Spec R[1/d]$ there is a canonical
    isomorphism
    \[
        m_\lambda:\mathcal T_1|_{d\ne 0}\xrightarrow{\sim}\mathcal T_2|_{d\ne 0},
        \qquad
        [p,g]\longmapsto [p,\lambda(d)g].
    \]
    \'Etale locally on $\Spec R$, this is the modification of the trivial torsor given
    by $\lambda(d)$. A modification which is \'etale locally of this form is said to be of \textbf{type $\lambda$}.

    Conversely, a modification whose associated section of
    $\mathcal T_1\times^{\mathcal G}\Gr_{\mathcal G,\leq \lambda}$ factors
    through the open Schubert cell
    $\Gr_{\mathcal G,\lambda}$ is recovered from the
    $\mathcal H_\lambda$-torsor of isomorphisms with the modification
    $\lambda(d)$ of the trivial torsor.
    Thus a modification of type $\lambda$ is the same as a reduction of $\mathcal T_1$ to $\mathcal H_\lambda$.
\end{remark}

\begin{remark}\label{rem:parabolic-dilatations}
    Assume $\G$ is a reductive group scheme over $R$ and $\lambda\colon \mathbb G_{m,R} \to \G$ is a cocharacter defined over $R$.
    Let $\P_\lambda^+ \subset \G$ (resp.\ $\mathcal U_\lambda^-$) be the parabolic subgroup (resp.\ opposite unipotent radical) corresponding to the nonnegative (resp.\ negative) weights of $\operatorname{Ad}(\lambda)$.

    Conjugation by $\lambda(d)$ multiplies the weight $i$ coordinates of $\mathcal U_\lambda^-$ by $d^i$. Hence, on the big cell $\mathcal U_\lambda^-\P_\lambda^+$, the group scheme $\mathcal H_\lambda$ of \cref{rem:modification} consists of the products of an element of $\mathcal U_\lambda^-$ whose weight $i$ coordinates are divisible by $d^{-i}$, for every $i<0$, and an element of $\P_\lambda^+$.

    Let $-N$ be the minimum weight of $\operatorname{Ad}(\lambda)$ on $\operatorname{Lie}(\G)$.
    For the dilatation $\G^{[(\P_\lambda^+)_{R/d^NR}]}$ of \cref{rem:dilatations}, all the coordinates of $\mathcal U_\lambda^-$ have to be divisible by $d^N$ instead.
    Therefore, as subfunctors of $\G$, we have
    \[
        \G^{[(\P_\lambda^+)_{R/d^NR}]} \subset \mathcal H_\lambda \subset \G^{[(\P_\lambda^+)_{R/dR}]},
    \]
    with equality on the left if and only if all negative weights of $\operatorname{Ad}(\lambda)$ are $-N$. In particular, if $\lambda = N\mu$ for a minuscule cocharacter $\mu$, then $\mathcal H_\lambda = \G^{[(\P_\lambda^+)_{R/d^NR}]}$.
    Thus, when $\lambda$ is minuscule, a modification bounded by $\lambda$ is the same as a reduction of $\mathcal T_1|_{d=0}$ to $\P_\lambda^+$, and it also determines a reduction of $\mathcal T_2|_{d=0}$ to $\P^-_\lambda$.
    For a modification which is locally of the form $\mu(d)^{-1}$, that is, for $\lambda=-\mu$, these are reductions to $\P^-_\mu$ and to $\P^+_\mu$, respectively.
    In general, an $\mathcal H_\lambda$-torsor canonically induces a $\P_\lambda^+$-reduction only modulo $d$. Modulo $d^N$, the induced reduction is to a subgroup scheme intermediate between $(\P_\lambda^+)_{R/d^NR}$ and $\G_{R/d^NR}$.
\end{remark}

\begin{definition}[$(\G,\mu)$-windows over Breuil--Kisin frames]\label{def:windows-over-frames}
    Let $\ul A = (A,I)$ be a Breuil--Kisin frame for $R$ with a chosen generator $d$ of $I$.
    An \textbf{$n$-truncated $(\G,\mu)$-window} over $\ul A$ is a triple $(\mathcal{Q}, Q^-, \alpha)$ where $\mathcal{Q}$ is a $\G$-torsor over $A/^{\mathbb L}p^nA$, $Q^- \subset Q \colonequals \mathcal{Q}|_{R/^{\mathbb L}p^nR}$ is a reduction of structure group of $Q$ to a $\P_\mu^-$-torsor, and $\alpha \colon \varphi^*\mathcal{Q}' \isoto \mathcal{Q}$ is an isomorphism of $\G$-torsors, where $\mathcal{Q}'$ is the modification of $\mathcal{Q}$ along $Q^-$.
    Here $\mathcal Q[1/I]\to\mathcal Q'[1/I]$ is the modification of \cref{rem:modification}, formed using $\mathcal H_{-\mu}$ and $c_{-\mu}$; in a trivialization with $Q^-=\P^-_\mu$, it is represented by $\mu(d)^{-1}$.
    A(n {\bf $\infty$-truncated) $(\G,\mu)$-window} over $\ul A$ is the data of a compatible system of $n$-truncated $(\G,\mu)$-windows over $\ul A$ for all $n\ge 1$.
\end{definition}

\begin{remark}\label{rem:alternate-description-via-modifications}
    In the notation of \cref{def:windows-over-frames}, assume $A$ and $R$ are $p$-torsion free. Then the derived quotients by $p^n$ can be replaced with ordinary quotients.
    Composing the Frobenius pullback of the modification with $\alpha$ gives
    \[
        m_{\mathcal Q}\colon\varphi^*\mathcal Q[1/\varphi(I)]\isoto\mathcal Q[1/\varphi(I)],
    \]
    called the \textbf{Frobenius} of the window.
    In a trivialization with $Q^-=\P^-_\mu$, if $C\in\G(A/p^nA)$ represents $\alpha$, then
    \[
        m_{\mathcal Q}=C\,\varphi(\mu)(\varphi(d))^{-1}.
    \]
    If $\varphi$ is an automorphism, put $\E=(\varphi^{-1})^*\mathcal Q$ and $m=(\varphi^{-1})^*m_{\mathcal Q}$.
    The window is then equivalently described by the pair $(\E,m)$, where
    \[
        m\colon\varphi^*\E[1/I]\isoto\E[1/I]
    \]
    is a modification of type $-\mu$, which we also call the Frobenius of the window.
    Note that the de Rham torsor is $\mathcal Q|_{A/(I,p^n)}=(\varphi^*\E)|_{A/(I,p^n)}$, and not $\E|_{A/(I,p^n)}$.
    The case $n=\infty$ is obtained by passing to the limit over $n$.
    Over perfectoid rings, we will mostly use this description of windows (see \cref{rem:windows-unramified}).
\end{remark}

\begin{terminology}
    When $R$ is a perfectoid ring, by a(n $n$-truncated) $(\G,\mu)$-window over $R$, we always mean a(n $n$-truncated) $(\G,\mu)$-window over the corresponding $\Ainf$ frame.
\end{terminology}

\begin{theorem}[Apertures over perfectoid rings are windows]\label{prop:apertures-over-perfectoid-rings}
    Let $R$ be a perfectoid ring and $n \in \ZZ_{\ge 1} \cup \{\infty\}$.
    There is a canonical equivalence between the groupoid $\BT_n^{\G,\mu}(R)$ and the groupoid of $n$-truncated $(\G,\mu)$-windows over $R$.
\end{theorem}

\begin{proof}
    See \cite[Lemma 9.2.3]{gm}.
\end{proof}

\begin{remark}\label{rem:windows-unramified}
    Let $R$ be a $p$-torsion free perfectoid $\O$-algebra, and let $\xi$ be a generator of $\Ker(\theta\colon\Ainf(R)\to R)$.
    By \cref{rem:alternate-description-via-modifications}, an $n$-truncated $(\G,\mu)$-window over $R$ is the same as a pair $(\E_n,m_n)$, where $\E_n$ is a $\G$-torsor over $W_n(R^\flat)$ and
    \[
        m_n\colon\varphi^*\E_n[1/\xi]\isoto\E_n[1/\xi]
    \]
    is a modification of type $-\mu$; that is, locally on $\Spf R$ for the $p$-completely \'etale topology, $\E_n$ is trivial and $m_n=g\mu(\xi)^{-1}h$ with $g,h\in\G(W_n(R^\flat))$.
    Changing the trivialization by $x$ replaces $m_n$ by $x^{-1}m_n\varphi(x)$.
    Hence $\BT_n^{\G,\mu}$, restricted to $p$-torsion free perfectoid $R$-algebras $S$, is the $p$-completely \'etale stackification of the quotient of $\G(W_n(S^\flat))\mu(\xi)^{-1}\G(W_n(S^\flat))$ by this action of $\G(W_n(S^\flat))$; for $\BT_\infty^{\G,\mu}$, one passes to the limit over $n$.

    Let $t\in R^\flat$ be the reduction of $\xi$ modulo $p$. Since $\xi\equiv[t]\pmod p$ and $p$ is nilpotent in $W_n(R^\flat)$, inverting $\xi$ in $W_n(R^\flat)$ is the same as inverting $[t]$, and gives $W_n(R^\flat[1/t])$.
    For $r\ge1$, we write
    \[
        m_n^{[r]}\colonequals m_n\circ\varphi^*m_n\circ\cdots\circ\varphi^{(r-1)*}m_n\colon\varphi^{r*}\E_n\otimes W_n(R^\flat[1/t])\isoto\E_n\otimes W_n(R^\flat[1/t])
    \]
    for the iterated Frobenius. Locally, its factor $\varphi^{i*}m_n$ is $\varphi^i(g)\,\varphi^i(\mu)(\varphi^i(\xi))^{-1}\varphi^i(h)$; the twist $\varphi^i(\mu)$ appears because Frobenius also acts on the coefficients $\O$.
    We use the same notation $m^{[r]}$ for windows over $\Ainf(R)$, where it is an isomorphism after inverting $\xi\varphi(\xi)\cdots\varphi^{r-1}(\xi)$.
    Finally, we write $\sigma$ for the Frobenius of $R^\flat$; when $n=1$, the factor $\sigma^{i*}m_1$ of $m_1^{[r]}$ is locally $\sigma^i(g)\,\varphi^i(\mu)(t^{p^i})^{-1}\sigma^i(h)$.
\end{remark}

\begin{example}[Breuil--Kisin--Fargues modules]\label{example:bkf-modules}
    Let $R$ be a $p$-torsion free perfectoid ring.
    When $(\G,\mu) = (\GL_h,\mu_d)$, \cref{prop:apertures-over-perfectoid-rings,example:BT-for-GLn,rem:alternate-description-via-modifications} give a description of $p$-divisible groups of height $h$ and dimension $d$ in terms of locally free modules $L$ of rank $h$ over $\Ainf(R)$ with an isomorphism $m\colon\varphi^*L[1/\xi]\isoto L[1/\xi]$ of type $-\mu_d$.
    Note that it is the inverse
    \[
        m^{-1}\colon L\longrightarrow\varphi^*L,
    \]
    and not $m$ itself, which is defined without inverting $\xi$; its cokernel is a locally free $R$-module of rank $d$.
    This convention therefore differs from the usual one for Breuil--Kisin--Fargues modules by inverting the Frobenius; it is compatible with the description in \cite[\S5.7]{gm} after the Frobenius twist of \cref{ex:perfectoid-frames}.
\end{example}

\subsection{\texorpdfstring{$\G$}{G}-zips}
We review the theory of $\G$-zips as in \cite{gzip} and their relationship with $(\G,\mu)$-apertures.

\begin{setup}\label{set:gzips}
    Let $k$ be the residue field of $\O$ and $\varphi$ the Frobenius automorphism of $\O$ over $\Zp$.
    When $\O=\Zp$, we have $k=\Fp$ and $\varphi(\mu)=\mu$.
    Let $\P^+_{\varphi(\mu)} \subset \mathcal{G}$ be the smooth subgroup
    scheme whose Lie algebra is identified with the sum of the
    weight-$i$ spaces in $\Lie \mathcal{G}_{{\O}}$ for
    $\varphi(\mu)$ with $i \ge 0$. Let $\mathcal{U}^-_\mu$ (resp.
    $\mathcal{U}^+_{\varphi(\mu)}$) be the smooth subgroup scheme of
    $\P^-_\mu$ (resp. $\P^+_{\varphi(\mu)}$) whose Lie algebra is
    the sum of the weight-$i$ spaces for $\mu$ (resp. for
    $\varphi(\mu)$) with $i < 0$ (resp. $i > 0$). Set $\mathcal{M}_\mu
        = \P^-_\mu/\mathcal{U}^-_\mu$ and $\mathcal{M}_{\varphi(\mu)} =
        \P^+_{\varphi(\mu)}/\mathcal{U}^+_{\varphi(\mu)}$. We have a
    canonical isomorphism of group schemes $\varphi^*\mathcal{M}_\mu
        \isoto \mathcal{M}_{\varphi(\mu)}$.
\end{setup}

\begin{definition}[$\G$-zips]
    Let $R$ be a $k$-algebra.
    An {\bf $F$-zip with $\G$-structure} or {\bf $\mathcal{G}$-zip} of type $\mu$ over $R$ (a $\G_{\Fp}$-zip of type $-\mu$ in the notation of \cite[Definition 1.4]{gzip}; our normalization is that of \cite[\S1.2]{strata}) is a tuple
    \[
        (\Q, \Q^-, \Q^+, \alpha)
    \]
    where $\Q$ is a $\mathcal{G}$-torsor over $R$, $\Q^- \subset \Q$
    is a reduction of structure to a $\P^-_\mu$-torsor, $\Q^+ \subset
        \Q$ is a reduction of structure to a $\P^+_{\varphi(\mu)}$-torsor
    and
    \[
        \alpha\colon \varphi^*(\Q^-/\mathcal{U}^-_\mu) \isoto \Q^+/\mathcal{U}^+_{\varphi(\mu)}
    \]
    is an isomorphism of $\mathcal{M}_{\varphi(\mu)}$-torsors. We call $\Q^-$ the \textbf{Hodge reduction} and $\Q^+$ the \textbf{conjugate reduction} of the $\G$-zip, and we denote the groupoid of such objects by $\Gzip(R)$.
\end{definition}

\begin{example}
    Let $X$ be a smooth projective scheme over a $k$-algebra $R$ whose Hodge cohomology groups are locally free of constant rank and whose Hodge-to-de Rham spectral sequence degenerates. Then $\HH^i_{\dR}(X/R)$, with its Hodge and conjugate filtrations and the Cartier isomorphism, is a $\GL_n$-zip over $R$, where $n = \rank_R \HH^i_{\dR}(X/R)$.
\end{example}

\begin{theorem}[Stack of $\G$-zips]\label{thm:gzip-stack}
    Assume that $\G$ is reductive.
    The assignment $R \mapsto \Gzip(R)$ for $k$-algebras $R$ is a smooth 0-dimensional Artin stack over $k$,
    which can be presented as $[E\backslash \G_k]$
    where
    \[E \colonequals \{(a,b) \in \P^-_{\mu,k}\times_k \P^+_{\varphi(\mu),k} \colon \varphi(a\bmod{\mathcal U^-_{\mu,k}}) = b\bmod{\mathcal U^+_{\varphi(\mu),k}}\}\]
    and the action is given by $(a,b)\cdot g = agb^{-1}$.
\end{theorem}

\begin{proof}
    See \cite[Theorem 1.5]{gzip}.
\end{proof}

The following theorem follows from the proof of \cite[Theorem 9.3.2]{gm}:

\begin{theorem}[$\G$-zip realization]\label{thm:gzip-realization}
    There is a canonical smooth surjective map
    \[\BT_1^{\G,\mu}\tensor_\O\, k \to \Gzip,\]
    called the \textbf{$\G$-zip realization}, which is a gerbe for a connected finite locally free commutative group scheme killed by $p$.
\end{theorem}

\begin{remark}
    Note that $\Gzip$ only depends on the geometric conjugacy class of $\mu_k$.
\end{remark}

\begin{setup}\label{set:dominant}
    In what follows, $\G$ is \textit{reductive}.
    Since $\G$ is quasi-split, we may choose a maximal torus $\mathcal T$ contained in a Borel subgroup $\mathcal B\subset\G$, both defined over $\Zp$ \cite[Corollary~5.2.14]{conrad-reductive}.
    The dominant representative of the conjugacy class of $\mu$ is then defined over $\O$, and it is conjugate to $\mu$ under $\G(\O)$: the transporter is a torsor under the centralizer of $\mu$, which is smooth with connected fibers, so Lang's theorem and Hensel's lemma give an $\O$-point.
    We will always take $\mu$ to be this representative, so that $\mu$ factors through $\mathcal T_\O$ and is dominant.
    Since Frobenius preserves the dominant chamber, the same holds for the twists $\varphi^i(\mu)$.
\end{setup}

\begin{remark}[Ekedahl--Oort stratification]\label{rem:gzip-stratification}
    The underlying topological space of the stack $\Gzip$, denoted $|\Gzip|$, is a finite poset consisting of the orbits of the $E$-action on $\mathcal{G}_k$. These orbits define the \textbf{Ekedahl--Oort stratification} on $\Gzip$ by smooth locally closed substacks.
    Let $W$ be the Weyl group of $\mathcal{G}_k$ and let $W_{\mathcal{M}_\mu}$ be the Weyl group of $\mathcal{M}_\mu$.
    Over an algebraic closure $\ol k$ of $k$, the strata are parameterized by the set ${}^{\mathcal{M}_\mu} W$ of minimal-length representatives for the quotient $W_{\mathcal{M}_\mu} \backslash W$.
    The closure relations in the topology of $|\Gzip\otimes_k\ol k|$ correspond to a partial order on ${}^{\mathcal{M}_\mu} W$ which in general is strictly finer than the Bruhat order; see \cite[Theorem~6.2 and Corollary~6.3]{algebraic-zip-data} and \cite[Theorem~3.20 and Remark~3.21]{gzip}.
\end{remark}

\begin{definition}[The $\mu$-ordinary stratum]
    The unique open dense stratum of $\Gzip$ is called the \textbf{$\mu$-ordinary stratum}, and we denote it by $\Gzip^\ord$. We call an aperture or a window \textbf{$\mu$-ordinary} if the $\G$-zip attached to it (\cref{thm:gzip-realization,rem:gzip-of-windows}) lies in this stratum.
\end{definition}

\begin{remark}\label{rem:ordinary-is-orbit-of-identity}
    The $\mu$-ordinary stratum corresponds to the longest element of ${}^{\mathcal{M}_{\mu}} W$.
    It is also the image of the $E$-orbit of the identity, because $\mathcal B\subseteq \P^+_{\varphi(\mu)}$ and $\P^-_{\mu}$ contains a Borel subgroup opposite to $\mathcal B$; see \cite[\S3.2]{koskivirta-wedhorn}.
\end{remark}

\begin{remark}[$a$-number stratification]\label{rem:p-rank-stratification}
    Assume $\mu$ is defined over $\Zp$ so that $\mu=\varphi(\mu)$.
    By the presentation in \cref{thm:gzip-stack},
    there is a natural map
    \[
        \pi\colon \Gzip \longrightarrow [\mathcal{P}_{\mu, k}^- \times_k \mathcal{P}_{\mu, k}^+ \backslash \mathcal{G}_k],
    \]
    where the stack quotient in the target is formed via the action $(a,b) \cdot g = a g b^{-1}$. The open dense big cell
    \[
        \mathcal{P}_{\mu, k}^- \mathcal{P}_{\mu, k}^+ \subseteq \mathcal{G}_k
    \]
    defines an open dense substack of the target, and the induced stratification of
    $\mathcal{G}_k$ is much coarser than the Ekedahl--Oort stratification: over $\ol k$, its strata are
    indexed by the double cosets
    \[
        W_{\mathcal{M}_\mu} \backslash W / W_{\mathcal{M}_{\mu}},
    \]
    and, in the context of Siegel Shimura varieties, this recovers the classical $a$-number
    stratification of the special fiber.
    The preimage of the open dense stratum under $\pi$ is the $\mu$-ordinary stratum
    $\Gzip^\ord$.
    Indeed, by Lang's theorem, the $E$-orbit of $1\in \G_k$ is $\P^-_{\mu,k}\P^+_{\mu,k}$.
\end{remark}

\begin{remark}\label{rem:gzip-of-windows}
    Let $\ul A=(A,I)$ be a Breuil--Kisin frame for $R$ such that $A$ is $p$-torsion free, with a generator $d$ of $I$, and let $(\mathcal Q_1,Q^-,\alpha)$ be a $1$-truncated $(\G,\mu)$-window over $\ul A$.
    In a trivialization with $Q^-=\P^-_\mu$, we have $m_{\mathcal Q_1}=C\,\varphi(\mu)(\varphi(d))^{-1}$ for some $C\in\G(A/pA)$ (\cref{rem:alternate-description-via-modifications}).
    Since $\varphi(d)\equiv d^p\pmod p$, the reduction $C\P^+_{\varphi(\mu)}$ of $\mathcal Q_1$ determined by $m_{\mathcal Q_1}$ (\cref{rem:parabolic-dilatations}) makes sense modulo $(I,p)$.
    Together with the Hodge reduction $Q^-$ and the isomorphism of $\M_{\varphi(\mu)}$-torsors $\varphi^*(Q^-/\U^-_\mu)\isoto C\P^+_{\varphi(\mu)}/\U^+_{\varphi(\mu)}$ induced by $\alpha$, it defines a $\G$-zip of type $\mu$ over $A/(I,p)\simeq R/pR$, which is represented by $C\bmod(I,p)$ in the presentation of \cref{thm:gzip-stack}.
    This zip depends on the choice of the generator $d$. If, for a unit $e\in A$, we replace $d$ with $ed$, then $C$ is replaced with $C\,\varphi(\mu)(\varphi(e))$, and the isomorphism of torsors changes by a central element of $\mathcal M_{\varphi(\mu)}$.
    The Hodge and conjugate reductions are independent of the choice of $d$, and the Hasse invariants (\cref{subsec:hasse-invariants}) change only by a unit.
\end{remark}

\begin{remark}\label{rem:computing-gzip-realization}
    Let $R$ be a $p$-torsion free perfectoid $\O$-algebra, and let $\sigma$ and $t$ be as in \cref{rem:windows-unramified}, so that $R^\flat/tR^\flat\simeq R/pR$.
    By \cref{rem:windows-unramified}, a $1$-truncated $(\G,\mu)$-window over $R$ is a $\G$-torsor $\E_1$ over $R^\flat$ together with an isomorphism $m_1\colon\sigma^*\E_1[1/t]\isoto\E_1[1/t]$ which is locally of the form $m_1=g\mu(t)^{-1}h$ with $g,h\in\G(R^\flat)$.
    By \cref{rem:parabolic-dilatations}, $m_1$ determines two reductions, the \textbf{Hodge reduction}
    \[
        T_\dR(\E_1)=h^{-1}\P^-_\mu\quad\text{of }(\sigma^*\E_1)|_{R^\flat/tR^\flat},
    \]
    and the \textbf{conjugate reduction}
    \[
        T_\conj(\E_1)=g\P^+_\mu\quad\text{of }\E_1|_{R^\flat/tR^\flat}.
    \]
    Both only depend on $m_1$, and they commute with base change.
    The $\G$-zip of the window (\cref{rem:gzip-of-windows}) has underlying torsor $(\sigma^*\E_1)|_{R^\flat/tR^\flat}$, which is the de Rham torsor $\mathcal Q_1|_{R^\flat/tR^\flat}$ of \cref{rem:alternate-description-via-modifications}. Its Hodge reduction is $T_\dR(\E_1)$, its conjugate reduction is the $\P^+_{\varphi(\mu)}$-reduction $(\sigma^*T_\conj(\E_1))|_{R^\flat/tR^\flat}$, and the isomorphism of $\M_{\varphi(\mu)}$-torsors is induced by $\sigma^*m_1$.
    Note that the conjugate reduction of the zip lives on $\sigma^*\E_1$, whereas $T_\conj(\E_1)$ lives on $\E_1$. In \cref{sec:canonical-subgroups}, we will construct lifts of $T_\conj(\E_1)$; their Frobenius pullbacks are then lifts of the conjugate reduction of the zip.

    Locally, we can change the trivialization of $\E_1$ by $g$, and so assume that $g=1$; then $m_1=\mu(t)^{-1}M$ and $T_\conj(\E_1)=\P^+_\mu$.
    In the induced trivialization of $\sigma^*\E_1$, the Hodge and conjugate reductions of the zip are $\overline M^{-1}\P^-_\mu$ and $\P^+_{\varphi(\mu)}$, and translating by $\overline M$ shows that the zip is represented by $\overline M\in\G(R/pR)$.
    In particular, when $f=1$, the window is $\mu$-ordinary if and only if $\overline M$ lies in $\P^-_\mu\P^+_\mu$, by \cref{rem:p-rank-stratification}.
\end{remark}

\begin{remark}[Filtered de Rham realization]\label{rem:filtered-de-rham-realization}
    Suppose $\mathcal A \in \BT^{\G,\mu}_\infty(R)$. Then pulling back by the filtered de Rham point $x_\dR^{\mathcal N}$ from \cref{rem:de_rham_point}, we get a \G-torsor over $\AA^1/\Gm \times \Spf R$. By the condition at geometric points in the definition of an aperture, giving such a $\G$-torsor over $\AA^1/\Gm \times \Spf R$ is equivalent to giving a $\P^-_\mu$-torsor over $R$.
    Thus, we get a canonical classifying map
    \[\BT^{\G,\mu}_{\infty} \to B\P^-_\mu\]
    which we call the \textbf{filtered de Rham realization}.
\end{remark}

\subsection{Hasse invariants}\label{subsec:hasse-invariants}
Group-theoretic Hasse invariants were constructed by Goldring and Koskivirta in \cite{strata}.
These are sections of line bundles over the closures of the Ekedahl--Oort strata of $\Gzip$ (\cref{rem:gzip-stratification}) whose nonvanishing loci are the strata.
Since it lives on $\Gzip$, this construction gives Hasse invariants on the special fibers of all Shimura varieties, via \cref{thm:syntomic-realization,thm:gzip-realization}.
In the second half of this subsection, we define finer invariants, the partial Hasse invariants, in terms of which the bounds of \cref{sec:canonical-subgroups} are stated.

\begin{setup}
    Maintain \cref{set:gzips,set:dominant} and the notation of \cref{thm:gzip-stack}.
\end{setup}

\begin{remark}\label{rem:line-bundles-on-gzip}
    Any character $\chi \in \XX^\bullet(\mathcal M_{\mu,k})$ inflates to a character of $\P_{\mu,k}^-$, and by restriction via the first projection, defines a character of the group $E$ of \cref{thm:gzip-stack}, which is called the \textbf{zip group}. This induces a line bundle on $\Gzip$, which we denote by $\mathcal{V}(\chi)$.
    Thus a section is represented by a regular function $\Theta$ with $\Theta(agb^{-1})=\chi(a)\Theta(g)$ for $(a,b)\in E$, as in \cite[\S N.4.1]{strata}.
\end{remark}

\begin{definition}[Hasse invariants]
    Let $\chi \in \XX^\bullet(\mathcal M_{\mu,k})$ be a character. A ($\mu$-ordinary) \textbf{Hasse invariant} of weight $\chi$ is a global section
    \[ \Ha \in \HH^0(\Gzip, \mathcal{V}(\chi)) \]
    whose nonvanishing locus is the $\mu$-ordinary stratum $\Gzip^\ord$.
\end{definition}

\begin{remark}
    Since the stratum $\Gzip^\ord$ is the quotient of a single $E$-orbit containing a $k$-point (\cref{rem:ordinary-is-orbit-of-identity}), it is the classifying stack of the stabilizer of that point, a finite group scheme over $k$.
    Thus $\dim_k\HH^0(\Gzip^\ord,\mathcal V(\chi))\le 1$.
    Since the restriction to the open dense stratum
    \[\HH^0(\Gzip,\mathcal V(\chi)) \to \HH^0(\Gzip^\ord, \mathcal V(\chi))\] is injective, it follows that
    $\dim_k \HH^0(\Gzip,\mathcal V(\chi))\le 1$.
\end{remark}

\begin{theorem}[Existence of Hasse invariants]\label{thm:existence-of-hasse-invariants}
    Let $\chi \in \XX^\bullet(\mathcal M_{\mu,k})$ be an $\mathcal M_{\mu,k}$-ample character (see \cite[Definition N.5.1]{strata}), that is, a character such that $\langle\chi,\alpha^\vee\rangle<0$ for every root $\alpha$ with $\langle\alpha,\mu\rangle>0$. Then there exists an integer $N \geq 1$ such that the line bundle $\mathcal{V}(N\chi)$ admits a Hasse invariant
    \[\Ha \in \HH^0(\Gzip, \mathcal{V}(N\chi)). \]
\end{theorem}

\begin{proof}
    See \cite[Theorem~5.1.4]{koskivirta-wedhorn}, and also \cite[Theorem~3.2.3 and Remark~3.2.4]{strata}. There the base field is algebraically closed, but the formation of $\HH^0(\Gzip,\mathcal{V}(N\chi))$ commutes with extension of the base field.
\end{proof}

\begin{remark}\label{rem:hasse-invariants-via-p-rank-stratification}
    Assume $\mu$ is defined over $\Zp$, and let $\pi$ be the map of \cref{rem:p-rank-stratification}.
    Any character $\eta \in \XX^\bullet(\mathcal M_{\mu,k})$ induces a character $(a,b) \mapsto \eta(a)\eta(b)^{-1}$ of $\mathcal{P}_{\mu, k}^- \times_k \mathcal{P}_{\mu, k}^+$, which defines a line bundle $\mathcal{L}(\eta)$ on the target of $\pi$.
    Choose a character $\eta$ of $\mathcal T_{\ol k}$ which is dominant, trivial on the coroots of $\mathcal M_\mu$, and strictly positive on the remaining simple coroots.
    Replacing $\eta$ by the sum of its conjugates under $\Gal(\ol k/\Fp)$, which has the same properties, we may assume that it is defined over $\Fp$; it is then a character of $\mathcal M_\mu$.
    The matrix coefficient of a highest weight vector in the representation of $\G_k$ of highest weight $\eta$ is a regular function $\Theta \colon \mathcal{G}_k \to \mathbb{A}^1_k$ with $\Theta(agb^{-1}) = \eta(a)\eta(b)^{-1}\Theta(g)$, whose nonvanishing locus is the big cell $\mathcal{P}_{\mu, k}^- \mathcal{P}_{\mu, k}^+$.
    It defines a global section of $\mathcal{L}(\eta)$.
    By definition of the zip group $E$ (\cref{thm:gzip-stack}), the pullback $\pi^*\mathcal{L}(\eta)$ to $\Gzip$ is the line bundle $\mathcal{V}(\chi)$, where $\chi = \eta-\eta\circ\varphi=(1-p)\eta$.
    Since the preimage of the big cell under $\pi$ is the $\mu$-ordinary stratum $\Gzip^\ord$ (\cref{rem:p-rank-stratification}), the pullback $\pi^*\Theta \in \HH^0(\Gzip, \mathcal{V}(\chi))$ is a Hasse invariant of weight $\chi$.
\end{remark}

\begin{example}\label{ex:hasse-gln}
    Let $(\G,\mu)=(\GL_h,\mu_d)$ as in \cref{example:BT-for-GLn}. The parabolic subgroup $\P^+_{\mu_d}$ consists of block upper triangular matrices with blocks of sizes $d$ and $h-d$, and its Levi quotient is $\mathcal{M}_{\mu_d} \cong \GL_d \times \GL_{h-d}$.
    Let $\eta$ be the character of $\mathcal{M}_{\mu_d}$ given by the determinant of the $\GL_d$-block.
    For a $p$-divisible group $G$ of height $h$ and dimension $d$ over an $\Fp$-algebra, the reduction of its covariant Dieudonn\'e module to $\P^-_{\mu_d}$ is the Hodge filtration, and $\mathcal{V}(\eta)$ becomes $\det(\Lie G) = \bigwedge^d \Lie G$.
    The corresponding Hasse invariant of \cref{rem:hasse-invariants-via-p-rank-stratification}, of weight $\chi=(1-p)\eta$, is the map $\det(\Lie G^{(p)}) \to \det(\Lie G)$ induced by the Verschiebung $V \colon G^{(p)} \to G$.
    Thus it is the classical Hasse invariant, and its truncated valuation is what is often called the \textit{Hodge height} of $G$.
\end{example}

\begin{remark}\label{rem:hasse-invariant-of-windows-over-frames}
    Let $\ul A = (A,I)$ be a Breuil--Kisin frame for $R$ such that $A$ is $p$-torsion free, and let $(\mathcal Q_1,Q^-,\alpha)$ be a $1$-truncated $(\G,\mu)$-window over $\ul A$, with $\G$-zip $z \colon \Spec R/pR \to \Gzip$ as in \cref{rem:gzip-of-windows}.
    Given a Hasse invariant $\Ha \in \HH^0(\Gzip, \mathcal{V}(\chi))$, we define the \textbf{Hasse invariant} of the window as the pullback $\Ha(\mathcal Q_1,Q^-,\alpha)=z^*\Ha \in \HH^0(\Spec R/pR, z^*\mathcal{V}(\chi))$.
    The window is $\mu$-ordinary if and only if this section vanishes nowhere.
\end{remark}

\begin{remark}
    Identifying the Hasse invariant $\Ha(\mathcal Q_1,Q^-,\alpha)$ with an element of $A/(I,p) \cong R/pR$ requires a choice of local trivialization of the line bundle $z^*\mathcal{V}(\chi)$, but any two such choices differ by a unit of $R/pR$.
    Hence the ideal of $R/pR$ generated by the Hasse invariant is well defined.
    If $R$ has a rank one valuation $\nu_p$ extending the $p$-adic valuation on $\Zp$, we define the truncated valuation of the Hasse invariant as $\min(1, \nu_p(\widetilde{\Ha})) \in [0, 1]$, where $\widetilde{\Ha} \in R$ is any lift of $\Ha(\mathcal Q_1,Q^-,\alpha)$.
    Since two lifts differ by a multiple of $p$ and two trivializations differ by a unit, this does not depend on the choices.
    For the $\Ainf$ frame of a perfectoid ring $R$, we have $A/(I,p)\simeq R^\flat/tR^\flat$, where $t$ is the reduction of a generator of $\Ker\theta$, and in the same way we get a well-defined truncated $t$-adic valuation $\min(1, \nu_t(\widetilde{\Ha}))$.
\end{remark}

\begin{remark}
    For a $1$-truncated $(\G,\mu)$-aperture $\mathcal A$ over an $\O$-algebra $R$, we write $\Ha(\mathcal A)$ for the pullback of $\Ha$ along the classifying map $\Spec R/pR\to\Gzip$ of the $\G$-zip of $\mathcal A$ (\cref{thm:gzip-realization}).
    The formation of the Hasse invariant commutes with base change: if $R \to S$ is a map of $\O$-algebras, the classifying map of $\mathcal{A}_S$ to $\Gzip$ is the composite of that of $\mathcal A$ with $\Spec S/pS \to \Spec R/pR$, so $\Ha(\mathcal{A}_S)$ is the image of $\Ha(\mathcal{A})$ under $R/pR \to S/pS$.
    If $R$ is a $k$-algebra and we base change along the absolute Frobenius $\varphi \colon R \to R$, then $\varphi^*\mathcal{A}$ is a $1$-truncated $(\G,\varphi(\mu))$-aperture. Its $\G$-zip has type $\varphi(\mu)$, and the stack of such $\G$-zips is the base change of $\Gzip$ along $\varphi\colon k\to k$. For the Frobenius twist $\varphi^*\Ha$ of the Hasse invariant, we have $(\varphi^*\Ha)(\varphi^*\mathcal{A}) = \Ha(\mathcal{A})^{\tensor p}$. In terms of truncated valuations as in the previous remark, a valuation $w$ is replaced by $\min(1,pw)$.
    As $\varphi^f$ is $k$-linear, we obtain $\Ha((\varphi^f)^*\mathcal A)=\Ha(\mathcal A)^{\tensor q}$.
\end{remark}

We now turn to partial Hasse invariants.
In \cref{sec:canonical-subgroups}, we will need the scalars by which the $f$-fold iterate of Frobenius acts on the highest weight lines determined by the conjugate reduction. These are the partial Hasse invariants, one for each $\varphi^f$-orbit of simple roots on which $\mu$ is nontrivial.
We first fix some representations of $\G$.

\begin{construction}[Highest weight representations]\label{cons:plucker-data}
    Put
    \[
        \nu\colonequals\sum_{i=0}^{f-1}\varphi^i(\mu),
        \qquad
        \tilde\nu\colonequals\sum_{i=0}^{f-1}p^i\varphi^i(\mu).
    \]
    The cocharacter $\nu$ is defined over $\Zp$ and is dominant, but it is not minuscule in general.
    The pairings of $\tilde\nu$ with characters give the powers of $t$ which occur in the $f$-fold iterate of Frobenius over the tilt of a perfectoid ring, where $\sigma(t)=t^p$.
    Since the pairings $\langle\alpha,\varphi^i(\mu)\rangle$ of a root $\alpha$ with the dominant cocharacters $\varphi^i(\mu)$ are either all nonnegative or all nonpositive, we have
    \[
        \P^+_\nu=\bigcap_{i=0}^{f-1}\P^+_{\varphi^i(\mu)}.
    \]

    After a finite unramified extension of $\O$ splitting $\T$, let $\Delta$ be the set of simple roots of $\B$, on which $\varphi$ acts. Put
    \[
        \Delta_0=\{\alpha\in\Delta:\langle\alpha,\nu\rangle=0\},\qquad
        \Delta_\nu=\Delta\setminus\Delta_0,\qquad
        J=\{\alpha\in\Delta:\langle\alpha,\mu\rangle>0\}.
    \]
    Since $\langle\alpha,\nu\rangle=\sum_i\langle\varphi^{-i}(\alpha),\mu\rangle$ is a sum of nonnegative integers, we have $\Delta_\nu=\bigcup_{i<f}\varphi^i(J)$, and since $\varphi^f(\mu)=\mu$, the sets $\Delta_\nu$ and $J$ are stable under $\varphi^f$.
    Let $\mathcal S$ be the set of $\varphi^f$-orbits in $\Delta_\nu$, and let $\mathcal J\subset\mathcal S$ be the set of orbits contained in $J$.
    Then $\varphi$ permutes $\mathcal S$, and every element of $\mathcal S$ is of the form $\varphi^i(\alpha)$ with $\alpha\in\mathcal J$.

    For $\beta\in\mathcal S$, choose a character $\lambda_\beta$ of $\T$ such that $\langle\lambda_\beta,\gamma^\vee\rangle=c$ for $\gamma\in\beta$ and $\langle\lambda_\beta,\gamma^\vee\rangle=0$ for $\gamma\in\Delta\setminus\beta$, where $c\ge1$ is an integer independent of $\beta$, and such that $\lambda_{\varphi(\beta)}=\varphi(\lambda_\beta)$ for all $\beta$; this is possible, since for sufficiently divisible $c$, there are unique characters with these pairings which are trivial on the connected centre of $\G$.
    Then $\lambda_\beta$ is fixed by $\varphi^f$, hence defined over $\O$.
    Let $\P_\beta\supset\B$ be the parabolic subgroup whose Levi quotient has simple roots $\Delta\setminus\beta$; it is the stabilizer of a highest weight line of weight $\lambda_\beta$, and
    \[
        \P^+_\mu=\bigcap_{\alpha\in\mathcal J}\P_\alpha,\qquad
        \P^+_\nu=\bigcap_{\beta\in\mathcal S}\P_\beta.
    \]
    Let $V_\beta$ be the Weyl module of highest weight $\lambda_\beta$, a representation $\rho_\beta\colon\G_\O\to\GL(V_\beta)$ on a finite free $\O$-module, and let $v_\beta\in V_\beta$ be a highest weight vector. Then $\varphi^*V_\beta\simeq V_{\varphi(\beta)}$, and the formal character of $V_\beta$ is given by Weyl's character formula. After replacing $c$ by a multiple, we may assume that the orbit maps of highest weight lines
    \[
        \G/\P_\beta\inj\mathbb P(V_\beta),\qquad
        \G/\P^+_\nu\inj\prod_{\beta\in\mathcal S}\mathbb P(V_\beta)
    \]
    are closed immersions \cite[Part~II]{jantzen}.
    The orbit map then also gives a closed immersion of $\G/\P^+_\mu$ into $\prod_{\alpha\in\mathcal J}\mathbb P(V_\alpha)$.
    Finally, we fix multihomogeneous equations for the special fiber of the second closed immersion, and let $D\ge1$ be a bound for their total degrees.
\end{construction}

\begin{lemma}\label{lem:top-weight-line}
    Let $\beta\in\mathcal S$, and let $i\ge0$ be such that $\beta\subset\varphi^i(J)$. Then the weight space of $V_\beta$ of maximal $\varphi^i(\mu)$-weight is the line spanned by $v_\beta$.
    In particular, for $\alpha\in\mathcal J$, the weight space of $V_\alpha$ of maximal $\mu$-weight is spanned by $v_\alpha$.
\end{lemma}

\begin{proof}
    Since $\mu$ is dominant and minuscule, $\langle\gamma,\varphi^i(\mu)\rangle\in\{0,1\}$ for $\gamma\in\Delta$, with value $1$ exactly on $\varphi^i(J)$.
    A weight $\lambda_\beta-\sum_\gamma n_\gamma\gamma$ of $V_\beta$ therefore has $\varphi^i(\mu)$-weight $\langle\lambda_\beta,\varphi^i(\mu)\rangle-\sum_{\gamma\in\varphi^i(J)}n_\gamma$, which is maximal if and only if $n_\gamma=0$ for all $\gamma\in\varphi^i(J)$.
    In characteristic zero, the sum of these weight spaces in the irreducible representation of highest weight $\lambda_\beta$ is the irreducible representation of the centralizer of $\varphi^i(\mu)$ with highest weight $\lambda_\beta$. It is one-dimensional, because $\lambda_\beta$ is orthogonal to the coroots of $\Delta\setminus\varphi^i(J)\subset\Delta\setminus\beta$.
    Since the formal character of $V_\beta$ is given by Weyl's character formula, the same holds for $V_\beta$.
\end{proof}

\begin{construction}[Partial Hasse invariants]\label{cons:partial-hasse-on-zips}
    Let $(\Q,\Q^-,\Q^+,\iota)$ be a $\G$-zip of type $\mu$ over a $k$-algebra $S$, and let $V$ be a representation of $\G_\O$.
    The $\P^-_\mu$-reduction $\Q^-$ gives an increasing filtration $\Fil^{\dR}_\bullet\Q(V)$ by the $\mu$-weights of $V$, with $\operatorname{gr}^{\dR}_i\Q(V)=\Q^-/\U^-_\mu\times^{\M_\mu}V_i$, and the $\P^+_{\varphi(\mu)}$-reduction $\Q^+$ gives a decreasing filtration $\Fil_{\conj}^\bullet\Q(V)$ by the $\varphi(\mu)$-weights.
    For every $\beta\in\mathcal S$ and every $i$, the isomorphism $\iota$ induces an isomorphism
    \[
        \varphi^*\bigl(\operatorname{gr}^{\dR}_i\Q(V_\beta)\bigr)\isoto\operatorname{gr}_{\conj}^i\Q(V_{\varphi(\beta)}),
    \]
    using $\varphi^*V_\beta\simeq V_{\varphi(\beta)}$. For $\gamma\in\mathcal S$, let
    \[
        \Phi_\gamma\colon\varphi^*\Q(V_{\varphi^{-1}(\gamma)})\to\Q(V_\gamma)
    \]
    be the composite of the projection onto the Frobenius pullback of the top graded piece of $\Fil^{\dR}_\bullet$, the isomorphism above in the top weight, and the inclusion of the smallest nonzero step of $\Fil_{\conj}^\bullet$, and put
    \[
        \Phi^{(f)}_\gamma\colonequals\Phi_\gamma\circ\varphi^*\Phi_{\varphi^{-1}(\gamma)}\circ\cdots\circ\varphi^{(f-1)*}\Phi_{\varphi^{-(f-1)}(\gamma)}\colon\varphi^{f*}\Q(V_\gamma)\longrightarrow\Q(V_\gamma).
    \]
    Now let $\gamma=\varphi(\alpha)$ with $\alpha\in\mathcal J$. By \cref{lem:top-weight-line}, the smallest nonzero step $\ell^+_\gamma$ of $\Fil^\bullet_{\conj}\Q(V_\gamma)$ is a line bundle, and we put
    \[
        \Ha^{\mathrm{zip}}_\gamma\colonequals\Phi^{(f)}_\gamma|_{\varphi^{f*}\ell^+_\gamma}\colon\varphi^{f*}\ell^+_\gamma\longrightarrow\ell^+_\gamma,
    \]
    a section of $(\ell^+_\gamma)^{\otimes(1-q)}$.
    This construction is functorial in $S$, so it defines sections of line bundles on $\Gzip$, and hence on $\BT_1^{\G,\mu}\tensor k$ by \cref{thm:gzip-realization}. We call them the \textbf{partial Hasse invariants}.
\end{construction}

Recall that the $\mu$-ordinary stratum is the orbit of the identity under the zip group (\cref{rem:ordinary-is-orbit-of-identity}).

\begin{lemma}\label{lem:partial-hasse-comparison}
    The partial Hasse invariants are nowhere vanishing on $\Gzip^\ord$.
    Consequently, if $\Ha$ is a $\mu$-ordinary Hasse invariant, there is an integer $N\ge1$ such that, for every $\gamma\in\varphi(\mathcal J)$, the pullbacks of $\Ha$ and $\Ha^{\mathrm{zip}}_\gamma$ to $\G_k$ satisfy $\Ha^N=c_\gamma\Ha^{\mathrm{zip}}_\gamma$ for some regular function $c_\gamma$ on $\G_k$.
\end{lemma}

\begin{proof}
    For the first assertion, it suffices to consider the zip of the identity, that is, the trivial torsor with $\Q^-=\P^-_\mu$, $\Q^+=\P^+_{\varphi(\mu)}$ and the canonical isomorphism $\varphi^*\M_\mu\isoto\M_{\varphi(\mu)}$.
    In this case, $\Phi_\gamma$ maps the Frobenius pullback of the line spanned by $v_{\varphi^{-1}(\gamma)}$ isomorphically onto the line spanned by $v_\gamma$, so $\Ha^{\mathrm{zip}}_\gamma$ is an isomorphism.
    For the second assertion, pull back along $\G_k\to\Gzip$. The line bundles become trivial, and the sections become regular functions on the affine Noetherian scheme $\G_k$.
    By the first assertion, the zero locus of $\Ha^{\mathrm{zip}}_\gamma$ is contained in the complement of the $\mu$-ordinary locus, which is the zero locus of $\Ha$. By the Nullstellensatz, some power of $\Ha$ lies in the ideal generated by $\Ha^{\mathrm{zip}}_\gamma$, and we take $N$ large enough to work for all $\gamma$.
\end{proof}

Let us now compute the partial Hasse invariants of windows over perfectoid rings.
For the rest of this subsection, let $R$ be a $p$-torsion free perfectoid $\O$-algebra, with $\sigma$ and $t$ as in \cref{rem:windows-unramified}, and let $(\E_1,m_1)$ be a $1$-truncated $(\G,\mu)$-window over $R$.
For a representation $V$ of $\G_\O$, we write $\E_1(V)$ for the associated vector bundle over $R^\flat$, formed using $\O\to k\to R^\flat$.

\begin{construction}[Frobenius on the vector bundles $\E_1(V_\beta)$]\label{cons:normalized-frobenius}
    For $\gamma\in\mathcal S$, the Frobenius $m_1$ induces a map $\sigma^*(\E_1(V_{\varphi^{-1}(\gamma)}))=(\sigma^*\E_1)(V_\gamma)\to\E_1(V_\gamma)$ after inverting $t$. We rescale it by the smallest power of $t$ for which it extends over $R^\flat$ (\cref{lem:normalized-frobenius}), and put
    \[
        A_\gamma\colonequals t^{\langle\lambda_\gamma,\mu\rangle}\rho_\gamma(m_1)\colon\sigma^*\E_1(V_{\varphi^{-1}(\gamma)})[1/t]\longrightarrow\E_1(V_\gamma)[1/t].
    \]
    Since $\varphi^f$ acts trivially on $\O$, we have $\sigma^{f*}(\E_1(V_\beta))=(\sigma^{f*}\E_1)(V_\beta)$, and for $\beta\in\mathcal S$ we put
    \[
        B_{\beta,1}\colonequals t^{\langle\lambda_\beta,\tilde\nu\rangle}\rho_\beta(m_1^{[f]})\colon
        \sigma^{f*}\E_1(V_\beta)[1/t]\longrightarrow\E_1(V_\beta)[1/t].
    \]
    Since $\langle\lambda_\beta,\tilde\nu\rangle=\sum_ip^i\langle\varphi^{-i}(\lambda_\beta),\mu\rangle$, we have
    \[
        B_{\beta,1}=A_\beta\circ\sigma^*A_{\varphi^{-1}(\beta)}\circ\cdots\circ\sigma^{(f-1)*}A_{\varphi^{-(f-1)}(\beta)}.
    \]
    By \cref{rem:windows-unramified}, the factor $\sigma^{i*}m_1$ of $m_1^{[f]}$ is locally $\sigma^i(g)\,\varphi^i(\mu)(t^{p^i})^{-1}\sigma^i(h)$, and $t^{p^i\langle\lambda_\beta,\varphi^i(\mu)\rangle}$ cancels the most negative power of $t$ occurring in $\rho_\beta(\varphi^i(\mu)(t^{p^i})^{-1})$.

    For $\alpha\in\mathcal J$, let $\ell_\alpha\subset\E_1(V_\alpha)|_{R^\flat/tR^\flat}$ be the line determined by the conjugate reduction: if $T_\conj(\E_1)=g\P^+_\mu$, then $\ell_\alpha$ is spanned by $\rho_\alpha(g)v_\alpha$. This is well defined because $\P^+_\mu\subset\P_\alpha$.
\end{construction}

\begin{lemma}\label{lem:normalized-frobenius}
    The maps $A_\gamma$ and $B_{\beta,1}$ extend over $R^\flat$, and $\bigwedge^2B_{\beta,1}$ is divisible by $t$.
    If $\alpha\in\mathcal J$, then the images of $A_\alpha\bmod t$ and $B_{\alpha,1}\bmod t$ lie in $\ell_\alpha$.
\end{lemma}

\begin{proof}
    Write $m_1=g\mu(t)^{-1}h$ locally. In a basis of $V_\gamma$ consisting of weight vectors, we have
    \[
        A_\gamma=\rho_\gamma(g)\operatorname{diag}\bigl(t^{\langle\lambda_\gamma-\chi,\mu\rangle}\bigr)\rho_\gamma(h),
    \]
    where $\chi$ runs over the weights of $V_\gamma$. Since $\lambda_\gamma-\chi$ is a sum of positive roots and $\mu$ is dominant, the exponents are nonnegative, so $A_\gamma$ extends over $R^\flat$, and hence so does $B_{\beta,1}$.
    If $\alpha\in\mathcal J$, then by \cref{lem:top-weight-line}, the only weight $\chi$ of $V_\alpha$ with $\langle\lambda_\alpha-\chi,\mu\rangle=0$ is $\lambda_\alpha$, with multiplicity one, so $A_\alpha\bmod t$ has image $\rho_\alpha(g)\langle v_\alpha\rangle=\ell_\alpha$. Since $B_{\alpha,1}$ is the composite of $A_\alpha$ with maps which extend over $R^\flat$, the same holds for $B_{\alpha,1}$.
    Finally, let $\beta\in\mathcal S$, and choose $i$ with $\beta\subset\varphi^i(J)$. In the representation $V_\beta$, the factor $\sigma^{i*}A_{\varphi^{-i}(\beta)}$ of $B_{\beta,1}$ is $\sigma^i(g)\operatorname{diag}(t^{p^i\langle\lambda_\beta-\chi,\varphi^i(\mu)\rangle})\sigma^i(h)$, so it has rank at most one modulo $t^{p^i}$ by \cref{lem:top-weight-line}. Hence its second exterior power is divisible by $t^{p^i}$, and since the other factors extend over $R^\flat$, $\bigwedge^2B_{\beta,1}$ is divisible by $t$.
\end{proof}

\begin{definition}\label{def:partial-hasse-invariants}
    Let $\alpha\in\mathcal J$. The \textbf{partial Hasse invariant} of $(\E_1,m_1)$ at $\alpha$ is the map of line bundles over $R^\flat/tR^\flat\simeq R/pR$
    \[
        \Ha_\alpha(\E_1)\colonequals(B_{\alpha,1}\bmod t)|_{\sigma^{f*}\ell_\alpha}\colon\sigma^{f*}\ell_\alpha\longrightarrow\ell_\alpha,
    \]
    which makes sense by \cref{lem:normalized-frobenius}.
    Equivalently, $\Ha_\alpha(\E_1)$ is a section of $\ell_\alpha\otimes(\sigma^{f*}\ell_\alpha)^\vee\simeq\ell_\alpha^{\otimes(1-q)}$, and we write $\mf h_\alpha\subset R/pR$ for the ideal it generates.
    If $R=\OO_C$ for a complete algebraically closed extension $C$ of $\O[1/p]$, we trivialize the two lines and also write $\Ha_\alpha(\E_1)$ for the resulting element of $\OO_{C^\flat}/t$. Let $\nu_t$ be the valuation on $\OO_{C^\flat}$ normalized by $\nu_t(t)=1$, and put
    \[
        w_\alpha(\E_1)=\min\{\nu_t(\widetilde{\Ha}_\alpha),1\},\qquad
        w(\E_1)=\max_{\alpha\in\mathcal J}w_\alpha(\E_1),
    \]
    where $\widetilde{\Ha}_\alpha\in\OO_{C^\flat}$ is any lift of $\Ha_\alpha(\E_1)$; if $\mathcal J$ is empty, we put $w(\E_1)=0$.
\end{definition}

These invariants agree with those of \cref{cons:partial-hasse-on-zips} up to a Frobenius twist, since the $\G$-zip of the window lives on $\sigma^*\E_1$ (\cref{rem:computing-gzip-realization}).

\begin{lemma}\label{lem:partial-hasse-on-zips}
    For every $\alpha\in\mathcal J$, the pullback of $\Ha^{\mathrm{zip}}_{\varphi(\alpha)}$ along the $\G$-zip of $(\E_1,m_1)$ is $\sigma^*\Ha_\alpha(\E_1)$.
\end{lemma}

\begin{proof}
    Write $m_1=g\mu(t)^{-1}h$ locally, and let $\gamma\in\mathcal S$. By the formula for $A_\gamma$ in the proof of \cref{lem:normalized-frobenius}, $A_\gamma\bmod t$ is the composite of the projection of $(\sigma^*\E_1)(V_\gamma)|_{R^\flat/tR^\flat}$ onto the top graded piece of the filtration defined by $T_\dR(\E_1)$, the map induced by $m_1$ on this graded piece, and the inclusion of the smallest nonzero step of the filtration of $\E_1(V_\gamma)|_{R^\flat/tR^\flat}$ defined by $T_\conj(\E_1)$.
    Pulling back along $\sigma$ and using $\sigma^*(\E_1(V_\gamma))=(\sigma^*\E_1)(V_{\varphi(\gamma)})$, we find that $\sigma^*(A_\gamma\bmod t)=\Phi_{\varphi(\gamma)}$, since the map induced by $\sigma^*m_1$ on graded pieces is the isomorphism $\iota$ of the zip. Hence $\sigma^*(B_{\alpha,1}\bmod t)=\Phi^{(f)}_{\varphi(\alpha)}$, and restricting to $\sigma^{f*}(\sigma^*\ell_\alpha)$, where $\sigma^*\ell_\alpha=\ell^+_{\varphi(\alpha)}$ is the smallest nonzero step of the conjugate filtration of the zip, gives the assertion.
\end{proof}

\begin{remark}\label{rem:partial-hasse-choices}
    The partial Hasse invariants of windows commute with base change between $p$-torsion free perfectoid $\O$-algebras, and replacing $\xi$ by a unit multiple multiplies each of them by a unit. Since the $V_\beta$ are compatible with Frobenius, their construction descends from the unramified extension of $\O$ splitting $\T$.
    If $m_1=\mu(t)^{-1}$, then $B_{\beta,1}$ is the identity on the highest weight line, so every $\Ha_\alpha(\E_1)$ is a unit and $w(\E_1)=0$.
    On the other hand, the partial Hasse invariants do depend on the choices made in \cref{cons:plucker-data}.
    Replacing a highest weight line by its $e$-th tensor power raises the corresponding partial Hasse invariant to the $e$-th power, and replacing $m_1^{[f]}$ by its $r$-fold iterate replaces $\Ha_\alpha(\E_1)$ by $\Ha_\alpha(\E_1)^{1+q+\cdots+q^{r-1}}$, and hence $w_\alpha(\E_1)$ by $\min\{(1+q+\cdots+q^{r-1})w_\alpha(\E_1),1\}$.
    The bounds in \cref{sec:canonical-subgroups} depend on these choices, but the canonical reductions constructed there do not.
\end{remark}

\begin{remark}\label{rem:partial-hasse-f1}
    Suppose $f=1$, and work in a trivialization in which $m_1=\mu(t)^{-1}M$, as in \cref{rem:computing-gzip-realization}.
    Then $B_{\alpha,1}=\operatorname{diag}(t^{\langle\lambda_\alpha-\chi,\mu\rangle})\rho_\alpha(M)$ and $\ell_\alpha$ is spanned by $v_\alpha$, so $\Ha_\alpha(\E_1)$ is represented by $\Theta_\alpha(\overline M)$, where $\Theta_\alpha(x)$ is the coefficient of $v_\alpha$ in $\rho_\alpha(x)v_\alpha$.
    Since $\U^-_\mu$ lowers $\mu$-weights and $\M_\mu$ acts on $v_\alpha$ through $\lambda_\alpha$, we have
    \[
        \Theta_\alpha(axb^{-1})=\lambda_\alpha(a)\lambda_\alpha(b)^{-1}\Theta_\alpha(x)\qquad(a\in\P^-_\mu,\ b\in\P^+_\mu).
    \]
    The product $\Theta=\prod_{\alpha\in\mathcal J}\Theta_\alpha$ is the matrix coefficient of the tensor product of the highest weight vectors, hence a function as in \cref{rem:hasse-invariants-via-p-rank-stratification}, for the character $\eta=\sum_\alpha\lambda_\alpha$.
    Let $\Ha$ be the Hasse invariant defined by $\Theta$ as in \cref{rem:hasse-invariants-via-p-rank-stratification}. Since the zip of the window is represented by $\overline M$, we have $\Ha(\E_1)=\Theta(\overline M)=\prod_{\alpha\in\mathcal J}\Ha_\alpha(\E_1)$ in this trivialization; in particular, $\Ha(\E_1)$ lies in every ideal $\mf h_\alpha$.
    When $f=1$, we will always work with this Hasse invariant, or with the following variant of it.

    In the case of Shimura varieties, we want a Hasse invariant whose weight is a multiple of the character $\chi_{\mathrm{can}}$ with which $\M_\mu$ acts on $\det((\Lie\G/\Lie\P^-_\mu)^\vee)$ (\cref{rem:automorphic-vector-bundles}). This character is minus the sum of the roots in $\U^+_\mu$, and it is defined over $\Zp$.
    Thus $n_\alpha\colonequals-\langle\chi_{\mathrm{can}},\gamma^\vee\rangle$ is a positive integer depending only on the orbit $\alpha\in\mathcal J$ of $\gamma\in J$, and, with $c$ as in \cref{cons:plucker-data}, the character $\psi\colonequals\sum_{\alpha\in\mathcal J}n_\alpha\lambda_\alpha+c\,\chi_{\mathrm{can}}$ of $\T$ is orthogonal to all coroots, and so extends to a character of $\G$.
    As above, $\prod_{\alpha\in\mathcal J}\Theta_\alpha^{n_\alpha}$ then gives a Hasse invariant of weight $(1-p)\sum_\alpha n_\alpha\lambda_\alpha$. On the other hand, $\psi(b)=\psi(a)^p$ for $(a,b)$ in the zip group, so $\psi$ is a nowhere vanishing section of $\mathcal V((1-p)\psi)$.
    Their quotient is a Hasse invariant of weight $(p-1)c\,\chi_{\mathrm{can}}$, whose value at $\E_1$ is a unit times $\prod_{\alpha\in\mathcal J}\Ha_\alpha(\E_1)^{n_\alpha}$, and so in particular lies in every ideal $\mf h_\alpha$.
\end{remark}

\begin{example}\label{ex:rank-two}
    Let $\G=\GL_2$, $f=1$, $\mu(z)=\operatorname{diag}(z,1)$, and let $\B$ be the upper triangular Borel subgroup, so that $\P^+_\mu=\B$.
    For $a\in R^\flat$, consider the $1$-truncated window on the trivial torsor given by
    \[
        m_1=\mu(t)^{-1}M,\qquad M=\begin{pmatrix}a&1\\1&0\end{pmatrix}.
    \]
    Here $\mathcal J$ consists of the unique simple root $\alpha$, $V_\alpha$ is the standard representation, $\lambda_\alpha=(1,0)$, and $\ell_\alpha$ is spanned by $e_1$.
    We find
    \[
        B_{\alpha,1}=tm_1=\begin{pmatrix}a&1\\t&0\end{pmatrix},\qquad\Ha_\alpha(\E_1)=a\bmod t,
    \]
    which is also the classical Hasse invariant $\Theta(M)=M_{11}$. If $R=\OO_C$, then $w(\E_1)=\min\{\nu_t(a),1\}$.
\end{example}

\subsection{Cartier duality}
To define Cartier duality for $(\mathcal{G}, \mu)$-apertures, we need an analogue of the map $g \mapsto (g^\top)^{-1}$ on $\GL_n$, namely the Chevalley involution.

\begin{definition}[Chevalley involution]
    A \textbf{Chevalley involution} of $\mathcal{G}$ is an automorphism $C \colon \mathcal{G} \to \mathcal{G}$ of order $2$ which restricts to the inversion map $t \mapsto t^{-1}$ on a maximal torus $\mathcal{T} \subset \mathcal{G}$, and maps a Borel subgroup $\mathcal{B}$ containing $\mathcal{T}$ to the opposite Borel subgroup $\mathcal{B}^-$ containing $\mathcal{T}$.
\end{definition}

\begin{theorem}[Existence of Chevalley involutions]\label{thm:existence-of-chevalley-involution}
    If $\mathcal{G}$ is a \emph{split} reductive group, fixing a pinning (\emph{\'epinglage}) $(\mathcal{T}, \mathcal{B}, \{X_\alpha\}_{\alpha \in \Delta})$ yields a unique automorphism $C$ that satisfies:
    \begin{enumerate}
        \item $C(t) = t^{-1}$ for all $t \in \mathcal{T}$,
        \item $dC(X_\alpha) = -X_{-\alpha}$ for all $\alpha \in \Delta$, where $X_{-\alpha}$ is the unique element of $\mathfrak{g}_{-\alpha}$ such that $[X_\alpha, X_{-\alpha}]$ is the corresponding simple coroot $H_\alpha$.
    \end{enumerate}
    This $C$ is a Chevalley involution ($C^2 = \mathrm{id}_{\mathcal{G}}$). Because any two pinnings are conjugate by an element of the adjoint group $\mathcal{G}^{\mathrm{ad}}$, $C$ is uniquely determined up to an inner automorphism.
\end{theorem}

\begin{proof}
    See \cite[Exp.~XXIII, Th\'eor\`eme 4.1]{SGA3}.
\end{proof}

\begin{remark}
    In general, $\mathcal{G}$ is quasi-split, so it is obtained from a split group by descent along pinned automorphisms. These commute with $C$, which therefore descends to $\mathbb{Z}_p$.
\end{remark}
We thus obtain:
\begin{theorem}[Cartier duality for apertures]\label{thm:cartier-duality-apertures}
    Let $C \colon \mathcal{G} \to \mathcal{G}$ be a Chevalley involution. For any $p$-complete $\mathcal{O}$-algebra $R$ and any $n \in \mathbb{Z}_{\ge 1} \cup \{\infty\}$, $C$ induces an equivalence of groupoids
    \[ \BT_n^{\mathcal{G}, \mu}(R) \isoto \BT_n^{\mathcal{G}, -w_0\mu}(R) \]
    where $w_0$ is the longest element of the Weyl group of $\mathcal{G}$.
\end{theorem}

\begin{example}
    When $(\mathcal{G}, \mu) = (\GL_h, \mu_d)$, we may take $C(g) = (g^\top)^{-1}$.
    On representations, this is passage to the dual, and $C\circ\mu_d=-\mu_d$.
    Classical Cartier duality of Barsotti--Tate groups also involves the Breuil--Kisin twist: on modules, it is given by $L\mapsto L^\vee\{1\}$, where $\{1\}$ is the rank one module of weight $1$ whose Frobenius is $\xi^{-1}$ in a suitable basis.
    Hence classical Cartier duality replaces $\mu_d$ by $z\mapsto z\,1_h\mu_d(z)^{-1}$, which is conjugate to $\mu_{h-d}$.
\end{example}

\subsection{Quasi-isogenies}\label{subsec:quasi-isogenies}
Isogenies of $p$-divisible groups become isomorphisms after inverting $p$, which does not make sense on the syntomification.
Instead, we use the Vinberg monoid of $\G$, as in \cite{nath2026}, to define quasi-isogenies between apertures whose relative position is bounded by a cocharacter.

\begin{setup}\label{set:quasi-isogenies}
    Maintain \cref{set:main,set:dominant}; in particular, $\G$ is reductive, and $\T\subset\B\subset\G$ are defined over $\Zp$.
    Let $\mf X$ be a $p$-adic formal scheme over $\Spf\O$, and let $\mathcal A_1$ and $\mathcal A_2$ be $(\G,\mu)$-apertures over $\mf X$, with underlying $\G$-torsors $\mathcal P_1$ and $\mathcal P_2$ over $\mf X^\syn$.
\end{setup}

Although $\mu$ is only defined over $\O$, the bounds for quasi-isogenies will be cocharacters defined over $\Zp$, such as the cocharacter $\nu=\sum_{i<f}\varphi^i(\mu)$ of \cref{cons:plucker-data}. The reason is that $\mf X^\syn$ does not live over $\Spf\O$: the Hodge--Tate embedding $j_{\mathrm{HT}}$ twists the coefficients by Frobenius \cite[\S9.1]{gm}.

\begin{recollection}[The Vinberg monoid]\label{rec:vinberg}
    Let $\T_{\ad}$ be the image of $\T$ in the adjoint group of $\G$, and let $\T_{\ad}\subset\T_{\ad}^+$ be the affine toric variety associated with the monoid of characters of $\T_{\ad}$ spanned by the simple roots.
    The \textbf{Vinberg monoid} of $\G$ is an affine flat monoid scheme $V_\G$ over $\Zp$ containing $\G$, together with a homomorphism of monoids
    \[
        \mf a\colon V_\G\longrightarrow\T_{\ad}^+
    \]
    whose fiber over $1$ is $\G$; in particular, $\G\times\G$ acts on $V_\G$ by left and right multiplication, preserving the fibers of $\mf a$. See \cite[\S3.2]{zhu-xiao} and \cite[\S2]{nath2026}; when $\G$ is not split, $V_\G$ is obtained by descent from an unramified extension of $\Zp$ splitting $\T$.
    Every dominant cocharacter $\lambda$ of $\T$ extends to a homomorphism of monoids $\AA^1\to V_\G$ lying over the map $\AA^1\to\T_{\ad}^+$ induced by $\lambda$ \cite[Proposition~2.2.1]{nath2026}. We write $\lambda(a)\in V_\G(\Lambda)$ for its value at $a\in\Lambda$, also when $a$ is not invertible, and we have $\lambda(a)\lambda'(a)=(\lambda+\lambda')(a)$ for dominant cocharacters $\lambda$ and $\lambda'$ of $\T$.

    For a dominant cocharacter $\lambda$ of $\T$ defined over $\Zp$, we write $V_{\G,\lambda}$ for the fiber of $\mf a$ over the point of $\T_{\ad}^+(\Zp)$ given by $\lambda(p)$.
    It is affine and flat over $\Zp$, and stable under $\G\times\G$.
    After inverting $p$, the element $\lambda(p)$ becomes a unit of $V_\G$, and every point of $V_{\G,\lambda}\otimes\Qp$ can be written uniquely as $g\lambda(p)$ with $g$ in $\G$; we identify $V_{\G,\lambda}\otimes\Qp$ with $\G_{\Qp}$ by sending this point to the product of $g$ and $\lambda(p)$ in $\G_{\Qp}$.
    This identification is $\G\times\G$-equivariant, and for dominant cocharacters $\lambda,\lambda'$ of $\T$ defined over $\Zp$, the multiplication $V_{\G,\lambda}\times V_{\G,\lambda'}\to V_{\G,\lambda+\lambda'}$ becomes the multiplication of $\G$.
\end{recollection}

\begin{definition}[Quasi-isogenies]\label{def:quasi-isogeny}
    Let $\lambda$ be a dominant cocharacter of $\T$ defined over $\Zp$.
    A \textbf{quasi-isogeny bounded by $\lambda$} from $\mathcal A_1$ to $\mathcal A_2$, denoted $\mathcal A_1\dasharrow\mathcal A_2$, is a section over $\mf X^\syn$ of
    \[
        V_\lambda(\mathcal P_1,\mathcal P_2)\colonequals(\mathcal P_1\times_{\mf X^\syn}\mathcal P_2)\times^{\G\times\G}V_{\G,\lambda},
    \]
    where $(g_1,g_2)\in\G\times\G$ acts on $V_{\G,\lambda}$ by $x\mapsto g_2xg_1^{-1}$.
\end{definition}

\begin{remark}\label{rem:quasi-isogeny-generic-fiber}
    Let $(A,I)$ be a $p$-torsion free prism in $\mf X_\Prism$. By \cref{rec:vinberg}, a quasi-isogeny bounded by $\lambda$ gives an isomorphism $\mathcal P_1(A)[1/p]\isoto\mathcal P_2(A)[1/p]$ of $\G$-torsors, compatible with the Frobenius isomorphisms, that is, a modification in the sense of \cref{rem:modification-of-syntomic-torsors}. When $\mf X$ is flat and quasisyntomic, the quasi-isogeny is determined by these isomorphisms, since $V_{\G,\lambda}$ is flat over $\Zp$.
    Multiplication in $V_\G$ gives the composite of quasi-isogenies bounded by $\lambda$ and $\lambda'$, which is a quasi-isogeny bounded by $\lambda+\lambda'$.
\end{remark}

\begin{remark}\label{rem:quasi-isogenies-preserve-mu-ordinariness}
    Since $\mu$-ordinariness is an open condition, it can be checked at geometric points. Let $\kappa$ be an algebraically closed field of characteristic $p$.
    Using the Witt frame of $\kappa$ \cite[Example~5.4.8]{gm}, a $(\G,\mu)$-aperture over $\kappa$ is the same as a $\G$-torsor $\E$ over $W(\kappa)$ together with a modification $\varphi^*\E[1/p]\isoto\E[1/p]$ of type $-\mu$ (\cref{rem:alternate-description-via-modifications}). In particular, it gives an isocrystal with $\G$-structure over $\kappa$ in the sense of Kottwitz (see, for instance, \cite[\S3.3]{my}), and a quasi-isogeny of $(\G,\mu)$-apertures over $\kappa$ induces an isomorphism of these isocrystals.
    Since $\mu$-ordinariness can be read off from the isocrystal \cite[Proposition 7.2]{wortmann} (see also \cite[Lemma 3.6.16]{my}), quasi-isogenies preserve $\mu$-ordinariness.
\end{remark}

In characteristic $p$, the basic example of a quasi-isogeny is relative Frobenius. Since $\mu$ is only defined over $\O$, the pullback of a $(\G,\mu)$-aperture along the absolute Frobenius is a $(\G,\varphi(\mu))$-aperture, so we use the $q$-th power map instead.

\begin{theorem}[Relative $q$-Frobenius]\label{thm:relative-frobenius-quasi-isogeny}
    Let $R$ be a $k$-algebra with absolute Frobenius $F$, so that $F^f\colon R\to R$ is the $q$-th power map, which is a map of $k$-algebras. For every $(\G,\mu)$-aperture $\mathcal A$ over $R$, the pullback $\mathcal A^{(q)}\colonequals(F^f)^*\mathcal A$ is again a $(\G,\mu)$-aperture, and there is a canonical quasi-isogeny bounded by $\nu$,
    \[
        \mathrm{Frob}_{\mathcal A}\colon\mathcal A\dasharrow\mathcal A^{(q)},
    \]
    whose formation commutes with base change in $R$. We call it the \textbf{relative $q$-Frobenius} of $\mathcal A$.
    If $R$ is quasiregular semiperfect, then $\mathrm{Frob}_{\mathcal A}$ is given over the crystalline prism $\Prism_R$ by
    \[
        (m^{[f]})^{-1}\colon\E[1/p]\isoto\varphi^{f*}\E[1/p],
    \]
    where $\E$ is the $\G$-torsor over $\Prism_R$ underlying the prismatic $F$-crystal of $\mathcal A$ (\cref{rem:f-gauges-prismatic}), and $m$ is its Frobenius.
\end{theorem}

\begin{proof}
    Since $\BT_\infty^{\G,\mu}\tensor k$ has a quasisyntomic atlas (\cref{thm:gm:main}), it is enough to construct $\mathrm{Frob}_{\mathcal A}$ for quasisyntomic $R$, compatibly with base change, and by quasisyntomic descent \cite[Proposition~9.2.2]{gm}, we may assume that $R$ is quasiregular semiperfect.
    Then $\Prism_R$ is $p$-torsion free, and $R^{\mathcal N}$ is the Rees stack of the Nygaard filtration of $\Prism_R$ (\cref{rem:filtered-prismatization-syntomification}). We write the Rees algebra as $\bigoplus_i\Fil^i_{\mathcal N}\Prism_R\,u^{-i}$, and put $v=pu^{-1}$, so that $uv=p$, and $u$ and $v$ have degrees $-1$ and $1$. The de Rham embedding $j_\dR$ sets $u=1$ and $v=p$, while the Hodge--Tate embedding $j_{\mathrm{HT}}$ sets $u=p$ and $v=1$, and acts on coefficients by $\varphi$.

    By \cite[Remarks~5.5.5 and 9.2.4]{gm}, after passing to a quasisyntomic cover of $R$, which we may again take to be quasiregular semiperfect, the restriction of $\mathcal P$ to $R^{\mathcal N}$ is the trivial $\G$-torsor on which $\Gm$ acts through $\mu$, and the gluing isomorphism $j_{\mathrm{HT}}^*\mathcal P\isoto j_\dR^*\mathcal P$ is given by some $C\in\G(\Prism_R)$. Then $\E=j_\dR^*\mathcal P$, and its Frobenius is $m=C\,\varphi(\mu)(p)^{-1}$.
    Since $F^f$ acts on $\Prism_R$ by $\varphi^f$, which fixes $\mu$, the same description holds for $\mathcal A^{(q)}$, with $\varphi^f(C)$ in place of $C$.
    Consider the products
    \[
        X=\varphi^{f-1}(C)^{-1}\varphi^{f-1}(\mu)(p)\cdots\varphi(C)^{-1}\varphi(\mu)(p)\cdot C^{-1},
        \qquad
        s=\mu(v)\,X\,\mu(u)
    \]
    in the Vinberg monoid over the Rees algebra, where the $\varphi^i(\mu)(p)$ are the $\O$-points of $V_\G$ of \cref{rec:vinberg}; when $f=1$, we have $X=C^{-1}$.
    By multiplicativity, $\mf a(s)$ is the image of
    \[
        \mu(uv)\prod_{i=1}^{f-1}\varphi^i(\mu)(p)=\nu(p),
    \]
    so $s$ is a point of $V_{\G,\nu}$. It is $\Gm$-equivariant, so it gives a section of $V_\nu(\mathcal P,\mathcal P^{(q)})$ over $R^{\mathcal N}$.
    Its restrictions along $j_\dR$ and $j_{\mathrm{HT}}$ are
    \[
        j_\dR^*s=\mu(p)X=(m^{[f]})^{-1},
        \qquad
        j_{\mathrm{HT}}^*s=\varphi(X)\,\varphi(\mu)(p),
    \]
    and since $\varphi^f(\mu)=\mu$, we find $(j_\dR^*s)\,C=\varphi^f(C)\,(j_{\mathrm{HT}}^*s)$. This says that $s$ is compatible with the gluings, so it descends to a quasi-isogeny $\mathcal A\dasharrow\mathcal A^{(q)}$ bounded by $\nu$.

    It remains to see that $s$ does not depend on the choices. After inverting $p$, we have $s=\mu(u)^{-1}(m^{[f]})^{-1}\mu(u)$, so $s$ is determined by the map $(m^{[f]})^{-1}\colon\E[1/p]\isoto\varphi^{f*}\E[1/p]$, which does not depend on the trivialization. Since $V_{\G,\nu}$ is flat over $\Zp$ and the Rees algebra is $p$-torsion free, it follows that the local sections glue, and that their formation commutes with base change.
\end{proof}

\begin{remark}\label{rem:relative-frobenius-f1}
    Suppose $f=1$, so that $\nu=\mu$ is minuscule. Then, over $\Prism_R$, the relative Frobenius $m^{-1}\colon\E\dasharrow\varphi^*\E$ is the modification of type $\mu$ along the reduction of $\E|_{\Prism_R/p}$ to $\P^+_\mu$ determined by $m$, that is, along the conjugate reduction (\cref{rem:parabolic-dilatations}).
\end{remark}

\begin{remark}\label{rem:cartier-duality-quasi-isogenies}
    Let $C\colon\G\to\G$ be a Chevalley involution.
    Recall from \cref{thm:cartier-duality-apertures} that $C$ induces an equivalence $\BT_\infty^{\G,\mu}\isoto\BT_\infty^{\G,-w_0\mu}$.
    Applying $C$ and then inverting transforms a quasi-isogeny $\mathcal A_1\dasharrow\mathcal A_2$ of $(\G,\mu)$-apertures bounded by $\lambda$ into a quasi-isogeny $\mathcal A_2^C\dasharrow\mathcal A_1^C$ of $(\G,-w_0\mu)$-apertures bounded by $\lambda$.
\end{remark}

\begin{remark}
    Stacks of quasi-isogenies between apertures, and more generally of $p$-isogenies with $\G$-structure, will be studied in forthcoming work of Lee and Madapusi \cite{lm}.
\end{remark}

\section{Shimura varieties}\label{sec:shimura}

\subsection{Integral models and the syntomic realization}\label{sec:shimura-varieties}

\begin{setup}\label{set:shimura}
    As in \protect{\cite{my}}, an \textbf{unramified Shimura datum} is a triple $(G, \G, X)$ where $(G, X)$ is a Shimura datum and $\G$ is a reductive model of $G$ over $\Zp$.
    Let $E$ be its reflex field, and fix a place $v$ of $E$ above $p$. Since $G_{\Qp}$ is unramified, so is $E_v$; let $f$ be its degree over $\Qp$, $\O$ its ring of integers, $k=\O/p\O$, and $q=p^f$.
    We set $K_p = \G(\Zp)$, and only consider level subgroups $K \subset G(\AA_f)$ of the form $K_pK^p$ for a neat compact open subgroup $K^p \subset G(\AA_f^p)$.
    We call the tuple $(G, \G, X, K)$ an \textbf{unramified Shimura tuple}.
    Over the associated Shimura variety $\Sh_K$, which is defined over $E$, we have a canonical \'etale $\G^c(\Zp)$-local system $\mathbf{Et}_{K,p}$, where $\G^c$ is a reductive model over $\Zp$ of the \textit{cuspidal quotient} $G^c$; this is a technical construction for which we refer the reader to \cite[\S6.1]{my}. When $G$ is adjoint, $G= G^c.$
    We will henceforth assume that $G=G^c$, so that $\G^c=\G$ and $\mathbf{Et}_{K,p}$ is a $\G(\Zp)$-local system. In the proof of \cref{thm:perfectoid-shimura-varieties}, we reduce to the case where $G$ is adjoint.
    For $h\in X$, let $\mu_h$ be the Hodge cocharacter. It acts by $z^{-a}$ on the factor of type $(a,b)$ in the Hodge structures attached to $h$. Let $\{\mu\}$ be the conjugacy class of the inverses $\mu_h^{-1}$. It is defined over $E_v$, and we choose a representative $\mu \colon \GG_{\mathrm m, \O} \to \G_\O$ as in \cref{set:dominant}.
    We can then form the formal stack $\BT^{\G^c,-\mu}_\infty$ over $\O$.
    The cocharacter of our apertures is $-\mu$: the conjugate reduction is a reduction to $\P^+_{-\mu}=\P^-_\mu$, and the Hodge reduction is a reduction to $\P^-_{-\mu}=\P^+_\mu$.
    In \cite{my}, where the conventions for apertures are opposite to ours, $\mu_v$ denotes a representative of the class of $\mu_h$, and our stack $\BT^{\G^c,-\mu}_\infty$ is denoted $\BT^{\G^c,-\mu_v}_\infty$.
    We put $\nu=\sum_{i<f}\varphi^i(\mu)$, a cocharacter of $\G$ defined over $\Zp$; up to conjugation, the cocharacter attached to $-\mu$ in \cref{cons:plucker-data} is $-\nu$.
    When $E_v=\Qp$, for instance when $E=\QQ$, we have $\O=\Zp$, $k=\Fp$ and $\nu=\mu$.
\end{setup}

\begin{notation}[Shimura varieties]\label{not:shimura-varieties}
    For the rest of the paper, we fix a compact open subgroup of $G(\AA_f)$, chosen independently of $p$, whose component at $p$ is $\G(\Zp)$ and whose prime-to-$p$ part $K^p \subset G(\AA_f^p)$ is neat. How large $p$ has to be may depend on this subgroup. We suppress $K^p$ from the notation: for any compact open subgroup $K_p \subset \G(\Zp)$, we denote the corresponding Shimura variety by $\Sh_{K_p}$ and its integral model(s) by $\mathscr{S}_{K_p}$.
    As usual, we denote formal completions by $\widehat{\mathscr{S}}_{K_p}$.
    Adic generic fibers are denoted by calligraphic letters $\mathcal S_{K_p}$.
    We use an asterisk in the superscript to denote the minimal compactification.
    For example, $\mathcal S_{K_p}^{*}$ is the analytification of the minimal compactification $\Sh_{K_p}^*$.
\end{notation}

\begin{notation}[Level subgroups at $p$]\label{not:level-structures-at-p}
    Recall from \cref{set:shimura} the cocharacter $\nu$, which is defined over $\Zp$.
    We generalize the usual level subgroups of modular curves as follows.
    Let $\delta_n = \nu(p^n) \in \G(\QQ_p)$, and put $\Gamma_0(p^n)=\G(\Zp) \cap \delta_n^{-1} \G(\Zp) \delta_n$; this is the group $\mathcal H_{n\nu}(\Zp)$ of \cref{rem:flags-determine-hecke}. Since $n\le|\langle\alpha,n\nu\rangle|\le fn$ for every root $\alpha$ with $\langle\alpha,\nu\rangle\ne0$, it contains the preimage of $\P^+_{\nu}$ under the reduction modulo $p^{fn}$ map, and it is contained in the preimage of $\P^+_{\nu}$ under the reduction modulo $p^n$ map (\cref{rem:parabolic-dilatations}); when $f=1$, it is the preimage of $\P^+_{\mu}$ under the reduction modulo $p^n$ map.
    Let $\Gamma(p^n)$ be the kernel of the reduction map $\G(\Zp) \to \G(\ZZ/p^n\ZZ)$.
    We have $\Gamma(p^{fn})\subset\Gamma_0(p^n)$ and $\Gamma_0(p^{n+1})\subset\Gamma_0(p^n)$.
    For $n\ge1$, the index of $\Gamma_0(p^{n+1})$ in $\Gamma_0(p^n)$ is the same as that of $\nu(p)^{-1}\,\mathcal U^-_\nu(\Zp)\,\nu(p)$ in $\mathcal U^-_\nu(\Zp)$, that is, $p^{\langle2\rho,\nu\rangle}$, where $2\rho$ is the sum of the positive roots.
    Note that $\P^+_\nu$ is opposite to the parabolic subgroup $\P^+_{-\nu}$ of the canonical reductions (\cref{prop:canonical-frobenius-lifting-apertures}). This is why, as in \cite{torsion}, the tower of \cref{rem:overconvergent-anticanonical-tower} is called anticanonical.
\end{notation}

\begin{remark}[$p$-Hecke correspondences]\label{rem:p-hecke-correspondences}
    Fix an element $h \in G(\QQ_p)$, and put $\G(\Zp)_h \colonequals \G(\Zp) \cap h\G(\Zp)h^{-1}$.
    This subgroup gives a Hecke correspondence:
    \[\begin{tikzcd}
            & \Sh_{\G(\Zp)_h} \arrow[dl, "s_h"'] \arrow[dr, "t_h"] & \\
            \Sh_{\G(\Zp)} & & \Sh_{\G(\Zp)}
        \end{tikzcd}\]
    Here $t_h$ is the projection, and $s_h$ is induced by $g \mapsto h^{-1} g h$, that is, by right multiplication by $h$ on the tower of the Shimura varieties $\Sh_{K_p}$.
    Multiplication on the right by $h$ also gives an isomorphism $r_h\colon\Sh_{\G(\Zp)_h}\isoto\Sh_{\G(\Zp)_{h^{-1}}}$, because $h^{-1}\G(\Zp)_hh=\G(\Zp)_{h^{-1}}$. We therefore have $s_h=t_{h^{-1}}\circ r_h$ and $t_h=s_{h^{-1}}\circ r_h$. The map $r_h$ extends to an isomorphism of the corresponding minimal compactifications. In particular, $s_h$, as well as $t_h$, extends to a finite map $\Sh^*_{\G(\Zp)_h}\to\Sh^*_{\G(\Zp)}$.
    Let $\operatorname{Loc}_{\G(\Zp)}= [*/\underline{\G(\Zp)}]$ be the classifying stack of \'etale $\G(\Zp)$-local systems. The double coset $\G(\Zp) h \G(\Zp)$ carries a natural right action of $\G(\Zp)$, and we form the quotient stack, which is finite \'etale over $\operatorname{Loc}_{\G(\Zp)}$:
    \[ \alpha_h \colon [\underline{\G(\Zp)} h \underline{\G(\Zp)} / \underline{\G(\Zp)}] \to [*/\underline{\G(\Zp)}] = \operatorname{Loc}_{\G(\Zp)}. \]
    By \cref{set:shimura}, the Shimura variety $\Sh_{\G(\Zp)}$ carries a canonical \'etale local system that induces a \textit{$p$-adic \'etale realization map} $\Sh_{\G(\Zp)} \to \operatorname{Loc}_{\G(\Zp)}$.
    The pullback of the cover $\alpha_h$ over $\Sh_{\G(\Zp)}$ along this realization map is canonically isomorphic to the cover $t_h \colon \Sh_{\G(\Zp)_h} \to \Sh_{\G(\Zp)}$.
\end{remark}

We recall the existence of universal $(\G^c,-\mu)$-apertures over the $p$-adic completion of the integral canonical models of Bakker, Shankar, and Tsimerman \cite{bst}.

\begin{theorem}[Syntomic realization for integral canonical models]\label{thm:syntomic-realization}
    For an unramified Shimura tuple $(G, \G, X, K)$ and all $p$ sufficiently large, there is a smooth integral model $\mathscr S_K$ of $\Sh_K$ over $\OO_{E,(v)}$, called the \textbf{integral canonical model}, with $p$-adic completion $\widehat{\mathscr S}_K$, such that
    \begin{enumerate}[(1)]
        \item (Serre--Tate property) There exists a formally \'etale map, called the \textbf{syntomic realization}, of $p$-adic formal stacks over $\Spf \O$
              \[ \varpi \colon \widehat{\mathscr{S}}_K \to \BT^{\G^c,-\mu}_\infty, \]
              such that the induced $\G^c(\Zp)$-local system on the generic fiber is isomorphic to $\mathbf{Et}_{K,p}$.
        \item (Pointwise criterion) For any mixed characteristic $(0, p)$ complete discrete valuation field $F$ over $E_v$ with perfect residue field and $x \in \Sh_K(F)$, the following are equivalent:
              \begin{enumerate}[(a)]
                  \item $x \in \mathscr{S}_K(\O_F)$;
                  \item $\mathbf{Et}_{K,p}|_x$ is a crystalline $\G^c(\Zp)$-local system;
                  \item $\mathbf{Et}_{K,p}|_x$ is a potentially crystalline $\G^c(\Zp)$-local system.
              \end{enumerate}
    \end{enumerate}
\end{theorem}

\begin{proof}
    See \cite[Theorem D]{my}; the model is smooth over $\OO_{E,(v)}$ by \cite[Lemma~6.4.7]{my}.
\end{proof}

\begin{remark}[Shimura data of exceptional type]\label{rem:exceptional-shimura-data}
    Let $(G,X)$ be a Shimura datum with $G=\Res_{F/\QQ}H$ adjoint and $\QQ$-simple. Let $I$ be the set of real places of $F$, let $I_{\mathrm{nc}}\subset I$ be the set of $v$ such that $H_v=H\otimes_{F,v}\RR$ is noncompact, and let $\Sigma(X)=\{s_v:v\in I_{\mathrm{nc}}\}$ be the set of special nodes attached to $X$.
    Recall that $(G,X)$ is the adjoint datum of a Shimura datum of Hodge type if and only if it is of type $A$, $B$, $C$, $D^\RR$ or $D^{\mathbb H}$, and that $E(G,X)$ is the fixed field of the stabilizer of $\Sigma(X)$ in $\Gal(\ol\QQ/\QQ)$ \cite[\S2.3]{DeligneCorvallis}.
    We say that a Shimura datum is of \textbf{exceptional type} if some $\QQ$-simple factor of its adjoint datum is of one of the following types.
    \begin{enumerate}[(a)]
        \item Type $E_6$: $H_v\simeq E_{6(-14)}$ for $v\in I_{\mathrm{nc}}$. Complex conjugation interchanges the two special nodes, so $E(G,X)$ is a CM field.
        \item Type $E_7$: $H_v\simeq E_{7(-25)}$ for $v\in I_{\mathrm{nc}}$. The Dynkin diagram has a unique special node and no automorphisms, so $E(G,X)$ is the fixed field of the stabilizer of $I_{\mathrm{nc}}$; it is totally real, and it is $\QQ$ if and only if $I_{\mathrm{nc}}=I$.
        \item Mixed type $D$: $H$ is of type $D_n$, and for $n\ge5$, both $\mathrm{PSO}(2,2n-2)$ and $\mathrm{PSO}^*(2n)$ occur among the $H_v$; see \cite[\S2.3.8]{DeligneCorvallis} for $n=4$. Here $E(G,X)\ne\QQ$, since for $n\ge5$, the Galois action preserves the nodes $\alpha_1$, and for $n=4$, the Galois orbit of $\Sigma(X)$ contains all end nodes.
    \end{enumerate}
    In particular, if a Shimura datum of exceptional type has reflex field $\QQ$, then its exceptional factors are of type $E_7$ and noncompact at all real places.
\end{remark}

\begin{remark}[Embeddings of Shimura data of type $E_7$]\label{rem:e7-embeddings}
    Let $(\tilde G,\tilde X)\hookrightarrow(G',X')$ be an embedding of Shimura data, where the adjoint datum $(G,X)$ of $(\tilde G,\tilde X)$ is of type $E_7$. Then $E(G'^{\mathrm{ad}},X'^{\mathrm{ad}})\supset E(G,X)$.
    Indeed, $\tilde G^{\mathrm{der}}$ maps with finite kernel to a $\QQ$-simple factor $G'_1=\Res_{F'/\QQ}H'$ of $G'^{\mathrm{ad}}$, and over $\CC$, the factor of $\tilde G^{\mathrm{der}}$ at some $v\in I_{\mathrm{nc}}$ maps nontrivially to some factor $H'_{v'}$. This forces $H'$ to be of type $E_7$: $E_8$, $F_4$ and $G_2$ do not occur, $E_6$ is too small, and if $H'$ were classical, restricting a representation of $H'_{v'}$ on which its Hodge cocharacter has at most two eigenvalues, differing by $1$ \cite[\S1.3.9]{DeligneCorvallis}, would give such a representation for $E_7$ and $\omega_7^\vee$ up to a shift, which does not exist \cite[\S1.3.10]{DeligneCorvallis}.
    Each $H'_{v'}$ is therefore isogenous to the factor of $\tilde G^{\mathrm{der}}$ at a unique place $\alpha(v')\in I$, with $\alpha\colon I'\to I$ Galois equivariant and surjective, and $I'_{\mathrm{nc}}=\alpha^{-1}(I_{\mathrm{nc}})$. Hence $E(G'^{\mathrm{ad}},X'^{\mathrm{ad}})\supset E(G'_1,X'_1)=E(G,X)$ by \cref{rem:exceptional-shimura-data}(b).

    By \cite[Proposition~5.18]{hansen-johansson}, perfectoidness at infinite level passes from $(G'^{\mathrm{ad}},X'^{\mathrm{ad}})$ to its central extension $(G',X')$, and hence to $(\tilde G,\tilde X)$. So one could try to reduce to the case $f=1$ by embedding $(\tilde G,\tilde X)$ into a central extension of a Shimura datum with reflex field $\QQ$. The above shows that this is impossible in general: if $F$ is real quadratic and $I_{\mathrm{nc}}$ is a single place (such $H$ exist by \cite[Proposition~1]{prasad-rapinchuk}), then $E(G,X)\simeq F$, so for $p$ inert in $F$, the adjoint datum of every $(G',X')$ as above has $f>1$.
\end{remark}

\subsection{Relative perfectness of the syntomic realization modulo \texorpdfstring{$p$}{p}}
It is well known that a relatively perfect homomorphism of $\Fp$-algebras is formally \'etale, but not conversely.
It is shown in \cite{datta} that relative perfectness of a map of $\Fp$-algebras is equivalent to the map being b-nil formally \'etale, where `b-nil' stands for `bounded nil'. The following is a straightforward generalization of this notion to stacks:

\begin{definition}[B-nil formal smoothness, unramifiedness, and \'etaleness]
    A morphism $f \colon \mathcal{X} \to \mathcal{Y}$ of (possibly nonalgebraic) stacks over $\FF_p$ is called \textbf{b-nil formally smooth} (resp.\ \textbf{b-nil formally unramified}, \textbf{b-nil formally \'etale}) if for every affine scheme $S$ over $\FF_p$ and every closed subscheme $S_0 \subset S$ defined by an ideal sheaf $\mathcal{I} \subset \OO_S$ such that $\mathcal{I}^{[p]} = 0$ ($\mathcal I^{[p]}$ is the ideal sheaf generated by $p$th powers of local sections of $\mathcal I$), the canonical restriction functor
    \[ \mathcal{X}(S) \to \mathcal{X}(S_0) \times_{\mathcal{Y}(S_0)} \mathcal{Y}(S) \]
    is essentially surjective (resp.\ fully faithful, an equivalence of groupoids).
\end{definition}

\begin{remark}
    Smooth (resp. unramified, \'etale) morphisms are b-nil formally smooth (resp. unramified, \'etale). These notions are stable under base change.
\end{remark}

\begin{proposition}[B-nil formally \'etale $\Leftrightarrow$ relatively perfect]\label{prop:bnil-etale-iff-relatively-perfect}
    Let $f \colon \mathcal{X} \to \mathcal{Y}$ be a morphism of stacks over $\FF_p$ that is representable by Deligne--Mumford stacks. Then $f$ is b-nil formally \'etale if and only if $f$ is relatively perfect (that is, the relative Frobenius $F_{\mathcal{X}/\mathcal{Y}} \colon \mathcal{X} \to \mathcal{X}^{(p)} \colonequals \mathcal{X} \times_{\mathcal{Y}, F_{\mathcal{Y}}} \mathcal{Y}$ is an isomorphism).
\end{proposition}

\begin{proof}
    First, assume $f$ is relatively perfect.
    Let $S_0 \hookrightarrow S$ be a closed immersion of affine schemes defined by an ideal $\mathcal{I}$ with $\mathcal{I}^{[p]} = 0$. The absolute Frobenius $F_S \colon S \to S$ factors canonically as $S \to S_0 \hookrightarrow S$. The argument of \cite[Lemma 3.17]{datta} is purely categorical; applied to the groupoids of points $\mathcal{X}(S)$ and $\mathcal{Y}(S)$, it shows that the canonical functor $\mathcal{X}(S) \to \mathcal{X}(S_0) \times_{\mathcal{Y}(S_0)} \mathcal{Y}(S)$ is an equivalence.

    Conversely, assume $f$ is b-nil formally \'etale. Let $V \to \mathcal{Y}$ be a map from an affine scheme.
    The projection $W \colonequals \mathcal{X} \times_{\mathcal{Y}} V \to V$ is b-nil formally \'etale, and $W$ is a Deligne--Mumford stack by assumption.
    Choose an \'etale covering family $\{U_i \to W\}$ where each $U_i$ is an affine scheme. The composition $U_i \to W \to V$ is a composition of an \'etale map and a b-nil formally \'etale map, so it is a b-nil formally \'etale morphism of affine schemes. By \cite[Theorem 3.23]{datta}, its relative Frobenius $F_{U_i/V} \colon U_i \to U_i^{(p)}$ is an isomorphism.
    Because the map $U_i \to W$ is \'etale, the relative Frobenius commutes with base change along it, that is, $U_i\simeq U_i^{(p)}\times_{W^{(p)}}W$. Since each $F_{U_i/V}$ is an isomorphism and $\{U_i^{(p)} \to W^{(p)}\}$ is an \'etale covering family, descent implies $F_{W/V}$ is an isomorphism. As $F_{W/V}$ is the base change of $F_{\mathcal{X}/\mathcal{Y}}$ to $V$, it follows that $F_{\mathcal{X}/\mathcal{Y}}$ is an isomorphism, that is, $f$ is relatively perfect.
\end{proof}

\begin{proposition}\label{prop:abstract-serre-tate}
    Let $k$ be a field of characteristic $p$, and let $f \colon X \to \mathcal{Y}$ be a formally \'etale morphism of stacks over $k$, where $X$ is a scheme locally of finite presentation over $k$.
    Suppose that $\mathcal{Y} \simeq \varprojlim_{n \ge 1} \mathcal{Y}_n$, where each $\mathcal{Y}_n$ is an Artin stack locally of finite presentation over $k$ with affine diagonal, and the transition maps $\mathcal{Y}_{n+1} \to \mathcal{Y}_n$ are smooth.
    Then $f$ is relatively perfect and b-nil formally \'etale.
\end{proposition}

\begin{proof}
    We may work on an affine open $U \subset X$. Write $f_n \colon U \to \mathcal{Y}_n$ for the composite map.
    First, we show that the projection $\mathcal{Y} \to \mathcal{Y}_n$ is formally smooth. Let $T_0 \hookrightarrow T$ be a square-zero thickening of affine schemes, let $y_0 \in \mathcal{Y}(T_0)$, and choose a lift $y_n \in \mathcal{Y}_n(T)$ of its $n$th truncation.
    Smoothness of $\mathcal{Y}_{n+1} \to \mathcal{Y}_n$ allows us to lift the $(n+1)$st truncation of $y_0$ over $y_n$, together with the prescribed identification over $T_0$.
    These lifts exist over the affine scheme $T$ itself by \cite[\href{https://stacks.math.columbia.edu/tag/0DNZ}{Tag 0DNZ}]{stacks}.
    Repeating this for $n+1,n+2,\ldots$ gives a compatible system, hence a lift in $\mathcal{Y}(T)$ with the prescribed $n$th truncation.
    Formal \'etaleness of $U \to \mathcal{Y}$ now implies that $f_n$ is formally smooth.
    Moreover, $f_n$ is locally of finite presentation by \cite[\href{https://stacks.math.columbia.edu/tag/06Q6}{Tag 06Q6}]{stacks}, since $U$ and $\mathcal{Y}_n$ are locally of finite presentation over $k$.
    Thus $f_n$ is smooth by the infinitesimal lifting criterion \cite[\href{https://stacks.math.columbia.edu/tag/0DP0}{Tag 0DP0}]{stacks}.

    Let $S\to\mathcal{Y}$ be a map from an affine scheme $S=\Spec A$. Because $\mathcal{Y}_n$ has affine diagonal, the scheme $U \times_{\mathcal{Y}_n} S$ is affine: its map to $U \times_k S$ is a base change of that diagonal.
    We can therefore write
    \[
        U \times_{\mathcal{Y}_n} S = \Spec B_n,
        \qquad
        U \times_{\mathcal{Y}} S = \varprojlim_n \Spec B_n
        = \Spec B,\quad B=\varinjlim_n B_n.
    \]
    Each $B_n$ is a smooth $A$-algebra, so $B$ is an ind-smooth $A$-algebra.
    On the other hand, $\Spec B \to \Spec A$ is formally \'etale, being a base change of $U \to \mathcal{Y}$; hence $\Omega^1_{B/A}=0$.

    For each $n$, the degree-zero Cartier isomorphism gives an exact sequence of $A$-modules
    \[
        0 \longrightarrow B_n \otimes_{A,F_A} A
        \xrightarrow{\ b\otimes a\,\mapsto\,ab^p\ } B_n
        \xrightarrow{\ d\ } \Omega^1_{B_n/A};
    \]
    see \cite[Definition E.10 and Remark E.11]{bhatt-lurie-absolute-prismatic}.
    These sequences are functorial in $n$. Since filtered colimits are exact and commute with tensor products and K\"ahler differentials, we obtain
    \[
        0 \longrightarrow B \otimes_{A,F_A} A
        \xrightarrow{\ b\otimes a\,\mapsto\,ab^p\ } B
        \xrightarrow{\ d\ } \Omega^1_{B/A}=0.
    \]
    Thus the relative Frobenius of $\Spec B$ over $\Spec A$ is an isomorphism.
    This holds for every affine $S \to \mathcal{Y}$, so $U \to \mathcal{Y}$ is relatively perfect.
    Since relative perfectness is Zariski local on the source, $f$ is relatively perfect as well.
    The affine fiber products above also show that $f$ is representable by schemes, and its b-nil formal \'etaleness follows from \cref{prop:bnil-etale-iff-relatively-perfect}.
\end{proof}

\begin{corollary}[The syntomic realization is relatively perfect modulo $p$]\label{cor:mod-p-syntomic-realization-is-relatively-perfect}
    The map $\varpi_k \colon \widehat{\mathscr{S}}_{K} \tensor k \to \BT_\infty^{\G^c,-\mu} \tensor k$ is relatively perfect and b-nil formally \'etale.
\end{corollary}

\begin{proof}
    Apply \cref{prop:abstract-serre-tate} with $X=\widehat{\mathscr{S}}_{K} \tensor k$ and $\mathcal{Y}_n=\BT_n^{\G^c,-\mu} \tensor k$.
\end{proof}

\subsection{The \texorpdfstring{$\mu$}{mu}-ordinary locus}

We briefly recall the definition of the $\mu$-ordinary locus, following \cite[\S3.6, \S7.2]{my}.

\begin{setup}\label{set:mu-ordinary-locus}
    Maintain \cref{set:main,set:gzips,set:dominant}, and put $\nu=\sum_{i<f}\varphi^i(\mu)$, a cocharacter defined over $\Zp$.
    In the following general statements, $\mu$ denotes the cocharacter of the apertures; for the Shimura datum of \cref{set:shimura}, we apply them with $-\mu$.
    Since all the $\varphi^i(\mu)$ are dominant, we have $\P^+_\nu\subset\P^+_\mu$, and $\mu$ is central in $\M_\nu$.
\end{setup}

\begin{definition}[The $\mu$-ordinary locus]\label{def:mu-ordinary-stratum}
    Recall from \cref{rem:gzip-stratification} that the stack $\Gzip$ admits a unique open dense stratum $\Gzip^{\mathrm{ord}}$.
    For any $n \in \mathbb{N} \cup \{\infty\}$, the \textbf{$\mu$-ordinary locus} of the stack of apertures is the open formal substack $\BT^{\G, \mu, \mathrm{ord}}_n \subset \BT^{\G, \mu}_n$ with special fiber
    \[\BT^{\G, \mu, \mathrm{ord}}_n \otimes\, k = (\BT^{\G, \mu}_n \otimes\, k) \times_{\Gzip} \Gzip^{\mathrm{ord}}. \]
\end{definition}

\begin{proposition}\label{prop:mu-ordinary-apertures-parabolic}
    The natural map $\BT^{\P^+_\nu,\mu}_n \to \BT^{\G,\mu}_n$ is an open immersion onto $\BT^{\G,\mu,\ord}_n$.
\end{proposition}

\begin{proof}
    See \protect{\cite[Proposition 3.6.14]{my}}. That the map is \'etale is \cite[Proposition~9.5.1]{gm}, and its image is described in \cite[Remarks~9.5.3 and~9.5.4]{gm}.
\end{proof}

There is a canonical projection $\BT^{\P^+_\nu, \mu}_n \to \BT^{\mathcal{M}_\nu,\mu}_n$ given by pushforward of torsors along $\P^+_\nu\to\M_\nu$.

\begin{theorem}\label{thm:relative-classifying-stack}
    For $n \ge 1$, the formal stack $\BT^{\M_\nu,\mu}_n$ is \'etale over $\O$ and (non-canonically) isomorphic to the formal classifying stack of the finite group $\M_\nu(\ZZ/p^n\ZZ)$, and $\BT^{\P^+_\nu, \mu}_n \to \BT^{\M_\nu,\mu}_n$ is the relative classifying stack of a finite locally free group scheme over $\BT^{\M_\nu,\mu}_n$.
\end{theorem}

\begin{proof}
    See \protect{\cite[Proposition 3.6.8]{my}}.
\end{proof}

\begin{remark}
    The fibers of the map $\BT^{\P^+_\nu,\mu}_n \to \BT^{\mathcal{M}_\nu,\mu}_n$ of \cref{thm:relative-classifying-stack} are as follows.
    Let $\mathcal{U}^+_\nu$ be the unipotent radical of $\P^+_\nu$, on which $\mathcal{M}_\nu$ acts by conjugation.
    A point in $\BT^{\mathcal{M}_\nu,\mu}_n(R)$ corresponds to an $\mathcal{M}_\nu$-torsor $\mathcal{Q}$ over $R^\syn \otimes \ZZ/p^n\ZZ$, and twisting gives a group $\mathcal{U} \colonequals \mathcal{Q} \times^{\mathcal{M}_\nu} \mathcal{U}^+_\nu$ over $R^\syn \otimes \ZZ/p^n\ZZ$, filtered by vector groups according to the $\nu$-weights.
    The fiber over $\mathcal{Q}$ sends an $R$-algebra $C$ to $\mathrm{Map}_{R^\syn\tensor \ZZ/p^n\ZZ}(C^\syn \tensor \ZZ/p^n\ZZ, B\mathcal{U})$.
    When $f=1$, the group $\mathcal{U}^+_\mu$ is a vector group, since $\mu$ is minuscule. Thus $\mathcal U$ is a vector bundle $F$-gauge with Hodge--Tate weights in $\{0,1\}$, and the fiber is the classifying stack of the $n$-truncated Barsotti--Tate group over $\BT^{\M_\mu,\mu}_n$ corresponding to $\mathcal U$ via \cite[Theorem A]{gm}.
\end{remark}

\begin{definition}[The $\mu$-ordinary locus]\label{def:global-mu-ordinary-locus}
    The \textbf{$\mu$-ordinary locus} of the integral canonical model is the open formal subscheme $\widehat{\mathscr{S}}_{K}^{\mathrm{ord}} \subset \widehat{\mathscr{S}}_{K}$ whose special fiber is the preimage of the $\mu$-ordinary stratum under the composite $\zeta\colon\widehat{\mathscr{S}}_{K}\otimes k\to\BT_1^{\G^c,-\mu}\otimes k\to\G^c\text{-}\mathrm{zip}_{-\mu}$ of the syntomic realization and the $\G^c$-zip realization (\cref{thm:gzip-realization}):
    \[ \widehat{\mathscr{S}}_{K}^{\mathrm{ord}} \otimes k \colonequals \zeta^{-1}(\G^c\text{-}\mathrm{zip}_{-\mu}^{\mathrm{ord}}). \]
\end{definition}

\begin{proposition}[Canonical Frobenius lift on $\BT_\infty^{\G^c, -\mu, \ord}$]\label{prop:canonical-frobenius-lifting-apertures}
    There is a canonical endomorphism $\widetilde{\Phi}_{\mathrm{ap}} \colon \BT_\infty^{\G^c, -\mu, \ord} \to \BT_\infty^{\G^c, -\mu, \ord}$ of $p$-adic formal stacks over $\Spf \O$, together with a canonical quasi-isogeny $\eta_{\mathcal A}\colon\mathcal A\dasharrow\widetilde\Phi_{\mathrm{ap}}(\mathcal A)$ bounded by $-\nu$ for every $\mu$-ordinary aperture $\mathcal A$, whose formation commutes with base change. They have the following properties.
    \begin{enumerate}[(i)]
        \item The endomorphism $\widetilde\Phi_{\mathrm{ap}}$ lifts the $q$-Frobenius endomorphism of $\BT_\infty^{\G^c, -\mu, \ord}\tensor k$, which sends an aperture $\mathcal A$ over a $k$-algebra with absolute Frobenius $F$ to $(F^f)^*\mathcal A$. More precisely, there is a unique isomorphism $\psi$ between $\widetilde\Phi_{\mathrm{ap}}\tensor k$ and this endomorphism which carries $\eta_{\mathcal A}$ to the relative $q$-Frobenius of $\mathcal A$ (\cref{thm:relative-frobenius-quasi-isogeny}) for every such $\mathcal A$.
        \item After base change to $\O^{\mathrm{cycl}}$, the pair $(\widetilde\Phi_{\mathrm{ap}}(\mathcal A),\eta_{\mathcal A})$ is the canonical quasi-isogeny of \cref{thm:canonical-subgroup-for-1-truncated-apertures} with $\e=0$, and the isomorphism modulo $p^c$ given there is the base change of $\psi$.
        \item After base change to $\O^{\mathrm{cycl}}$, the canonical reduction of $T_\et(\mathcal A)$ to $\mathcal H_{-\nu}(\Zp)$ given by the same theorem is induced by the reduction to $\P^+_{-\nu}(\Zp)$ coming from \cref{prop:mu-ordinary-apertures-parabolic}.
    \end{enumerate}
\end{proposition}

\begin{proof}
    By \cref{prop:mu-ordinary-apertures-parabolic}, $\BT_\infty^{\G^c,-\mu,\ord}$ is the stack of $(\P^+_{-\nu},-\mu)$-apertures.
    The conjugation action of $\Gm$ on $\P^+_{-\nu}$ through $-\nu$ extends to an action of the multiplicative monoid $\AA^1$. Thus conjugation by $(-\nu)(p)=\nu(p)^{-1}$ defines an endomorphism $\operatorname{inn}_{\nu(p)^{-1}}$ of the group scheme $\P^+_{-\nu}$ over $\Zp$. As this is the identity on $\M_{-\nu}$, it fixes $-\mu$.
    We define $\widetilde\Phi_{\mathrm{ap}}$ to be the pushforward of $(\P^+_{-\nu},-\mu)$-apertures along this endomorphism. This is the endomorphism constructed in \cite[Proposition~3.6.11]{my}; see also \cite[Remark~3.8.3]{my}.

    Let $\mathcal A$ be a $\mu$-ordinary aperture over a $p$-adic formal scheme $\mf X$ over $\Spf\O$, let $\mathcal Q^+$ be the $\P^+_{-\nu}$-torsor over $\mf X^\syn$ underlying its reduction to $\P^+_{-\nu}$, and let $\mathcal P$ and $\mathcal P'$ be the $\G^c$-torsors underlying $\mathcal A$ and $\widetilde\Phi_{\mathrm{ap}}(\mathcal A)$. Then
    \[
        V_{-\nu}(\mathcal P,\mathcal P')=\mathcal Q^+\times^{\P^+_{-\nu}}V_{\G^c,-\nu},
    \]
    where $g\in\P^+_{-\nu}$ acts on $V_{\G^c,-\nu}$ by $x\mapsto\operatorname{inn}_{\nu(p)^{-1}}(g)\,x\,g^{-1}$ (\cref{def:quasi-isogeny}).
    The element $(-\nu)(p)$ of $V_{\G^c,-\nu}(\Zp)$ (\cref{rec:vinberg}) is fixed by this action, since this holds after inverting $p$ and $\P^+_{-\nu}$ is flat over $\Zp$. Hence it defines a quasi-isogeny $\eta_{\mathcal A}\colon\mathcal A\dasharrow\widetilde\Phi_{\mathrm{ap}}(\mathcal A)$ bounded by $-\nu$, whose formation commutes with base change.
    By construction, $T_\et(\eta_{\mathcal A})$ is the Hecke modification of type $-\nu$ determined by the reduction $T_\et(\mathcal Q^+)$ of $T_\et(\mathcal A)$ to $\P^+_{-\nu}(\Zp)$ (\cref{rem:flags-determine-hecke}).

    Suppose now that $\mf X$ is flat over $\Spf\O^{\mathrm{cycl}}$, and let $(\mathcal A',\mathrm{can}_{\mathcal A})$ be as in \cref{thm:canonical-subgroup-for-1-truncated-apertures}, with $\e=0$. As both constructions commute with base change, we may assume, to compare them, that $\mf X$ is quasisyntomic.
    Over a point $\Spf\OO_C\to\mf X$ with $C$ a complete algebraically closed extension of $\O^{\mathrm{cycl}}[1/p]$, the torsor $\mathcal Q^+$ gives a reduction to $\P^+_{-\nu}$ of the window of $\mathcal A$ over $\OO_C$. With respect to a trivialization of this reduction, the Frobenius on the window takes the form $g\mu(\xi)h$ with $g,h\in\P^+_{-\nu}$ (\cref{rem:windows-unramified}). Thus the reduction is preserved by the Frobenius, and, as $\P^+_{-\nu}\subset\P^+_{-\mu}$, its reduction modulo $p$ induces the conjugate reduction (\cref{rem:computing-gzip-realization}).
    By the uniqueness in \cref{thm:canonical-parabolic-reduction,thm:higher-canonical-reduction}, applied with $w=U=0$, its truncations are the canonical reductions of level $n$ for all $n$. Hence, by \cref{rem:etale-realization-general-f}, at each geometric point of $\mf X^{\ad}$, $T_\et(\mathrm{can}_{\mathcal A})$ is the Hecke modification of type $-\nu$ associated to $T_\et(\mathcal Q^+)$ as well.
    As $\mathcal H_{-\nu}(\Zp)$ is open in $\G^c(\Zp)$, two reductions of $T_\et(\mathcal A)$ to $\mathcal H_{-\nu}(\Zp)$ coinciding at all geometric points must be equal. Thus the canonical reduction to $\mathcal H_{-\nu}(\Zp)$ of \cref{thm:canonical-subgroup-for-1-truncated-apertures} is the one induced by $T_\et(\mathcal Q^+)$, and \cref{lem:generic-fiber-functor} identifies $(\widetilde\Phi_{\mathrm{ap}}(\mathcal A),\eta_{\mathcal A})$ with $(\mathcal A',\mathrm{can}_{\mathcal A})$.

    It remains to construct $\psi$. Let $\mf X$ be a flat quasisyntomic $p$-adic formal scheme over $\Spf\O$, let $\mathcal A$ be a $\mu$-ordinary aperture over $\mf X$, and let $c\in\frac1{p-1}\ZZ[1/p]$ with $0<c<1$, so that $\O^{\mathrm{cycl}}/(p^c)$ is a quasiregular semiperfect $k$-algebra. Put $\mf X_0=\mf X\tensor_\O\O^{\mathrm{cycl}}/(p^c)$.
    Then, by \cref{thm:canonical-subgroup-for-1-truncated-apertures}, we have an isomorphism $\widetilde\Phi_{\mathrm{ap}}(\mathcal A)\isoto(F^f)^*\mathcal A$ over $\mf X_0$ taking $\eta_{\mathcal A}$ to the relative $q$-Frobenius.
    As in the proof of that theorem, there is at most one such isomorphism over any quasisyntomic $k$-scheme: over quasiregular semiperfect covers, any two differ by an automorphism which is the identity on the associated $F$-crystal after inverting $p$, hence the identity by \cref{rem:f-gauges-prismatic}.
    Thus the two pullbacks to $\mf X_0\times_{\mf X\tensor k}\mf X_0$ of our isomorphism agree, and it descends to an isomorphism $\psi_{\mathcal A}$ over $\mf X\tensor k$ (\cref{thm:pentland-quasisyntomic-descent}) taking $\eta_{\mathcal A}$ to the relative $q$-Frobenius, independent of $c$ and compatible with base change in $\mf X$.
    Applying this to the $\mu$-ordinary locus of a quasisyntomic atlas $\Spf B_0\to\BT_\infty^{\G^c,-\mu}$ as in \cref{cons:perfectoid-cover-of-charts}, and to its fiber product with itself over $\BT_\infty^{\G^c,-\mu}$, which is again flat and quasisyntomic, gives $\psi$ and its uniqueness. The isomorphism modulo $p^c$ of \cref{thm:canonical-subgroup-for-1-truncated-apertures} is, by construction, the base change of $\psi$.
\end{proof}

We now use the relative perfectness of $\varpi$ modulo $p$ (\cref{cor:mod-p-syntomic-realization-is-relatively-perfect}) to construct canonical Frobenius lifts on the $\mu$-ordinary loci of Shimura varieties (cf. \cite[Corollary 7.2.11]{my} and \cite[Proposition 6.6]{bst-2}).
On generic fibers, this lift, as well as the lifts over neighbourhoods of the $\mu$-ordinary locus in \cref{sec:perfectoid-shimura-varieties}, is given by the following maps, which are obtained from Hecke correspondences (cf.\ \cite[Lemma~7.2.7]{my}).
Put $h=\nu(p)$, so that, in the notation of \cref{rem:p-hecke-correspondences}, the group $\G(\Zp)_h=\G(\Zp)\cap\nu(p)\G(\Zp)\nu(p)^{-1}$ is the group $\mathcal H_{-\nu}(\Zp)$ of \cref{rem:flags-determine-hecke}.
In what follows, $(-)^\an$ denotes the analytification functor over $E_v$.

\begin{lemma}\label{lem:hecke-map}
    Let $U\subset\Sh_K^{\an}$ be an open subspace over which the canonical local system $\mathbf{Et}_{K,p}$ has a reduction $\mathcal L$ to $\mathcal H_{-\nu}(\Zp)$.
    Then there is a canonical map $\Phi'_{\mathcal L}\colon U\to\Sh_K^{\an}$, the composite of $s_h^{\an}$ with a section of $t_h^{\an}$ over $U$, such that the pullback of $\mathbf{Et}_{K,p}$ along $\Phi'_{\mathcal L}$ is the pushforward of $\mathcal L$ along $\operatorname{inn}_{\nu(p)^{-1}}\colon\mathcal H_{-\nu}(\Zp)\to\G(\Zp)$.
\end{lemma}

\begin{proof}
    By \cref{rem:p-hecke-correspondences}, the restriction of $t_h^{\an}$ to $U$ is the pullback of $\alpha_h^{\an}$ along the \'etale realization, which factors through the classifying map $U\to\operatorname{Loc}_{\mathcal H_{-\nu}(\Zp)}^{\an}$ of $\mathcal L$. It is therefore the pullback along this map of
    \[
        [\underline{\G(\Zp)}h\underline{\G(\Zp)}/\underline{\G(\Zp)}]^{\an}\times_{\operatorname{Loc}_{\G(\Zp)}^{\an}}\operatorname{Loc}_{\mathcal H_{-\nu}(\Zp)}^{\an}\simeq[\underline{\G(\Zp)}h\underline{\G(\Zp)}/\underline{\mathcal H_{-\nu}(\Zp)}]^{\an}.
    \]
    Since $\mathcal H_{-\nu}(\Zp)\,h\subset h\,\G(\Zp)$, the coset $h\G(\Zp)$ is fixed by $\mathcal H_{-\nu}(\Zp)$, and so it gives a section
    \[
        \operatorname{Loc}_{\mathcal H_{-\nu}(\Zp)}^{\an}\longrightarrow[\underline{\G(\Zp)}h\underline{\G(\Zp)}/\underline{\mathcal H_{-\nu}(\Zp)}]^{\an},
    \]
    hence a section $\sigma$ of $t_h^{\an}$ over $U$. Put $\Phi'_{\mathcal L}=s_h^{\an}\circ\sigma$. Since $s_h$ is induced by the conjugation $g\mapsto h^{-1}gh$ (\cref{rem:p-hecke-correspondences}), the pullback of $\mathbf{Et}_{K,p}$ along $\Phi'_{\mathcal L}$ is as asserted.
\end{proof}

\begin{theorem}[Canonical Frobenius lift on the $\mu$-ordinary locus]\label{thm:canonical-frobenius-lift-mu-ordinary}
    There exists a unique endomorphism $\widetilde{\Phi}$ of $\widehat{\mathscr{S}}_{K}^{\mathrm{ord}}$ over $\Spf \O$ which lifts the $q$-Frobenius endomorphism of $\widehat{\mathscr{S}}_{K}^{\mathrm{ord}}\tensor k$ and for which, with $\widetilde{\Phi}_{\mathrm{ap}}$ as in \cref{prop:canonical-frobenius-lifting-apertures}, the following square of $p$-adic formal stacks over $\Spf \O$ commutes up to isomorphism:
    \[\begin{tikzcd}[row sep=2.5em, column sep=4em]
            {\widehat{\mathscr{S}}_{K}^{\mathrm{ord}}} \arrow[r, "\widetilde{\Phi}"] \arrow[d, "\varpi"'] & {\widehat{\mathscr{S}}_{K}^{\mathrm{ord}}} \arrow[d, "\varpi"] \\
            {\BT_\infty^{\G^c, -\mu, \mathrm{ord}}} \arrow[r, "\widetilde{\Phi}_{\mathrm{ap}}"] & {\BT_\infty^{\G^c, -\mu, \mathrm{ord}}}
        \end{tikzcd}\]
    There is a unique isomorphism $\varpi\circ\widetilde\Phi\simeq\widetilde\Phi_{\mathrm{ap}}\circ\varpi$ which is given modulo $p$ by the isomorphism $\psi$ of \cref{prop:canonical-frobenius-lifting-apertures}, and with this isomorphism, the square is Cartesian.
    The adic generic fiber of $\widetilde\Phi$ is the map of \cref{lem:hecke-map} attached to the canonical reduction of $\mathbf{Et}_{K,p}$ to $\P^+_{-\nu}(\Zp)\subset\mathcal H_{-\nu}(\Zp)$.
\end{theorem}

\begin{proof}
    Let $\mathcal P$ be the fiber product of $\varpi$ and $\widetilde\Phi_{\mathrm{ap}}$, with projections $\mathrm{pr}_1$ to $\widehat{\mathscr S}_K^{\ord}$ and $\mathrm{pr}_2$ to $\BT_\infty^{\G^c,-\mu,\ord}$. Then, modulo $p$, $\psi$ identifies $\widetilde\Phi_{\mathrm{ap}}$ with the $q$-Frobenius endomorphism. Hence, by \cref{cor:mod-p-syntomic-realization-is-relatively-perfect}, applied $f$ times, the $q$-Frobenius endomorphism of $\widehat{\mathscr S}_K^{\ord}\tensor k$ and $\varpi_k$ induce an isomorphism $\widehat{\mathscr S}_K^{\ord}\tensor k\isoto\mathcal P\tensor k$. Since $\widehat{\mathscr S}_K^{\ord}$ and $\mathcal P$ are both formally \'etale over $\BT_\infty^{\G^c,-\mu,\ord}$, via $\varpi$ and $\mathrm{pr}_2$ respectively, this isomorphism lifts uniquely to an isomorphism $j\colon\widehat{\mathscr S}_K^{\ord}\isoto\mathcal P$ over $\BT_\infty^{\G^c,-\mu,\ord}$. Then $\widetilde\Phi=\mathrm{pr}_1\circ j$ lifts the $q$-Frobenius endomorphism and fits into a Cartesian square as in the statement, with isomorphism given by $\psi$ modulo $p$. Any isomorphism $\varpi\circ\widetilde\Phi\simeq\widetilde\Phi_{\mathrm{ap}}\circ\varpi$ which is given by $\psi$ modulo $p$ defines a map $\widehat{\mathscr S}_K^{\ord}\to\mathcal P$ over $\BT_\infty^{\G^c,-\mu,\ord}$ lifting the same isomorphism modulo $p$, so it is the one just constructed.

    For the uniqueness of $\widetilde\Phi$, let $g$ be an endomorphism of $\widehat{\mathscr S}_K^{\ord}$ over $\Spf\O$ which lifts the $q$-Frobenius endomorphism and admits an isomorphism $\varpi\circ g\simeq\widetilde\Phi_{\mathrm{ap}}\circ\varpi$.
    Let $\kappa$ be an algebraic closure of $k$, and let $x\in\widehat{\mathscr S}_K^{\ord}(\kappa)$.
    Since $\BT_n^{\M_{-\nu},-\mu}$ is \'etale over $\O$ for every $n$ (\cref{thm:relative-classifying-stack}) and the projection $\BT_\infty^{\P^+_{-\nu},-\mu}(\kappa)\to\BT_\infty^{\M_{-\nu},-\mu}(\kappa)$ is an equivalence \cite[proof of Proposition~3.6.14]{my}, inducing apertures from $\M_{-\nu}$ to $\P^+_{-\nu}$ and reducing them modulo $p$ gives an equivalence $\BT_\infty^{\M_{-\nu},-\mu}(W(\kappa))\isoto\BT_\infty^{\G^c,-\mu,\ord}(\kappa)$.
    Hence, up to isomorphism, the aperture of $x$ has exactly one deformation to $W(\kappa)$ which is induced from an $(\M_{-\nu},-\mu)$-aperture, and since $\varpi$ is formally \'etale, $x$ has exactly one lift $x^{\mathrm{can}}\in\widehat{\mathscr S}_K^{\ord}(W(\kappa))$ whose aperture is induced from an $(\M_{-\nu},-\mu)$-aperture. This is the canonical lift of \cite[Definition~3.6.18 and Theorem~7.2.4]{my}.
    Now $\widetilde\Phi_{\mathrm{ap}}$ is the pushforward along an endomorphism of $\P^+_{-\nu}$ which is the identity on $\M_{-\nu}$, so it preserves the apertures induced from $\M_{-\nu}$. Hence the aperture of $g(x^{\mathrm{can}})$ is induced from $\M_{-\nu}$, and $g(x^{\mathrm{can}})$ is the canonical lift of $g(x)$, which is the image of $x$ under the $q$-Frobenius endomorphism.

    Let $g_1$ and $g_2$ be two such endomorphisms. By the above, they agree at all canonical lifts.
    They are the identity on the underlying topological space, so they preserve every affine open $\Spf A$ of $\widehat{\mathscr S}_K^{\ord}$, and for $a\in A$, the element $d=g_1^*(a)-g_2^*(a)$ vanishes at the canonical lifts of all $\kappa$-points of $\Spf A$.
    As $\widehat{\mathscr S}_K$ is smooth over $\Spf\O$, the ring $A$ is $p$-torsion free and $A/pA$ is reduced and of finite type over $k$. If $d\ne0$, write $d=p^nd'$ with $d'\notin pA$. Then $d'$ vanishes at the same canonical lifts, so its image in $A/pA$ vanishes at all $\kappa$-points, and hence $d'\in pA$, a contradiction. Thus $g_1=g_2$.

    Finally, by \cref{prop:mu-ordinary-apertures-parabolic}, the universal aperture over $\widehat{\mathscr S}_K^{\ord}$ has a canonical reduction to $\P^+_{-\nu}$, so the restriction of $\mathbf{Et}_{K,p}$ to $\Sad_K^{\ord}$ has a canonical reduction to $\P^+_{-\nu}(\Zp)$, which is contained in $\mathcal H_{-\nu}(\Zp)$.
    Let $\Phi'\colon\Sad_K^{\ord}\to\Sh_K^{\an}$ be the corresponding map of \cref{lem:hecke-map}.
    By \cite[Lemma~7.2.7]{my} and its proof, $\Phi'$ is the adic generic fiber of an endomorphism of $\widehat{\mathscr S}_K^{\ord}$ such that the square of the statement commutes up to isomorphism, and by \cite[Corollary~7.2.11]{my} this endomorphism lifts the $q$-Frobenius.
    By the uniqueness we have just proved, this is $\widetilde\Phi$.
\end{proof}

\subsection{Minimal compactifications}

We will use Hartogs's lemma to pass from the open Shimura variety to its minimal compactification.

\begin{notation}
    For a compact open subgroup $K_p \subset \G(\Zp)$, we denote by $\Sh^*_{K_p}$ the minimal (Baily--Borel--Satake) compactification of $\Sh_{K_p}$.
    It is a normal projective variety over the reflex field $E$.
\end{notation}

\begin{remark}[Automorphic line bundles]\label{rem:automorphic-vector-bundles}
    Composing the syntomic realization $\widehat{\mathscr{S}}_{\G(\Zp)} \to \BT_\infty^{\G^c, -\mu}$ with the filtered de Rham realization $\BT_\infty^{\G^c, -\mu} \to B\P^-_{-\mu}$ (\cref{rem:filtered-de-rham-realization}), we obtain a classifying map $\widehat{\mathscr{S}}_{\G(\Zp)} \to B\P^-_{-\mu}$.
    Thus every representation of $\P^-_{-\mu}$ gives a vector bundle over $\widehat{\mathscr{S}}_{\G(\Zp)}$, which algebraizes to $\mathscr{S}_{\G(\Zp)}$.
    In particular, a character $\chi$ of $\mathcal{M}_{\mu}$, inflated to $\P^-_{-\mu}$, gives a line bundle $\omega^\chi$ on $\mathscr{S}_{\G(\Zp)}$, whose restriction to $\Sh_{\G(\Zp)}$ is the automorphic line bundle of weight $\chi$; it is defined over $E$.
    We let $\chi_{\mathrm{can}}$ denote the character by which $\mathcal{M}_{\mu}$ acts on $\det((\mathfrak g/\mathfrak p)^\vee)$, where $\mathfrak g=\Lie\G^c$ and $\mathfrak p=\Lie\P^-_{-\mu}$. By \cref{thm:syntomic-realization} and \cite[Remark~6.4.6 and Lemma~6.4.7]{my}, the Kodaira--Spencer map identifies the tangent bundle of $\mathscr{S}_{\G(\Zp)}$ over $\OO_{E,(v)}$ with the vector bundle associated to $\mathfrak g/\mathfrak p$. Thus $\omega^{\chi_{\mathrm{can}}}$ is the canonical bundle of $\mathscr{S}_{\G(\Zp)}$.
    Since $K^p$ is neat, the canonical bundle of $\Sh_{\G(\Zp)}$ extends to an ample line bundle on $\Sh^*_{\G(\Zp)}$, whose pullback to a smooth toroidal compactification with boundary $D$ is the canonical extension $\det\Omega^1(\log D)$; this is \cite[Proposition~3.4]{mumford-proportionality} over $\CC$, and it descends to $E$, being the pushforward of $\det\Omega^1(\log D)$ from a toroidal compactification defined over $E$. We denote this extension by $\omega^{\chi_{\mathrm{can}}}$ as well.
    On the other hand, $\chi_{\mathrm{can}}$ is minus the sum of the roots $\alpha$ with $\langle\alpha,-\mu\rangle>0$, so it is ample in the sense of \cref{thm:existence-of-hasse-invariants} for the pair $(\G^c,-\mu)$.
    By that theorem there is a $\mu$-ordinary Hasse invariant $\Ha\in\HH^0(\G^c\text{-}\mathrm{zip}_{-\mu},\mathcal{V}(\chi))$ with weight $\chi$ a positive multiple of $\chi_{\mathrm{can}}$. We fix this one, and from now on $\chi$ denotes its weight. When $f=1$, we take for $\Ha$ the variant constructed at the end of \cref{rem:partial-hasse-f1}, which has weight a positive multiple of $\chi_{\mathrm{can}}$.
\end{remark}

\begin{construction}[Integral models of the minimal compactifications]\label{cons:minimal-compactification}
    The integral models of \cite{bst} are all spread out from the generic fiber, and $\omega^{\chi_{\mathrm{can}}}$ is the canonical bundle of $\mathscr{S}_{\G(\Zp)}$. It follows that, after enlarging $p$, the minimal compactification $\Sh^*_{\G(\Zp)}$ and its ample line bundle $\omega^{\chi_{\mathrm{can}}}$ of \cref{rem:automorphic-vector-bundles} also spread out, and we obtain an integral model $\mathscr{S}^*_{\G(\Zp)}$ of the minimal compactification over $\OO_{E,(v)}$.
    It is a normal projective scheme over $\OO_{E,(v)}$ with generic fiber $\Sh^*_{\G(\Zp)}$, and it contains $\mathscr{S}_{\G(\Zp)}$ as an open dense subscheme.
    The line bundle $\omega^{\chi_{\mathrm{can}}}$ extends to an ample line bundle on $\mathscr{S}^*_{\G(\Zp)}$, which we denote in the same way; hence so does $\omega^\chi$, and
    \[ \mathscr{S}^*_{\G(\Zp)} = \operatorname{Proj} \left( \bigoplus_{n \ge 0} \HH^0(\mathscr{S}^*_{\G(\Zp)}, (\omega^\chi)^{\otimes n}) \right). \]
    After enlarging $p$ further, the special fiber $\mathscr{S}^*_{\G(\Zp)}\otimes k$ is normal as well.

    For a smaller level $K_p \subset \G(\Zp)$, such as $\Gamma_0(p^n)$ or $\Gamma(p^n)$, we define $\mathscr{S}^*_{K_p}$ to be the normalization of $\mathscr{S}^*_{\G(\Zp)}$ in the function field of $\Sh^*_{K_p}$.
    In this way, we get a tower of normal projective schemes over $\OO_{E,(v)}$ extending the tower of integral models $\mathscr{S}_{K_p}$.
\end{construction}

The following is true essentially by construction:

\begin{proposition}[Automorphic line bundles on the special fiber]\label{prop:comparison-line-bundles}
    Let $\zeta \colon \mathscr{S}_{\G(\Zp)} \otimes k \to \G^c\text{-}\mathrm{zip}_{-\mu}$ be the map classifying the universal $\G^c$-zip.
    Then the restriction of the automorphic line bundle $\omega^\chi$ to the special fiber $\mathscr{S}_{\G(\Zp)} \otimes k$ is canonically isomorphic to $\zeta^*\mathcal{V}(\chi)$ (cf. \cref{rem:line-bundles-on-gzip}).
\end{proposition}
\begin{proof}
    The assignment $(\Q, \Q^-, \Q^+, \alpha) \mapsto \Q^-$ gives a classifying map
    $\G^c\text{-zip}_{-\mu} \to B\P^-_{-\mu}$ whose composition with $\zeta$ is the mod $p$ reduction of the filtered de Rham realization.
\end{proof}

Let $Z_{K_p} \colonequals \mathscr{S}^*_{K_p} \setminus \mathscr{S}_{K_p}$ denote the boundary of the compactification. Since the transition morphisms in the tower $\mathscr{S}^*_{K_p} \to \mathscr{S}^*_{\G(\Zp)}$ are finite, the codimension of the boundary is independent of the choice of $K_p$.

\begin{assumption}\label{assump:boundary-codimension}
    We assume that the boundary $Z \colonequals \mathscr{S}^*_{\G(\Zp)} \setminus \mathscr{S}_{\G(\Zp)}$ has codimension $\ge 2$ in $\mathscr{S}^*_{\G(\Zp)}$.
    On the generic fiber, this is satisfied whenever $G^{\mathrm{ad}}$ has no $\PGL_2$-quotient over $\QQ$; see \cite[Remark 3.13(b)]{MilneSVIntro}.
    For instance, in the Siegel case, this excludes only the modular curves.
    After excluding finitely many primes, the boundary has codimension at least $2$ on the special fiber as well.
    In the proof of \cref{thm:perfectoid-shimura-varieties}, at the end of \cref{sec:perfectoid-shimura-varieties}, we remove this assumption by passing to a restriction of scalars.
\end{assumption}

Because $\mathscr{S}^*_{\G(\Zp)}$ is a normal scheme, the codimension $\ge 2$ assumption allows us to use the algebraic Hartogs's lemma:

\begin{proposition}[Algebraic Hartogs's lemma]\label{prop:classical-hartog}
    Let $R$ be a normal Noetherian ring, and let $Z \subset \Spec R$ be a closed subset everywhere of codimension $\ge 2$. Then the restriction map
    \[ R \to \HH^0(\Spec R \setminus Z, \mathcal{O}_{\Spec R}) \]
    is an isomorphism.
\end{proposition}

\begin{proposition}[Extension of the Hasse invariant]\label{prop:hasse-invariant-extension}
    The Hasse invariant $\Ha$ of \cref{rem:automorphic-vector-bundles}, of weight $\chi$, extends uniquely to a section of $\omega^\chi$ over $\mathscr{S}^*_{\G(\Zp)} \otimes k$.
\end{proposition}
\begin{proof}
    By \cref{prop:comparison-line-bundles}, $\Ha$ gives a section of $\omega^\chi$ over $\mathscr{S}_{\G(\Zp)} \otimes k$.
    Since $\mathscr{S}^*_{\G(\Zp)} \otimes k$ is normal and the boundary has codimension $\ge 2$ (\cref{assump:boundary-codimension}), it extends uniquely by \cref{prop:classical-hartog}.
\end{proof}

The following generalizes \cite[Corollary I.2.6]{strata} for the $\mu$-ordinary stratum, and recovers \cite[Lemma 6.4]{bst-2}:

\begin{corollary}[Affineness of the extended $\mu$-ordinary locus]\label{cor:affine-extended-mu-ordinary-locus}
    The $\mu$-ordinary locus of $\mathscr{S}^*_{\G(\Zp)} \otimes k$, defined as the nonvanishing locus of the extended Hasse invariant $\Ha$, is an affine open subscheme.
\end{corollary}
\begin{proof}
    Since $\omega^\chi$ is ample on $\mathscr{S}^*_{\G(\Zp)} \otimes k$ (\cref{cons:minimal-compactification}), which is projective, the complement of the zero set of any section of $\omega^\chi$ must be affine.
\end{proof}

\begin{remark}[Extended $\mu$-ordinary locus]
    The $\mu$-ordinary locus extends to an affine open formal subscheme $\widehat{\mathscr{S}}_K^{*\ord}$ of the (formal) minimal compactification $\widehat{\mathscr{S}}_K^*$, and we have Cartesian squares
    \[\begin{tikzcd}
            {\widehat{\mathscr{S}}_K^{*\ord}} \arrow[d, hook] & {\widehat{\mathscr{S}}_{K}^{\mathrm{ord}}} \arrow[l, hook'] \arrow[r] \arrow[d, hook] & {\BT^{\G^c, -\mu, \mathrm{ord}}_\infty} \arrow[d, hook] \\
            {\widehat{\mathscr{S}}_K^*} & {\widehat{\mathscr{S}}_{K}} \arrow[l, hook'] \arrow[r, "\varpi"'] & {\BT^{\G^c, -\mu}_\infty}
        \end{tikzcd}\]
    whose vertical maps and left horizontal maps are open immersions.
\end{remark}

\section{Canonical subgroups}\label{sec:canonical-subgroups}

In this section, we construct the overconvergent canonical quasi-isogeny of \cref{thm:intro-canonical-subgroup}.
Let us first explain the strategy.
Over a perfectoid ring, a $1$-truncated window is a $\G$-torsor $\E_1$ over the tilt together with a Frobenius $m_1$, and the analogue of the canonical subgroup, which we call the canonical reduction, is an $m_1$-stable reduction of $\E_1$ lifting the conjugate reduction.
In \cref{subsec:conjugate-fixed-point}, we use a contraction argument to construct an $m_1^{[f]}$-stable reduction to $\P^+_\mu$, under a bound on the partial Hasse invariants.
When $f=1$, this is already the canonical reduction.
In general, Frobenius permutes the parabolic subgroups $\P^+_{\varphi^i(\mu)}$, and the canonical reduction should be a reduction to their intersection $\P^+_\nu$.
Over $\OO_C$, we obtain it by applying Frobenius repeatedly to the reduction to $\P^+_\mu$ (\cref{subsec:canonical-parabolic-reduction}), but this does not work over general perfectoid rings (\cref{rem:no-integral-flag}).
Moreover, $\nu$ is not minuscule in general, so we have to lift the canonical reduction to higher truncations (\cref{subsec:higher-truncations}) before taking the corresponding modification (\cref{subsec:hecke-modifications}).
We then show that this modification lifts relative $q$-Frobenius (\cref{subsec:comparison-with-frobenius}), and descend it, first to perfectoid rings (\cref{subsec:lifting-q-frobenius}) and then to flat $p$-adic formal schemes (\cref{subsec:canonical-subgroups-bt1}).
When $f=1$, the higher truncations are not needed, and the bounds are better.

\begin{setup}\label{set:canonical-subgroups}
    Maintain \cref{set:main,set:gzips,set:dominant}; recall that $\O=W(k)$ is unramified of degree $f$ over $\Zp$, that $q=p^f$, and that $\mu$ is minuscule and dominant.
    We use the cocharacters $\nu$ and $\tilde\nu$, the representations $V_\beta$, and the integer $D$ of \cref{cons:plucker-data}.
    We fix a $\mu$-ordinary Hasse invariant $\Ha\in\HH^0(\Gzip,\mathcal{V}(\chi))$ (\cref{thm:existence-of-hasse-invariants}), and we also write $\Ha$ for the induced Hasse invariant on $\BT_1^{\G,\mu}\tensor k$.
    When $f=1$, we say `ordinary' instead of `$\mu$-ordinary', and we take $\Ha$ to be the Hasse invariant defined by $\Theta$ in \cref{rem:partial-hasse-f1}.
    For the pair $(\G^c,-\mu)$ attached to a Shimura datum (\cref{set:shimura}), $\chi$ and $\Ha$ will always be the character and the Hasse invariant fixed in \cref{rem:automorphic-vector-bundles}, so $\chi$ is a multiple of the character $\chi_{\mathrm{can}}$ of the canonical bundle. When $f=1$, this is the variant constructed in \cref{rem:partial-hasse-f1}.
\end{setup}

\begin{notation}\label{not:cyclotomic}
    Put $\O^{\mathrm{cycl}}=\O\otimes_{\Zp}\Zpcycl$.
    Choose $t_0\in(\Zpcycl)^\flat$ of valuation $1/(p-1)$, and put $t=t_0^{p-1}$, so that $t^\sharp$ is $p$ times a unit. For $r\in\frac{1}{p-1}\ZZ[1/p]$, we put $t^r=t_0^{(p-1)r}$, using the $p$-power roots of $t_0$ in the tilt.
    We fix a generator $\xi$ of $\Ker(\theta\colon\Ainf(\Zpcycl)\to\Zpcycl)$ with $\xi\equiv[t]$ modulo $p$, and write $\xi=[t]+pu_\xi$; then $u_\xi$ is a unit.

    Let $R$ be a $p$-torsion free perfectoid $\O^{\mathrm{cycl}}$-algebra, and let $\sigma$ be the Frobenius of $R^\flat$. Then $\Ainf(R)$ is an $\O$-algebra, and for $0<r\le1$, we write $R/p^r$ for $R^\flat/t^r\simeq R/(t^r)^\sharp$.
    If $C$ is a complete algebraically closed extension of $\O^{\mathrm{cycl}}[1/p]$, we normalize the valuation $\nu_t$ of $\OO_{C^\flat}$ by $\nu_t(t)=1$; for vectors and matrices, $\nu_t$ is the minimum of the valuations of the entries. We write $I_c\subset\OO_{C^\flat}$ for the ideal of elements of valuation at least $c$.
\end{notation}

\begin{notation}\label{not:uniformizer-radii}
    We will also work over finite totally ramified subextensions $K/\Qp$ of $\Qpcycl$ with $e=[K:\Qp]\ge2$, and we let $\pi$ be a uniformizer of $\OO_K$, so that $\nu_p(\pi)=1/e$.
    The possible values of $\nu_p(\pi)$ form the set
    \[
        \mathscr R_p=\{1/e:e\ge2,\ e\mid(p-1)p^a\text{ for some }a\ge0\}.
    \]
\end{notation}

\begin{definition}\label{def:m1-stable-reduction}
    Let $(\E_n,m_n)$ be an $n$-truncated $(\G,\mu)$-window over $R$, and let $\mathcal{H}\subset\G_\O$ be a smooth subgroup scheme with $\varphi(\mathcal H)=\mathcal H$.
    A reduction $\E_n^+$ of $\E_n$, or of $\E_n\otimes W_n(R^\flat[1/t])$, to $\mathcal{H}$ is \textbf{$m_n$-stable} if $m_n$ maps $\varphi^*\E_n^+\otimes W_n(R^\flat[1/t])$ into $\E_n^+\otimes W_n(R^\flat[1/t])$.
    If we only have $\varphi^f(\mathcal H)=\mathcal H$, we say that $\E_n^+$ is \textbf{$m_n^{[f]}$-stable} if the same holds with $m_n^{[f]}$ and $\varphi^{f*}$ in place of $m_n$ and $\varphi^*$. In a trivialization of $\E_n$, we call the reduction given by $\mathcal H\subset\G$ the \textbf{standard reduction}.
\end{definition}

\begin{remark}\label{rem:hasse-divisibility}
    We express bounds on the partial Hasse invariants of \cref{def:partial-hasse-invariants} as divisibility conditions in $R^\flat$.
    Let $(\E_1,m_1)$ be a $1$-truncated $(\G,\mu)$-window over $R$, let $a_\alpha\in R^\flat$ be a lift of $\Ha_\alpha(\E_1)$ in a local trivialization, and let $0\le\delta<1$.
    Then $a_\alpha$ divides $t^\delta$ if and only if $t^\delta(R/pR)\subseteq\mf h_\alpha$: if $t^\delta=a_\alpha v+tz$, then $a_\alpha v=t^\delta(1-t^{1-\delta}z)$, and the second factor is a unit.
    In particular, this condition does not depend on the lift or on the trivialization, and if it holds, then $a_\alpha$ is a nonzerodivisor with $a_\alpha^{-1}\in t^{-\delta}R^\flat$. If $R=\OO_C$, it says that $w_\alpha(\E_1)\le\delta$.
\end{remark}

\begin{lemma}\label{lem:partial-hasse-divisibility}
    Let $N$ be the integer of \cref{lem:partial-hasse-comparison}, let $0\le\e<1/N$, and let $(\E_1,m_1)$ be a $1$-truncated $(\G,\mu)$-window over $R$ such that, locally on $\Spf R$, a lift of $\Ha(\E_1)$ to $R^\flat$ divides $t^\e$.
    Then lifts of all partial Hasse invariants of $(\E_1,m_1)$ divide $t^{N\e/p}$. If $f=1$, they divide $t^\e$, and it is enough to assume $0\le\e<1$.
\end{lemma}

\begin{proof}
    Locally on $\Spf R$, the zip of $\E_1$ is given by a map $\Spec R/pR\to\G_k$, and we pull back along it the identity $\Ha^N=c_\gamma\Ha^{\mathrm{zip}}_\gamma$ of \cref{lem:partial-hasse-comparison} for $\gamma=\varphi(\alpha)$. By \cref{lem:partial-hasse-on-zips}, this shows that $t^{N\e}(R/pR)$ lies in the ideal generated by $\sigma^*\Ha_\alpha(\E_1)$. Hence, if $a_\alpha$ lifts $\Ha_\alpha(\E_1)$, then $\sigma(a_\alpha)$ divides $t^{N\e}$ by \cref{rem:hasse-divisibility}, and $a_\alpha$ divides $t^{N\e/p}$.
    If $f=1$, then $\Ha(\E_1)$ lies in every ideal $\mf h_\alpha$ by \cref{rem:partial-hasse-f1}.
\end{proof}

\subsection{Lifting the conjugate reduction}\label{subsec:conjugate-fixed-point}
We now construct the $m_1^{[f]}$-stable reduction to $\P^+_\mu$ over perfectoid rings, by starting with a lift of the conjugate reduction and applying Frobenius repeatedly.
If we write lines near a highest weight line as spans of vectors $e_0+\sum_kx_ke_k$, this amounts to iterating a rational map in $x$ whose denominator lifts a partial Hasse invariant.
This map is a contraction as long as the valuation of the denominator is small.

\begin{lemma}\label{lem:graph-contraction}
    Let $S$ be a perfect $(\Zpcycl)^\flat$-algebra which is $t$-adically complete and $t$-torsion free, let $r\ge0$, and let
    \[
        B=\begin{pmatrix}a&b\\tc&tB'\end{pmatrix}\in\mathrm M_{r+1}(S),
    \]
    where $a\in S$, $b$ is a row vector, $c$ is a column vector, and $B'\in\mathrm M_r(S)$.
    For $x\in S[1/t]^r$, let $x^{[q]}$ be the vector of $q$-th powers of its entries, and put
    \[
        T(x)=t\,\frac{c+B'x^{[q]}}{a+bx^{[q]}}
    \]
    whenever the denominator is a unit of $S[1/t]$; thus $B\circ\sigma^f$ maps the line spanned by $e_0+\sum_kx_ke_k$ to the line spanned by $e_0+\sum_kT(x)_ke_k$.
    \begin{enumerate}
        \item If $a$ divides $t^\delta$ for some $0\le\delta<q/(q+1)$, then $T$ maps $t^{1-\delta}S^r$ into itself and has a unique fixed point there, which is the limit of the iterates of $T$ starting from any point of $t^{1-\delta}S^r$.
        \item If $S=\OO_{C^\flat}$ and $w=\nu_t(a)<1/2$, then $T$ maps $I_{1/2}^r$ into $I_{1-w}^r$ and has a unique fixed point in $I_{1/2}^r$, which is the limit of the iterates of $T$ starting from any point of $I_{1/2}^r$.
    \end{enumerate}
\end{lemma}

\begin{proof}
    Suppose that $t^\delta=au$, so that $a^{-1}=ut^{-\delta}$ in $S[1/t]$. For $x\in t^{1-\delta}S^r$, we have
    \[
        a+bx^{[q]}=a\bigl(1+a^{-1}bx^{[q]}\bigr),\qquad a^{-1}bx^{[q]}\in t^{q(1-\delta)-\delta}S,
    \]
    and $q(1-\delta)-\delta>0$, so the second factor is a unit and $T(x)\in t^{1-\delta}S^r$.
    If moreover $y\in t^{1-\delta}S^r$ and $x-y\in t^dS^r$ with $d\ge1-\delta$, then $x^{[q]}-y^{[q]}=(x-y)^{[q]}\in t^{qd}S^r$, and expanding the difference of the two fractions gives
    \[
        T(x)-T(y)\in t^{1+qd-2\delta}S^r\subseteq t^{d+q-(q+1)\delta}S^r,
    \]
    since $1+qd-2\delta-d\ge q-(q+1)\delta>0$. This proves (1).
    For (2), if $\nu_t(x)\ge1/2$, then $\nu_t(bx^{[q]})\ge q/2>w$, so the denominator has valuation $w$ and $\nu_t(T(x))\ge1-w$. The same expansion gives $\nu_t(T(x)-T(y))\ge1-2w+q\,\nu_t(x-y)$, and $1-2w+(q-1)/2>0$.
\end{proof}

\begin{proposition}\label{prop:conjugate-fixed-point}
    Let $(\E_1,m_1)$ be a $1$-truncated $(\G,\mu)$-window over $R$, let $0\le\delta<q/(q+1)$, and suppose that, locally on $\Spf R$, lifts to $R^\flat$ of all partial Hasse invariants $\Ha_\alpha(\E_1)$ divide $t^\delta$.
    Then there is a unique $m_1^{[f]}$-stable reduction $\E_{1,\mu}^+$ of $\E_1$ to $\P^+_\mu$ which agrees with $T_\conj(\E_1)$ modulo $t^{1-\delta}$.
    Its formation commutes with base change in $R$.
    If $R=\OO_C$ and $w(\E_1)<1/2$, then there is a unique $m_1^{[f]}$-stable reduction $\E_{1,\mu}^+$ of $\E_1$ to $\P^+_\mu$ which agrees with $T_\conj(\E_1)$ modulo $I_{1/2}$, and it agrees with $T_\conj(\E_1)$ modulo $I_{1-w(\E_1)}$.
\end{proposition}

\begin{proof}
    By uniqueness, we may work locally, and assume that $\E_1$ is trivial and $m_1=\mu(t)^{-1}h$. Then the standard reduction $\P^+_\mu$ lifts $T_\conj(\E_1)$.
    For $\alpha\in\mathcal J$, complete the highest weight vector $e_0=v_\alpha$ to an $\O$-basis $e_0,\dots,e_r$ of $V_\alpha$. By \cref{lem:normalized-frobenius}, the matrix of $B_{\alpha,1}$ in this basis has the shape of \cref{lem:graph-contraction}, and its upper left entry lifts $\Ha_\alpha(\E_1)$, so it divides $t^\delta$. Let $T_\alpha$ be the corresponding map.

    A reduction of $\E_1$ to $\P^+_\mu$ which agrees with $\P^+_\mu$ modulo $t^{1-\delta}$ has coordinates $x\in t^{1-\delta}(R^\flat)^r$ in each $\mathbb P(V_\alpha)$, and it is $m_1^{[f]}$-stable if and only if each such $x$ is fixed by $T_\alpha$.
    Since $\G/\P^+_\mu\inj\prod_{\alpha\in\mathcal J}\mathbb P(V_\alpha)$ is a closed immersion, \cref{lem:graph-contraction}(1) shows that there is at most one such reduction.
    For existence, iterate $y\mapsto m_1^{[f]}(\sigma^{f*}y)$, starting with $y_0=\P^+_\mu$. The iterates have coordinates $T_\alpha^j(0)\in t^{1-\delta}(R^\flat)^r$, which converge to the fixed points of the $T_\alpha$, and the equations of $\G/\P^+_\mu$ hold at the limit.
    If $R=\OO_C$ and $w(\E_1)<1/2$, the same argument, using \cref{lem:graph-contraction}(2), proves the last assertion.
\end{proof}

When $f=1$, \cref{prop:conjugate-fixed-point} applies as soon as a lift of $\Ha(\E_1)$ divides $t^\delta$ for some $\delta<p/(p+1)$, by \cref{lem:partial-hasse-divisibility}.
The congruence modulo $t^{1-\delta}$ cannot be weakened to a congruence modulo the maximal ideal:

\begin{example}\label{ex:residue-flag}
    Let us return to the window of \cref{ex:rank-two}, with $R=\OO_C$ and $0<w=\nu_t(a)<p/(p+1)$.
    Since $B_{\alpha,1}$ maps $e_1+x^pe_2$ to $(a+x^p)e_1+te_2$, the line spanned by $e_1+xe_2$ is $m_1$-stable if and only if $x^{p+1}+ax-t=0$.
    This polynomial has one root of valuation $1-w$ and $p$ roots of valuation $w/p$, and all its roots are simple.
    Thus there are $p+1$ stable lines. They all reduce to the line spanned by $e_1$ over the residue field, but only the first one agrees with the conjugate reduction modulo $I_{1-w}$.
\end{example}

\subsection{Canonical reductions over \texorpdfstring{$\OO_C$}{O\_C}}\label{subsec:canonical-parabolic-reduction}
We return to general $f$.
Throughout this subsection, $C$ is a complete algebraically closed extension of $\O^{\mathrm{cycl}}[1/p]$, and $(\E_1,m_1)$ is a $1$-truncated $(\G,\mu)$-window over $\OO_C$, with $w=w(\E_1)$. As $\OO_{C^\flat}$ is strictly henselian, $\E_1$ is trivial, and we fix a trivialization.

\begin{theorem}\label{thm:canonical-parabolic-reduction}
    Suppose that
    \[
        w<\min\Bigl\{\frac12,\ \frac1{Dp^{f-1}}\Bigr\}.
    \]
    Then there is a unique $m_1$-stable reduction $\E_1^+$ of $\E_1$ to $\P^+_\nu$ whose image in $\E_1/\P^+_\mu$ agrees with $T_\conj(\E_1)$ modulo $I_{1/2}$.
    This image agrees with $T_\conj(\E_1)$ modulo $I_{1-w}$.
\end{theorem}

We call $\E_1^+$ the \textbf{canonical reduction} of $(\E_1,m_1)$, or the canonical reduction of level $1$. When $f=1$, we have $\P^+_\nu=\P^+_\mu$, and the theorem is contained in the case $R=\OO_C$ of \cref{prop:conjugate-fixed-point}, which only requires $w<1/2$.
In general, the image of $\E_1^+$ in $\E_1/\P^+_\mu$ has to be the reduction $\E^+_{1,\mu}$ of \cref{prop:conjugate-fixed-point}, and we recover its images in the other quotients $\E_1/\P^+_{\varphi^i(\mu)}$ by applying Frobenius repeatedly to $\E^+_{1,\mu}$.
Recall the maps $A_\gamma\colon\sigma^*\E_1(V_{\varphi^{-1}(\gamma)})\to\E_1(V_\gamma)$ of \cref{cons:normalized-frobenius}, for $\gamma\in\mathcal S$, which become isomorphisms after inverting $t$. By a line we mean a direct summand of rank one; since $\OO_{C^\flat}$ is a valuation ring, every nonzero element of $\E_1(V_\gamma)$ lies in a unique line. If $L\subset\E_1(V_{\varphi^{-1}(\gamma)})$ is a line, we write $A_\gamma(L)$ for the line in $\E_1(V_\gamma)$ containing $A_\gamma(\sigma^*L)$.

\begin{lemma}\label{lem:cyclic-scalar-bounds}
    Suppose that $w<1/2$, and for $\alpha\in\mathcal J$, let $L_\alpha\subset\E_1(V_\alpha)$ be the line determined by the reduction $\E^+_{1,\mu}$ of \cref{prop:conjugate-fixed-point}.
    Then there is a unique family of lines $L_\beta\subset\E_1(V_\beta)$, for $\beta\in\mathcal S$, which extends $(L_\alpha)_{\alpha\in\mathcal J}$ and satisfies $A_{\varphi(\beta)}(L_\beta)=L_{\varphi(\beta)}$ for all $\beta$.
    Each $L_\beta$ is stable under $B_{\beta,1}\circ\sigma^{f*}$, and the valuation $u_\beta$ of the scalar by which $B_{\beta,1}\circ\sigma^{f*}$ acts on generators of $L_\beta$ satisfies
    \[
        0\le u_\beta\le p^{f-1}w.
    \]
    For $\alpha\in\mathcal J$, we have $u_\alpha=w_\alpha(\E_1)$, and $L_\alpha$ agrees with $\ell_\alpha$ modulo $I_{1-w}$.
\end{lemma}

\begin{proof}
    Fix $\alpha\in\mathcal J$, put $\beta_i=\varphi^i(\alpha)$, with indices taken modulo $f$, let $v_0$ be a generator of $L_\alpha$, and define generators $v_i$ of lines in $\E_1(V_{\beta_i})$ by $A_{\beta_i}(\sigma^*v_{i-1})=d_iv_i$, with $\delta_i=\nu_t(d_i)\ge0$. Every element of $\mathcal S$ is of the form $\beta_i$ for some $\alpha$, and $L_{\beta_i}$ has to be the line spanned by $v_i$, so the family is unique.
    Since $L_\alpha$ is stable under $B_{\alpha,1}\circ\sigma^{f*}$, we may take $v_f=v_0$, and the scalar of $B_{\beta_i,1}\circ\sigma^{f*}$ on $v_i$ has valuation $u_i=\sum_{j=0}^{f-1}p^j\delta_{i-j}$.
    In the notation of \cref{lem:graph-contraction}, $L_\alpha$ is spanned by $e_0+\sum_kx_ke_k$ with $\nu_t(x)\ge1-w_\alpha(\E_1)$, and its scalar is $a+bx^{[q]}$; since $q(1-w_\alpha(\E_1))>w_\alpha(\E_1)=\nu_t(a)$, we get $u_0=w_\alpha(\E_1)$.
    Hence every $\delta_i$ is at most $w_\alpha(\E_1)$, and comparing the coefficients of the $\delta_j$ in $u_i$ and in $u_0$ gives $u_i\le p^{f-1}u_0\le p^{f-1}w$.

    For existence, it remains to see that these lines do not depend on the choice of $\alpha$, which is only an issue if $\beta_i\in\mathcal J$ for some $0<i<f$.
    In this case, the image of $A_{\beta_i}\bmod t$ lies in $\ell_{\beta_i}$ (\cref{lem:normalized-frobenius}), so $v_i$ agrees with a generator of $\ell_{\beta_i}$ modulo $I_{1-\delta_i}$, where $1-\delta_i\ge1-w>1/2$. As the line spanned by $v_i$ is stable under $B_{\beta_i,1}\circ\sigma^{f*}$, \cref{lem:graph-contraction}(2) identifies it with the line of $\E^+_{1,\mu}$ in $\E_1(V_{\beta_i})$.
    The last assertion follows from \cref{prop:conjugate-fixed-point}.
\end{proof}

A priori, the lines $L_\beta$ need not satisfy the Pl\"ucker relations, that is, they need not come from a point of $\G/\P^+_\nu$.
To show that they do, we use the following estimate on weights.

\begin{remark}\label{rem:weight-gap}
    For a multidegree $\mathbf e=(e_\beta)_{\beta\in\mathcal S}$, put
    \[
        V_{\mathbf e}=\bigotimes_{\beta\in\mathcal S}(V_\beta\otimes_\O k)^{\otimes e_\beta},\qquad\Lambda_{\mathbf e}=\sum_{\beta\in\mathcal S}e_\beta\lambda_\beta,
    \]
    and let $H_{\mathbf e}\subset V_{\mathbf e}$ be the $\G_k$-submodule generated by the tensor product of the highest weight vectors.
    Then every composition factor of $V_{\mathbf e}/H_{\mathbf e}$ has a highest weight $\gamma$ with $\langle\Lambda_{\mathbf e}-\gamma,\tilde\nu\rangle\ge1$.
    Indeed, $\gamma$ is a weight of $V_{\mathbf e}$ other than $\Lambda_{\mathbf e}$, since the latter has multiplicity one and its weight space lies in $H_{\mathbf e}$. As $\lambda_\beta$ is orthogonal to the coroots of $\Delta_0$, no weight of $V_\beta$ other than $\lambda_\beta$ differs from $\lambda_\beta$ by a combination of roots in $\Delta_0$. Hence $\Lambda_{\mathbf e}-\gamma$ is a nonnegative combination of simple roots involving a root of $\Delta_\nu$, and $\langle\gamma',\tilde\nu\rangle=\sum_ip^i\langle\gamma',\varphi^i(\mu)\rangle$ is a positive integer for $\gamma'\in\Delta_\nu$ and vanishes for $\gamma'\in\Delta_0$.
\end{remark}

\begin{proof}[Proof of \cref{thm:canonical-parabolic-reduction}]
    Let $L_\beta$ be the lines of \cref{lem:cyclic-scalar-bounds}. We first show that they define a point of $\G/\P^+_\nu$.
    Let $\mathbf e$ be the multidegree of one of the chosen equations, choose generators $x_\beta$ of the $L_\beta$, and put $z=\bigotimes_\beta x_\beta^{\otimes e_\beta}\in V_{\mathbf e}\otimes_k\OO_{C^\flat}$.
    Then $z$ is an eigenvector of $B_{\mathbf e}\circ\sigma^{f*}$, where $B_{\mathbf e}=\bigotimes_\beta B_{\beta,1}^{\otimes e_\beta}$, with eigenvalue of valuation
    \[
        U_{\mathbf e}=\sum_\beta e_\beta u_\beta\le Dp^{f-1}w<1.
    \]
    Suppose that the image of $z$ in $(V_{\mathbf e}/H_{\mathbf e})\otimes_k\OO_{C^\flat}$ is nonzero.
    Choose a composition series of $V_{\mathbf e}/H_{\mathbf e}$ defined over a finite extension $k'$ of $k$, and choose $r\ge1$ such that $\varphi^{rf}$ is the identity on $k'$.
    The $r$-fold iterate $B^{(r)}_{\mathbf e}=B_{\mathbf e}\circ\sigma^{f*}B_{\mathbf e}\circ\cdots\circ\sigma^{(r-1)f*}B_{\mathbf e}$ preserves the induced filtration, and $z$ has a nonzero image $\bar z$ in some graded piece, say of highest weight $\gamma$. It is an eigenvector of $B^{(r)}_{\mathbf e}\circ\sigma^{rf*}$ with eigenvalue of valuation $b_rU_{\mathbf e}$, where $b_r=1+q+\cdots+q^{r-1}$.
    On this graded piece, $t^{b_r\langle\gamma,\tilde\nu\rangle}m_1^{[rf]}$ extends over $\OO_{C^\flat}$ as in \cref{lem:normalized-frobenius}, and $B^{(r)}_{\mathbf e}$ is $t^{b_r\langle\Lambda_{\mathbf e}-\gamma,\tilde\nu\rangle}$ times it. By \cref{rem:weight-gap}, $B^{(r)}_{\mathbf e}$ is therefore divisible by $t^{b_r}$. Comparing valuations gives
    \[
        b_rU_{\mathbf e}+\nu_t(\bar z)\ge b_r+q^r\nu_t(\bar z)\ge b_r+\nu_t(\bar z),
    \]
    so $U_{\mathbf e}\ge1$, a contradiction. Hence $z\in H_{\mathbf e}\otimes_k\OO_{C^\flat}$.
    A multihomogeneous equation of multidegree $\mathbf e$ vanishing on $\G/\P^+_\nu$ vanishes on $H_{\mathbf e}$, hence at $z$.
    Thus the lines $L_\beta$ define a reduction $\E_1^+$ of $\E_1$ to $\P^+_\nu$. It is $m_1$-stable because $A_{\varphi(\beta)}(L_\beta)=L_{\varphi(\beta)}$ for all $\beta\in\mathcal S$, and its image in $\E_1/\P^+_\mu$ is $\E^+_{1,\mu}$.

    For uniqueness, let $\E_1^{+\prime}$ be another reduction as in the statement. Its image in $\E_1/\P^+_\mu$ is $m_1^{[f]}$-stable, so it is $\E^+_{1,\mu}$ by \cref{prop:conjugate-fixed-point}.
    Since $\E_1^{+\prime}$ is $m_1$-stable, its images in the quotients $\E_1/\P^+_{\varphi^i(\mu)}$ are obtained from this one by applying $m_1\circ\sigma^*$ after inverting $t$, so they agree with those of $\E_1^+$.
    As $\P^+_\nu=\bigcap_i\P^+_{\varphi^i(\mu)}$, the two reductions agree after inverting $t$, and hence agree.
\end{proof}

\begin{remark}\label{rem:no-integral-flag}
    Over a general perfectoid ring $R$, \cref{prop:conjugate-fixed-point} still gives the reduction $\E^+_{1,\mu}$, but there need not be an $m_1$-stable reduction to $\P^+_\nu$ inducing it, however small the valuations of the partial Hasse invariants are.
    For example, let $\O=W(\FF_{p^2})$, $\G=\operatorname{Res}_{\O/\Zp}\GL_3$ and $\mu=((1,0,0),(1,1,0))$, so that $\P^+_\nu=\B$. Let $R=\OO_C\langle T^{1/p^\infty}\rangle$, so that $R^\flat$ is the $t$-adic completion of $\OO_{C^\flat}[X^{1/p^\infty}]$, put $b=t^c$ with $0<pc<1/2$, and consider the $1$-truncated window over $R$ given by
    \[
        m^{(0)}=\mu^{(0)}(t)^{-1}\begin{pmatrix}0&1&0\\1&0&0\\0&0&1\end{pmatrix},\qquad
        m^{(1)}=\mu^{(1)}(t)^{-1}\begin{pmatrix}X&1&0\\b&0&1\\1&0&0\end{pmatrix},
    \]
    whose partial Hasse invariants are $b^p$ and $b$. The line of $\E^+_{1,\mu}$ in the first factor is spanned by $e_1+ue_2+ve_3$ with $u,v\in t^{1-pc}R^\flat$, and its image under $m_1\circ\sigma^*$ is the line in the second factor spanned by $(X+u^p,\,b+v^p,\,t)$ after inverting $t$. Under the map $R^\flat\to\OO_{C^\flat}$ sending $X$ to $0$, we have $u=0$, and the corresponding direct summand is spanned by $(0,1,t/(b+v^p))$, which reduces to $e_2$ modulo the maximal ideal. Under the map sending $X$ to $t^{c/p}$, the first coordinate has the smallest valuation, namely $c/p$, so the corresponding direct summand is spanned by a vector which reduces to $e_1$. Since the two maps agree on the residue field, the line does not extend to a direct summand of $(R^\flat)^3$.
    For this reason, we will work with the canonical reductions after base change along maps $R\to\OO_C$, and descend the resulting modifications rather than the reductions themselves (\cref{subsec:lifting-q-frobenius}).
\end{remark}

\subsection{Lifting to higher truncations}\label{subsec:higher-truncations}
Keep the notation of \cref{subsec:canonical-parabolic-reduction}, suppose that $(\E_1,m_1)$ satisfies the hypotheses of \cref{thm:canonical-parabolic-reduction}, and let $(\E_n,m_n)$ be an $n$-truncated $(\G,\mu)$-window over $\OO_C$ with $1$-truncation $(\E_1,m_1)$.
If $\nu$ is not minuscule, the modification of type $\nu$ along a $\P^+_\nu$-reduction depends on more than the reduction modulo $p$ (\cref{rem:parabolic-dilatations}). For instance, in the example of \cref{rem:no-integral-flag}, we have $\nu=((2,1,0),(2,1,0))$, and the group $\mathcal H_\nu(\Zp)\subset\GL_3(\O)$ of \cref{rem:modification} consists of the matrices whose $(2,1)$ and $(3,2)$ entries are divisible by $p$ and whose $(3,1)$ entry is divisible by $p^2$.
We therefore have to lift $\E_1^+$ to higher truncations. In general, these lifts are only defined over $W_n(C^\flat)$ (\cref{ex:higher-flag-not-integral}), so we need bounds on the valuations of their Teichm\"uller coefficients.

\begin{notation}\label{not:witt-topology}
    Every $x\in W_n(C^\flat)$ has a unique expansion $x=\sum_{j=0}^{n-1}p^j[x_j]$ with $x_j\in C^\flat$; we call the $x_j$ the \textbf{Teichm\"uller coefficients} of $x$, and for vectors and matrices, we take them entrywise. We have $\varphi^f(x)=\sum_jp^j[x_j^q]$. We give $W_n(C^\flat)$ the topology for which $x\mapsto(x_0,\dots,x_{n-1})$ is a homeomorphism onto $(C^\flat)^n$.
    The $j$-th Teichm\"uller coefficient of a finite sum of terms $\pm p^i[x]$ has valuation at least the minimum of $\nu_t(x)$ over the terms with $i\le j$.
\end{notation}

Put
\[
    d_1=1,\qquad d_j=2+qd_{j-1}\quad(j\ge2),\qquad\text{so that}\qquad d_j=\frac{(q+1)q^{j-1}-2}{q-1}.
\]
Since the closed formula is convex in $j$, we have, for $j\ge2$,
\begin{equation}\label{eq:dj-max}
    \max_{\substack{i,k\ge1\\ i+k\le j}}\bigl(d_i+qd_k\bigr)=1+qd_{j-1}.
\end{equation}
For $U\ge0$ and $r\ge0$, let $\mathcal B_{n,U}\subset pW_n(C^\flat)^r$ be the set of vectors $x=\sum_{j=1}^{n-1}p^j[x_j]$ with $\nu_t(x_j)\ge-d_jU$ for $1\le j<n$.
In the applications, a line over $W_n(C^\flat)$ lifting the line spanned by $e_0$ will be spanned by $e_0+\sum_kx_ke_k$ with $x\in\mathcal B_{n,U}$.

\begin{theorem}\label{thm:successive-contraction}
    Let $n\ge2$ and
    \[
        B=\begin{pmatrix}a&b\\c&B'\end{pmatrix}\in\mathrm M_{r+1}(W_n(\OO_{C^\flat})),
    \]
    where $a$ is a scalar, and denote reduction modulo $p$ by a subscript $0$. Assume that
    \[
        c_0=0,\qquad a_0\ne0,\qquad\nu_t(a_0)\le U,\qquad\nu_t(B'_0/a_0)\ge1-2U,\qquad U<\frac1{(q+1)q^{n-2}}.
    \]
    Then the map
    \[
        T(x)=\frac{c+B'\varphi^f(x)}{a+b\varphi^f(x)}
    \]
    sends $\mathcal B_{n,U}$ into itself and has a unique fixed point there, which is the limit of the iterates of $T$ starting from any point of $\mathcal B_{n,U}$.
\end{theorem}

\begin{proof}
    The denominator is a unit, as $a_0\ne0$. Write $y=T(x)$, so that
    \begin{equation}\label{eq:graph-equation}
        ay+y\,b\varphi^f(x)=c+B'\varphi^f(x).
    \end{equation}
    Since $c_0=0$ and $x_0=0$, we have $y_0=0$. The vectors $x_j$ and $y_j$ enter the $j$-th coefficient of \eqref{eq:graph-equation} only through $a_0y_j$ and $B'_0x_j^{[q]}$, since all other terms containing them are divisible by $p^{j+1}$. Hence
    \[
        y_j=S(x_j)+g_j,\qquad S(z)=(B'_0/a_0)z^{[q]},
    \]
    where $g_j$ is a continuous function of $x_1,\dots,x_{j-1}$.

    For $j=1$, we have $g_1=c_1/a_0$, of valuation at least $-U$.
    Let $j\ge2$, and suppose that $\nu_t(x_i),\nu_t(y_i)\ge-d_iU$ for $i<j$. By \cref{not:witt-topology}, the terms of \eqref{eq:graph-equation} involving only lower coefficients have $j$-th coefficient of valuation at least $-(1+qd_{j-1})U$: for the products $y_i\,b\varphi^f(x_k)$ with $i,k\ge1$ and $i+k\le j$, this is \eqref{eq:dj-max}; the terms of $ay$ and $B'\varphi^f(x)$ have valuation at least $-d_{j-1}U$ and $-qd_{j-1}U$, respectively, and $c$ has coefficients in $\OO_{C^\flat}$. Dividing by $a_0$ gives
    \[
        \nu_t(g_j)\ge-(2+qd_{j-1})U=-d_jU.
    \]
    For $\nu_t(z)\ge-d_jU$, we have $\nu_t(S(z))\ge1-2U+q\nu_t(z)$, and therefore
    \[
        \nu_t(S(z))-\nu_t(z)\ge1-2U-(q-1)d_jU=1-(q+1)q^{j-1}U,
    \]
    and we put $\varrho_j=1-(q+1)q^{j-1}U$, which is positive since $j\le n-1$. This shows that $T$ preserves $\mathcal B_{n,U}$.

    A fixed point must satisfy $x_j-S(x_j)=g_j(x_1,\dots,x_{j-1})$ for every $j$. Since $S$ is additive and raises valuations by at least $\varrho_j$ on the set of $z$ with $\nu_t(z)\ge-d_jU$, the series $\sum_{k\ge0}S^k(g_j)$ converges to the unique solution there, which determines the fixed point inductively.
    For the convergence of iterates, we induct on $j$. If the coefficients of index less than $j$ of the iterates converge, then so do the corresponding $g_j$, and the valuation $V_m$ of the difference between the $j$-th coefficient of the $m$-th iterate and that of the fixed point satisfies $V_{m+1}\ge\min\{V_m+\varrho_j,E_m\}$ with $E_m\to\infty$. Hence $V_m\to\infty$.
\end{proof}

\begin{remark}\label{rem:hattori-radius}
    For $f=1$, the bound $U<1/((p+1)p^{n-2})$ is the same as the bound for level-$n$ canonical subgroups in [\citelabel{Hattori}; \citelabel{hattori-p2}].
\end{remark}

\begin{construction}[Frobenius on the vector bundles $\E_n(V_\beta)$]\label{cons:normalized-frobenius-level-n}
    For $\beta\in\mathcal S$, put
    \[
        B_{\beta,n}\colonequals\Bigl(\prod_{i=0}^{f-1}\varphi^i(\xi)^{\langle\lambda_\beta,\varphi^i(\mu)\rangle}\Bigr)\rho_\beta(m_n^{[f]})\colon
        \varphi^{f*}\E_n(V_\beta)\otimes W_n(C^\flat)\longrightarrow\E_n(V_\beta)\otimes W_n(C^\flat).
    \]
    As in \cref{lem:normalized-frobenius}, $B_{\beta,n}$ extends over $W_n(\OO_{C^\flat})$, and its reduction modulo $p$ is $B_{\beta,1}$.
    Let $L_\beta$ and $u_\beta$ be as in \cref{lem:cyclic-scalar-bounds}, so that $L_\beta$ is the line of $\E_1^+$ in $\E_1(V_\beta)$, and put $U=\max_\beta u_\beta$. Then $w\le U\le p^{f-1}w$.

    We call a basis $e_0,\dots,e_r$ of $\E_n(V_\beta)$ \textbf{adapted} if $e_0$ reduces to a generator of $L_\beta$. In an adapted basis, the matrix of $B_{\beta,n}$ satisfies the hypotheses of \cref{thm:successive-contraction}, except possibly the bound on $U$. Indeed, if $B_{\beta,1}=\begin{pmatrix}a_0&b_0\\c_0&B'_0\end{pmatrix}$, then $c_0=0$ since $L_\beta$ is stable, $\nu_t(a_0)=u_\beta\le U$, and the entries of $a_0B'_0$ are $2\times2$ minors of $B_{\beta,1}$, so they are divisible by $t$ (\cref{lem:normalized-frobenius}), and $\nu_t(B'_0/a_0)\ge1-2U$.
\end{construction}

\begin{theorem}\label{thm:higher-canonical-reduction}
    Let $n\ge2$ and suppose that
    \[
        U<\frac1{(q+1)q^{n-2}}.
    \]
    Then there is a unique $m_n$-stable reduction $\E_n^+$ of $\E_n\otimes W_n(C^\flat)$ to $\P^+_\nu$ which lifts $\E_1^+\otimes C^\flat$ and whose coordinates in every adapted basis lie in $\mathcal B_{n,U}$.
    It is the limit of the iterates of $m_n^{[f]}$ applied to any lift of $\E_1^+$ to a reduction of $\E_n$, and the reductions for different $n$ are compatible under truncation.
\end{theorem}

\begin{proof}
    Lift $\E_1^+$ to a reduction $x^{(0)}$ of $\E_n$ to $\P^+_\nu$. In every adapted basis, its coordinates lie in $pW_n(\OO_{C^\flat})^r\subset\mathcal B_{n,U}$. As $\xi$ is a unit in $W_n(C^\flat)$, the map $m_n^{[f]}$ acts on $(\E_n/\P^+_\nu)(W_n(C^\flat))$.
    By \cref{cons:normalized-frobenius-level-n,thm:successive-contraction}, the coordinates of the iterates of $x^{(0)}$ converge in each $\mathbb P(V_\beta)$ to the unique fixed point in $\mathcal B_{n,U}$.
    Each iterate lies in $\G/\P^+_\nu$, whose equations are continuous for the topology of \cref{not:witt-topology}, so the limit is a $\P^+_\nu$-reduction $\E_n^+$. It is $m_n^{[f]}$-stable, and it is unique by \cref{thm:successive-contraction}.

    To see that $\E_n^+$ is $m_n$-stable, let $\Psi$ be the action of $m_n\circ\varphi^*$ on $\P^+_\nu$-reductions.
    As in \cref{lem:normalized-frobenius}, the maps $\xi^{\langle\lambda_\gamma,\mu\rangle}\rho_\gamma(m_n)\colon\varphi^*\E_n(V_{\varphi^{-1}(\gamma)})\otimes W_n(C^\flat)\to\E_n(V_\gamma)\otimes W_n(C^\flat)$, for $\gamma\in\mathcal S$, extend over $W_n(\OO_{C^\flat})$, and their reductions modulo $p$ are the maps $A_\gamma$ of \cref{cons:normalized-frobenius}.
    The map $A_\gamma$ sends a generator of $L_{\varphi^{-1}(\gamma)}$ to a scalar multiple of a generator of $L_\gamma$, and the scalar has valuation at most $u_\gamma\le U$, since $B_{\gamma,1}$ is the composite of $A_\gamma$ with maps defined over $\OO_{C^\flat}$.
    In an adapted basis, the point $\Psi(x^{(0)})$ therefore has coordinates $c/a$, with $c\in pW_n(\OO_{C^\flat})^r$ and $\nu_t(a_0)\le U$; expanding $a^{-1}$ shows that their $j$-th coefficients have valuation at least $-jU\ge-d_jU$.
    Thus the coordinates of $\Psi(x^{(0)})$ lie in $\mathcal B_{n,U}$, and the iterates of $m_n^{[f]}$ applied to $\Psi(x^{(0)})$ converge to $\E_n^+$ as well. Since $\Psi$ is continuous and commutes with $m_n^{[f]}$, we get
    \[
        \Psi(\E_n^+)=\lim_{m\to\infty}\Psi^{fm}\bigl(\Psi(x^{(0)})\bigr)=\E_n^+.
    \]
    Finally, the truncation of $\E_n^+$ to level $n'<n$ is $m_{n'}$-stable, lifts $\E_1^+\otimes C^\flat$ and has coordinates in $\mathcal B_{n',U}$, so it is $\E_{n'}^+$ by uniqueness.
\end{proof}

We call $\E_n^+$ the \textbf{canonical reduction of level $n$}.
Since $U\le p^{f-1}w$, it is defined as soon as
\[
    w<\min\Bigl\{\frac12,\ \frac1{Dp^{f-1}},\ \frac1{p^{f-1}(q+1)q^{n-2}}\Bigr\}.
\]

\begin{remark}\label{rem:higher-truncation-compatibility}
    As limits of iterates of $m_n^{[f]}$ applied to lifts of $\E_1^+$, the canonical reductions do not depend on the choices of \cref{cons:plucker-data}, as long as the bounds hold for both choices, and they do not change if we replace $m_n^{[f]}$ by an iterate.
    If $U=0$, then all coefficients of elements of $\mathcal B_{n,0}$ lie in $\OO_{C^\flat}$, so the canonical reductions extend over $W_n(\OO_{C^\flat})$ for every $n$, and give an $m$-stable $\P^+_\nu$-reduction of $\E$ over $W(\OO_{C^\flat})$.
\end{remark}

\begin{remark}\label{rem:relative-coefficient-bounds}
    The argument of \cref{thm:successive-contraction} also works over a $p$-torsion free perfectoid $\O^{\mathrm{cycl}}$-algebra $R$, once the reduction modulo $p$ exists over $R$; this is not automatic (\cref{rem:no-integral-flag}).
    Namely, let $U_0\in\ZZ[1/p]$ with $0\le U_0<1/((q+1)q^{n-2})$, and let $B$ be a matrix over $W_n(R^\flat)$ as in \cref{thm:successive-contraction}, with $c_0=0$, $a_0^{-1}\in t^{-U_0}R^\flat$ and $B'_0/a_0\in t^{1-2U_0}\mathrm M_r(R^\flat)$. Then the proof of \cref{thm:successive-contraction}, with the ideals $t^sR^\flat$ in place of bounds on valuations, shows that $T$ has a unique fixed point among the vectors $\sum_{j=1}^{n-1}p^j[x_j]$ with $x_j\in t^{-d_jU_0}(R^\flat)^r$, and that the iterates of $T$, starting from any such vector, converge to it coefficient by coefficient. By uniqueness, its formation commutes with base change.
\end{remark}

\subsection{Modifications over \texorpdfstring{$\OO_C$}{O\_C}}\label{subsec:hecke-modifications}
We now use the canonical reductions to modify windows over $\OO_C$, where $C$ is a complete algebraically closed extension of $\O^{\mathrm{cycl}}[1/p]$.
Let us first observe that Frobenius-stable reductions over $W_n(C^\flat)$ are the same as reductions of the \'etale realization.

\begin{remark}\label{rem:generic-reductions-etale}
    Let $\E_n$ be a $\G$-torsor over $W_n(C^\flat)$ with an isomorphism $m_n\colon\varphi^*\E_n\isoto\E_n$.
    By Lang's theorem and successive approximation, the trivializations of $\E_n$ fixed by $m_n$ form a $\G(\ZZ/p^n)$-torsor, and the $m_n$-stable reductions of $\E_n$ to a parabolic subgroup $\P$ defined over $\Zp$ correspond to the $\P(\ZZ/p^n)$-reductions of this torsor.
    For an $n$-truncated window over $\OO_C$, this torsor is the fiber at $\Spa C$ of the \'etale realization, as $W_n(C^\flat)=(\Ainf(\OO_C)[1/[t]])^\wedge_p/p^n$.
    In particular, the canonical reduction $\E_n^+$ of \cref{thm:higher-canonical-reduction} is a reduction of the \'etale realization to $\P^+_\nu(\ZZ/p^n)$.
\end{remark}

However, $\E_n^+$ need not extend over $W_n(\OO_{C^\flat})$, already for $n=2$ and $f=1$.

\begin{example}\label{ex:higher-flag-not-integral}
    Let $\G=\GL_2$, $f=1$, $\mu(z)=\operatorname{diag}(z,1)$, and $0<w<1/(p+1)$. Choose $a\in\OO_{C^\flat}$ with $\nu_t(a)=w$, and put
    \[
        m=\mu(\xi)^{-1}M,\qquad M=\begin{pmatrix}[a]&1\\1&0\end{pmatrix}
    \]
    on the trivial torsor over $\Ainf(\OO_C)$.
    Its $1$-truncation is the window of \cref{ex:rank-two}, whose canonical reduction is given by the line spanned by $e_1+xe_2$, with $x^{p+1}+ax-t=0$ and $\nu_t(x)=1-w$. Here $tm_1$ maps $e_1+x^pe_2$ to $(a+x^p)(e_1+xe_2)$, and $\nu_t(a+x^p)=w$. Thus $U=w$, and \cref{thm:higher-canonical-reduction} applies with $n=2$.
    However, $\E_2$ has no $m_2$-stable direct summand $L$ of rank one over $W_2(\OO_{C^\flat})$.
    Indeed, $m^{-1}=M^{-1}\mu(\xi)$ is defined over $\Ainf(\OO_C)$, and $m^{-1}(L)\subset\varphi^*L$, as $\varphi^*L$ is a direct summand. Hence, in bases adapted to $L$ and $\varphi^*L$, the matrix of $m^{-1}$ is triangular, and the product of its diagonal entries is a unit multiple of $\det(m^{-1})=-\xi$.
    Over $W_2(\kappa)$, where $\kappa$ is the residue field of $\OO_{C^\flat}$, the reduction of $m^{-1}$ modulo $p$ is the semilinear map with matrix $\begin{pmatrix}0&1\\0&0\end{pmatrix}$, which acts by zero on its only stable line and on the quotient. Thus both diagonal entries vanish modulo $p$, and their product vanishes in $W_2(\kappa)$, whereas the image of $\xi$ is $pu_\xi\ne0$.
\end{example}

So instead of the canonical reduction itself, we will use the Hecke modification which it determines.

\begin{remark}[Hecke modifications]\label{rem:flags-determine-hecke}
    Let $\lambda$ be a dominant cocharacter of $\T$ defined over $\Zp$, let $N\ge1$ with $N\ge|\langle\alpha,\lambda\rangle|$ for every root $\alpha$, and let $\Lambda$ be a $p$-adically complete and $p$-torsion free ring.
    Every element of $\G(\Lambda)$ whose reduction modulo $p^N$ lies in $\P^+_\lambda$ lies in
    \[
        \mathcal H_\lambda(\Lambda)=\{h\in\G(\Lambda):\lambda(p)h\lambda(p)^{-1}\in\G(\Lambda)\},
    \]
    since it is the product of an element of $\P^+_\lambda(\Lambda)$ and an element of the big cell congruent to $1$ modulo $p^N$, and conjugation by $\lambda(p)$ multiplies the coordinate of the root group of $\alpha$ by $p^{\langle\alpha,\lambda\rangle}$.
    A reduction of a $\G(\Zp)$-local system $\mathcal L$ to $\mathcal H_\lambda(\Zp)$ determines, by pushforward along $\operatorname{inn}_{\lambda(p)}\colon\mathcal H_\lambda(\Zp)\to\G(\Zp)$, a $\G(\Zp)$-local system $\mathcal L'$ with an isomorphism $\mathcal L_{\Qp}\isoto\mathcal L'_{\Qp}$. We call this isomorphism the \textbf{Hecke modification of type $\lambda$} determined by the reduction.
    By the above, a reduction of $\mathcal L$ to $\P^+_\lambda(\ZZ/p^N)$ determines a reduction to $\mathcal H_\lambda(\Zp)$, and hence also a Hecke modification of type $\lambda$.
\end{remark}

\begin{remark}\label{rem:bounded-denominators}
    Put $A=\Ainf(\OO_C)$, and let $B$ be $A[1/[t]]$ or $A[1/[t],1/\xi]$. Since $B/p^rB=W_r(C^\flat)$ for $r\ge1$, an element of $p^{-r}B$ whose image in $W(C^\flat)[1/p]$ lies in $W(C^\flat)$ lies in $B$. Similarly, $A[1/p]\cap W(C^\flat)=A$ inside $W(C^\flat)[1/p]$, since $W_r(\OO_{C^\flat})\to W_r(C^\flat)$ is injective.
\end{remark}

\begin{proposition}\label{prop:hecke-modification-OC}
    Let $(\E,m)$ be a $(\G,\mu)$-window over $\OO_C$, put $A=\Ainf(\OO_C)$, and let $\lambda$ be a dominant cocharacter of $\T$ defined over $\Zp$.
    Let $n\ge1$ with $n\ge|\langle\alpha,\lambda\rangle|$ for every root $\alpha$, and let $\E^+$ be an $m_n$-stable $\P^+_\lambda$-reduction of $\E_n\otimes W_n(C^\flat)$.
    Then there are a $\G$-torsor $\E'$ over $A$ and an isomorphism $\eta\colon\E[1/p]\isoto\E'[1/p]$ with the following properties.
    \begin{enumerate}
        \item Over $W(C^\flat)$, in a trivialization of $\E$ whose reduction modulo $p^n$ carries the standard reduction to $\E^+$, the isomorphism $\eta$ is represented by $\lambda(p)$.
        \item The map $m'=\eta\circ m\circ\varphi^*(\eta)^{-1}$ extends to an isomorphism $\varphi^*\E'[1/\xi]\isoto\E'[1/\xi]$.
    \end{enumerate}
    The pair $(\E',\eta)$ is determined by (1) up to unique isomorphism, and we call it the \textbf{modification of $\E$ of type $\lambda$ along $\E^+$}.
    By \cref{rem:generic-reductions-etale,rem:flags-determine-hecke}, property (1) says that the \'etale realization of $\eta$ is the Hecke modification of type $\lambda$ determined by $\E^+$.
\end{proposition}

\begin{proof}
    Property (1) does not depend on the trivialization, by \cref{rem:flags-determine-hecke}.
    We may assume that $\E$ is trivial.
    The reduction of $\E^+$ modulo $p$ extends over $\OO_{C^\flat}$ by properness, and it is $g_0\P^+_\lambda$ for some $g_0\in\G(\OO_{C^\flat})$, which we lift to $\G(A)$.
    Relative to $g_0$, the reduction $\E^+$ lies in the big cell of $\G/\P^+_\lambda$, so it is $u\P^+_\lambda$ for some $u\in\U^-_\lambda(W_n(C^\flat))$ congruent to $1$ modulo $p$. Writing $u$ as a product of elements of root subgroups and lifting the Teichm\"uller expansions of their entries to $A[1/[t]]$, we get $\tilde g\in\G(A[1/[t]])$ whose reduction modulo $p^n$ carries the standard reduction to $\E^+$.

    The punctured spectrum of $A$ is $X^\circ=D(p)\cup D([t])$. We define a $\G$-torsor on $X^\circ$ by gluing $\E[1/p]$ on $D(p)$ and the trivial torsor on $D([t])$ along $\tilde g\lambda(p)^{-1}$.
    Replacing $\tilde g$ by $\tilde gh$ changes the gluing by $\lambda(p)h\lambda(p)^{-1}$, which lies in $\G(A[1/[t]])$ together with its inverse, by \cref{rem:flags-determine-hecke,rem:bounded-denominators}; so the glued torsor does not depend on the choices.
    By \cite[Lemma~8.4 and Proposition~8.5]{anschutz-extending}, it extends uniquely to a $\G$-torsor $\E'$ over $A$, and the identification on $D(p)$ gives $\eta$; property (1) holds by construction.

    For (2), the map $m'$ is defined on $D(p\xi)$. On $D([t]\xi)$, it is represented by $\lambda(p)\tilde g^{-1}m\varphi(\tilde g)\lambda(p)^{-1}$, as $\varphi(\lambda)=\lambda$. Since $\E^+$ is $m_n$-stable, $\tilde g^{-1}m\varphi(\tilde g)$ lies in $\P^+_\lambda$ modulo $p^n$, so this element and its inverse lie in $\G(A[1/[t],1/\xi])$, again by \cref{rem:flags-determine-hecke,rem:bounded-denominators}. As $D(\xi)\subset X^\circ$, the two descriptions glue.
    Finally, if $(\E'_1,\eta_1)$ and $(\E'_2,\eta_2)$ both satisfy (1), then $\eta_2\eta_1^{-1}$ and its inverse are defined over $W(C^\flat)$, hence over $A$ by \cref{rem:bounded-denominators}.
\end{proof}

If $\E^+$ is the canonical reduction of level $n$ and $U$ is small enough, the pair $(\E',m')$ of \cref{prop:hecke-modification-OC} is again a window (\cref{cor:valuative-window}). To prove this, we will use the following criterion.

\begin{lemma}\label{lem:type-of-modification}
    Let $R$ be a $p$-torsion free perfectoid $\O^{\mathrm{cycl}}$-algebra, let $(\E,m)$ be a $(\G,\mu)$-window over $R$, let $\E'$ be a $\G$-torsor over $\Ainf(R)$, and let $\eta\colon\E[1/p]\isoto\E'[1/p]$ be an isomorphism.
    Suppose that
    \[
        m'\colonequals\eta\circ m\circ\varphi^*(\eta)^{-1},
    \]
    which is a priori defined after inverting $p\xi$, extends to an isomorphism $\varphi^*\E'[1/\xi]\isoto\E'[1/\xi]$.
    Suppose moreover that for every algebraically closed field $\kappa$ of characteristic $p$ and every map $R\to\kappa$, the base change of $(\E',m')$ to $W(\kappa)$ is a $(\G,\mu)$-window.
    Then $(\E',m')$ is a $(\G,\mu)$-window over $R$.
\end{lemma}

\begin{proof}
    Since $p,\xi$ is a regular sequence, $\Ainf(R)=\Ainf(R)[1/p]\cap\Ainf(R)[1/\xi]$ inside $\Ainf(R)[1/p\xi]$.
    Work locally, and let $V$ be a representation of $\G_\O$ whose $\mu$-weights lie in $[a_V,b_V]$. Then $\xi^{b_V}\rho(m)$ and $\xi^{-a_V}\rho(m)^{-1}$ have entries in $\Ainf(R)$, so the entries of $\xi^{b_V}\rho(m')$ and $\xi^{-a_V}\rho(m')^{-1}$ lie in $\Ainf(R)[1/p]$, and by assumption in $\Ainf(R)[1/\xi]$, hence in $\Ainf(R)$.
    Thus the relative position of $m'$ is bounded by that of $\mu(\xi)^{-1}$ at every point of $\Spec R$. It is equal to it at the points of $\Spec R[1/p]$, where $\eta$ is an isomorphism, and at the points of characteristic $p$ by assumption.
    Hence $m'$ has relative position $-\mu$ everywhere, and it is locally of the form $g\mu(\xi)^{-1}h$ (\cref{rem:modification}).
\end{proof}

\subsection{Comparison with relative \texorpdfstring{$q$}{q}-Frobenius}\label{subsec:comparison-with-frobenius}
We now show that the modification of type $\nu$ along the canonical reduction lifts relative $q$-Frobenius.
By a \textbf{quasi-isogeny} $\eta\colon(\E,m)\dasharrow(\E',m')$ of $(\G,\mu)$-windows over $R$, we mean an isomorphism $\eta\colon\E[1/p]\isoto\E'[1/p]$ with $\eta\circ m=m'\circ\varphi^*\eta$ over $A[1/(p\xi)]$, where $A=\Ainf(R)$.
Over quasiregular semiperfect $k$-algebras, relative $q$-Frobenius is given by $(m^{[f]})^{-1}$ (\cref{thm:relative-frobenius-quasi-isogeny}), so we will compare quasi-isogenies of windows over $R$ with $(m^{[f]})^{-1}\colon\E\dasharrow\varphi^{f*}\E$. We do this over the quotients
\[
    A_a\colonequals A/[a]A,
\]
for divisors $a$ of $t$ in $R^\flat$.

\begin{remark}\label{rem:quotient-Aa}
    An element $\sum_jp^j[y_j]$ of $A$ lies in $[a]A$ if and only if every $y_j$ is divisible by $a$. In particular, $A_a$ is $p$-torsion free and $p$-adically complete, and $\xi=pu_\xi$ in $A_a$, so
    \[
        \xi A_a=pA_a,\qquad A_a/pA_a=R^\flat/aR^\flat\simeq R/a^\sharp R.
    \]
    Similarly, for $y=\sum_jp^j[y_j]\in A$, the element $p^{-b}y$ of $A_a[1/p]$ lies in $A_a$ if and only if $y_j\in aR^\flat$ for $0\le j<b$.
    Since $\delta([a])=0$, the $\delta$-structure of $A$ descends to $A_a$, and $(A_a,(p))$ is a crystalline prism over $R/a^\sharp R$. In particular, the initial prism of the quasiregular semiperfect ring $R/a^\sharp R$ maps to $A_a$.
    If $R=\OO_C$, then $\nu_p(a^\sharp)=\nu_t(a)$.
\end{remark}

\begin{definition}[Lifts of relative $q$-Frobenius]\label{def:lift-of-q-frobenius}
    Let $(\E,m)$ be a $(\G,\mu)$-window over $R$, and let $a$ divide $t$. A \textbf{lift of relative $q$-Frobenius modulo $a$} consists of a $(\G,\mu)$-window $(\E',m')$, a quasi-isogeny $\eta\colon(\E,m)\dasharrow(\E',m')$, and an isomorphism
    \[
        \beta\colon\varphi^{f*}\E\otimes_AA_a\isoto\E'\otimes_AA_a
        \qquad\text{with}\qquad
        \eta=\beta\circ(m^{[f]})^{-1}\quad\text{over }A_a[1/p].
    \]
    If it exists, $\beta$ is determined by $\eta$, and it intertwines $\varphi^{f*}m$ and $m'$.
\end{definition}

\begin{construction}\label{cons:representation-for-estimate}
    Choose a faithful representation $\rho\colon\G\inj\GL(V)$ on a finite free $\Zp$-module.
    Over an unramified extension splitting $\T$, choose a basis of $V$ which consists of weight vectors and is permuted by Frobenius.
    Choose an integer $h_V\ge0$ with $h_V\ge\langle\chi,\varphi^i(\mu)\rangle$ for every weight $\chi$ of $V$ and every $i$, and put
    \[
        \kappa_i(\chi)=h_V-\langle\chi,\varphi^i(\mu)\rangle,\qquad
        \kappa(\chi)=\sum_{i=0}^{f-1}\kappa_i(\chi)=fh_V-\langle\chi,\nu\rangle,
    \]
    with weights repeated according to their multiplicities. Put
    \[
        n=\max\bigl\{2,\ f,\ f\max_{i,\chi}\kappa_i(\chi)\bigr\},
    \]
    so that $0\le\kappa(\chi)\le n$.
    Since $|\langle\alpha,\nu\rangle|\le f$ for every root $\alpha$, \cref{rem:flags-determine-hecke} shows that the Hecke modification of type $\nu$ determined by the canonical reduction of level $n$ only depends on its truncation to level $f$.
\end{construction}

Until \cref{cor:valuative-window}, we work over $R=\OO_C$ and put $A=\Ainf(\OO_C)$. Let $(\E,m)$ be a $(\G,\mu)$-window over $\OO_C$ with $w=w(\E_1)<\min\{\frac12,\frac1{Dp^{f-1}}\}$ and $U<\frac1{(q+1)q^{n-2}}$, so that the canonical reduction $\E_n^+$ of level $n$ is defined, and fix a trivialization of $\E$. For $x\in W_n(C^\flat)$, we write $x_j$ for its $j$-th Teichm\"uller coefficient.
The constants $b$, $b_1$ and $b_2$ below only depend on $n$, on the representations $V$ and $V_\beta$, and on the chosen bases.

\begin{remark}\label{rem:finite-witt-arithmetic}
    For $b\ge0$, let $\mathcal W_b$ be the set of $x\in W_n(C^\flat)$ with $\nu_t(x_j)\ge-jbU$ for all $j$. By \cref{not:witt-topology}, it is a subring, and an element $x\in\mathcal W_b$ is invertible in $\mathcal W_b$ if $x_0$ is a unit of $\OO_{C^\flat}$.
    If $r$ of the factors of a product of elements of $\mathcal W_b$ have zeroth coefficient of valuation at least $1-bU$, then the $j$-th coefficient of the product has valuation at least $\max\{r-j,0\}-(r+n)bU$, since at least $r-j$ of these factors contribute through their zeroth coefficients.
\end{remark}

\begin{lemma}\label{lem:adapted-frames}\label{lem:row-estimate}
    Choose $g_0\in\G(\OO_{C^\flat})$ with $\E_1^+=g_0\P^+_\nu$.
    \begin{enumerate}
        \item There is a constant $b\ge1$ such that $\E_n^+=g\P^+_\nu$ for some $g\in\G(\mathcal W_b)$ with $g\equiv g_0\pmod p$.
        \item Put $m_V=\xi^{h_V}\rho(m)$ and $A_g=\rho(g)^{-1}m_V\varphi(\rho(g))$, a matrix over $W_n(C^\flat)$ indexed by the weights of $V$. There is a constant $b_1\ge1$ such that, for $0\le j<n$ and weights $\chi,\psi$,
              \[
                  \nu_t\bigl((A_g)_{\chi\psi,j}\bigr)\ge\max\{\kappa_0(\chi)-j,0\}-b_1U.
              \]
              If $(A_g)_{\chi\psi}\ne0$, then $\kappa_i(\chi)\le\kappa_i(\psi)$ for all $i$.
              The same holds for $\varphi^i(A_g)$, with $\kappa_i$ in place of $\kappa_0$, and with the lower bound multiplied by $p^i$.
    \end{enumerate}
\end{lemma}

\begin{proof}
    Relative to $g_0$, the reduction $\E_n^+$ reduces modulo $p$ to the standard one, so it lies in the big cell $\U^-_\nu\P^+_\nu/\P^+_\nu\simeq\U^-_\nu$. Since $\G/\P^+_\nu$ is closed in $\prod_\beta\mathbb P(V_\beta)$, the functions on this cell are polynomials over $\O$ in the coordinates $x$ of the lines $e_0+\sum_kx_ke_k$ in the $V_\beta$. By \cref{thm:higher-canonical-reduction}, these coordinates lie in $\mathcal W_b$ for $b=\max_{1\le j<n}d_j/j$, and (1) follows.

    For (2), write $m=k_1\mu(\xi)^{-1}k_2$ locally, with $k_1,k_2\in\G(A)$. Since $T_\conj(\E_1)=k_1\P^+_\mu\bmod t$, \cref{thm:canonical-parabolic-reduction} shows that the image of $g_0^{-1}k_1$ in $\G/\P^+_\mu$ agrees with the base point modulo $I_{1-w}$. By \cref{rem:finite-witt-arithmetic}, we may therefore write $g^{-1}k_1=uz$ with $u\in\U^-_\mu(\mathcal W_b)$ and $z\in\P^+_\mu(\mathcal W_b)$, where, in coordinates on the vector group $\U^-_\mu$, the zeroth Teichm\"uller coefficients of $u$ have valuation at least $1-w$.
    Now $g^{-1}m\varphi(g)=u\,\mu(\xi)^{-1}\bigl(\mu(\xi)z\mu(\xi)^{-1}\bigr)k_2\varphi(g)$, and conjugation by $\mu(\xi)$ acts on the root subgroups of $\P^+_\mu$ by nonnegative powers of $\xi$. Hence
    \[
        A_g=\rho(u)\operatorname{diag}\bigl(\xi^{\kappa_0(\psi)}\bigr)R_g,
    \]
    where $R_g$ has entries in $\mathcal W_{pb}$.
    Since $\mu$ is minuscule, every root of $\U^-_\mu$ pairs to $-1$ with $\mu$, so a monomial of degree $d$ in the coordinates of $u$ which carries a weight $\psi$ to $\chi$ satisfies $\kappa_0(\chi)=\kappa_0(\psi)+d$. Its product with $\xi^{\kappa_0(\psi)}$ therefore has $\kappa_0(\chi)$ factors whose zeroth coefficients have valuation at least $1-w\ge1-U$, as $\xi$ has zeroth coefficient $t$, and \cref{rem:finite-witt-arithmetic} gives the estimate.
    Since $\E_n^+$ is $m_n$-stable, $g^{-1}m\varphi(g)$ lies in $\P^+_\nu$. Each $\varphi^i(\mu)$ is dominant and pairs trivially with the roots of the Levi quotient of $\P^+_\nu$, as $\langle\alpha,\nu\rangle=\sum_i\langle\alpha,\varphi^i(\mu)\rangle$ is a sum of terms of the same sign; so $\P^+_\nu$ can only raise $\varphi^i(\mu)$-weights, which gives the second assertion of (2).
    Finally, $\varphi^i$ permutes the chosen basis, with $\kappa_0(\chi)=\kappa_i(\varphi^i(\chi))$, and multiplies the valuations of coefficients by $p^i$.
\end{proof}

\begin{proposition}\label{prop:cyclic-divisibility}
    Put
    \[
        m_V^{[f]}=m_V\varphi(m_V)\cdots\varphi^{f-1}(m_V)=\Bigl(\prod_{i=0}^{f-1}\varphi^i(\xi)^{h_V}\Bigr)\rho(m^{[f]}).
    \]
    There is a constant $b_2\ge1$ such that
    \[
        \nu_t\bigl((\rho(g)^{-1}m_V^{[f]})_{\chi\psi,j}\bigr)\ge1-b_2U\qquad\text{for }0\le j<\kappa(\chi).
    \]
\end{proposition}

\begin{proof}
    First consider $A_g\varphi(A_g)\cdots\varphi^{f-1}(A_g)=\rho(g)^{-1}m_V^{[f]}\varphi^f(\rho(g))$.
    Its $(\chi,\psi)$ entry is the sum of the products $\prod_{i=0}^{f-1}\varphi^i(A_g)_{\chi_i\chi_{i+1}}$ over the sequences of weights $\chi=\chi_0,\chi_1,\dots,\chi_f=\psi$. If such a product is nonzero, then $\kappa_i(\chi_{i'})\ge\kappa_i(\chi)$ for all $i$ and $i'$ by \cref{lem:row-estimate}.
    Its $j$-th coefficient involves products of coefficients of the factors of indices $j_0,\dots,j_{f-1}$ with $\sum_ij_i\le j$. If $j<\kappa(\chi)=\sum_i\kappa_i(\chi)$, then $j_i<\kappa_i(\chi)$ for some $i$, and by \cref{lem:row-estimate}, the corresponding coefficient of the $i$-th factor has valuation at least $p^i(1-b_1U)$, while those of the other factors have valuation at least $-p^{i'}b_1U$.
    Thus the product of these coefficients has valuation at least $1-b_1(1+p+\cdots+p^{f-1})U$, and by \cref{not:witt-topology}, the same bound holds for the $j$-th coefficient of the entry.
    Finally, by \cref{lem:adapted-frames}, multiplying on the right by $\varphi^f(\rho(g))^{-1}$ lowers the valuations by at most a constant multiple of $U$.
\end{proof}

For $\operatorname{Res}_{\O/\Zp}\GL_h$ and the standard representation, \cref{prop:cyclic-divisibility} is a version of the divisibility by powers of $p$ of the $f$-th iterate of Frobenius which is used in the proof of \cite[Proposition~9.2]{hernandez}: up to Teichm\"uller coefficients of valuation at least $1-b_2U$, the row of weight $\chi$ is divisible by $p^{\kappa(\chi)}$.

\begin{lemma}\label{lem:modification-lattice}
    Let $\eta\colon\E[1/p]\isoto\E'[1/p]$ be the modification of type $\nu$ along $\E_n^+$ (\cref{prop:hecke-modification-OC}). Put $M=\E(V)$, $M'=\E'(V)$, and
    \[
        N=p^{fh_V}\rho(\eta)^{-1}(M')\subset M[1/p].
    \]
    Then $N$ is free, $p^nM\subset N\subset M$, and $N\cap[a]M=[a]N$ for every divisor $a$ of $t$.
    Over $W(C^\flat)$, we have $N\otimes_AW(C^\flat)=\rho(\tilde g)\operatorname{diag}(p^{\kappa(\chi)})W(C^\flat)^{\rank V}$ for any $\tilde g\in\G(W(C^\flat))$ whose reduction modulo $p^n$ carries the standard reduction to $\E_n^+$.
    The inclusion $N\subset M$ has determinant a unit times $p^{\sum_\chi\kappa(\chi)}$.
\end{lemma}

\begin{proof}
    By \cref{prop:hecke-modification-OC}(1), $\rho(\eta)^{-1}(M')\otimes_AW(C^\flat)=\rho(\tilde g)\rho(\nu(p))^{-1}W(C^\flat)^{\rank V}$, and $\rho(\nu(p))^{-1}$ is the diagonal matrix with entries $p^{-\langle\chi,\nu\rangle}=p^{\kappa(\chi)-fh_V}$. This gives the description over $W(C^\flat)$; the module $N$ is free since it is isomorphic to $M'$.
    Since $0\le\kappa(\chi)\le n$, the inclusions $p^nM\subset N\subset M$ hold over $W(C^\flat)$, hence over $A[1/[t]]$ by \cref{rem:bounded-denominators}, and over $A[1/p]$. They therefore hold over the punctured spectrum $X^\circ$ of $A$, and hence over $A$, by the full faithfulness of restriction to $X^\circ$ for vector bundles \cite[Lemma~4.1]{anschutz-extending}.
    If $[a]x\in N$ with $x\in M$, then $x$ lies in $N$ over $D([t])$, where $a$ is invertible, and over $D(p)$, where $N$ and $M$ agree, so $x\in N$ by the same full faithfulness.
    Finally, the determinant of $N\subset M$ is invertible after inverting $p$, so it is a unit times a power of $p$, which can be read off over $W(C^\flat)$.
\end{proof}

\begin{proposition}\label{prop:valuative-frobenius-comparison}
    There is a constant $C_0\ge1$, depending only on the data of \cref{cons:representation-for-estimate} and on the choices in \cref{cons:plucker-data}, and not on $C$ or on $(\E,m)$, with the following property.
    Let $\eta\colon\E[1/p]\isoto\E'[1/p]$ be the modification of type $\nu$ along $\E_n^+$.
    Then, for every divisor $a$ of $t$ in $\OO_{C^\flat}$ with
    \[
        0<\nu_t(a)\le1-C_0U,
    \]
    the map $\eta\circ m^{[f]}$ extends to an isomorphism $\beta\colon\varphi^{f*}\E\otimes_AA_a\isoto\E'\otimes_AA_a$.
\end{proposition}

\begin{proof}
    We work in the representation $V$, with the notation of \cref{lem:modification-lattice}.
    Let $Y=\rho(g)^{-1}m_V^{[f]}$, reduced modulo $p^n$, with Teichm\"uller coefficients $Y_{\chi\psi,j}$, and let $Y^{<}$ be the matrix with entries $\sum_{j<\kappa(\chi)}p^j[Y_{\chi\psi,j}]$. Then
    \[
        Y-Y^{<}\in\operatorname{diag}(p^{\kappa(\chi)})\mathrm M_{\rank V}(W_n(C^\flat)).
    \]
    By \cref{prop:cyclic-divisibility,lem:adapted-frames}, all coefficients of $\rho(g)Y^{<}$ have valuation at least $1-C_0U$, for a suitable constant $C_0$. By the assumption on $a$, the matrix $\rho(g)Y^{<}$ is therefore divisible by $[a]$ in $\mathrm M_{\rank V}(W_n(\OO_{C^\flat}))$, and we lift it to a matrix $Y_0$ over $A$ which is divisible by $[a]$.

    The columns of $m_V^{[f]}-Y_0$ lie in $\rho(g)\operatorname{diag}(p^{\kappa(\chi)})W_n(C^\flat)^{\rank V}$ modulo $p^n$. Let $\tilde g\in\G(W(C^\flat))$ be a lift of $g$. By \cref{lem:modification-lattice}, we have $N\otimes_AW(C^\flat)=\rho(\tilde g)\operatorname{diag}(p^{\kappa(\chi)})W(C^\flat)^{\rank V}$, and this contains $p^nM\otimes_AW(C^\flat)$, so the columns of $m_V^{[f]}-Y_0$ lie in $N\otimes_AW(C^\flat)$.
    Since $M/N$ is killed by $p^n$, they then lie in $N$ over $A[1/[t]]$; over $A[1/p]$ this is automatic, and so they lie in $N$, as in the proof of \cref{lem:modification-lattice}. Thus
    \[
        m_V^{[f]}(\varphi^{f*}M)\subset N+[a]M,
    \]
    and since $N\cap[a]M=[a]N$, the map $m_V^{[f]}$ induces a homomorphism $\varphi^{f*}M\otimes_AA_a\to N\otimes_AA_a$.
    In $A_a$, each $\varphi^i(\xi)$ is $p$ times a unit, so the determinant of $m_V^{[f]}$ is a unit times $p^{\sum_\chi\kappa(\chi)}$, which is also the determinant of $N\subset M$. Since $A_a$ is $p$-torsion free, the induced homomorphism has unit determinant, and is an isomorphism.
    The scalar $\prod_i\varphi^i(\xi)^{h_V}/p^{fh_V}$ is a unit in $A_a$. Dividing by it and composing with $p^{-fh_V}\rho(\eta)$, which maps $N$ isomorphically onto $M'$, shows that $\rho(\eta\circ m^{[f]})$ is an invertible matrix over $A_a$, which gives $\beta$.
\end{proof}

\begin{corollary}\label{cor:valuative-window}
    In the situation of \cref{prop:valuative-frobenius-comparison}, $(\E',m')$ is a $(\G,\mu)$-window over $\OO_C$, and $(\E',m',\eta,\beta)$ is a lift of relative $q$-Frobenius modulo $a$ in the sense of \cref{def:lift-of-q-frobenius}.
\end{corollary}

\begin{proof}
    By \cref{prop:hecke-modification-OC}, the map $m'$ extends over $A[1/\xi]$.
    For a map from $\OO_C$ to an algebraically closed field $\kappa$ of characteristic $p$, the map $A\to W(\kappa)$ factors through $A_a$, so $\beta$ identifies the base change of $(\E',m')$ to $W(\kappa)$ with that of $(\varphi^{f*}\E,\varphi^{f*}m)$, which is a $(\G,\mu)$-window since $\varphi^f(\mu)=\mu$. Now apply \cref{lem:type-of-modification}.
\end{proof}

\subsection{Lifting relative \texorpdfstring{$q$}{q}-Frobenius}\label{subsec:lifting-q-frobenius}
We now descend the construction of \cref{cor:valuative-window} from valuation rings to general perfectoid rings.

\begin{theorem}\label{thm:canonical-lift-q-frobenius}
    Let $n$ be as in \cref{cons:representation-for-estimate}, and let $C_0$ be the constant of \cref{prop:valuative-frobenius-comparison}.
    Let $0<\e<1$ with $1-\e\in\frac1{p-1}\ZZ[1/p]$, so that $t^{1-\e}$ is defined, and put
    \[
        \delta_\e=\min\Bigl\{\frac12,\ \frac1{Dp^{f-1}},\ \frac1{p^{f-1}(q+1)q^{n-2}},\ \frac{\e}{C_0p^{f-1}}\Bigr\}.
    \]
    Let $R$ be a $p$-torsion free perfectoid $\O^{\mathrm{cycl}}$-algebra, and let $(\E,m)$ be a $(\G,\mu)$-window over $R$.
    Suppose that there is a constant $w_0<\delta_\e$ with $w(\E_1\otimes\OO_{C^\flat})\le w_0$ for all maps $R\to\OO_C$, where $C$ is a complete algebraically closed extension of $\O^{\mathrm{cycl}}[1/p]$.
    Then there are a canonical $(\G,\mu)$-window $(\E',m')$ over $R$ and a quasi-isogeny
    \[
        \mathrm{can}\colon(\E,m)\dasharrow(\E',m'),
    \]
    with the following properties.
    \begin{enumerate}
        \item There is an isomorphism $\beta$ such that $(\E',m',\mathrm{can},\beta)$ is a lift of relative $q$-Frobenius modulo $t^{1-\e}$ (\cref{def:lift-of-q-frobenius}).
        \item For every map $R\to\OO_C$ as above, the base change of $\mathrm{can}$ is the modification of type $\nu$ along the canonical reduction of level $n$ of \cref{thm:higher-canonical-reduction}; it only depends on the canonical reduction of level $f$.
        \item The construction commutes with base change, and does not depend on the representation chosen in \cref{cons:representation-for-estimate}.
    \end{enumerate}
\end{theorem}

By \cref{rem:hasse-divisibility}, the hypothesis of the theorem holds if, locally on $\Spf R$, lifts of all partial Hasse invariants of $(\E_1,m_1)$ divide $t^\delta$ for some $\delta\in\frac1{p-1}\ZZ[1/p]$ with $0\le\delta<\delta_\e$.

Since the canonical reductions themselves do not descend (\cref{rem:no-integral-flag}), we descend the windows $(\E',m')$ of \cref{cor:valuative-window} together with the quasi-isogenies $\eta$, using uniform bounds on the denominators of $\eta$.

\begin{remark}\label{rem:common-bound}
    Put $b=\max\{fh_V,n-fh_V\}$. In the situation of \cref{prop:valuative-frobenius-comparison}, both $p^b\rho(\eta)$ and $p^b\rho(\eta)^{-1}$ have entries in $A$, since $\rho(\eta)^{-1}(M')=p^{-fh_V}N\subset p^{-fh_V}M$ and $\rho(\eta)(M)\subset\rho(\eta)(p^{-n}N)=p^{fh_V-n}M'$ by \cref{lem:modification-lattice}.
    The same holds for $\eta=(m^{[f]})^{-1}$ over a perfect valuation ring $\Lambda$ of characteristic $p$. Indeed, $\xi$ and the $\varphi^i(\xi)$ are $p$ times units in $W(\Lambda)$, so by the choice of $n$, the image of $m_V^{[f]}$ lies between $p^nM$ and $M$, and $\rho(m^{[f]})$ is $p^{-fh_V}m_V^{[f]}$ up to a unit.
\end{remark}

\begin{recollection}[$p$-complete arc descent]\label{rec:arc-descent}
    We use the $p$-complete arc topology on perfectoid $\O^{\mathrm{cycl}}$-algebras, including those of characteristic $p$.
    Its covers are detected by maps to $p$-complete valuation rings of rank at most one, and every perfectoid algebra has a cover by a product of such valuation rings with algebraically closed fraction fields; completed tensor products of such products are again covered by products of the same kind \cite[Remark~5.6.2]{ito-g-displays}.
    Finite projective modules over the rings $\Ainf(-)$, torsors under smooth affine group schemes, and $(\G,\mu)$-windows satisfy descent for this topology \cite[Corollary~5.6.5, Proposition~5.6.7 and Corollary~5.6.10]{ito-g-displays}; see also \cite[Corollary~4.2]{ito-arc}.
    We apply these results with $\O_E=\Zp$ in the notation of \cite{ito-g-displays}, where the cocharacter $\mu$ is defined over the unramified extension $\O$ of $\O_E$, and use the local description of windows in \cref{rem:windows-unramified}.
    Over a valuation ring of characteristic $p$, $(\varphi^{f*}\E,\varphi^{f*}m)$ is again a $(\G,\mu)$-window, as $\varphi^f(\mu)=\mu$.
\end{recollection}

\begin{proposition}\label{prop:products}
    Let $w_0<\delta_1$ be a real number, where $\delta_1$ is given by the formula for $\delta_\e$ in \cref{thm:canonical-lift-q-frobenius} with $\e=1$.
    Let $(\E,m)$ be a $(\G,\mu)$-window over a $p$-torsion free perfectoid $\O^{\mathrm{cycl}}$-algebra $R$, and let $R\to R_0=\prod_i\Lambda_i$ be a map to a product of $p$-complete valuation rings of rank at most one with algebraically closed fraction fields. Suppose that the base change of $(\E_1,m_1)$ to every factor $\Lambda_i$ of mixed characteristic satisfies $w\le w_0$. For each $i$, let $(\E'_i,m'_i,\eta_i)$ be
    \begin{itemize}
        \item the modification of type $\nu$ along the canonical reduction of level $n$ (\cref{cor:valuative-window}), which is defined since $w_0<\delta_1$, if $\Lambda_i$ has mixed characteristic;
        \item the window $(\varphi^{f*}\E,\varphi^{f*}m)$ with the quasi-isogeny $(m^{[f]})^{-1}$, if $\Lambda_i$ has characteristic $p$.
    \end{itemize}
    Then the product $(\E'_{R_0},m'_{R_0},\eta_{R_0})$ of the $(\E'_i,m'_i,\eta_i)$ is a $(\G,\mu)$-window over $R_0$ with a quasi-isogeny from the base change of $(\E,m)$.
    For every map $R_0\to R_1$ of such products over $R$, there is a unique isomorphism between the base change of $(\E'_{R_0},m'_{R_0})$ to $R_1$ and $(\E'_{R_1},m'_{R_1})$ which is compatible with $\eta_{R_0}$ and $\eta_{R_1}$.
\end{proposition}

\begin{proof}
    We have $\Ainf(R_0)=\prod_i\Ainf(\Lambda_i)$. By \cref{rem:common-bound}, the denominators of $\eta_i$ and $\eta_i^{-1}$ are bounded independently of $i$, and in trivializations of the $\E'_i$, we have $m'_i=g_i\mu(\xi)^{-1}h_i$ with $g_i,h_i\in\G(\Ainf(\Lambda_i))$. Hence the products of the $\eta_i$ and of the $m'_i$ make sense.

    In the second assertion, uniqueness is clear, since $\Ainf(R_1)$ is $p$-torsion free. For existence, it suffices to compare the constructions along maps $R_0\to\Lambda$ to valuation rings $\Lambda$ as above. Such a map factors through the mixed characteristic part or through the characteristic $p$ part of $R_0$, and through the latter only if $\Lambda$ has characteristic $p$. In this last case, both constructions are $(\varphi^{f*}\E,(m^{[f]})^{-1})$, whose formation commutes with base change.

    Suppose that $R_0$ has mixed characteristic and that $\Lambda$ has characteristic $p$. Choose $c'\in\ZZ[1/p]$ with $0<c'<1-C_0p^{f-1}w_0$. The map $\Ainf(R_0)\to W(\Lambda)$ kills $[t^{c'}]$.
    Over each factor $\Lambda_i$, the number $U$ of \cref{cons:normalized-frobenius-level-n} is at most $p^{f-1}w_0$, so $c'<1-C_0U$, and \cref{prop:valuative-frobenius-comparison} gives an isomorphism $\beta_i$ over $\Ainf(\Lambda_i)/[t^{c'}]$. The product of the $\beta_i$ is an isomorphism over $\Ainf(R_0)/[t^{c'}]$.
    Pulling it back along $\Ainf(R_0)\to W(\Lambda)$ identifies the base change of $(\E'_{R_0},\eta_{R_0})$ with $(\varphi^{f*}\E,(m^{[f]})^{-1})$.

    Suppose now that $R_0$ and $\Lambda$ have mixed characteristic.
    The reductions $\E_1^+$ over the factors give a reduction over $R_0^\flat$, whose image in $\E_1/\P^+_\mu$ agrees with the conjugate reduction modulo $t^r$ for every $r<1-w_0$ in $\ZZ[1/p]$. Since $w\le w_0<1/2$ over $\Lambda$ as well, the uniqueness in \cref{thm:canonical-parabolic-reduction} shows that its pullback to $\Lambda$ is the canonical reduction.
    Choose $U_0\in\ZZ[1/p]$ with $p^{f-1}w_0<U_0<1/((q+1)q^{n-2})$. Over the factors and over $\Lambda$, we have $U\le p^{f-1}w_0<U_0$, so the coordinates of the canonical reductions of level $n$ lie in $\mathcal B_{n,U_0}$, and by \cref{cons:normalized-frobenius-level-n}, the hypotheses of \cref{rem:relative-coefficient-bounds} hold over $R_0$ for this $U_0$. By that remark, the canonical reductions of level $n$ over the factors come from a reduction over $W_n(R_0^\flat[1/t])$, whose pullback to $\Lambda$ is the canonical reduction of level $n$.
    The pullback of $(\E'_{R_0},\eta_{R_0})$ therefore satisfies property (1) of \cref{prop:hecke-modification-OC} for the latter, and by the uniqueness there, it is the construction over $\Lambda$.
\end{proof}

\begin{proposition}\label{prop:arc-descent-modification}
    Let $w_0$ be as in \cref{prop:products}, and let $(\E,m)$ be a $(\G,\mu)$-window over a $p$-torsion free perfectoid $\O^{\mathrm{cycl}}$-algebra $R$ such that $w\le w_0$ after base change along every map $R\to\OO_C$.
    There are a $(\G,\mu)$-window $(\E',m')$ over $R$ and a quasi-isogeny $\eta\colon(\E,m)\dasharrow(\E',m')$, unique up to unique isomorphism, whose base change to every product $R_0$ as in \cref{prop:products} is $(\E'_{R_0},m'_{R_0},\eta_{R_0})$, compatibly with maps of such products. Their formation commutes with base change in $R$.
\end{proposition}

\begin{proof}
    Choose a $p$-complete arc cover of $R$ by a product $R_0$ as in \cref{rec:arc-descent}. By \cref{prop:products}, the two pullbacks of $(\E'_{R_0},m'_{R_0})$ to any product covering $R_0\widehat\otimes_RR_0$ are isomorphic by a unique isomorphism compatible with $\eta_{R_0}$.
    By uniqueness, these isomorphisms define a descent datum, so $(\E'_{R_0},m'_{R_0})$ descends to a window $(\E',m')$ over $R$ (\cref{rec:arc-descent}).
    With $b$ as in \cref{rem:common-bound}, $p^b\rho(\eta_{R_0})$ and $p^b\rho(\eta_{R_0})^{-1}$ are defined over $\Ainf(R_0)$, so they descend to $\Ainf(R)$. Since $\Ainf(R)\to\Ainf(R_0)$ is injective, they give an isomorphism $\eta$ of $\G$-torsors after inverting $p$, which commutes with Frobenius.
    The remaining assertions follow from the uniqueness in \cref{prop:products}.
\end{proof}

\begin{proof}[Proof of \cref{thm:canonical-lift-q-frobenius}]
    Since $\delta_\e\le\delta_1$, \cref{prop:arc-descent-modification} gives $(\E',m')$ and $\mathrm{can}\colonequals\eta$.
    We show that $\eta\circ m^{[f]}$ extends to an isomorphism $\beta$ over $A_a$, where $a=t^{1-\e}$. By uniqueness (\cref{def:lift-of-q-frobenius}), this is local on $\Spf R$, so we may assume that $\E$ and $\E'$ are trivial.

    Since $w_0<\e/(C_0p^{f-1})$, we can choose $c'\in\ZZ[1/p]$ with $1-\e<c'<1-C_0p^{f-1}w_0$. In the representation $V$, the map $\eta\circ m^{[f]}$ and its inverse are given by matrices over $A_{a'}[1/p]$, where $a'=t^{c'}$. Choose $b$ such that $p^b$ times these matrices have entries in $A_{a'}$, and lift these entries to $A$.
    For a map $R\to\OO_C$, \cref{prop:arc-descent-modification} identifies the base change of $(\E',\eta)$ with the construction over $\OO_C$, for which $\eta\circ m^{[f]}$ and its inverse are defined over $\Ainf(\OO_C)/[t^{c'}]$ by \cref{prop:valuative-frobenius-comparison}, since $U\le p^{f-1}w_0$ and hence $c'<1-C_0U$.
    By \cref{rem:quotient-Aa}, the Teichm\"uller coefficients of index less than $b$ of these lifts therefore have valuation at least $c'$ after base change along every such map. Since $1-\e<c'$, their quotients by $t^{1-\e}$ are topologically nilpotent in $R^\flat[1/t]$, and they lie in $R^\flat$, as $R^\flat$ is perfect. Hence the two maps are defined over $A_a$, by \cref{rem:quotient-Aa} again.

    Property (2) holds by construction, together with \cref{cons:representation-for-estimate}. For (3), compatibility with base change is part of \cref{prop:arc-descent-modification}; a different representation in \cref{cons:representation-for-estimate} gives, over each valuation ring, a modification with the same property (1) of \cref{prop:hecke-modification-OC}, hence the same one, and the descended objects agree by the uniqueness in \cref{prop:arc-descent-modification}.
    For the same reason, the construction does not depend on $\e$, as long as the hypotheses hold for both values of $\e$.
\end{proof}

\begin{remark}\label{rem:other-coefficient-rings}
    The results of \cref{subsec:conjugate-fixed-point,subsec:canonical-parabolic-reduction,subsec:higher-truncations,subsec:hecke-modifications,subsec:comparison-with-frobenius,subsec:lifting-q-frobenius}, as well as \cref{rem:hasse-divisibility,lem:partial-hasse-divisibility}, also hold, with the same proofs, for a $p$-torsion free perfectoid $\O\otimes_{\Zp}\OO_K$-algebra $R$, for $K$, $\pi$ and $e$ as in \cref{not:uniformizer-radii}, together with an element $\pi^\flat\in R^\flat$ such that $(\pi^\flat)^\sharp$ is a unit multiple of $\pi$.
    Here $\xi$ is a generator of $\Ker(\theta\colon\Ainf(R)\to R)$ congruent to $[\pi^\flat]^e$ modulo $p$, and we put $t=(\pi^\flat)^e$ and $t^{k/e}=(\pi^\flat)^k$ for $k\in\ZZ[1/p]$, so the exponents of $t$ range over $\frac1e\ZZ[1/p]$ instead of $\frac1{p-1}\ZZ[1/p]$. The proofs only use that $\xi=[t]+pu_\xi$ for a unit $u_\xi$.
    A different choice of $\pi^\flat$ and $\xi$ differs from this one by units, since $e\ge2$. It therefore gives the same ideals $t^cR^\flat$ and $[t^c]A$, and the same valuations $\nu_t$, so the constructions are independent of this choice.

    When we say below that $R$ is a perfectoid ring as in this remark, we allow both $p$-torsion free perfectoid $\O^{\mathrm{cycl}}$-algebras and algebras of this kind, and when we write $t^c$, we assume that it is defined, that is, $c\in\frac1{p-1}\ZZ[1/p]$ or $c\in\frac1e\ZZ[1/p]$, respectively.
\end{remark}

\begin{remark}\label{rem:etale-realization-general-f}
    Over $R[1/p]$, the \'etale realization of $\mathrm{can}$ is, at every geometric point, the Hecke modification of type $\nu$ determined by the reduction of the \'etale realization of $(\E,m)$ to $\P^+_\nu(\ZZ/p^f)$ given by the canonical reduction of level $f$ (\cref{rem:generic-reductions-etale,rem:flags-determine-hecke}).
    Hence, at every geometric point, the pairs of trivializations of the \'etale realizations of $(\E,m)$ and $(\E',m')$ in which $T_\et(\mathrm{can})$ is given by $\nu(p)$ form an $\mathcal H_\nu(\Zp)$-torsor, and so the same holds over $R[1/p]$. This torsor is a reduction of the \'etale realization of $(\E,m)$ to $\mathcal H_\nu(\Zp)$, and $T_\et(\mathrm{can})$ is the Hecke modification of type $\nu$ which it determines.
\end{remark}

\subsection{The canonical quasi-isogeny over general bases}\label{subsec:canonical-subgroups-bt1}
We now descend the construction of \cref{thm:canonical-lift-q-frobenius} to flat $p$-adic formal schemes, and show that it agrees with relative $q$-Frobenius modulo $p^c$, as a quasi-isogeny of apertures. From now on, we formulate the hypothesis in terms of the Hasse invariant $\Ha$ of \cref{set:canonical-subgroups}, which is a section of a line bundle on $\BT_1^{\G,\mu}\tensor k$.

\begin{theorem}[Overconvergent canonical quasi-isogeny]\label{thm:canonical-subgroup-for-1-truncated-apertures}
    Let $0<c<1$. There is a constant $\e_c>0$, depending only on $(\G,\mu)$, $c$ and the choices in \cref{cons:plucker-data,cons:representation-for-estimate}, with $\e_c=1-c$ if $f=1$, such that the following holds for every $\e=1/e\in\mathscr R_p$ with $\e\le\e_c$ and $c\in\frac1e\ZZ[1/p]$. Choose an element $p^\e\in\Zpcycl$ of $p$-adic valuation $\e$.
    Let $\mathcal A$ be a $(\G,\mu)$-aperture over a flat $p$-adic formal scheme $\mf X$ over $\Spf\O^{\mathrm{cycl}}$, and suppose that, locally on $\mf X$, a lift of the Hasse invariant of its $1$-truncation $\mathcal A_1$ divides $p^\e$.
    Then there exist a canonical $(\G,\mu)$-aperture $\mathcal A'$ over $\mf X$ and a quasi-isogeny bounded by $\nu$
    \[
        \mathrm{can}_{\mathcal A}\colon\mathcal A\dasharrow\mathcal A'.
    \]
    Put $\mf X_0=\mf X\tensor_{\O^{\mathrm{cycl}}}\O^{\mathrm{cycl}}/(p^c)$, an $\Fp$-scheme with absolute Frobenius $F$. There is a canonical isomorphism
    \[
        \mathcal A'|_{\mf X_0}\isoto(F^f)^*(\mathcal A|_{\mf X_0})
    \]
    carrying $\mathrm{can}_{\mathcal A}|_{\mf X_0}$ to the relative $q$-Frobenius of $\mathcal A|_{\mf X_0}$ (\cref{thm:relative-frobenius-quasi-isogeny}).
    The \'etale realization of $\mathcal A$ over $\mf X^{\ad}$ has a canonical reduction to $\mathcal H_\nu(\Zp)$, and $T_\et(\mathrm{can}_{\mathcal A})$ is the Hecke modification of type $\nu$ which it determines (\cref{rem:flags-determine-hecke}).
    The formation of $\mathcal A'$ and $\mathrm{can}_{\mathcal A}$ commutes with base change between flat $p$-adic formal schemes over $\O^{\mathrm{cycl}}$, and the same assertions hold with $\e=0$ over the $\mu$-ordinary locus, for every $c\in\frac1{p-1}\ZZ[1/p]$ with $0<c<1$.
\end{theorem}

When $f=1$, the cocharacter $\nu=\mu$ is minuscule, $\mathrm{can}_{\mathcal A}$ is bounded by $\mu$, and the theorem gives the congruence modulo $p^{1-\e}$ for every $\e\in\mathscr R_p$; this is the case used for Barsotti--Tate groups in \cref{sec:comparison}.
For general $f$, we do not have an explicit value for $\e_c$, since it depends on the constant $C_0$ of \cref{prop:valuative-frobenius-comparison}.

We first define neighbourhoods of the $\mu$-ordinary locus in $\BT_1^{\G,\mu}$.

\begin{construction}\label{cons:epsilon-neighborhood-of-ordinary-locus}
    Let $\e\in\frac1{p-1}\ZZ[1/p]$ with $0\le\e<1$, and fix an element $p^\e\in\Zpcycl$ of $p$-adic valuation $\e$. For a $p$-complete flat $\O^{\mathrm{cycl}}$-algebra $S$, let $\BT_1^{\G,\mu}(\e)(S)$ be the full subgroupoid of $(\BT_1^{\G,\mu}\tensor_\O\O^{\mathrm{cycl}})(S)$ consisting of the $1$-truncated apertures such that, $p$-completely \'etale locally on $\Spf S$, a lift to $S$ of the Hasse invariant, in a trivialization of its line bundle, divides $p^\e$.
    Since $\e<1$ and $S$ is $p$-complete, this does not depend on the choice of the lift, and since $S$ is $p$-torsion free, the quotient of $p^\e$ by a lift of the Hasse invariant is unique.
    We call $\BT_1^{\G,\mu}(\e)$ the neighbourhood of radius $\e$ of the $\mu$-ordinary locus.
\end{construction}

\begin{proposition}\label{prop:lci-stack}
    Let $\Spf A_0\to\BT_1^{\G,\mu}$ be a smooth affine atlas over which the line bundle of the Hasse invariant is trivial, let $\widetilde{\Ha}\in A_0$ be a lift of the Hasse invariant, and put $A=A_0\widehat\otimes_{\Zp}\Zpcycl$. Then
    \[
        \Spf A\times_{\BT_1^{\G,\mu}}\BT_1^{\G,\mu}(\e)=\Spf A\langle s\rangle/(s\widetilde{\Ha}-p^\e),
    \]
    and this ring is flat over $\O^{\mathrm{cycl}}$. In particular, $\BT_1^{\G,\mu}(\e)$ is a syntomic $p$-adic formal stack over $\Spf\O^{\mathrm{cycl}}$.
    The same holds over $\OO_K$, for $K$ and $\pi$ as in \cref{not:uniformizer-radii} with $\nu_p(\pi)=\e$, with the Noetherian ring $(A_0\widehat\otimes_{\Zp}\OO_K)\langle s\rangle/(s\widetilde{\Ha}-\pi)$.
\end{proposition}

\begin{proof}
    For a $p$-complete flat $\O^{\mathrm{cycl}}$-algebra $S$ and a map $A\to S$, an element $s\in S$ with $s\widetilde{\Ha}=p^\e$ is unique, so it exists as soon as it exists $p$-completely \'etale locally. Hence both sides have the same $S$-points.
    Since the $\mu$-ordinary locus is dense, the Hasse invariant is a nonzerodivisor on $A_0/p$. For flatness, we may descend to the ring of integers of a finite extension of $\Qp$ containing an element of valuation $\e$ and reduce modulo its uniformizer; for $\e>0$, the equation becomes $s\widetilde{\Ha}$, which is a nonzerodivisor, and for $\e=0$, the ring is $A[1/\widetilde{\Ha}]^\wedge_p$.
\end{proof}

The following lemma is an analogue of the fact that a finite locally free subgroup of a truncated Barsotti--Tate group over a $p$-torsion free ring is determined by its generic fiber.

\begin{lemma}\label{lem:generic-fiber-functor}
    Let $\mf X$ be a flat quasisyntomic $p$-adic formal scheme, let $\E$ be a $\G$-torsor on $\mf X^\syn$, and let $\lambda$ be a dominant cocharacter of $\T$ defined over $\Zp$.
    Then the functor $(\E',\eta)\mapsto(T_\et(\E'),T_\et(\eta))$, from quasi-isogenies $\eta\colon\E\dasharrow\E'$ bounded by $\lambda$ to pairs consisting of a $\G(\Zp)$-local system $\mathcal L$ on $\mf X^{\ad}$ and an isomorphism $T_\et(\E)_{\Qp}\isoto\mathcal L_{\Qp}$, is fully faithful.
\end{lemma}

\begin{proof}
    By quasisyntomic descent, we may assume that $\mf X=\Spf R$ with $R$ a $p$-torsion free qrsp ring. Let $(\Prism_R,I_R)$ be its initial prism, and let $d$ be a generator of $I_R$. This prism is transversal, so $\Prism_R/p^r\to(\Prism_R[1/d])^\wedge_p/p^r$ is injective for every $r$, and hence
    \[
        \Prism_R[1/p]\cap(\Prism_R[1/d])^\wedge_p=\Prism_R
        \qquad\text{inside }(\Prism_R[1/d])^\wedge_p[1/p].
    \]
    Let $\eta_i\colon\E\dasharrow\E'_i$, for $i=1,2$, be two such quasi-isogenies, and let $\beta\colon T_\et(\E'_1)\isoto T_\et(\E'_2)$ be an isomorphism with $\beta_{\Qp}T_\et(\eta_1)=T_\et(\eta_2)$. An isomorphism $\iota\colon\E'_1\isoto\E'_2$ with $\iota\eta_1=\eta_2$ has to be $\psi=\eta_2\eta_1^{-1}$ over $\Prism_R[1/p]$ (\cref{rem:quasi-isogeny-generic-fiber}).
    By the equivalence between Laurent $F$-crystals and local systems used in \cref{rem:etale-realization}, $\beta$ gives an isomorphism over $(\Prism_R[1/d])^\wedge_p$, which agrees with $\psi$ after inverting $p$. Applying the displayed identity to the Hom modules in every representation of $\G$ shows that $\psi$ and $\psi^{-1}$ are defined over $\Prism_R$, and by \cite[Corollary 3.53]{guo2025}, they come from a unique isomorphism $\iota$.
\end{proof}

To pass from windows over $A_a$ (\cref{subsec:comparison-with-frobenius}) to apertures, we use the following result of Gardner and Madapusi.

\begin{proposition}\label{prop:windows-over-Aa}
    Let $R$ be a perfectoid ring as in \cref{rem:other-coefficient-rings}, and let $a=t^c$ with $0<c\le1$.
    Then $(A_a,(\xi))$, with $\xi A_a=pA_a$, is a Breuil--Kisin frame for $A_a/\xi A_a=R/a^\sharp R$ in the sense of \cref{def:breuil-kisin-frames}, and the Frobenius of $A_a$ lifts the Frobenius of $R/a^\sharp R$.
    Pullback along the map from the Rees stack of this frame to $(R/a^\sharp R)^{\mathcal N}$ \cite[Example~5.4.14 and Proposition~6.10.3]{gm} induces, for every $n$, an equivalence between $\BT_n^{\G,\mu}(R/a^\sharp R)$ and the groupoid of $n$-truncated $(\G,\mu)$-windows over $(A_a,(\xi))$.
    It is compatible with base change in $R$ and with Frobenius.
\end{proposition}

\begin{proof}
    This is \cite[Example~10.1.4]{gm}, applied to the ideal of $\Ainf(R)$ generated by the Teichm\"uller lift of $a^{1/p}$.
    That example uses the usual normalization recalled in \cref{ex:perfectoid-frames}, in which the filtration is generated by $\varphi^{-1}(\xi)$; the Frobenius of $\Ainf(R)$ carries this frame to the one with filtration generated by $\xi$, the ideal $([a^{1/p}])$ to $([a])$, and the quotient by the first step of the filtration to $A_a/\xi A_a=R/a^\sharp R$ (\cref{rem:quotient-Aa}).
    The hypotheses of loc.\ cit.\ hold, since $a^{1/p}$ is topologically nilpotent and $([a],\xi)$ is a regular sequence, $\xi$ being $p$ times a unit in the $p$-torsion free ring $A_a$.
\end{proof}

The next lemma is a form of the rigidity of quasi-isogenies.

\begin{lemma}\label{lem:crystalline-rigidity}
    In the situation of \cref{prop:windows-over-Aa}, put $R_0=R/a^\sharp R$, and let $\mathcal A_1,\mathcal A_2$ be $(\G,\mu)$-apertures over $R_0$.
    Two quasi-isogenies $\mathcal A_1\dasharrow\mathcal A_2$ which induce the same isomorphism of windows over $(A_a,(\xi))$ after inverting $p$ are equal.
\end{lemma}

\begin{proof}
    The initial prism of $R_0$ is $\Prism_{R_0}=A_{\cris}(R_0)$, the $p$-completed divided power envelope of $(p,[a])\subset\Ainf(R)$; in the normalization of \cref{ex:perfectoid-frames}, the map $\Ainf(R)\to\Prism_{R_0}$ is the natural one, and $\varphi(\xi)$ is $p$ times a unit in $\Prism_{R_0}$.
    The kernel $\mathcal K$ of $\Prism_{R_0}\to A_a$ is the closure of the ideal generated by the divided powers $[a]^n/n!$, $n\ge1$. Since $\varphi([a]^n/n!)=[a]^{pn}/n!$ and $v_p((p^kn)!/n!)\ge(p^k-1)/(p-1)$, we have
    \[
        \varphi^k(\mathcal K)\subseteq p^{(p^k-1)/(p-1)}\Prism_{R_0}\qquad(k\ge1).
    \]
    By \cref{rem:filtered-prismatization-syntomification}, the filtered prismatization of $R_0$ is the Rees stack of the Nygaard filtration of $\Prism_{R_0}$, so a quasi-isogeny is determined by the section of $V_\lambda(\mathcal P_1,\mathcal P_2)$ that it gives over the Rees algebra, which embeds into $\Prism_{R_0}[u^{\pm1}]$; hence it is determined by the induced isomorphism of prismatic $F$-crystals over $\Prism_{R_0}[1/p]$.
    Let $\eta_1,\eta_2$ be two quasi-isogenies as in the statement, and put $\gamma=\eta_2^{-1}\eta_1$, an automorphism of the $F$-crystal of $\mathcal A_1$ over $\Prism_{R_0}[1/p]$ which becomes the identity over $A_a[1/p]$.
    Fix a faithful representation $V$ of $\G$, and write $\rho(\gamma)=1+\delta$ with $\delta\in p^{-N}\mathrm M(\mathcal K)$. Since $\gamma$ commutes with Frobenius, we have $\delta=\rho(m_k)\varphi^k(\delta)\rho(m_k)^{-1}$ for all $k$, where $m_k$ is the $k$-fold iterate of the Frobenius of the $F$-crystal; since $\varphi(\xi)$ is $p$ times a unit, $\rho(m_k)$ and its inverse have entries in $p^{-C'k}\Prism_{R_0}$ for a constant $C'$ depending only on $V$ and $\mu$.
    Hence $\delta\in p^{(p^k-1)/(p-1)-2C'k-N}\mathrm M(\Prism_{R_0})$ for all $k$, and since $\Prism_{R_0}$ is $p$-adically separated, $\delta=0$.
\end{proof}

We now prove \cref{thm:canonical-subgroup-for-1-truncated-apertures}, first over perfectoid rings, and then in general by descent.
Let $N$ be the integer of \cref{lem:partial-hasse-divisibility}, and let $0<c<1$. If $f\ge2$, we put $\e_c=p\,\delta_{1-c}/(2N)$, where $\delta_{1-c}$ is the constant of \cref{thm:canonical-lift-q-frobenius} with $1-c$ in place of $\e$; if $f=1$, we put $\e_c=1-c$.

\begin{lemma}\label{lem:can-bounded}
    Let $R$ be a $p$-torsion free perfectoid $\O$-algebra, let $\mathcal A_1$ and $\mathcal A_2$ be $(\G,\mu)$-apertures over $R$, with windows $(\E_1,m_1)$ and $(\E_2,m_2)$, let $\lambda$ be a dominant cocharacter of $\T$ defined over $\Zp$, and let $\eta\colon(\E_1,m_1)\dasharrow(\E_2,m_2)$ be a quasi-isogeny of windows.
    \begin{enumerate}
        \item If $\eta$ is a section over $\Ainf(R)$ of $V_\lambda(\E_1,\E_2)$, defined as in \cref{def:quasi-isogeny}, then it is induced by a unique quasi-isogeny $\mathcal A_1\dasharrow\mathcal A_2$ bounded by $\lambda$.
        \item Let $R\to\prod_i\Lambda_i$ be a cover as in \cref{rec:arc-descent}. If, for every $i$, the base change of $\eta$ to $\Ainf(\Lambda_i)$ is a section of $V_\lambda(\E_1,\E_2)$, then so is $\eta$.
    \end{enumerate}
\end{lemma}

\begin{proof}
    Put $A=\Ainf(R)$.
    For (1), we may work locally on $\Spf R$. We use the normalization of \cref{ex:perfectoid-frames}, in which $R^{\mathcal N}$ is the quotient of $\Spf A\{u,v\}/(uv-\xi)$ by $\Gm$; the map $j_\dR$ sets $u=1$, and $j_{\mathrm{HT}}$ sets $u=\varphi(\xi)$ and $v=1$ and acts on coefficients by $\varphi$.
    By \cite[Lemma~9.2.3 and Remark~5.5.5]{gm}, we may assume that the restrictions of $\mathcal P_1$ and $\mathcal P_2$ to $R^{\mathcal N}$ are trivial, with $\Gm$ acting through $\mu$, and that their gluings $j_{\mathrm{HT}}^*\mathcal P_i\isoto j_\dR^*\mathcal P_i$ are given by elements $C_i\in\G(A)$. Then $j_\dR^*\mathcal P_i=\varphi^*\E_i$, with Frobenius $\varphi^*m_i=C_i\,\varphi(\mu)(\varphi(\xi))^{-1}$ (\cref{rem:alternate-description-via-modifications}).
    A section of $V_\lambda(\mathcal P_1,\mathcal P_2)$ over $R^{\mathcal N}$ is then a point of $V_{\G,\lambda}$ over the Rees algebra $S=A[u,v]/(uv-\xi)$ which is equivariant for the action of $\Gm$ on $V_{\G,\lambda}$ by conjugation through $\mu$.

    Put $s_\dR=\varphi^*\eta$, a point of $V_{\G,\lambda}(A)$. The compatibility of $\eta$ with Frobenius says that
    \[
        \varphi\bigl(\mu(\xi)^{-1}s_\dR\,\mu(\xi)\bigr)=C_2^{-1}s_\dR\,C_1
    \]
    after inverting $p\varphi(\xi)$. The right side lies in $V_{\G,\lambda}(A)$, and $\varphi$ is bijective on $A$, so $s_{\mathrm{HT}}\colonequals\mu(\xi)^{-1}s_\dR\,\mu(\xi)$ lies in $V_{\G,\lambda}(A)$.
    Now $\mu(u)^{-1}s_\dR\,\mu(u)$ and $\mu(v)\,s_{\mathrm{HT}}\,\mu(v)^{-1}$ are $\Gm$-equivariant points of $V_{\G,\lambda}$ over $S[1/u]=A[u^{\pm1}]$ and $S[1/v]=A[v^{\pm1}]$, respectively, which agree over $S[1/uv]$. Since $u,v$ is a regular sequence in $S$, we have $S=S[1/u]\cap S[1/v]$, so they glue to a point $s$ of $V_{\G,\lambda}(S)$, and the displayed identity says that $s$ is compatible with the gluings. This gives the quasi-isogeny, which is unique because $S$ embeds into $A[1/p][u^{\pm1}]$.

    For (2), choose a closed immersion of the affine $A$-scheme $V_\lambda(\E_1,\E_2)$ into an affine space. The coordinates of $\eta$ lie in $p^{-r}A$ for some $r$, so, by assumption, their images in $\Ainf(\prod_i\Lambda_i)[1/p]$ lie in $\Ainf(\prod_i\Lambda_i)=\prod_i\Ainf(\Lambda_i)$. Since $\Ainf(-)$ satisfies descent for the $p$-complete arc topology (\cref{rec:arc-descent}) and these rings are $p$-torsion free, the coordinates of $\eta$ lie in $A$.
\end{proof}

When $f=1$, we do not need \cref{subsec:higher-truncations,subsec:lifting-q-frobenius}: since $\nu=\mu$ is minuscule, the modification of type $\mu$ is determined by the reduction $\E^+_{1,\mu}$ of \cref{prop:conjugate-fixed-point} (\cref{rem:parabolic-dilatations}), and we can compare it with Frobenius modulo $p^{1-\e}$ directly.

\begin{lemma}\label{lem:canonical-subgroup-perfectoid-f1}
    Suppose that $f=1$. Let $R$ be a perfectoid ring as in \cref{rem:other-coefficient-rings}, let $\e\in\mathscr R_p\cup\{0\}$, and let $\mathcal A$ be a $(\G,\mu)$-aperture over $R$, with window $(\E,m)$, such that, locally on $\Spf R$, a lift of $\Ha(\mathcal A_1)$ to $R^\flat$ divides $t^\e$.
    Let $\mathrm{can}\colon\E\dasharrow\E'$ be the modification of type $\mu$ along the reduction $\E^+_{1,\mu}$ of $\E_1$ of \cref{prop:conjugate-fixed-point} (see \cref{rem:parabolic-dilatations}), and put $m'=\mathrm{can}\circ m\circ\varphi^*(\mathrm{can})^{-1}$.
    Then $(\E',m')$ is the window of a $(\G,\mu)$-aperture $\mathcal A'$, and $\mathrm{can}$ is induced by a quasi-isogeny $\mathcal A\dasharrow\mathcal A'$ bounded by $\mu$.
    Moreover, with $R_1=R/(t^{1-\e})^\sharp R$, there is a unique isomorphism $\mathcal A'|_{R_1}\isoto F^*(\mathcal A|_{R_1})$ which carries $\mathrm{can}|_{R_1}$ to the relative Frobenius of $\mathcal A|_{R_1}$.
    The formation of $\mathcal A'$ and $\mathrm{can}$ commutes with base change in $R$.
\end{lemma}

\begin{proof}
    By \cref{lem:partial-hasse-divisibility}, lifts of all partial Hasse invariants divide $t^\e$, and $\e\le1/2<p/(p+1)$, so \cref{prop:conjugate-fixed-point} applies: $\E^+_{1,\mu}$ is $m_1$-stable, agrees with $T_\conj(\E_1)$ modulo $t^{1-\e}$, and its formation commutes with base change.
    Locally on $\Spf R$, we may choose a trivialization of $\E$ in which $\E^+_{1,\mu}$ is the standard reduction. Then $\mathrm{can}$ is represented by $\mu(p)$, so it is a section of $V_\mu(\E,\E')$ over $\Ainf(R)$, and $m'=\mu(p)\,m\,\mu(p)^{-1}$.
    Since $\E^+_{1,\mu}$ is $m_1$-stable, the reduction of $m$ modulo $p$ lies in $\P^+_\mu$, so \cref{rem:flags-determine-hecke}, applied over $W(R^\flat[1/t])$, and the argument of \cref{rem:bounded-denominators} show that $m'$ and its inverse are defined over $\Ainf(R)[1/\xi]$.
    Under a map from $R$ to an algebraically closed field $\kappa$ of characteristic $p$, the image of $t$ vanishes, so $\E^+_{1,\mu}$ becomes the conjugate reduction, and by \cref{rem:relative-frobenius-f1}, the base change of $(\E',m')$ to $W(\kappa)$ is $(\varphi^*\E,\varphi^*m)$. Hence $(\E',m')$ is a window by \cref{lem:type-of-modification}, and the first assertion follows from \cref{prop:apertures-over-perfectoid-rings} and \cref{lem:can-bounded}(1).

    Let $\psi\colon(\Ainf(R),(\xi))\to(\Prism_{R_1},(p))$ be the map from the perfect prism of $R$, with the usual normalization recalled in \cref{ex:perfectoid-frames}, to the initial prism of $R_1$. This is the natural map $\Ainf(R)\to A_{\cris}(R_1)=\Prism_{R_1}$ followed by Frobenius. As $\theta([t^{1-\e}])=(t^{1-\e})^\sharp$ is zero in $R_1$, we obtain $\psi([t^{1-\e}])\in p\Prism_{R_1}$.
    Thus $\E^+_{1,\mu}$ and $T_\conj(\E_1)$ agree after base change along $\psi$ modulo $p$, and $\psi^*\mathrm{can}$ is the modification of $\psi^*\E$ along the conjugate reduction, which is the relative Frobenius $(\psi^*m)^{-1}$ by \cref{rem:relative-frobenius-f1}. This gives an isomorphism $\psi^*\E'\isoto\varphi^*\psi^*\E$ compatible with Frobenius, hence, by \cref{rem:f-gauges-prismatic}, an isomorphism $\iota\colon\mathcal A'|_{R_1}\isoto F^*(\mathcal A|_{R_1})$.
    The quasi-isogenies $\iota\circ\mathrm{can}|_{R_1}$ and $\mathrm{Frob}_{\mathcal A|_{R_1}}$ induce the same isomorphism over $\Prism_{R_1}[1/p]$, so they are equal, as in the proof of \cref{lem:crystalline-rigidity}. Uniqueness holds for the same reason, since $\Prism_{R_1}$ is $p$-torsion free.
\end{proof}

\begin{proposition}\label{prop:canonical-subgroup-perfectoid}
    Let $R$ be a perfectoid ring as in \cref{rem:other-coefficient-rings}.
    Let $0<c<1$ and $\e\in\mathscr R_p\cup\{0\}$, with $\e\le1-c$ if $f=1$ and $N\e<p\,\delta_{1-c}$ if $f\ge2$; this holds if $\e\le\e_c$.
    Let $\mathcal A$ be a $(\G,\mu)$-aperture over $R$ such that, locally on $\Spf R$, a lift of the Hasse invariant of $\mathcal A_1$ to $R^\flat$ divides $t^\e$, and put $R_0=R/(t^c)^\sharp R$.
    Then there are a $(\G,\mu)$-aperture $\mathcal A'$ over $R$, a quasi-isogeny $\mathrm{can}_{\mathcal A}\colon\mathcal A\dasharrow\mathcal A'$ bounded by $\nu$, and a unique isomorphism $\mathcal A'|_{R_0}\isoto(F^f)^*(\mathcal A|_{R_0})$ which carries $\mathrm{can}_{\mathcal A}|_{R_0}$ to the relative $q$-Frobenius of $\mathcal A|_{R_0}$.
    The \'etale realization of $\mathcal A$ has a canonical reduction to $\mathcal H_\nu(\Zp)$, and $T_\et(\mathrm{can}_{\mathcal A})$ is the Hecke modification of type $\nu$ which it determines (\cref{rem:flags-determine-hecke}).
    The formation of $\mathcal A'$ and $\mathrm{can}_{\mathcal A}$ commutes with base change in $R$.
\end{proposition}

\begin{proof}
    If $f=1$, then $\e\le1-c$, so $R_0$ is a quotient of $R/(t^{1-\e})^\sharp R$, and everything follows from \cref{lem:canonical-subgroup-perfectoid-f1}, together with \cref{rem:generic-reductions-etale,rem:flags-determine-hecke} for the \'etale realization.

    Suppose that $f\ge2$. Then $\delta_{1-c}\le1/(Dp^{f-1})\le1/p$, so $N\e<p\,\delta_{1-c}\le1$, and by \cref{lem:partial-hasse-divisibility}, lifts of all partial Hasse invariants divide $t^{N\e/p}$. By \cref{rem:hasse-divisibility}, we therefore have $w\le N\e/p<\delta_{1-c}$ after base change along every map $R\to\OO_C$, and \cref{thm:canonical-lift-q-frobenius}, applied with $1-c$ in place of $\e$, gives a lift $(\E',m',\mathrm{can},\beta)$ of relative $q$-Frobenius modulo $a=t^c$, and $(\E',m')$ is the window of an aperture $\mathcal A'$; the \'etale realization of $\mathrm{can}$ is described in \cref{rem:etale-realization-general-f}.
    To see that $\mathrm{can}$ is bounded by $\nu$, let $R\to\prod_i\Lambda_i$ be a cover as in \cref{rec:arc-descent}. If $\Lambda_i=\OO_C$ has mixed characteristic, then by \cref{thm:canonical-lift-q-frobenius}(2) and \cref{prop:hecke-modification-OC}(1), the base change of $\mathrm{can}$ is a section of $V_\nu$ over $W(C^\flat)$, hence over $\Ainf(\OO_C)$ by \cref{rem:bounded-denominators}. If $\Lambda_i$ has characteristic $p$, then the base change of $\mathrm{can}$ is $(m^{[f]})^{-1}$ (\cref{prop:products}), which is bounded by $\nu$ by \cref{thm:relative-frobenius-quasi-isogeny}. Thus $\mathrm{can}$ is a quasi-isogeny of apertures bounded by $\nu$, by \cref{lem:can-bounded}.

    It remains to compare $\mathrm{can}$ with relative $q$-Frobenius over $R_0=R/a^\sharp R$. By \cref{prop:windows-over-Aa}, apertures over $R_0$ are windows over the frame $(A_a,(\xi))$, and the windows of $\mathcal A'|_{R_0}$ and of $(F^f)^*(\mathcal A|_{R_0})$ are the Frobenius pullbacks of $\E'\otimes_AA_a$ and of $\varphi^{f*}\E\otimes_AA_a$, as the Frobenius of $A_a$ lifts $F$. Since $\beta$ intertwines the Frobenius structures (\cref{def:lift-of-q-frobenius}), it gives an isomorphism $\iota\colon\mathcal A'|_{R_0}\isoto(F^f)^*(\mathcal A|_{R_0})$ inducing $\beta^{-1}$.
    By \cref{thm:relative-frobenius-quasi-isogeny}, the relative $q$-Frobenius of $\mathcal A|_{R_0}$ induces $(m^{[f]})^{-1}$ over $A_a[1/p]$, via the map from the initial prism of $R_0$ to $A_a$, and $\mathrm{can}=\beta\circ(m^{[f]})^{-1}$ there; so $\iota\circ\mathrm{can}|_{R_0}$ is the relative $q$-Frobenius by \cref{lem:crystalline-rigidity}. Conversely, any such $\iota$ induces $\beta^{-1}$ over $A_a$, which is $p$-torsion free, so $\iota$ is unique. Compatibility with base change follows from \cref{thm:canonical-lift-q-frobenius}(3).
\end{proof}

For the descent, we use the following covers of the neighbourhoods of \cref{prop:lci-stack}.

\begin{construction}\label{cons:perfectoid-cover-of-charts}
    Let $\e\in\mathscr R_p$, and choose $K$ and a uniformizer $\pi$ of $\OO_K$ as in \cref{not:uniformizer-radii}, with $\nu_p(\pi)=\e$.
    Choose a smooth affine atlas $\Spf B_{0,1}\to\BT_1^{\G,\mu}$ and a lift $f_1\in B_{0,1}$ of the Hasse invariant as in \cref{prop:lci-stack}, and then, using \cref{thm:gm:main}, affine smooth covers $\Spf B_{0,n+1}\to\Spf B_{0,n}\times_{\BT_n^{\G,\mu}}\BT_{n+1}^{\G,\mu}$ for $n\ge1$. Then $B_0=(\varinjlim_nB_{0,n})^\wedge_p$ gives a quasisyntomic atlas $\Spf B_0\to\BT_\infty^{\G,\mu}$, and we put
    \[
        B=(B_0\widehat\otimes_{\Zp}\OO_K)\langle s\rangle/(sf_1-\pi).
    \]
    Refining the covers, we may choose, with $B_{0,0}=\O$, $p$-completely \'etale maps $B_{0,n-1}\langle T_j^{\pm1}\mid j\in J_n\rangle\to B_{0,n}$ for finite pairwise disjoint sets $J_n$, and we put $J=\coprod_nJ_n$.
    The $\delta$-structure of $\O$, with $\delta(T_j)=\delta(s)=0$, extends uniquely to $P_1=B_0\langle s\rangle$. Let $E(x)\in\Zp[x]$ be the Eisenstein polynomial of $\pi$, and put $d=E(sf_1)$. Then $(P,(d))$, with $P=(P_1)^\wedge_{(p,d)}$, is a bounded prism with $P/dP\simeq B$, and we let $B_\infty$ be the Hodge--Tate quotient of its perfection.

    Since $P$ is $(p,d)$-completely ind-\'etale over $\O\langle T_j^{\pm1},s\rangle$, its perfection is obtained by adjoining compatible $p$-power roots of the $T_j$ and of $s$. Hence $B\to B_\infty$ is the base change of the quasisyntomic cover $\O\langle T_j^{\pm1},s\rangle\to\O\langle T_j^{\pm1/p^\infty},s^{1/p^\infty}\rangle$, and $B_\infty$ is a $p$-torsion free perfectoid ring.
    Let $\pi^\flat\in B_\infty^\flat$ be the reduction modulo $p$ of the image of $sf_1$. Since $E$ is Eisenstein, the image $\xi$ of $d$ satisfies $\xi\equiv(\pi^\flat)^e$ modulo $p$, and $(\pi^\flat)^\sharp$ is a unit multiple of $\pi$. We are therefore in the situation of \cref{rem:other-coefficient-rings}, with $t=(\pi^\flat)^e$, and since $\pi^\flat$ is the product of the images of $s$ and $f_1$ in $B_\infty^\flat$, a lift of the Hasse invariant divides $\pi^\flat=t^\e$.
    Finally, let $X$ be the generic fiber of $\Spf B$, and let $Y_\infty$ be that of $\Spf(B_\infty\widehat\otimes_{\O\otimes\OO_K}\O^{\mathrm{cycl}})$. Since the $T_j$ and $s$ are units on $X$, the map $Y_\infty\to X$ is a pro-\'etale torsor under
    \[
        \widetilde\Gamma=\Gamma\rtimes\operatorname{Gal}(K(\mu_{p^\infty})/K),\qquad
        \Gamma=\Bigl(\prod_{j\in J}\Zp(1)\Bigr)\times\Zp(1),
    \]
    where $\Gamma$ acts on the $p$-power roots of the $T_j$ and of $s$.
\end{construction}

\begin{proof}[Proof of \cref{thm:canonical-subgroup-for-1-truncated-apertures}]
    Choose $K$, $\pi$, $B_0$, $B$ and $B_\infty$ as in \cref{cons:perfectoid-cover-of-charts}, and let $\mathcal A$ also denote the pullback to $B$ of the universal aperture.
    Since $p^\e/\pi$ is a unit of $\Zpcycl$, the substitution $s\mapsto(\pi/p^\e)s$ identifies $B\widehat\otimes_{\OO_K}\Zpcycl$ with the pullback to $B_0$ of the neighbourhood of \cref{prop:lci-stack}. It therefore suffices to construct the data canonically over $B$; extending scalars to $\O^{\mathrm{cycl}}$ and pulling back along the classifying map of $\mathcal A$ then gives the construction over $\mf X$, together with its compatibility with base change.

    The element $(t^c)^\sharp$ of $B_\infty$ is a unit multiple of an element of $\OO_K$ only if $ec$ is an integer. So we first enlarge $c$. Let $c_1$ be the smallest element of $\frac1e\ZZ$ with $c_1\ge c$, so that $c_1<c+\e$. If $f=1$, then $\e\le\e_c=1-c$, and hence $c_1\le1-\e$. If $f\ge2$, then $\delta_{1-c}\le(1-c)/p$, so $\e\le\e_c\le(1-c)/2$ and $1-c_1>(1-c)/2$. By the definition of $\delta$, this gives $\delta_{1-c_1}>\delta_{1-c}/2$, and hence $N\e\le p\,\delta_{1-c}/2<p\,\delta_{1-c_1}$.
    Thus $c_1<1$, and by \cref{cons:perfectoid-cover-of-charts}, we can apply \cref{prop:canonical-subgroup-perfectoid} over $B_\infty$ with $c_1$ instead of $c$. We obtain $(\mathcal A'_\infty,\mathrm{can}_\infty)$, together with an isomorphism $\iota_\infty$ modulo $(t^{c_1})^\sharp=((\pi^\flat)^\sharp)^{ec_1}$, which is a unit multiple of $\pi^{ec_1}$; in $\Zpcycl$, the element $\pi^{ec_1}$ is divisible by $p^c$.
    By compatibility with base change, the two pullbacks of $(\mathcal A'_\infty,\mathrm{can}_\infty)$ to the affinoid perfectoid space $Y_\infty\times_XY_\infty=Y_\infty\times\widetilde\Gamma$ have isomorphic \'etale realizations, by an isomorphism compatible with $T_\et(\mathrm{can}_\infty)$.
    Such an isomorphism is unique, so it descends to the generic fiber of $B_\infty\widehat\otimes_BB_\infty$, and by \cref{lem:generic-fiber-functor}, applied with $\lambda=\nu$, it comes from a unique isomorphism between the two pullbacks of $(\mathcal A'_\infty,\mathrm{can}_\infty)$ to $B_\infty\widehat\otimes_BB_\infty$. By uniqueness again, this is a descent datum, and quasisyntomic descent gives $(\mathcal A',\mathrm{can})$ over $B$.
    The same uniqueness shows that the construction is canonical, and the description of the \'etale realization follows from the perfectoid case.

    After extending scalars to $\O^{\mathrm{cycl}}$ and reducing modulo $p^c$, the isomorphism $\iota_\infty$ descends as well. Indeed, over the reductions modulo $p^c$ of the terms of the \v Cech nerve of $B\to B_\infty$, which are quasiregular semiperfect, so that their initial prisms are $p$-torsion free, the two pullbacks of $\iota_\infty$ both carry $\mathrm{can}$ to relative $q$-Frobenius. They therefore differ by an automorphism of $\mathcal A'$ which is the identity on the associated $F$-crystal after inverting $p$, hence the identity by \cref{rem:f-gauges-prismatic}, and $\iota_\infty$ descends by \cref{thm:pentland-quasisyntomic-descent}.
    Finally, let $c\in\frac1{p-1}\ZZ[1/p]$ with $0<c<1$, and choose $\e'=1/e'\in\mathscr R_p$ with $\e'\le\e_c$ and $e'=(p-1)p^a$ for some $a\ge1$, so that $c\in\frac1{e'}\ZZ[1/p]$. The $\mu$-ordinary locus is contained in the neighbourhood of radius $\e'$, and restricting the construction for $\e'$ and $c$ to it gives the assertions for $\e=0$. As before, \cref{lem:generic-fiber-functor} and the description of the \'etale realization show that the result does not depend on $\e'$.
\end{proof}

\begin{definition}\label{def:overconvergent-canonical-quasi-isogeny}
    The quasi-isogeny $\mathrm{can}_{\mathcal{A}}\colon\mathcal{A}\dasharrow\mathcal{A}'$ bounded by $\nu$ of \cref{thm:canonical-subgroup-for-1-truncated-apertures} is called the \textbf{overconvergent canonical quasi-isogeny of level $1$}. We call it overconvergent because it is defined over a neighbourhood of the $\mu$-ordinary locus, and not only over this locus. By \cref{lem:generic-fiber-functor} and the description of the \'etale realization, it does not depend on $c$ or on $\e$. Here the level counts iterates of relative $q$-Frobenius (see also \cref{thm:level-n-frobenius-lifts}): for $f>1$, the quasi-isogeny of level $1$ is given by the canonical reduction of level $f$ (\cref{thm:canonical-lift-q-frobenius}(2)).
\end{definition}

\begin{remark}\label{rem:degeneration}
    The quasi-isogeny $\mathrm{can}$ of \cref{thm:canonical-lift-q-frobenius} is bounded by $\nu$ (see the proof of \cref{prop:canonical-subgroup-perfectoid}), but its relative position need not be constant. For instance, the $1$-truncated window of \cref{rem:no-integral-flag} lifts to a window over $R=\OO_C\langle T^{1/p^\infty}\rangle$, given by the same formulas with $\xi$, $[X]$ and $[b]$ in place of $t$, $X$ and $b$. Let $R\to\kappa$ be the map to the residue field of $\OO_C$ with $T\mapsto0$. Over $W(\kappa)$, the second factor of $m^{[2]}$ is
    \[
        \begin{pmatrix}\xi^{-1}&0&0\\0&0&\xi^{-1}\\0&\varphi(\xi)^{-1}&0\end{pmatrix},
    \]
    and since $\xi$ and $\varphi(\xi)$ are $p$ times units in $W(\kappa)$, its relative position is $(-1,-1,-1)$ rather than $-\nu=(-2,-1,0)$. If the exponent $c$ of \cref{rem:no-integral-flag} is small enough, then \cref{thm:canonical-lift-q-frobenius} applies, and by part (1) of that theorem, the same holds for $\mathrm{can}^{-1}$ at this point.
    In particular, the pair $(\E',\mathrm{can})$ does not in general come from a reduction of $\E$ to the group $\mathcal H_\nu$ of \cref{rem:modification}, since such a modification has relative position $\nu$ everywhere.
\end{remark}

\begin{remark}\label{rem:analytic-fiber-of-overconvergent-canonical-quasi-isogeny}
    Let $\BT_\infty^{\G,\mu}(\e)$ be the pullback of $\BT_1^{\G,\mu}(\e)$ along the truncation map.
    By \cref{thm:canonical-subgroup-for-1-truncated-apertures}, the Hasse invariant of $\mathcal A'_1$ agrees with the $q$-th power of that of $\mathcal A_1$ modulo $p^c$: locally, if $h$ lifts the Hasse invariant of $\mathcal A_1$, then, in a suitable trivialization, the Hasse invariant of $\mathcal A'_1$ has a lift of the form $h'=h^q+p^cz$.
    Now let $\e\in\mathscr R_p\cup\{0\}$ and $c$ be as in the theorem, with $\e\le\e_c$ and $\e<c$, and apply the theorem with $\e/q$ in place of $\e$, taking $p^\e=(p^{\e/q})^q$. If $sh=p^{\e/q}$, then $s^qh'=p^\e(1+p^{c-\e}s^qz)$, and the last factor is a unit because $\e<c$; so $h'$ divides $p^\e$.
    Hence, for any flat quasisyntomic $\O^{\mathrm{cycl}}$-algebra $R$, we get a commutative diagram
    \[\begin{tikzcd}
            {\BT_\infty^{\G,\mu}(q^{-1}\e)(R)} \arrow[r, "T_{\text{\'et}}"] \arrow[d] & {\operatorname{Loc}_{\mathcal{H}_\nu(\Zp)}(R[1/p])} \arrow[d, "\operatorname{inn}_{\nu(p)}"] \\
            {\BT_\infty^{\G,\mu}(\e)(R)} \arrow[r, "T_{\text{\'et}}"'] & {\operatorname{Loc}_{\G(\Zp)}(R[1/p])}
        \end{tikzcd}\]
    whose left vertical arrow is $\mathcal A\mapsto\mathcal A'$, and whose top arrow is the canonical factorization of the \'etale realization through $\operatorname{Loc}_{\mathcal H_\nu(\Zp)}$ given by \cref{thm:canonical-subgroup-for-1-truncated-apertures}.
    On apertures, the left vertical arrow reduces to $\mathcal A\mapsto(F^f)^*\mathcal A$ modulo $p^c$. On the other hand, on the coordinate $s$ of the charts of \cref{prop:lci-stack}, it is given by $s\mapsto s^q(1+p^{c-\e}s^qz)^{-1}$. Thus, as a map from $\BT_\infty^{\G,\mu}(q^{-1}\e)$ to $\BT_\infty^{\G,\mu}(\e)$, it reduces modulo $p^{c-\e}$ to relative $q$-Frobenius, which is given by $s\mapsto s^q$ on these charts.
\end{remark}

\begin{theorem}\label{thm:level-n-frobenius-lifts}
    Let $n\ge1$, let $\e_0\in\mathscr R_p$, say $\e_0=1/e_0$, let $0<c<1$ with $c\in\frac1{e_0}\ZZ[1/p]$, and let $\e_c$ be the constant of \cref{thm:canonical-subgroup-for-1-truncated-apertures}. Suppose that $\e_0\le\e_c$ and $\e_0<c$, and put $\e=\e_0/q^{n-1}$.
    Let $\mathcal A$ be a $(\G,\mu)$-aperture over a flat $p$-adic formal scheme over $\O^{\mathrm{cycl}}$, and suppose that, locally, a lift of the Hasse invariant of $\mathcal A_1$ divides $p^\e$.
    Then iterating the overconvergent canonical quasi-isogeny $n$ times gives a composite
    \[
        \mathcal A=\mathcal A^{(0)}\dasharrow\mathcal A^{(1)}\dasharrow\cdots\dasharrow\mathcal A^{(n)},
    \]
    denoted $\mathrm{can}_{\mathcal A}^{(n)}\colon\mathcal A\dasharrow\mathcal A^{(n)}$ and called the \textbf{overconvergent canonical quasi-isogeny of level $n$}.
    It is bounded by $n\nu$, and it reduces to the $n$-fold iterate of relative $q$-Frobenius modulo $p^c$.
    The same assertions hold with $\e=0$ over the $\mu$-ordinary locus, for every $c\in\frac1{p-1}\ZZ[1/p]$ with $0<c<1$.
\end{theorem}

\begin{proof}
    For $0\le k<n$, we have $q^k\e\le\e_0$, hence $q^k\e\le\e_c$ and $q^k\e<c$. It follows from \cref{rem:analytic-fiber-of-overconvergent-canonical-quasi-isogeny} and induction on $k$ that a lift of the Hasse invariant of $\mathcal A^{(k)}_1$ divides $p^{q^k\e}$ for $0\le k<n$. Thus \cref{thm:canonical-subgroup-for-1-truncated-apertures} applies at every step, and a composite of $n$ quasi-isogenies bounded by $\nu$ is bounded by $n\nu$ (\cref{rem:quasi-isogeny-generic-fiber}). Composing the identifications modulo $p^c$ and their Frobenius pullbacks gives the last assertion. The case $\e=0$ is the same.
\end{proof}

Over the neighbourhoods of the $\mu$-ordinary locus of a Shimura variety, the \'etale realization of $\mathrm{can}^{(n)}_{\mathcal A}$ has relative position $n\nu$ (\cref{lem:exact-relative-position}).

\subsection{Comparison with existing results}\label{sec:comparison}
Canonical subgroups of abelian varieties and Barsotti--Tate groups have been constructed by many authors, for example Abbes--Mokrane \cite{AM04}, Andreatta--Gasbarri \cite{AG06}, Tian \cite{Tia10}, Rabinoff \cite{rabinoff}, Fargues \cite{Far11} and Hattori [\citelabel{Hattori}; \citelabel{hattori-p2}]; Scholze \cite[\S III.2.1]{torsion} also constructs canonical subgroups over $p$-adically complete flat bases, using Illusie's theory of the cotangent complex.
We compare our construction with those of Fargues, Hattori and Rabinoff (\cref{rem:when-rabinoff-lifts-frobenius}).
Let us take $\O=\Zp$, so that $f=1$, $\G=\GL_h$ and $\mu(z)=\operatorname{diag}(z,\dots,z,1,\dots,1)$, with $d$ occurrences of $z$. In \cref{cons:plucker-data}, we take $V_\alpha$ to be the $d$-th exterior power of the standard representation, so that $\lambda_\alpha=(1,\dots,1,0,\dots,0)$ and $c=1$.
Then the Hasse invariant defined by $\Theta$ in \cref{rem:partial-hasse-f1} is the classical Hasse invariant of \cref{ex:hasse-gln}, and we obtain the following.

\begin{theorem}[Canonical subgroup for $1$-truncated Barsotti--Tate groups]\label{thm:canonical-subgroup-for-1-truncated-barsotti-tate-groups}
    Let $G$ be a $1$-truncated Barsotti--Tate group of height $h$ and dimension $d$ over a $p$-complete flat $\Zpcycl$-algebra $R$, and let $G_0\colonequals G|_{R/pR}$ be its reduction modulo $p$.
    Let $\e\in\mathscr R_p\cup\{0\}$, and assume that, locally on $\Spf R$, some lift of the Hasse invariant of $G_0$ divides $p^\e$.
    Then there is a canonical finite locally free subgroup scheme $C_1\subset G$ of rank $p^d$ which coincides with $\Ker(G_0\to G_0^{(p)})$ modulo $p^{1-\e}$.
    Its construction commutes with base change between such rings.
\end{theorem}

\begin{proof}
    Assume first that $\e\in\mathscr R_p$.
    Over some quasisyntomic cover, $G$ can be lifted to a $p$-divisible group $H$, using the smoothness of the truncation maps (\cref{thm:gm:main}).
    We may apply \cref{thm:canonical-subgroup-for-1-truncated-apertures}, with $c=1-\e$, to the aperture of $H$. For $\GL_h$, the resulting quasi-isogeny is bounded by $\mu$, and is therefore an isogeny. Let $C_1$ be its kernel, a finite locally free subgroup of $H[p]=G$.
    Over geometric points, the generic fiber of $C_1$ is given by the reduction of \cref{prop:conjugate-fixed-point} for the window of $G$, and so depends only on $G$. As finite locally free subgroups of $G$ are determined by their generic fibers, $C_1$ descends, independently of the choice of $H$, and so does the congruence. It has rank $p^d$, as one sees modulo $p^{1-\e}$.

    Now let $\e=0$, so that $G_0$ is ordinary. Then the hypothesis holds for all $\e'\in\mathscr R_p$, so $C_1$ is defined, independent of $\e'$ (\cref{def:overconvergent-canonical-quasi-isogeny}), and coincides with $\Ker(G_0\to G_0^{(p)})$ modulo $p^{1-\e'}$.
    As $G_0$ is ordinary, this kernel is of multiplicative type. Therefore the Cartier dual of $C_1$ is \'etale modulo $p^{1-\e'}$, and hence \'etale, since $R$ is $p$-complete.
    It follows that the Verschiebung of $C_1|_{R/pR}$ is an isomorphism. Its composite with the Frobenius of $C_1|_{R/pR}$ is multiplication by $p$, that is, zero. Hence this Frobenius is zero, so $C_1|_{R/pR}\subset\Ker(G_0\to G_0^{(p)})$.
    Both are finite locally free of rank $p^d$, so they are equal.
\end{proof}

\begin{remark}\label{rem:general-base-rings}
    The same proof works at level $1$ over a $p$-complete flat $\OO_K$-algebra, for $K$ and $\pi$ as in \cref{not:uniformizer-radii}: if some lift of the Hasse invariant divides $\pi$, then the congruence holds modulo $p/\pi$.
\end{remark}

We also have a higher-level analogue:

\begin{theorem}[Level-$n$ canonical subgroup for $p$-divisible groups]\label{thm:level-n-canonical-subgroup-for-p-divisible-groups}
    Let $n\ge1$, choose $\e_0\in\mathscr R_p$, and put $\e=\e_0/p^{n-1}$.
    Let $G$ be a $p$-divisible group of height $h$ and dimension $d$ over a $p$-complete flat $\Zpcycl$-algebra $R$, with reduction $G_0\colonequals G|_{R/pR}$ modulo $p$.
    Assume that some local lift of the Hasse invariant of $G_0$ divides $p^\e$.
    Then there is a canonical finite locally free subgroup scheme $C_n\subset G[p^n]$ of rank $p^{nd}$, called the \textbf{canonical subgroup of level $n$}. It has the following properties.
    \begin{enumerate}[(1)]
        \item The subgroup scheme $C_n$ coincides with the kernel $\Ker(G_0\to G_0^{(p^n)})$ of the $n$-fold relative Frobenius modulo $p^{1-p^{n-1}\e}$.
        \item For $1\le k<n$, put $G^{(k)}\colonequals G/C_k$. Then some local lift of the Hasse invariant of $G^{(k)}$ divides $p^{p^k\e}$, and the canonical subgroup of level $n-k$ of $G^{(k)}$ is $C_n/C_k$, where
              \[
                  (G/C_k)[p^{n-k}]\simeq [p^{n-k}]^{-1}(C_k)/C_k,
              \]
              and the preimage is taken in $G[p^n]$.
              Over a valuation ring, if $G$ has Hodge height $w$, then $G^{(k)}$ has Hodge height $p^k w$.
        \item The Cartier dual $G^D$, of height $h$ and dimension $h-d$, also has some local lift of its Hasse invariant dividing $p^\e$. Its canonical subgroup of level $n$, denoted $C_n^D \subset G^D[p^n]$, has rank $p^{n(h-d)}$ and is the orthogonal complement of $C_n$ under the Cartier pairing $G[p^n]\times G^D[p^n]\to\mu_{p^n}$:
              \[ C_n^D = C_n^\bot \subset G^D[p^n]. \]
        \item For all geometric points $R \to \ol\kappa$ of characteristic $0$ and all integers $1 \le k < n$, we have
              \[
                  C_n(\ol\kappa)[p^k]=C_k(\ol\kappa).
              \]
              In particular, $C_n(\ol\kappa) \simeq (\ZZ/p^n\ZZ)^d$.
    \end{enumerate}
    All these statements also hold with $\e=0$ over the ordinary locus.
\end{theorem}

For (3) and (4), we rely on Hattori's results over discrete valuation rings \cite{Hattori}, extended to all primes in \cite{hattori-p2}.
We begin by comparing the two constructions at level one.

\begin{lemma}\label{lem:comparison-hattori}
    Let $L$ be a complete discretely valued extension of $\Qp$, let $C$ be the completion of an algebraic closure $\ol L$ of $L$, and let $G$ be a $1$-truncated Barsotti--Tate group of height $h$ and dimension $d$ over $\OO_L$, with $0<d<h$. Suppose that the Hodge height $w$ of $G$ satisfies $w\le\e$, for some $\e\in\mathscr R_p$.
    Then the subgroup $C_1$ of $G_{\OO_C}$ given by \cref{thm:canonical-subgroup-for-1-truncated-barsotti-tate-groups} is the base change of the canonical subgroup of $G$ of \cite[Theorem~3.5]{hattori-p2}.
\end{lemma}

\begin{proof}
    Hattori defines the Hodge height of $G$ to be our Hodge height of its Cartier dual, which is also $w$ \cite[Proposition~2]{Far11}. Since $w\le\e\le1/2$, his theorem applies.
    Let $I$ be the augmentation ideal of the affine algebra of $C_1$. Modulo $p^{1-\e}$, the group $C_1$ is a kernel of Frobenius, so its own Frobenius is zero, that is, $f^p\in p^{1-\e}I$ for all $f\in I$.
    Let $x$ be any nonzero point of $C_1(\OO_C)$, and let $m$ be the minimum of the valuations $\nu_p(f(x))$ for $f\in I$. Then $pm\ge1-\e+m$, that is, $m\ge b$, where $b=(1-\e)/(p-1)$.
    Thus $x$ is a point of $G(\OO_C)=G(\OO_{\ol L})$ which is trivial modulo all elements of valuation at least $b$, so it lies in the lower ramification subgroup $G_b$ of \cite[\S1]{hattori-p2}.
    But $G_b$ is the canonical subgroup in the sense of Hattori: if $w<1/2$, then $w/(p-1)<b\le(1-w)/(p-1)$, and this is \cite[Theorem~3.5(3)]{hattori-p2}; if $w=1/2$, then $\e=1/2$ and $b=(1-w)/(p-1)$, and this is \cite[Theorem~3.5(1)(c)]{hattori-p2}.
    It has order $p^d$, as does $C_1$. Thus $C_1$ and the base change of Hattori's canonical subgroup are both finite locally free subgroups of $G_{\OO_C}$ with the same generic fiber, and so they coincide.
\end{proof}

\begin{proof}[Proof of \cref{thm:level-n-canonical-subgroup-for-p-divisible-groups}]
    We first construct $C_n$. For $0\le k<n$, the radius $p^k\e=\e_0/p^{n-1-k}$ lies in $\mathscr R_p$. We set $c_k=1-p^k\e$, and take $p^{p^k\e}=(p^\e)^{p^k}$ and $p^{c_k}=p/p^{p^k\e}$.
    Put $G^{(0)}=G$, and assume that, for some $k<n$, there is a $p$-divisible group $G^{(k)}$ over $R$ such that, locally, some lift $h_k$ of its Hasse invariant divides $p^{p^k\e}$.
    Then, by \cref{thm:canonical-subgroup-for-1-truncated-barsotti-tate-groups} with $p^k\e$ in place of $\e$, the group $G^{(k)}[p]$ admits a canonical subgroup of rank $p^d$, which coincides modulo $p^{c_k}$ with the kernel of Frobenius. Let $G^{(k+1)}$ be the quotient of $G^{(k)}$ by this subgroup.
    Modulo $p^{c_k}$, relative Frobenius induces an isomorphism of $G^{(k+1)}$ with the Frobenius pullback of $G^{(k)}$, so the Hasse invariant of $G^{(k+1)}$ is the $p$-th power of that of $G^{(k)}$, and in a suitable trivialization, it has a lift of the form $h_{k+1}=h_k^p+p^{c_k}z$.
    If $sh_k=p^{p^k\e}$, then
    \[
        s^ph_{k+1}=p^{p^{k+1}\e}\bigl(1+p^{c_k-p^{k+1}\e}s^pz\bigr).
    \]
    For $k\le n-2$, we have $p^k\e\le\e_0/p\le1/(2p)$, hence $c_k-p^{k+1}\e=1-(p+1)p^k\e>0$, so that the last factor is a unit and $h_{k+1}$ divides $p^{p^{k+1}\e}$.
    Thus, by induction, we obtain a sequence of isogenies
    \[
        G=G^{(0)}\to G^{(1)}\to\cdots\to G^{(n)}.
    \]
    We let $C_k$ be the kernel of $G\to G^{(k)}$, for $1\le k\le n$. It is finite locally free of rank $p^{kd}$, and contained in $G[p^k]$. Its formation commutes with base change, and, by \cref{def:overconvergent-canonical-quasi-isogeny}, it is independent of $n$ and $\e_0$.

    Since $c_k\ge c_{n-1}=1-p^{n-1}\e$ for $k<n$, each of these isogenies is identified modulo $p^{1-p^{n-1}\e}$ with relative Frobenius. Thus $G\to G^{(n)}$ is identified with the $n$-fold relative Frobenius, giving (1).
    The construction for $G^{(k)}=G/C_k$ and $n-k$ involves only the last $n-k$ of these isogenies. Thus the canonical subgroup of level $n-k$ of $G^{(k)}$ is $C_n/C_k$, and we have already seen that $h_k$ divides $p^{p^k\e}$.
    Over a valuation ring, if $G$ has Hodge height $w$, then $\nu_p(h_0)=w$. If $\nu_p(h_k)=p^kw$ for some $k\le n-2$, then $p^{k+1}w\le p^{k+1}\e<c_k$, and so $\nu_p(h_{k+1})=p^{k+1}w$. This proves (2).

    For the remaining assertions, let $L$ and $C$ be as in \cref{lem:comparison-hattori}, and assume first that $0<d<h$, that $R=\OO_C$, and that $G[p^n]$ is obtained by base change from an $n$-truncated Barsotti--Tate group over $\OO_L$; let $w\le\e$ be its Hodge height.
    Then $C_n$ is obtained by base change from the canonical subgroup of level $n$ of this group \cite[Theorem~1.1]{hattori-p2}, which is defined because $w\le1/(2p^{n-1})<1/(p^{n-2}(p+1))$.
    For $n=1$, this is just \cref{lem:comparison-hattori}. In general, it follows by induction on $n$: by the lemma, the group $G^{(1)}[p^{n-1}]=[p^{n-1}]^{-1}(C_1)/C_1$ also descends to $\OO_L$, and Hattori's subgroup of level $n$ is the inverse image of his subgroup of level $n-1$ of this group; see the proof of \cite[Theorem~1.1]{Hattori}, which works for all primes by \cite[\S3]{hattori-p2}.

    In general, if $d=0$ or $d=h$, then $C_n=0$ or $C_n=G[p^n]$, respectively, by comparing ranks, and similarly for $C_n^D$, so (3) and (4) are clear. So assume that $0<d<h$.
    The recursive construction depends only on $G[p^n]$: once $C_1$ has been constructed, the next truncated group to consider is $[p^{n-1}]^{-1}(C_1)/C_1$.
    Let $K$ and $\pi$ be as in \cref{not:uniformizer-radii}, with $\nu_p(\pi)=\e$, and let $\Spf B_{0,n}\to\BT_n^{\GL_h,\mu}$ be a smooth affine atlas as in \cref{cons:perfectoid-cover-of-charts}. Locally on $\Spf R$, the group $G[p^n]$ and the divisibility of the Hasse invariant are pulled back from $\Spf B_n$, where $B_n=(B_{0,n}\widehat\otimes_{\Zp}\OO_K)\langle s\rangle/(sf_1-\pi)$ (\cref{prop:lci-stack}).
    The construction may be carried out in the same way over $B_n$, using \cref{rem:general-base-rings} at the $k$-th step for the subfield of $K$ of degree $e/p^k$, whose uniformizers are unit multiples of $\pi^{p^k}$, and it commutes with base change to $R$.
    The ring $B_n$ is topologically of finite type over $\OO_K$, and the generic fibers of all the groups considered are finite \'etale. Thus the group structure on their geometric points and equalities between their subgroups are locally constant on the generic fiber of $\Spf B_n$, and so may be checked at its classical points.
    Such a point gives an $n$-truncated Barsotti--Tate group over the ring of integers of some finite extension of $K$, which after base change to $\OO_C$ lifts to a $p$-divisible group, so the preceding comparison applies.
    Since
    \[
        w\le\e\le\frac{1}{2p^{n-1}}<\frac{p-1}{p^n-1},
    \]
    we obtain (4) from \cite[Theorem 1.1(2)]{hattori-p2}.

    Passing to Cartier duals (compare \cref{rem:cartier-duality-quasi-isogenies}), the cocharacter becomes $z\mapsto z\mu(z)^{-1}$, and the Hasse invariant is unchanged, up to an isomorphism of line bundles \cite[Proposition~2]{Far11}.
    Hence we may apply the same construction to $G^D$.
    By the comparison at classical points and \cite[Theorem 1.1(1)(b)]{hattori-p2}, the generic fiber of $C_n^D$ coincides with that of $C_n^\bot$.
    Both are finite locally free closed subgroups of $G^D[p^n]$ with the same generic fiber, and so they coincide.
    All these assertions then pull back from $\Spf B_n$ to $\Spf R$.

    Finally, suppose that $G_0$ is ordinary. Then the hypothesis holds for all $\e_0\in\mathscr R_p$, so $C_n$ is defined and satisfies (2), (3) and (4). Also, by the identity $h_{k+1}=h_k^p+p^{c_k}z$, each $G^{(k)}$ is ordinary, and so is $G^D$.
    It remains to check that $C_n$ coincides with $\Ker(G_0\to G_0^{(p^n)})$ modulo $p$. This kernel is built up by successive extensions from kernels of Frobenius of ordinary groups, so it is of multiplicative type. As in the proof of \cref{thm:canonical-subgroup-for-1-truncated-barsotti-tate-groups}, (1) implies that the Cartier dual of $C_n$ is \'etale, and hence that the $n$-fold Verschiebung of $C_n|_{R/pR}$ is an isomorphism. Its composite with the $n$-fold Frobenius is multiplication by $p^n$, which vanishes, so $C_n|_{R/pR}$ is contained in $\Ker(G_0\to G_0^{(p^n)})$. As both are finite locally free of rank $p^{nd}$, they must coincide.
\end{proof}

\begin{remark}[Comparison with Fargues and Hattori]\label{rem:comparison-fargues}
    Fargues \cite{Far11} finds the canonical subgroup as one step of the Harder--Narasimhan filtration; we instead lift the kernel of relative Frobenius.
    Over complete discrete valuation rings, Hattori [\citelabel{Hattori}, Theorem~1.1; \citelabel{hattori-p2}, Theorem~1.1] finds level-$n$ canonical subgroups provided that the Hodge height satisfies $w<1/(p^{n-2}(p+1))$, which is also the bound of \cref{thm:successive-contraction} for $f=1$ (\cref{rem:hattori-radius}).
    For $n=1$, \cref{prop:conjugate-fixed-point} works in the same range over perfectoid rings. However, over general bases we can descend only for the radii in $\mathscr R_p$, which are at most $1/2$. Fargues's bound is $w<1/2$ for $p\ge5$ and $w<1/3$ for $p=3$ \cite[Th\'eor\`eme~4]{Far11}, so for $p\ge5$ we do not improve on it. On the other hand, we allow arbitrary flat $p$-adic formal schemes over $\Zpcycl$.
\end{remark}

\begin{remark}[Comparison with Rabinoff]\label{rem:when-rabinoff-lifts-frobenius}
    Let $L$ and $C$ be as in \cref{lem:comparison-hattori}. Let $G$ be a $p$-divisible group over $\OO_L$ of height $h$ and dimension $d$, with $0<d<h$, whose Hodge height satisfies $w\le\e$, where $\e$ is as in \cref{thm:level-n-canonical-subgroup-for-p-divisible-groups}, and $w<(p-1)/p^n$. The last condition follows from $w\le\e$ if $p\ne2$.
    Rabinoff gives a metric definition of canonical subgroups \cite[\S1.6]{rabinoff}: for $\rho>0$, let $G^\circ[p^n]_{\le\rho}\subset G[p^n]_L$ be the subgroup of the points of the formal group $G^\circ$ of $G$ which lie within distance $\rho$ of the origin. If its group of geometric points is isomorphic to $(\ZZ/p^n\ZZ)^d$, then it is the level-$n$ canonical subgroup.
    By \cite[Theorem~1.9]{rabinoff}, this holds for $\rho=p^{-r}$, where $r=\frac1{p^{n-1}(p-1)}-\frac w{p-1}$.
    The schematic closure of $G^\circ[p^n]_{\le\rho}$ in $G[p^n]$ is then the lower ramification subgroup of index $r$, and so coincides with Hattori's canonical subgroup of level $n$ by \cite[Theorem~1.2]{HattoriLowerRamification}. Its base change to $\OO_C$ is $C_n$, by the proof of \cref{thm:level-n-canonical-subgroup-for-p-divisible-groups}.
\end{remark}

For $f>1$, the construction most similar to ours is that of Hernandez \cite{hernandez}, who defines a canonical filtration on $p$-divisible $\O$-modules. We now compare the two.

\begin{example}[Hernandez's filtration]\label{ex:hernandez-weights}
    Let $\G=\operatorname{Res}_{\O/\Zp}\GL_h$. Over $\O$, this is a product of copies of $\GL_h$ indexed by the embeddings $\tau$ of $\O$, which are permuted transitively by Frobenius.
    Fix integers $p_\tau+q_\tau=h$, and let $\mu=(\mu_\tau)_\tau$ with
    \[
        \mu_\tau(z)=\operatorname{diag}(1_{q_\tau},z^{-1}1_{p_\tau}),
    \]
    which is dominant with respect to the upper triangular Borel subgroup. Then in each factor we have
    \[
        \nu(z)=\operatorname{diag}(z^{-\nu_1},\dots,z^{-\nu_h})\qquad\text{with}\qquad\nu_j=\#\{\tau:q_\tau<j\},
    \]
    and $\P^+_\nu$ leaves invariant the subspaces generated by the first $q_\tau$ standard basis vectors.
    The set $\mathcal J$ consists of the simple roots $\alpha_{q_\tau}$ of the $\tau$-th factors with $0<q_\tau<h$. We let the corresponding representations be the exterior powers $\bigwedge^{q_\tau}$ of the standard representation; twisting a representation by a character of $\G$ only changes the maps of \cref{cons:normalized-frobenius} by units.

    Assume now that $p\ge3$. Let $H$ be a $p$-divisible $\O$-module over $\OO_C$ of signature $(p_\tau,q_\tau)_\tau$, and let $\E=D(H)$ be the associated contravariant Breuil--Kisin--Fargues module \cite[Theorem~9.8]{lau-perfectoid}. Its Frobenius $m\colon\varphi^*\E\to\E$ is defined over $\Ainf(\OO_C)$, so $(\E,m)$ is a $(\G,\mu)$-window in the sense of \cref{rem:windows-unramified}, and its conjugate reduction is the image of $m_1$ modulo $t$.
    An isogeny $q_H\colon H\to H'$ induces an injection $D(q_H)\colon D(H')\to D(H)$, and the relative $q$-Frobenius $F^f\colon H\to H^{(q)}$ modulo $p$ gives $m^{[f]}$.

    Let $T=T_p(H)$, a free $\O$-module of rank $h$. Up to a Tate twist, the \'etale realization of $\E$ is its dual $T^\vee$.
    The terms of Hernandez's filtration of $H[p^f]$ are subgroups $\Fil_\tau(H[p^f])$ whose generic fibers are free $\O/p^f$-modules of rank $p_\tau$, with $\Fil_\tau(H[p^f])\subset\Fil_{\tau'}(H[p^f])$ when $p_\tau\le p_{\tau'}$.
    We can therefore choose an $\O$-basis $e_1,\dots,e_h$ of $T$ such that $\Fil_\tau(H[p^f])(C)\subset T/p^fT$ is generated by the images of the $e_j$ with $j>q_\tau$. The annihilators of these subgroups in $T^\vee/p^f$ are then generated by the $e_j^\vee$ with $j\le q_\tau$, so that with respect to the dual basis, Hernandez's filtration is a reduction of the \'etale realization of $\E$ modulo $p^f$ to $\P^+_\nu(\ZZ/p^f)$.
    Now set $r_\tau=\#\{\rho:q_\rho\le q_\tau\}$ and
    \[
        K_1=\sum_\tau\Fil_\tau(H[p^f])[p^{r_\tau}].
    \]
    Then the image of $e_j$ lies in $\Fil_\tau(H[p^f])(C)$ if and only if $q_\tau<j$, and the largest $r_\tau$ among these $\tau$ is $\#\{\rho:q_\rho<j\}=\nu_j$ (and $\nu_j=0$ if there is no such $\tau$). Hence $K_1(C)$ is generated by the images of the $p^{f-\nu_j}e_j$, and
    \[
        T_p(H/K_1)=\bigoplus_jp^{-\nu_j}\O e_j\subset T[1/p].
    \]
    Dually, over $W(C^\flat)$ and with respect to the bases dual to $(e_j)$ and $(p^{-\nu_j}e_j)$, the map $D(H/K_1)\to D(H)$ is represented by $\nu(p)^{-1}$, and its inverse by $\nu(p)$, exactly as for the modifications of \cref{prop:hecke-modification-OC}.
    Note that $K_1$ depends on the filtration of $H[p^f]$, and not only on that of $H[p]$.
\end{example}

For the rest of this subsection, we take $H$ to be as in \cref{ex:hernandez-weights}, and suppose that $p>4h$ and that the $\mu$-ordinary Hasse invariant of $H$ has valuation less than $1/2$. These are the hypotheses of \cite[Theorem~1.2]{hernandez} for $r=1$, and under them, \cite[Theorems~8.3 and~8.8]{hernandez} with $n=1$ give the filtration of $H[p]$ and the degree formula of \cite[Theorem~6.11]{hernandez} over $\OO_C$ for every $C$.
Hernandez works with the modified degrees
\[
    \operatorname{Deg}_\tau(Z)=\sum_{i=1}^fp^{f-i}\deg_{\varphi^i\tau}(Z)
\]
of \cite[Definition~7.12 and Remark~7.11]{hernandez}, and the steps of his filtration are steps of the corresponding Harder--Narasimhan filtrations \cite[Theorem~8.8]{hernandez}.
Below, all partial Hasse invariants will be those of the window $\E=D(H)$, and we write $\Ha_\tau(H)\in[0,1]$ for the valuation of Hernandez's partial Hasse invariant of $H$ at $\tau$.

\begin{proposition}[Hernandez's filtration at level one]\label{prop:hernandez-level-one}
    Write $C_\tau=\Fil_\tau(H[p])$, and let $L_\tau\subset\E_1=D(H[p])$ be the kernel of the surjection $D(H[p])\to D(C_\tau)$. Then the $L_\tau$ give an $m_1$-stable $\P^+_\nu$-reduction of $\E_1$, whose image in $\E_1/\P^+_\mu$ coincides, in the $\tau$-th factor, with the conjugate reduction modulo $I_{1-\Ha_\tau(H)}$.
    With the representations of \cref{ex:hernandez-weights}, the partial Hasse invariant of $\E_1$ at the simple root $\alpha_{q_\tau}$ of the $\tau$-th factor has valuation $\Ha_\tau(H)$.
\end{proposition}

\begin{proof}
    We use Lau's classification of finite locally free group schemes in terms of torsion Breuil--Kisin--Fargues modules \cite[Theorem~10.12 and Remark~10.7]{lau-perfectoid}, which is valid for $p\ge3$.
    Write $M=\E_1$ and $N_\tau=D(C_\tau)$, in the standard representation. Then $N_\tau$ is killed by $p$, is finitely presented over $\OO_{C^\flat}$ and has no $t$-torsion, so it is free, and $L_\tau$ is a direct summand of $M$. In each factor, $N_\tau$ and $L_\tau$ have ranks $p_\tau$ and $q_\tau$. The inclusions between the various $C_\tau$ give reverse inclusions between the $L_\tau=D(H[p]/C_\tau)$, and hence a $\P^+_\nu$-reduction, which is $m_1$-stable by functoriality.

    If $Z\subset H[p]$ is an $\O$-stable finite locally free subgroup, then its degree $\deg_\rho(Z)$ is the valuation of the determinant of $m$ on the $\rho$-th factor of $D(Z)$.
    To see this, note that $m$ is injective on $D(Z)$, as it becomes an isomorphism after inverting $t$. Thus the snake lemma for $0\to D(H/Z)\to D(H)\to D(Z)\to0$ identifies $\Coker(m|_{D(Z)})$ with the cokernel of the injection $\Coker(m|_{D(H/Z)})\to\Coker(m|_{D(H)})$. On the other hand, for a $p$-divisible group $G$, the cokernel of $m$ on $D(G)$ is identified with $\omega_G$, functorially and compatibly with $\O$ \cite[(9.6)]{lau-perfectoid}, and $\Coker(\omega_{H/Z}\to\omega_H)=\omega_Z$. Recall also that $\OO_{C^\flat}/t\simeq\OO_C/p$ preserves valuations.
    Let $N_{\tau,\tau}$ and $L_{\tau,\tau}$ be the $\tau$-th factors of $N_\tau$ and $L_\tau$. As in the proof of \cite[Proposition~9.2]{hernandez}, it follows that
    \[
        m\bigl(\varphi^*N_\tau\bigr)_\tau\subseteq I_{1-\Ha_\tau(H)}N_{\tau,\tau}.
    \]
    Indeed, the $p_\tau$ elementary divisors of $m$ on $N_{\tau,\tau}$ all have valuations in $[0,1]$, since $tN_\tau\subset m(\varphi^*N_\tau)$, and their sum is $\deg_\tau(C_\tau)\ge p_\tau-\Ha_\tau(H)$ (see the remarks after \cite[Theorem~6.11]{hernandez}), so each of them is at least $1-\Ha_\tau(H)$. Since $L_\tau$ is $m_1$-stable, we see that the image of $m$ in the $\tau$-th factor of $M$ is contained in $L_{\tau,\tau}$ modulo $I_{1-\Ha_\tau(H)}$.
    Working locally, we may write $m_1=g\mu(t)^{-1}h$, where $\mu_\tau(t)^{-1}$ has $q_\tau$ diagonal entries equal to $1$ and $p_\tau$ diagonal entries equal to $t$. Then modulo $t$, the image of $m$ in the $\tau$-th factor is just the $\tau$-th factor of the conjugate reduction, which is a direct summand of rank $q_\tau$. Since $L_{\tau,\tau}$ is also a direct summand of this rank, the two coincide modulo $I_{1-\Ha_\tau(H)}$. This proves the congruence; compare \cite[Lemmas~3.2 and~3.3]{Hattori}.

    Finally, we compute the partial Hasse invariant at $\alpha=\alpha_{q_\tau}$. Put
    \[
        P_\tau=\sum_{i=1}^fp^{f-i}p_{\varphi^i\tau},\qquad
        \kappa_\tau=\sum_{i=1}^fp^{f-i}\min(p_\tau,p_{\varphi^i\tau}),\qquad
        e_\tau=P_\tau-\kappa_\tau=\sum_{i=1}^fp^{f-i}\max(p_{\varphi^i\tau}-p_\tau,0).
    \]
    The highest weight of $\bigwedge^{q_\tau}$ pairs with the factor of $\mu$ indexed by $\varphi^i\tau$ to give $-\max(p_{\varphi^i\tau}-p_\tau,0)$, and so $B_{\alpha,1}=t^{-e_\tau}\bigwedge^{q_\tau}m_1^{[f]}$.
    With the notation of \cite[Theorem~6.11]{hernandez}, we have $e_\tau=K_\tau(p^f-1)$, and that theorem tells us that $\operatorname{Deg}_\tau(H[p]/C_\tau)=e_\tau+\Ha_\tau(H)$. Since $\operatorname{Deg}_\tau(H[p])=P_\tau$ and $\operatorname{Deg}_\tau$ is additive \cite[Definition~7.12]{hernandez}, we see from the description of degrees above that
    \[
        \nu_t\bigl(\det m^{[f]}|_{N_\tau}\bigr)=\operatorname{Deg}_\tau(C_\tau)=\kappa_\tau-\Ha_\tau(H).
    \]
    Similarly, $\nu_t(\det m^{[f]}|_M)=P_\tau$, and so the exact sequence $0\to L_\tau\to M\to N_\tau\to0$ tells us that
    \[
        \nu_t\bigl(\det m^{[f]}|_{L_\tau}\bigr)=P_\tau-\kappa_\tau+\Ha_\tau(H)=e_\tau+\Ha_\tau(H).
    \]
    Thus $B_{\alpha,1}$ acts on the line $\det L_{\tau,\tau}\subset\bigwedge^{q_\tau}M_\tau$ via a scalar of valuation $\Ha_\tau(H)$.
    With the notation of \cref{lem:graph-contraction}, this scalar is $a+bx^{[q]}$, where $\nu_t(x)\ge1-\Ha_\tau(H)$ and $b$ has entries in $\OO_{C^\flat}$. Since $\Ha_\tau(H)<1/2$, we see that $q(1-\Ha_\tau(H))>\Ha_\tau(H)$, and hence that $\nu_t(a)=\Ha_\tau(H)$. As $a$ lifts the partial Hasse invariant, this proves the claim.
\end{proof}

It follows from the uniqueness in \cref{thm:canonical-parabolic-reduction} that if \cite[Theorem~6.11]{hernandez} and \cref{thm:canonical-parabolic-reduction} both apply, then the canonical reduction $\E_1^+$ coincides with $(L_\tau)_\tau$, that is, with the flag of the submodules $D(H[p]/C_\tau)\subset D(H[p])$ coming from the filtration of $H[p]$ by Hernandez. If we are working with PEL data, then this also describes the corresponding reductions of the torsor under the group in the PEL datum, as the corresponding flag variety is defined by incidence and isotropy conditions.
The equality of the various partial Hasse invariants of $D(H)$ with those of Hernandez depends on the choice of the representations $\bigwedge^{q_\tau}$, and on taking the $f$-fold iterate of Frobenius (see \cref{rem:partial-hasse-choices}).

For the higher level canonical reductions we can only make a comparison in a neighbourhood of the $\mu$-ordinary locus, working with families.
Suppose that we have a PEL type Shimura variety, with hyperspecial level at $p$. Let $H$ be one of the $p$-divisible $\O$-modules associated to its universal $p$-divisible group, via the Morita equivalence \cite[\S1.3]{hernandez}.

\begin{proposition}\label{prop:hernandez-higher}
    Let $\mathcal U$ be a quasi-compact open in the adic generic fiber of the $p$-adic completion of the integral model of our Shimura variety. Assume that Hernandez's filtration of $H[p^f]$ and the canonical reductions of level $f$ (constructed using \cref{rem:relative-coefficient-bounds}) are both defined over $\mathcal U$, as reductions to $\P^+_\nu(\ZZ/p^f)$ of the \'etale realization of $D(H)$ modulo $p^f$, and that they coincide on the $\mu$-ordinary locus.
    Then they coincide on $\mathcal U\cap\{|\Ha|\ge|p|^\delta\}$, for some $\delta>0$.
\end{proposition}

\begin{proof}
    The two reductions are sections of a common finite \'etale covering of $\mathcal U$, so coincide on some open and closed subset of $\mathcal U$. By assumption this contains the $\mu$-ordinary locus $\{|\Ha|=1\}$, so $|\Ha|<1$ on the complement of this subset, which is quasi-compact. Thus by the maximum modulus principle $|\Ha|<|p|^\delta$ on this complement, for some $\delta>0$.
\end{proof}

The two reductions coincide on the $\mu$-ordinary locus, since both are given there by the slope filtration: see \cref{rem:higher-truncation-compatibility} for the canonical reductions, and \cite[\S1.3 and Theorem~9.1]{hernandez} for Hernandez's filtration.

\begin{corollary}\label{cor:hernandez-deformation}
    With the assumptions and notation of \cref{prop:hernandez-higher}, after shrinking $\delta$ we can ensure the following. At each $\OO_C$-point of $\mathcal U\cap\{|\Ha|\ge|p|^\delta\}$, the quasi-isogeny $\mathrm{can}$ of \cref{thm:canonical-lift-q-frobenius} is $D(q_H)^{-1}$, with $q_H\colon H\to H/K_1$ the natural projection, and
    \[
        K_1=\sum_\tau\Fil_\tau(H[p^f])[p^{r_\tau}],\qquad r_\tau=\#\{\rho:q_\rho\le q_\tau\}.
    \]
    Further, for each $0<\e<1$ with $1-\e\in\frac1{p-1}\ZZ[1/p]$, if the valuations of the partial Hasse invariants are sufficiently small, then $K_1\otimes\OO_C/a^\sharp=\Ker(F^f)$, with $a=t^{1-\e}$.
\end{corollary}

\begin{proof}
    Over the $\mu$-ordinary locus, $H$ is $\mu$-ordinary \cite[\S1.3]{hernandez}, so all the partial Hasse invariants of $D(H)$ are units (\cref{lem:partial-hasse-comparison}). Arguing as in the proof of \cref{prop:hernandez-higher}, applied to each of the quasi-compact subsets of $\mathcal U$ on which one of the partial Hasse invariants has valuation at least a prescribed $w_0>0$, we see that, after shrinking $\delta$, \cref{thm:canonical-parabolic-reduction,thm:higher-canonical-reduction} apply at each $\OO_C$-point of $\mathcal U\cap\{|\Ha|\ge|p|^\delta\}$, with $n$ as in \cref{cons:representation-for-estimate}. Thus $\mathrm{can}$ is defined at these points.
    By \cref{prop:hernandez-higher}, this canonical reduction of level $f$ coincides with that given by Hernandez's filtration, and \cref{ex:hernandez-weights} describes the corresponding Hecke modification.
    The weights of $\mu$ occurring in the standard representation are $0$ and $-1$, so we may take $h_V=0$ in \cref{cons:representation-for-estimate}. It then follows from \cref{lem:modification-lattice} that $\mathrm{can}^{-1}$ is defined over $\Ainf(\OO_C)$, so that $\mathrm{can}^{-1}=D(\psi)$ for some isogeny $\psi\colon H\to H'$. By \cref{ex:hernandez-weights}, $\Ker(\psi)$ and $K_1$ have the same generic fiber, so $\Ker(\psi)$ is the schematic closure in $H$ of $K_1\otimes C$, that is, $K_1$. Thus $H'=H/K_1$ and $\psi=q_H$.
    By \cref{thm:canonical-lift-q-frobenius}, $\beta=\mathrm{can}\circ m^{[f]}$ is defined over $A_a$ and is Frobenius equivariant. Contravariant Dieudonn\'e theory over the crystalline prism $(A_a,(p))$ is fully faithful \cite[Theorem~6.3.6]{ito-deformation}, so $\beta$ gives an isomorphism $\vartheta\colon H'\otimes\OO_C/a^\sharp\isoto H^{(q)}\otimes\OO_C/a^\sharp$. Thus $D(\vartheta\circ q_H)=\mathrm{can}^{-1}\circ\beta=m^{[f]}=D(F^f)$, and so $\vartheta\circ q_H=F^f$. Taking kernels, we get the congruence.
\end{proof}

\begin{remark}\label{rem:hernandez-exponent}
    Hernandez shows that $K_1$ and $\Ker(F^f)$ coincide on the special fiber \cite[Propositions~9.2 and~9.4]{hernandez}, and suggests that they should agree modulo $p^{1-\max_\tau\Ha_\tau(H)}$ \cite[Remark~9.3]{hernandez}. In \cref{cor:hernandez-deformation} we prove a congruence modulo $p^{1-\e}$, in a neighbourhood of the $\mu$-ordinary locus. The constant $C_0$ in \cref{prop:valuative-frobenius-comparison} prevents us from reaching the power of $p$ suggested by Hernandez.
\end{remark}

\section{Perfectoid Shimura varieties}\label{sec:perfectoid-shimura-varieties}
We prove \cref{thm:perfectoid-shimura-varieties} by following Scholze's method \cite{torsion}.

\begin{setup}
    Keep the notation of \cref{sec:shimura-varieties}; in particular $\O=\OO_{E_v}$ has degree $f$ over $\Zp$, $q=p^f$, and $\nu=\sum_{i<f}\varphi^i(\mu)$. We also keep \cref{assump:boundary-codimension}.
    Fix $c\in\frac1{p-1}\ZZ[1/p]$ with $0<c<1$, and let $\e_c$ be the constant of \cref{thm:canonical-subgroup-for-1-truncated-apertures} for the cocharacter $-\mu$ of $\G^c$.
    We call $\e\in\mathscr R_p\cup\{0\}$ \textbf{admissible} if $\e\le\e_c$, $\e<c$ and, when $\e>0$, $c\in\e\ZZ[1/p]$.
    If $\e$ is admissible, then so is $q^{-m}\e$ for every $m\ge0$.
    When $f=1$, we have $\e_c=1-c$; for instance, every $\e\in\mathscr R_p$ with $\e<1/2$ is admissible for $c=1-\e$.
\end{setup}

\subsection{The overconvergent anticanonical tower}
\begin{construction}\label{cons:eps-neighbourhoods}
    Recall that we have a formally \'etale syntomic realization $\varpi \colon \Sformal_{\G(\Zp)} \to \BT_\infty^{\G^c, -\mu}$ by \cref{thm:syntomic-realization}.
    \begin{itemize}
        \item ($\mu$-ordinary loci) Let $\Sad^\ord_{\G(\Zp)}$ be the adic generic fiber of $\Sformal^\ord_{\G(\Zp)}$ from \cref{def:global-mu-ordinary-locus}, an open adic subspace of $\Sad_{\G(\Zp)}$.
              Let $\Sad^{*,\ord}_{\G(\Zp)}$ be the adic generic fiber of the unique open formal subscheme of $\Sformal_{\G(\Zp)}^{*}$ whose special fiber is the extended $\mu$-ordinary locus of \cref{cor:affine-extended-mu-ordinary-locus}.
        \item (Neighbourhoods of radius $\e$) For $\e\in\frac1{p-1}\ZZ[1/p]$ with $0 \le \e < 1$, we define $\Sformal_{\G(\Zp)}(\e)$ and $\Sformal^*_{\G(\Zp)}(\e)$ as the formal schemes over $\Spf \O^{\mathrm{cycl}}$ representing the functors which assign to any $p$-adically complete flat $\O^{\mathrm{cycl}}$-algebra $R$ the set of equivalence classes of pairs $(f, u)$, where $f \colon \Spf R \to \Sformal_{\G(\Zp)}$ (resp. $\Sformal^*_{\G(\Zp)}$) and $u \in \HH^0(\Spf R, f^*\omega^{-\chi})$ is a section such that $u \Ha(f) = p^\e$ modulo $p$. Here $(f,u)$ and $(f',u')$ are equivalent if $f=f'$ and $u'=u(1+p^{1-\e}h)$ for some $h\in R$. By \cref{prop:hasse-invariant-extension}, $\Ha$ extends to $\Sformal^*_{\G(\Zp)}\tensor k$, so this makes sense in both cases. These formal schemes are open in admissible blow-ups, and their adic generic fibers, denoted $\Sad_{\G(\Zp)}(\e)$ and $\Sad^*_{\G(\Zp)}(\e)$, are the open subspaces of $\Sad_{\G(\Zp)}$ and $\Sad^*_{\G(\Zp)}$ where $|\Ha| \ge |p|^\e$. For any deeper level $K_p$, we define $\Sad_{K_p}(\e)$ and $\Sad^*_{K_p}(\e)$ as their preimages under the natural projections.
        \item (Neighbourhoods in $\BT_\infty^{\G^c,-\mu}$) Let $\BT_\infty^{\G^c, -\mu}(\e)$ be the formal stack of \cref{rem:analytic-fiber-of-overconvergent-canonical-quasi-isogeny}, the base change of the neighbourhood $\BT_1^{\G^c, -\mu}(\e)$ of \cref{cons:epsilon-neighborhood-of-ordinary-locus} along the truncation map $\BT_\infty^{\G^c, -\mu}  \tensor\, \O^{\mathrm{cycl}}\to \BT_1^{\G^c, -\mu} \tensor\, \O^{\mathrm{cycl}}$.
    \end{itemize}
\end{construction}

\begin{remark}\label{rem:radius-charts}
    The following lets us reduce statements over $\Sad_{\G(\Zp)}(a)$ to the $\mu$-ordinary locus.
    Let $a\in\mathscr R_p$, let $\pi_a$ be a uniformizer of a finite totally ramified extension of $\Qp$ with $\nu_p(\pi_a)=a$, and let $E_a(X)\in\Zp[X]$ be its Eisenstein polynomial. If $\Spf A_0\subset\Sformal_{\G(\Zp)}$ is an open affine with $A_0/p$ connected, over which $\omega^\chi$ is trivial, and $\widetilde{\Ha}\in A_0$ lifts the Hasse invariant, then the corresponding chart of the neighbourhood of radius $a$ is $\Spf B_a$, where $B_a=A_0\langle s\rangle/(E_a(s\widetilde{\Ha}))$.
    It is regular, since $E_a(s\widetilde{\Ha})$ is $p$ times a unit modulo the square of the maximal ideal at every point of the special fiber (as $\deg E_a\ge2$), and connected, since in $B_a/\pi_a=(A_0/p)[s]/(s\widetilde{\Ha})$, the component $s=0$ meets every component lying over $\widetilde{\Ha}=0$. Hence $B_a$ is a domain, and its generic fiber is irreducible and contains a nonempty $\mu$-ordinary open, which is therefore Zariski dense. As it is defined over the base field, it stays Zariski dense in the smooth space $\Sad_{\G(\Zp)}(a)$ after base change to $\O^{\mathrm{cycl}}[1/p]$. In particular, every connected component of $\Sad_{\G(\Zp)}(a)$ contains a $\mu$-ordinary point.
\end{remark}

\begin{theorem}[Canonical Frobenius lifts on the neighbourhoods of radius $\e$]\label{lem:canonical-frobenius-lifts}
    Let $\e$ be admissible. There exists a Cartesian square of $p$-adic formal stacks over $\Spf \O^{\mathrm{cycl}}$
    \[\begin{tikzcd}[row sep=2.5em, column sep=4em]
            {\Sformal_{\G(\Zp)}(q^{-1}\e)} \arrow[r, "\widetilde{F}"] \arrow[d, "\varpi"'] & {\Sformal_{\G(\Zp)}(\e)} \arrow[d, "\varpi"] \\
            {\BT_\infty^{\G^c, -\mu}(q^{-1}\e)} \arrow[r, ""] & {\BT_\infty^{\G^c, -\mu}(\e)}
        \end{tikzcd}\]
    whose vertical maps are the syntomic realizations, whose bottom map is $\mathcal A\mapsto\mathcal A'$ (\cref{thm:canonical-subgroup-for-1-truncated-apertures}), and whose horizontal maps reduce to the relative $q$-Frobenii modulo $p^{c-\e}$.
    Modulo $p^c$, the map $\widetilde F$ lies over the $q$-Frobenius endomorphism of $\Sformal_{\G(\Zp)}\tensor k$, and the isomorphism between the two composites in the square is the one of \cref{thm:canonical-subgroup-for-1-truncated-apertures}; the map $\widetilde F$ and this isomorphism are uniquely determined by these two properties.
    The adic generic fiber of $\widetilde F$ is the map of \cref{lem:hecke-map} attached to the canonical reduction of the \'etale realization to $\mathcal H_{-\nu}(\Zp)$ over $\Sad_{\G(\Zp)}(q^{-1}\e)$ (\cref{rem:analytic-fiber-of-overconvergent-canonical-quasi-isogeny}).
\end{theorem}

\begin{proof}
    Put
    \[
        \mathcal P=\Sformal_{\G(\Zp)}(\e)
        \times_{\BT_\infty^{\G^c,-\mu}(\e)}
        \BT_\infty^{\G^c,-\mu}(q^{-1}\e),
    \]
    the second map being induced by the overconvergent canonical quasi-isogeny $\mathcal A\dasharrow\mathcal A'$; it takes values in $\BT_\infty^{\G^c,-\mu}(\e)$ because $\e<c$ (\cref{rem:analytic-fiber-of-overconvergent-canonical-quasi-isogeny}).
    As $\Sformal_{\G(\Zp)}(\e)$ is obtained from $\BT_\infty^{\G^c,-\mu}(\e)$ by base change along $\varpi$, the stack $\mathcal P$ is also the fiber product of $\Sformal_{\G(\Zp)}$ and $\BT_\infty^{\G^c,-\mu}(q^{-1}\e)$ over $\BT_\infty^{\G^c,-\mu}$, via $\varpi$ and $\mathcal A\mapsto\mathcal A'$.
    Modulo $p^c$, the isomorphism of \cref{thm:canonical-subgroup-for-1-truncated-apertures} identifies the latter map with $\mathcal A\mapsto(F^f)^*\mathcal A$, so by \cref{cor:mod-p-syntomic-realization-is-relatively-perfect}, applied $f$ times, the $q$-Frobenius endomorphism of $\Sformal_{\G(\Zp)}\tensor k$ and the projection to $\BT_\infty^{\G^c,-\mu}(q^{-1}\e)$ induce an isomorphism from $\Sformal_{\G(\Zp)}(q^{-1}\e)$ to $\mathcal P$ modulo $p^c$.
    Both are formally \'etale over $\BT_\infty^{\G^c,-\mu}(q^{-1}\e)$, so there is a unique lift of this identification, and we obtain $\widetilde F$, the Cartesian square and the uniqueness assertion.
    Finally, by \cref{rem:analytic-fiber-of-overconvergent-canonical-quasi-isogeny}, the bottom arrow is relative $q$-Frobenius modulo $p^{c-\e}$, and so the same is true of $\widetilde F$, which lies over the $q$-Frobenius endomorphism of $\Sformal_{\G(\Zp)}\tensor k$ modulo $p^c$.

    Let $\Phi'$ be the map of \cref{lem:hecke-map} in the statement. After a finite extension of the base field, $q^{-1}\e$ is the valuation of a uniformizer, and it suffices to compare $\Phi'$ and $\widetilde F^{\ad}$ on the generic fibers of the charts $\Spf B_{q^{-1}\e}$ of \cref{rem:radius-charts}.
    Over the $\mu$-ordinary locus, the overconvergent canonical quasi-isogeny and its comparison with relative $q$-Frobenius are obtained by base change from those of \cref{prop:canonical-frobenius-lifting-apertures}. Thus, by \cref{thm:canonical-frobenius-lift-mu-ordinary}, the base change of $\widetilde\Phi$ and the isomorphism $\varpi\circ\widetilde\Phi\simeq\widetilde\Phi_{\mathrm{ap}}\circ\varpi$ give a map from the $\mu$-ordinary locus to $\mathcal P$ lifting the identification above, and so, by uniqueness of such a lift, $\widetilde F$ agrees with the base change of $\widetilde\Phi$ there. Hence, over this locus, $\widetilde F^{\ad}$ is the map of \cref{lem:hecke-map} associated to the canonical reduction to $\P^+_{-\nu}(\Zp)$, and so is $\Phi'$, since this reduction gives rise to the canonical reduction to $\mathcal H_{-\nu}(\Zp)$ (\cref{prop:canonical-frobenius-lifting-apertures}).
    By Zariski density, they agree everywhere. For $\e=0$, this is the $\mu$-ordinary case.
\end{proof}

\begin{lemma}\label{lem:exact-relative-position}
    Let $\e$ be admissible, let $m\ge1$, and let $\mathcal A$ be the pullback of the universal aperture to $\Sformal_{\G(\Zp)}(q^{-m}\e)$.
    At every geometric point of $\Sad_{\G(\Zp)}(q^{-m}\e)$, the \'etale realization of the overconvergent canonical quasi-isogeny $\mathrm{can}^{(m)}_{\mathcal A}$ of level $m$ (\cref{thm:level-n-frobenius-lifts}) has relative position $\G^c(\Zp)\nu(p)^{-m}\G^c(\Zp)$.
\end{lemma}

\begin{proof}
    The relative position of $T_{\text{\'et}}(\mathrm{can}^{(m)}_{\mathcal A})$ is locally constant, so by \cref{rem:radius-charts} it suffices to check it at $\mu$-ordinary points $\Spf\OO_C\to\Sformal_{\G(\Zp)}(q^{-m}\e)$.
    There, the window of $\mathcal A$ has a canonical reduction to $\P^+_{-\nu}$ over $\Ainf(\OO_C)$ (\cref{prop:mu-ordinary-apertures-parabolic}; see also \cref{rem:higher-truncation-compatibility}), and by the uniqueness in \cref{prop:hecke-modification-OC}, $\mathcal A^{(1)}$ is the modification of $\mathcal A$ of type $-\nu$ along it (\cref{rem:modification}).
    Since conjugation by $\nu(p)^{-1}$ preserves $\P^+_{-\nu}$, the aperture $\mathcal A^{(1)}$ inherits a reduction to $\P^+_{-\nu}$, which is $m'$-stable and agrees with the conjugate reduction modulo $t$; by \cref{prop:conjugate-fixed-point}, it is again the canonical one.
    By induction, in a trivialization of $T_{\text{\'et}}(\mathcal A)$ adapted to the canonical reduction, $T_{\text{\'et}}(\mathrm{can}^{(m)}_{\mathcal A})$ is represented by $\nu(p)^{-m}$.
\end{proof}

\begin{lemma}\label{lem:anticanonical-open-immersion}
    Let $\e$ be admissible, let $m\ge1$, and put $h=\nu(p)$, so that $\Gamma_0(p^m)=\G(\Zp)_{h^{-m}}$ in the notation of \cref{rem:p-hecke-correspondences}. Let $\widetilde F^m\colon\Sformal_{\G(\Zp)}(q^{-m}\e)\to\Sformal_{\G(\Zp)}(\e)$ be the composite of the maps $\widetilde F$ of \cref{lem:canonical-frobenius-lifts} for the admissible radii $q^{-j}\e$ with $0\le j<m$.
    The inverse of the overconvergent canonical quasi-isogeny of level $m$ (\cref{thm:level-n-frobenius-lifts}) induces an open immersion
    \[ j_m\colon \Sad_{\G(\Zp)}(q^{-m}\e)\longrightarrow \Sad_{\Gamma_0(p^m)} \]
    whose composites with the natural projection $t_{h^{-m}}$ and with the map $s_{h^{-m}}$ are
    \[
        t_{h^{-m}}^{\an}\circ j_m=(\widetilde F^m)^{\ad},
        \qquad
        s_{h^{-m}}^{\an}\circ j_m
        =\bigl(\Sad_{\G(\Zp)}(q^{-m}\e)\hookrightarrow\Sad_{\G(\Zp)}\bigr).
    \]
    Moreover, the composite of $j_{m+1}$ with the natural projection $\Sad_{\Gamma_0(p^{m+1})}\to\Sad_{\Gamma_0(p^m)}$ is $j_m\circ\widetilde F^{\ad}$, where $\widetilde F\colon\Sformal_{\G(\Zp)}(q^{-m-1}\e)\to\Sformal_{\G(\Zp)}(q^{-m}\e)$.
\end{lemma}

\begin{proof}
    Let $\mathcal A$ be the pullback of the universal aperture to $\Sformal_{\G(\Zp)}(q^{-m}\e)$.
    By \cref{lem:exact-relative-position}, the \'etale realization of $\mathrm{can}^{(m)}_{\mathcal A}$ has relative position $-m\nu$ everywhere, so it gives a reduction of $T_{\text{\'et}}(\mathcal A)$ to
    \[
        \mathcal H_{-m\nu}(\Zp)
        =\G(\Zp)\cap \nu(p)^m\G(\Zp)\nu(p)^{-m}
        =\G(\Zp)_{h^m},
    \]
    whose pushforward along $\operatorname{inn}_{\nu(p)^{-m}}$ is $T_{\text{\'et}}(\mathcal A^{(m)})$ by \cref{rem:analytic-fiber-of-overconvergent-canonical-quasi-isogeny}.
    By \cref{rem:p-hecke-correspondences}, this reduction is a section $\sigma$ of $t_{h^m}^{\an}$ over $\Sad_{\G(\Zp)}(q^{-m}\e)$, and we put $j_m=r_{h^m}^{\an}\circ\sigma$. Then $s_{h^{-m}}^{\an}\circ j_m=t_{h^m}^{\an}\circ\sigma$ is the inclusion, so $j_m$ is a section of a finite \'etale map, hence an open immersion, and $t_{h^{-m}}^{\an}\circ j_m=s_{h^m}^{\an}\circ\sigma$.
    It remains to show that $s_{h^m}^{\an}\circ\sigma=(\widetilde F^m)^{\ad}$, so that $j_m$ takes values in $\Sad_{\Gamma_0(p^m)}$, and to prove the last assertion.

    We begin with the $\mu$-ordinary locus. Write $\mathcal A_0$ for the universal aperture over $\Sformal^{\ord}_{\G(\Zp)}$, and $\mathcal R$ for the canonical reduction of the \'etale realization to $\P^+_{-\nu}(\Zp)$ over $\Sad^{\ord}_{\G(\Zp)}$, which comes from the reduction of $\mathcal A_0$ to $\P^+_{-\nu}$ (\cref{prop:mu-ordinary-apertures-parabolic}).
    Then by \cref{thm:canonical-frobenius-lift-mu-ordinary}, $\widetilde\Phi^{\ad}$ is the map of \cref{lem:hecke-map} associated to $\mathcal R$. Thus if a point $\tilde x$ of the tower of the $\Sh_{K_p}$ lies in $\mathcal R$ over a point $x$, then $\tilde xh$ lies over $\widetilde\Phi^{\ad}(x)$, and $\tilde x\mapsto\tilde xh$ identifies the pushforward of $\mathcal R$ along $\operatorname{inn}_{\nu(p)^{-1}}$ with the \'etale realization of $\widetilde\Phi^*\mathcal A_0$.
    We claim that $\tilde xh$ lies in $\mathcal R$ again.
    The pushforward of $\mathcal R$ is also the \'etale realization of $\widetilde\Phi_{\mathrm{ap}}(\mathcal A_0)$, by the definition of $\widetilde\Phi_{\mathrm{ap}}$ in the proof of \cref{prop:canonical-frobenius-lifting-apertures}. Since $\Sformal^{\ord}_{\G(\Zp)}$ is smooth over $\Spf\O$, it follows by Tate full faithfulness \cite[Theorem~4.1.5]{my} that this identification is the \'etale realization of an isomorphism of apertures $\widetilde\Phi_{\mathrm{ap}}(\mathcal A_0)\simeq\widetilde\Phi^*\mathcal A_0$.
    This isomorphism respects the reductions to $\P^+_{-\nu}$ (\cref{prop:mu-ordinary-apertures-parabolic}), and the reduction of $\widetilde\Phi_{\mathrm{ap}}(\mathcal A_0)$ is the pushforward of that of $\mathcal A_0$ along the endomorphism $\operatorname{inn}_{\nu(p)^{-1}}$ of $\P^+_{-\nu}$. This proves the claim.

    By induction, if $\tilde x$ lies in $\mathcal R$ over $x$, then $\tilde xh^j$ lies in $\mathcal R$ over $(\widetilde\Phi^j)^{\ad}(x)$ for all $j\ge0$.
    Over the $\mu$-ordinary locus of $\Sad_{\G(\Zp)}(q^{-m}\e)$, $\widetilde F$ is the base change of $\widetilde\Phi$ (see the proof of \cref{lem:canonical-frobenius-lifts}), and the reduction to $\mathcal H_{-m\nu}(\Zp)$ above is induced by $\mathcal R$ (\cref{prop:canonical-frobenius-lifting-apertures} and the proof of \cref{lem:exact-relative-position}). Thus $\sigma(x)$ is the image of $\tilde x$ in $\Sh_{\G(\Zp)_{h^m}}$.
    It follows that $j_m(x)$ is the image of $\tilde xh^m$ in $\Sh_{\Gamma_0(p^m)}$, and $s_{h^m}^{\an}(\sigma(x))$ is its image in $\Sh_{\G(\Zp)}$, namely $(\widetilde F^m)^{\ad}(x)$.
    For the last assertion, both maps send $x$ to the image of $\tilde xh^{m+1}$ in $\Sh_{\Gamma_0(p^m)}$, since $\tilde xh$ is in $\mathcal R$ over $\widetilde F^{\ad}(x)$.
    Since the $\mu$-ordinary locus is Zariski dense (\cref{rem:radius-charts}), these identities hold everywhere.
\end{proof}

The following is the analogue of \cite[Theorem~III.2.15]{torsion}:

\begin{theorem}\label{thm:overconvergent-anticanonical-tower}
    Let $\e$ be admissible.
    \begin{enumerate}[(a)]
        \item The map $\widetilde F$ of \cref{lem:canonical-frobenius-lifts} extends uniquely to a commutative diagram of formal schemes over $\Spf \O^{\mathrm{cycl}}$:
              \[\begin{tikzcd}
                      {\Sformal_{\G(\Zp)}(q^{-1}\e)} \arrow[r, "\widetilde{F}"] \arrow[d, hook] & {\Sformal_{\G(\Zp)}(\e)} \arrow[d, hook] \\
                      {\Sformal^*_{\G(\Zp)}(q^{-1}\e)} \arrow[r, "\widetilde{F}"] & {\Sformal^*_{\G(\Zp)}(\e)}
                  \end{tikzcd}\]
              where the horizontal arrows modulo $p^{c-\e}$ agree with the relative $q$-Frobenii.

        \item For any integer $m \ge 0$, the inverse of the overconvergent canonical quasi-isogeny of level $m$ (cf.\ \cref{thm:level-n-frobenius-lifts}) induces a morphism on the adic generic fibers
              \[ \Sad_{\G(\Zp)}(q^{-m}\e) \to \Sad_{\Gamma_0(p^m)} \]
              (the map $j_m$ of \cref{lem:anticanonical-open-immersion} if $m\ge1$, and the inclusion if $m=0$), which extends uniquely to a morphism of adic spaces $\Sad^*_{\G(\Zp)}(q^{-m}\e) \to \Sad^*_{\Gamma_0(p^m)}$. These morphisms are open immersions.
              Denote their images by $\Sad_{\Gamma_0(p^m)}^\anti(\e)$ and $\Sad^{*,\anti}_{\Gamma_0(p^m)}(\e)$ inside $\Sad_{\Gamma_0(p^m)}$ and $\Sad^*_{\Gamma_0(p^m)}$, respectively.
              Moreover, the diagram
              \[\begin{tikzcd}
                      {\Sad^*_{\G(\Zp)}(q^{-m-1}\e)} \arrow[r, hook] \arrow[d, "{(\widetilde{F})^{\mathrm{ad}}}"'] & {\Sad^*_{\Gamma_0(p^{m+1})}} \arrow[d] \\
                      {\Sad^*_{\G(\Zp)}(q^{-m}\e)} \arrow[r, hook] & {\Sad^*_{\Gamma_0(p^m)}}
                  \end{tikzcd}\]
              whose right vertical arrow is the natural projection, is commutative, and it is Cartesian if $m \ge 1$.

        \item The images $\Sad^{\anti}_{\Gamma_0(p^m)}(\e)$ and $\Sad^{*,\anti}_{\Gamma_0(p^m)}(\e)$ are open and closed adic subspaces of the neighbourhoods $\Sad_{\Gamma_0(p^m)}(\e)$ and $\Sad^*_{\Gamma_0(p^m)}(\e)$, respectively, and the natural projections map them onto $\Sad_{\G(\Zp)}(\e)$ and $\Sad^*_{\G(\Zp)}(\e)$.
    \end{enumerate}
\end{theorem}

\begin{proof}
    Over the open Shimura varieties, (a) is \cref{lem:canonical-frobenius-lifts}, and the open immersions of (b) are given by \cref{lem:anticanonical-open-immersion}.
    The square in (b) commutes by the last assertion of that lemma; for $m=0$, this is its first identity for $m=1$.
    To see that the square is Cartesian for $m\ge1$, we compare degrees. The map $\widetilde F$ is finite, as it is so modulo $p^{c-\e}$, and $\widetilde F^{\ad}$ is \'etale, being the composite of a section of $t_h^{\an}$ with $s_h^{\an}$ (\cref{lem:canonical-frobenius-lifts}). By \cref{rem:analytic-fiber-of-overconvergent-canonical-quasi-isogeny}, the preimage under $\widetilde F^{\ad}$ of the $\mu$-ordinary locus is the $\mu$-ordinary locus, where $\widetilde F$ is the base change of $\widetilde\Phi$ (see the proof of \cref{lem:canonical-frobenius-lifts}). Since $\widetilde\Phi$ lifts the $q$-Frobenius endomorphism of a smooth $k$-scheme of dimension $\dim\Sh_{\G(\Zp)}$, it is finite locally free of degree $q^{\dim\Sh_{\G(\Zp)}}$. As each connected component of $\Sad_{\G(\Zp)}(q^{-m}\e)$ contains a $\mu$-ordinary point (\cref{rem:radius-charts}), the left vertical map is therefore finite \'etale of this degree. The natural projection on the right is finite \'etale of degree $[\Gamma_0(p^m):\Gamma_0(p^{m+1})]=p^{\langle2\rho,\nu\rangle}$ (\cref{not:level-structures-at-p}), and $\langle2\rho,\nu\rangle=f\langle2\rho,\mu\rangle=f\dim\Sh_{\G(\Zp)}$. Thus the map from $\Sad_{\G(\Zp)}(q^{-m-1}\e)$ to the fiber product is an open immersion between finite \'etale covers of $\Sad_{\G(\Zp)}(q^{-m}\e)$ of the same degree, whence an isomorphism.

    We now pass to minimal compactifications. By \cref{assump:boundary-codimension}, the Hartogs argument of \cite[Lemma~III.2.10 and proof of Theorem~III.2.15]{torsion} extends $\widetilde F$ uniquely to $\Sformal_{\G(\Zp)}^*(q^{-1}\e)$, proving (a), and extends $j_m$ uniquely to
    \[ j_m^*\colon \Sad_{\G(\Zp)}^*(q^{-m}\e)\longrightarrow \Sad_{\Gamma_0(p^m)}^*. \]
    Over an affinoid of $\Sad_{\G(\Zp)}^*(q^{-m}\e)$, $j_m^*$ is a section of the base change of the map $s_{h^{-m}}$ of minimal compactifications (\cref{rem:p-hecke-correspondences}), which is finite with normal source. The section is finite and generically an open immersion, hence an open and closed immersion.
    By \cite[Lemma~III.2.10]{torsion} again, $\Sad^*_{\G(\Zp)}(q^{-m}\e)$ is covered by affinoids over which any function vanishing on $\Sad_{\G(\Zp)}(q^{-m}\e)$ is zero. Hence $\Sad_{\G(\Zp)}(q^{-m}\e)$ is Zariski dense in $\Sad^*_{\G(\Zp)}(q^{-m}\e)$ for all $m\ge0$, and the squares in (b) remain commutative.

    To see that they remain Cartesian for $m\ge1$, let $\mathcal Y$ be the fiber product. It is open in $\Sad^*_{\Gamma_0(p^{m+1})}$, hence normal, and it is finite over $\Sad^*_{\G(\Zp)}(q^{-m}\e)$, which is normal of the same dimension. Thus every connected component of $\mathcal Y$ maps onto a connected component of $\Sad^*_{\G(\Zp)}(q^{-m}\e)$, and therefore meets the preimage of $\Sad_{\G(\Zp)}(q^{-m}\e)$. This preimage is the fiber product over the open Shimura varieties, so it lies in the image of $\Sad^*_{\G(\Zp)}(q^{-m-1}\e)\to\mathcal Y$. The latter map is an open immersion, and it is finite because $\widetilde F^{\ad}$ is, so its image is a union of connected components of $\mathcal Y$. Hence it is an isomorphism, proving (b).

    For (c), recall that the neighbourhoods of radius $\e$ at level $\Gamma_0(p^m)$ are the preimages of those at level $\G(\Zp)$ under the natural projections. The composites of $j_m$ and $j_m^*$ with the natural projections are $(\widetilde F^m)^{\ad}$ (\cref{lem:anticanonical-open-immersion}), so the images of $j_m$ and $j_m^*$ lie in the neighbourhoods of radius $\e$ at level $\Gamma_0(p^m)$, and they are open by (b). They are closed since the composite
    \[
        \Sad_{\G(\Zp)}^*(q^{-m}\e)\xrightarrow{\sim}
        \Sad_{\Gamma_0(p^m)}^{*,\anti}(\e)
        \lhook\joinrel\longrightarrow \Sad_{\Gamma_0(p^m)}^*(\e)
        \longrightarrow \Sad_{\G(\Zp)}^*(\e)
    \]
    is the finite map $(\widetilde F^m)^{\ad}$, so the inclusion of the image is finite. This map is surjective: its restriction $\Sad_{\G(\Zp)}(q^{-m}\e)\to\Sad_{\G(\Zp)}(\e)$ is finite \'etale of degree $q^{m\dim\Sh_{\G(\Zp)}}$, so its image is a closed analytic subset containing $\Sad_{\G(\Zp)}(\e)$, which is Zariski dense. The open Shimura variety is handled in the same way.
\end{proof}

\begin{remark}[The overconvergent anticanonical tower]\label{rem:overconvergent-anticanonical-tower}
    The \textbf{overconvergent anticanonical tower} is the inverse system on the right side of the following diagram of Cartesian squares:
    \[\begin{tikzcd}
            \vdots \arrow[d] & \vdots \arrow[d]\\
            {\Sad^*_{\G(\Zp)}(q^{-(n+1)}\e)} \arrow[r, "\sim"] \arrow[d, "{(\widetilde{F})^{\mathrm{ad}}}"'] & {\Sad^{*,\anti}_{\Gamma_0(p^{n+1})}(\e)} \arrow[d] \\
            {\Sad^*_{\G(\Zp)}(q^{-n}\e)} \arrow[r, "\sim"] \arrow[d, "{(\widetilde{F})^{\mathrm{ad}}}"'] & {\Sad^{*,\anti}_{\Gamma_0(p^n)}(\e)} \arrow[d] \\
            \vdots \arrow[d] & \vdots \arrow[d] \\
            {\Sad^*_{\G(\Zp)}(\e)} \arrow[r, equal] & {\Sad^{*,\anti}_{\G(\Zp)}(\e)}
        \end{tikzcd}\]
    The vertical maps on the right are the natural projections. The same holds for the open Shimura variety. Thus the tower on the right has an integral model, given by the tower on the left, with transition maps reducing to relative $q$-Frobenii modulo $p^{c-\e}$.
\end{remark}

\subsection{Perfectoid anticanonical neighbourhood}
This subsection closely follows \cite[\S III.2.3]{torsion}.
We show that the inverse limit of the overconvergent anticanonical tower constructed in \cref{rem:overconvergent-anticanonical-tower} is a perfectoid space.

\begin{lemma}[Anticanonical neighbourhoods are affinoid]\label{lem:affinoidness}
    Fix an admissible $\e$. For $m$ sufficiently large, the adic space $\Sad^{*,\anti}_{\Gamma_0(p^m)}(\e)$ is affinoid.
\end{lemma}
\begin{proof}
    By \cref{thm:overconvergent-anticanonical-tower}(b), $\Sad^{*,\anti}_{\Gamma_0(p^m)}(\e) \simeq \Sad^*_{\G(\Zp)}(q^{-m}\e)$.
    Since $\omega^\chi$ is ample on $\mathscr{S}^*_{\G(\Zp)}$, for $m \gg 0$ we can lift $\Ha^{q^m}$ to a global section $\widetilde{\Ha}_{m}$ of $(\omega^\chi)^{\otimes q^m}$ over $\Sformal^*_{\G(\Zp)}$.
    Then $\Sad^*_{\G(\Zp)}(q^{-m}\e)$ is the locus where $|\widetilde{\Ha}_{m}| \ge |p|^\e$, which is affinoid.
\end{proof}

Fix $t \in (\Zpcycl)^\flat$ with $|t| = |p|$ such that $(\Zpcycl)^\flat = \Fp\llbracket t^{1/(p-1)p^\infty}\rrbracket$, as in \cite[\S III.2.3]{torsion}; then $(\O^{\mathrm{cycl}})^\flat = k\llbracket t^{1/(p-1)p^\infty}\rrbracket$.
Let $\Sformal^{\prime *}$ be the $t$-adic completion of $\mathscr{S}^*_{\G(\Zp)} \otimes_{\OO_{E,(v)}} k\llbracket t^{1/(p-1)p^\infty}\rrbracket$ over $k\llbracket t^{1/(p-1)p^\infty}\rrbracket$, and $\Sad^{\prime *}$ its generic fiber.
As in characteristic $0$, let $\Sformal^{\prime *}(\e)$ be the locus where $|\Ha| \ge |t|^\e$.
Taking the inverse limit along relative Frobenius yields a perfect formal scheme $\Sformal^{\prime *}(\e)_{\perf} = \varprojlim_{\Phi} \Sformal^{\prime *}(\e)$ with perfectoid generic fiber $\Sad^{\prime *}_{\perf}(\e)$.

\begin{theorem}[Perfectoid anticanonical neighbourhood]\label{thm:perfectoid-anticanonical-locus}
    Fix an admissible $\e$. There are unique perfectoid spaces $\Sad_{\Gamma_0(p^\infty)}^\anti(\e)$ and $\Sad_{\Gamma_0(p^\infty)}^{*,\anti}(\e)$ over $\O^{\mathrm{cycl}}[1/p]$ such that
    \[ \Sad_{\Gamma_0(p^\infty)}^\anti(\e) \sim \varprojlim_m \Sad_{\Gamma_0(p^m)}^\anti(\e) \quad \text{and} \quad \Sad_{\Gamma_0(p^\infty)}^{*,\anti}(\e) \sim \varprojlim_m \Sad_{\Gamma_0(p^m)}^{*,\anti}(\e). \]
    Moreover, the tilt $\Sad_{\Gamma_0(p^\infty)}^{*,\anti}(\e)^\flat$ identifies naturally with the open subset $\Sad^{\prime *}_{\perf}(\e) \subset \Sad^{\prime *}_{\perf}$ where $|\Ha| \ge |t|^\e$.
    In particular, $\Sad_{\Gamma_0(p^\infty)}^{*,\anti}(\e)$ is affinoid perfectoid, and the boundary
    \[ \mathcal{Z}_{\Gamma_0(p^\infty)}^\anti(\e) \subset \Sad_{\Gamma_0(p^\infty)}^{*,\anti}(\e) \]
    is strongly Zariski closed \cite[Definition~II.2.6]{torsion}.
\end{theorem}
\begin{proof}
    We treat the minimal compactification; the argument for the open Shimura variety is the same.
    By \cref{thm:overconvergent-anticanonical-tower}, the tower $\Sad^{*,\anti}_{\Gamma_0(p^m)}(\e)$ has the formal models $\Sformal^*_{\G(\Zp)}(q^{-m}\e)$, with transition maps reducing to relative $q$-Frobenius modulo $p^{c-\e}$.
    Locally, for compatible $\Spf R_m \subset \Sformal^*_{\G(\Zp)}(q^{-m}\e)$, put $R_\infty = (\varinjlim_m R_m)^\wedge_p$. As in the proof of \cite[Corollary~III.2.19]{torsion}, the $q$-Frobenius induces an isomorphism $R_\infty/p^{(c-\e)/q} \isoto R_\infty/p^{c-\e}$, so $R_\infty$ is perfectoid. This gives $\Sad_{\Gamma_0(p^\infty)}^{*,\anti}(\e)$ (cf.\ \cite[Definition 2.4.1, Proposition 2.4.2, Proposition 2.4.5]{scholze-weinstein}).

    We take $p^{q^{-m}\e}=(t^{q^{-m}\e})^\sharp$ for all $m\ge0$, so that $p^{q^{-m}\e}=(p^{q^{-m-1}\e})^q$, as in \cref{rem:analytic-fiber-of-overconvergent-canonical-quasi-isogeny}. Then the identifications $\Sformal^{\prime *}(q^{-m}\e) / t^{c-\e} = \Sformal^*_{\G(\Zp)}(q^{-m}\e) / p^{c-\e}$ are compatible with the transition maps, which on the left are the relative $q$-Frobenii, by \cref{thm:overconvergent-anticanonical-tower}(a). They therefore pass to the limit, and since $\varprojlim_m\Sformal^{\prime *}(q^{-m}\e)=\Sformal^{\prime *}(\e)_{\perf}$, the perfectoid space $\Sad^{\prime *}_{\perf}(\e)$ is the tilt of $\Sad_{\Gamma_0(p^\infty)}^{*,\anti}(\e)$.
    Since $\Sad^{\prime *}_{\perf}(\e)$ is affinoid with Zariski closed boundary, $\Sad_{\Gamma_0(p^\infty)}^{*,\anti}(\e)$ is affinoid perfectoid with strongly Zariski closed boundary.
\end{proof}

\subsection{Passage to full level}
We now pass to the full level tower at $p$, using the cofinal levels $\Gamma(p^{fm})\subset\Gamma_0(p^m)$ (\cref{not:level-structures-at-p}). For $m \ge 0$, let
\[ \pi_m \colon \Sad_{\Gamma(p^{fm})} \to \Sad_{\Gamma_0(p^m)} \quad \text{and} \quad \pi_m^* \colon \Sad^*_{\Gamma(p^{fm})} \to \Sad^*_{\Gamma_0(p^m)} \]
be the natural projections.

\begin{definition}[Anticanonical loci at level $\Gamma(p^{fm})$]\label{def:anticanonical-loci-full-level}
    Fix an admissible $\e$. For $m\ge0$, we put
    \[
        \Sad_{\Gamma(p^{fm})}^\anti(\e)\colonequals\pi_m^{-1}\bigl(\Sad_{\Gamma_0(p^m)}^\anti(\e)\bigr)
        \qquad\text{and}\qquad
        \Sad^{*,\anti}_{\Gamma(p^{fm})}(\e)\colonequals(\pi_m^*)^{-1}\bigl(\Sad^{*,\anti}_{\Gamma_0(p^m)}(\e)\bigr),
    \]
    and call them the \textbf{anticanonical loci of level $\Gamma(p^{fm})$ and radius $\e$} in the open Shimura variety and in its minimal compactification. Since the anticanonical loci of level $\Gamma_0(p^m)$ are open and closed in the respective neighbourhoods of radius $\e$, the same holds for $\Sad_{\Gamma(p^{fm})}^\anti(\e)$ and $\Sad^{*,\anti}_{\Gamma(p^{fm})}(\e)$.
\end{definition}

To pass to the limit, we use the following result of Hansen and Johansson.

\begin{lemma}[{\cite[Lemma 5.9]{hansen-johansson}}]\label{lem:hansen-johansson-5-9}
    Let $(X_m)_{m\in I} \to (Y_m)_{m\in I}$ be a morphism of cofiltered inverse systems of locally Noetherian adic spaces. Assume that the maps $f_m \colon X_m \to Y_m$ and the transition maps in both inverse systems are finite, and that $Y_\infty \colonequals \varprojlim_m Y_m^\lozenge$ is perfectoid.
    Then $X_\infty \colonequals \varprojlim_m X_m^\lozenge$ is perfectoid, and the morphism $f_\infty \colon X_\infty \to Y_\infty$ is quasicompact. Moreover, if $U \subset Y_\infty$ is an open affinoid perfectoid subset which arises as the preimage of an open affinoid $U_m \subset Y_m$ for some $m$, then $f_\infty^{-1}(U) \subset X_\infty$ is also affinoid perfectoid. Finally, $f_\infty$ is affinoid in the sense of \cite[Theorem 5.8]{hansen-johansson}.
\end{lemma}

Applying this lemma, we obtain the analogue of \cref{thm:perfectoid-anticanonical-locus} at full level:

\begin{theorem}[Perfectoid anticanonical neighbourhood at full level]\label{thm:perfectoid-anticanonical-locus-full-level}
    Fix an admissible $\e$. There are unique perfectoid spaces $\Sad_{\Gamma(p^\infty)}^\anti(\e)$ and $\Sad_{\Gamma(p^\infty)}^{*,\anti}(\e)$ over $\O^{\mathrm{cycl}}[1/p]$ such that
    \[ \Sad_{\Gamma(p^\infty)}^\anti(\e) \sim \varprojlim_m \Sad_{\Gamma(p^{fm})}^\anti(\e) \quad \text{and} \quad \Sad_{\Gamma(p^\infty)}^{*,\anti}(\e) \sim \varprojlim_m \Sad_{\Gamma(p^{fm})}^{*,\anti}(\e) \]
    as diamonds over $\mathrm{Spd}\,\O^{\mathrm{cycl}}[1/p]$.
    Moreover, $\Sad_{\Gamma(p^\infty)}^{*,\anti}(\e)$ is affinoid perfectoid, its boundary $\mathcal{Z}_{\Gamma(p^\infty)}^\anti(\e)$ is strongly Zariski closed, and the natural projection
    \[ f_\infty \colon \Sad_{\Gamma(p^\infty)}^{*,\anti}(\e) \to \Sad_{\Gamma_0(p^\infty)}^{*,\anti}(\e) \]
    is affinoid in the sense of \cite[Theorem 5.8]{hansen-johansson}.
\end{theorem}

\begin{proof}
    We treat the minimal compactification; the statement for the open Shimura variety follows by restriction.
    The natural projections restrict to finite maps
    \[ f_m \colon \Sad^{*,\anti}_{\Gamma(p^{fm})}(\e) \to \Sad^{*,\anti}_{\Gamma_0(p^m)}(\e), \]
    compatible with the finite transition maps of both towers.
    By \cref{thm:perfectoid-anticanonical-locus}, the limit of the targets is the affinoid perfectoid space $\Sad^{*,\anti}_{\Gamma_0(p^\infty)}(\e)$, so \cref{lem:hansen-johansson-5-9} shows that $\Sad^{*,\anti}_{\Gamma(p^\infty)}(\e)$ is perfectoid and $f_\infty$ is affinoid. Moreover, $\Sad^{*,\anti}_{\Gamma_0(p^\infty)}(\e)$ is the preimage of $\Sad^{*,\anti}_{\Gamma_0(p^m)}(\e)$, which is affinoid for $m$ large (\cref{lem:affinoidness}), so $\Sad^{*,\anti}_{\Gamma(p^\infty)}(\e)$ is affinoid perfectoid, again by \cref{lem:hansen-johansson-5-9}.
    The boundary $\mathcal{Z}_{\Gamma(p^\infty)}^\anti(\e)$ is the preimage under $f_\infty$ of $\mathcal{Z}_{\Gamma_0(p^\infty)}^\anti(\e)$, which is strongly Zariski closed by \cref{thm:perfectoid-anticanonical-locus}, so it is strongly Zariski closed as well.
\end{proof}

\subsection{The Hodge--Tate period map}\label{subsec:hodge-tate-period-map}
We construct the Hodge--Tate period maps on the toroidal and minimal towers.
This theory is well known to experts and the author learnt a part of it from \cite[\S 4.4]{boxer-pilloni}.

\begin{setup}
    We do not use \cref{assump:boundary-codimension} in this subsection. The flag variety $\mathscr{F}\!\ell_{\G,\mu}=\G^c/\P^{c,-}_\mu$ is defined over $E_v$. We view all adic spaces and diamonds over a complete algebraically closed extension of $\Qp$. The diamonds below are spatial, since they are attached to quasicompact quasiseparated analytic adic spaces, or are inverse limits of such along quasicompact quasiseparated maps \cite[Lemmas~11.22 and~15.6]{scholze-diamonds}.
\end{setup}

\begin{remark}[The Hodge--Tate filtration]\label{rem:hodge-tate-filtration}
    Let $Y=\Sad_{K,\Sigma}^{\mathrm{tor}}$ be a log-smooth toroidal
    compactification. Recall the canonical $\G^c(\Zp)$-local system
    $\mathbf{Et}_{K,p}$ from \cref{set:shimura}, viewed here on
    $Y_{\mathrm{prok\acute et}}$.
    For $W\in\operatorname{Rep}_{\Qp}(\G^c)$, write
    $\mathcal W_p$ for its associated $\Qp$-local system
    and $\mathcal W_{\dR}$ for the canonical extension of its associated filtered
    vector bundle with connection. The local system is de Rham on the open Shimura
    variety and has unipotent monodromy along the boundary; see
    \cite[(5.2.13) and the paragraph following it]{DLLZ23}.
    There is a comparison isomorphism
    \[
        \mathcal W_p\otimes_{\Qp}\mathcal O\mathbb B_{\dR,\log}
        \simeq
        \mathcal W_{\dR}\otimes_{\mathcal O_Y}\mathcal O\mathbb B_{\dR,\log}
    \]
    respecting the filtrations, connections, and Hecke correspondences
    \cite[Theorems~3.2.12 and~5.3.1]{DLLZ23}.

    On $Y_{\mathrm{prok\acute et}}$ put
    \[
        \mathbb M=\mathcal W_p\otimes_{\Qp}\mathbb B_{\dR}^+,
        \qquad
        \mathbb M_0=
        \bigl(\mathcal W_{\dR}\otimes_{\mathcal O_Y}
        \mathcal O\mathbb B_{\dR,\log}^+\bigr)^{\nabla=0}.
    \]
    These are $\mathbb B_{\dR}^+$-lattices in the common
    $\mathbb B_{\dR}$-module. Fix $\varepsilon=(1,\zeta_p,\zeta_{p^2},\ldots)$
    and put $t=\log[\varepsilon]$. The increasing Hodge--Tate filtration is
    \[
        F_i^{\mathrm{HT}}(\mathcal W_p\otimes\widehat{\mathcal O}_Y)
        =\operatorname{im}\!\left(
        \mathbb M\cap t^{-i}\mathbb M_0
        \longrightarrow\mathbb M/t\mathbb M\right).
    \]
    The graded pieces are locally free and satisfy
    \[
        \operatorname{gr}^{\mathrm{HT}}_i
        (\mathcal W_p\otimes\widehat{\mathcal O}_Y)(i)
        \simeq
        \operatorname{gr}^i\mathcal W_{\dR}
        \otimes_{\mathcal O_Y}\widehat{\mathcal O}_Y;
    \]
    see \cite[Corollaries~3.4.21--3.4.22]{DLLZ23}.

    By the Tannakian formalism, the tensor functor $W\mapsto\mathcal W_{\dR}$
    defines a $\G^c$-torsor over $\mathcal O_Y$, and the Hodge filtration
    gives a $\P_\mu^{c,+}$-reduction $\mathcal P_{\dR}$.
    Similarly, the tensor functor
    $W\mapsto\mathcal W_p\otimes_{\Qp}\widehat{\mathcal O}_Y$
    defines a $\G^c$-torsor on the ringed pro-Kummer \'etale site
    $(Y_{\mathrm{prok\acute et}},\widehat{\mathcal O}_Y)$, and the
    Hodge--Tate filtration gives a $\P_\mu^{c,-}$-reduction
    $\mathcal P_{\mathrm{HT}}$.
    Let $\mathcal M_{\dR}$ and
    $\mathcal M_{\mathrm{HT}}$ be their torsors for the common Levi
    $\mathcal M_\mu^c$.
    For the $\mu$-weight space $W_i$ corresponding to
    $\operatorname{gr}^i\mathcal W_{\dR}$, the comparison isomorphism on graded pieces reads
    \[
        \bigl(\mathcal M_{\mathrm{HT}}\times^{\mathcal M_\mu^c}W_i\bigr)(i)
        \simeq\mathcal M_{\dR}\times^{\mathcal M_\mu^c}W_i.
    \]
    Inflate a character $\chi$ of $\mathcal M_\mu^c$ to both
    parabolics, and put $a_\chi=\langle\chi,\mu\rangle$. Then
    \[
        \bigl(\mathcal P_{\mathrm{HT}}
        \times^{\P_\mu^{c,-}}\AA^1_\chi\bigr)(a_\chi)
        \simeq
        \mathcal P_{\dR}\times^{\P_\mu^{c,+}}\AA^1_\chi.
    \]
    Thus $\mathcal L_{\chi,\mathrm{HT}}
        \simeq\mathcal L_{\chi,\dR}(n_\chi)$ with $n_\chi=-a_\chi$.
\end{remark}

\begin{setup}[Toroidal towers and Hecke equivariance]\label{conv:compatible-toroidal-tower}
    Choose an open subgroup $K_{p,0} \subset \G(\Zp)$ and a cofinal decreasing sequence of open normal subgroups $K_{p,m} \subset K_{p,0}$. Choose a smooth projective $K^p K_{p,0}$-admissible cone decomposition $\Sigma_0$. For any index $m \ge 0$, let $\Sad_{K^p K_{p,m}, \Sigma_m}^{\mathrm{tor}}$ be the normalization of $\Sad_{K^p K_{p,0}, \Sigma_0}^{\mathrm{tor}}$ inside $\Sad_{K^p K_{p,m}}$, equipped with its divisorial log structure. This is the toroidal compactification for the induced cone decomposition $\Sigma_m$, and the transition maps are finite Kummer \'etale and surjective. Put
    \[
        \Sad_{K^p, \Sigma}^{\mathrm{tor},\diamond} \colonequals \varprojlim_m \Sad_{K^p K_{p,m}, \Sigma_m}^{\mathrm{tor},\diamond} \qquad \text{and} \qquad \Sad_{K^p}^{*,\diamond} \colonequals \varprojlim_m \Sad_{K^p K_{p,m}}^{*,\diamond},
    \]
    let $\mathrm{pr} \colon \Sad_{K^p, \Sigma}^{\mathrm{tor},\diamond} \to \Sad_{K^p}^{*,\diamond}$ be the limit of the projections $\mathrm{pr}_m \colon \Sad_{K^p K_{p,m}, \Sigma_m}^{\mathrm{tor},\diamond} \to \Sad_{K^p K_{p,m}}^{*,\diamond}$, and write $\eta_m \colon \Sad_{K^p}^{*,\diamond} \to \Sad_{K^p K_{p,m}}^{*,\diamond}$ for the projections to finite level.

    As usual, $G(\Qp)$-equivariance on the toroidal tower is understood after passing to common refinements of cone decompositions; on the minimal tower it holds on the nose.
\end{setup}

\begin{lemma}\label{lem:toroidal-period-map}
    The Hodge--Tate filtration defines a morphism of spatial diamonds
    \[
        \pi_{\mathrm{HT}}^{\mathrm{tor}}:
        \Sad_{K^p,\Sigma}^{\mathrm{tor},\diamond}
        \longrightarrow\mathscr{F}\!\ell_{\G,\mu}^{\diamond}.
    \]
    It extends the period map on the open Shimura variety and is compatible with level
    changes, refinements of cone decompositions, and Hecke correspondences.
\end{lemma}

\begin{proof}
    This is because the $\G^c$-torsor carrying the Hodge--Tate filtration is trivialized over the infinite-level diamond $\Sad_{K^p,\Sigma}^{\mathrm{tor},\diamond}$.
\end{proof}

\begin{lemma}\label{lem:positive-character-for-minimal}
    There exists a character $\chi \colon \P_\mu^{c,-} \to \Gm$ and an index $m \ge 0$ such that the line bundle $\mathscr{A}_\chi \colonequals \G^c_{E_v} \times^{\P_\mu^{c,-}} \AA^1_\chi$ is very ample on $\mathscr{F}\!\ell_{\G,\mu}$, and the canonical extension $\omega^{\mathrm{tor}}_{\chi,m}$ of the automorphic line bundle at level $K^p K_{p,m}$ descends to an ample line bundle $\omega^*_{\chi,m}$ on the minimal compactification:
    \[
        \omega^{\mathrm{tor}}_{\chi,m} \simeq \mathrm{pr}_m^* \omega^*_{\chi,m}.
    \]
    Moreover, this isomorphism is compatible with change of level.
\end{lemma}

\begin{proof}
    Put $\mathfrak g=\Lie\G^c_{E_v}$ and
    $\mathfrak p^\pm=\Lie\P_\mu^{c,\pm}$. Consider the character
    \[
        \chi_{\mathrm{can}}
        =\det\bigl((\mathfrak g/\mathfrak p^+)^\vee\bigr)
    \]
    of $\mathcal M_\mu^c$, inflated to both parabolics. On the de Rham
    side its automorphic line bundle is the canonical bundle. Its canonical
    extension is
    \[
        \omega^{\mathrm{tor}}_{\chi_{\mathrm{can}},m}
        \simeq
        \det\Omega^1_{\Sad_{K^pK_{p,m},\Sigma_m}^{\mathrm{tor}}}(\log D_m),
    \]
    where $D_m$ is the toroidal boundary. At level $m=0$, it is the
    pullback of an ample line bundle on the minimal compactification by
    \cite[Proposition~3.4(a), (b)]{mumford-proportionality} (over $\CC$,
    hence over the reflex field by flat base change).

    On the Hodge--Tate side, the Killing form
    identifies $(\mathfrak g/\mathfrak p^+)^\vee$ with
    $\mathfrak g/\mathfrak p^-$ as representations of $\mathcal M_\mu^c$, so
    \[
        \mathscr A_{\chi_{\mathrm{can}}}
        \simeq\det T_{\mathscr{F}\!\ell_{\G,\mu}}
        =\omega_{\mathscr{F}\!\ell_{\G,\mu}}^{-1},
    \]
    which is ample. Take $\chi=\chi_{\mathrm{can}}^N$ for $N\gg0$.
    Compatibility with level changes and refinements of cone decompositions holds since
    the transition maps between the toroidal compactifications are log \'etale.
\end{proof}

\begin{lemma}\label{lem:infinite-level-Stein}
    Put $X=\Sad_{K^p}^{*,\diamond}$ and
    $Y=\Sad_{K^p,\Sigma}^{\mathrm{tor},\diamond}$.
    The projection $\mathrm{pr}:Y\to X$ is quasicompact, quasiseparated, and surjective, hence a
    $v$-cover, and on the quasi-pro-\'etale sites
    \[
        \widehat{\mathcal O}_X
        \xrightarrow{\ \sim\ }\mathrm{pr}_*\widehat{\mathcal O}_Y.
    \]
    In particular, let $X_m=\Sad_{K^p K_{p,m}}^*$, let $\mathcal E_m$ be a
    finite locally free $\mathcal O_{X_m}$-module, let $\mathcal L_m$ be a
    line bundle on $X_m$, and put
    \[
        \mathcal E=\eta_m^*\mathcal E_m\otimes\widehat{\mathcal O}_X,
        \qquad
        \mathcal L=\eta_m^*\mathcal L_m\otimes\widehat{\mathcal O}_X(r),
        \qquad r\in\Z.
    \]
    Then pullback gives an isomorphism
    \[
        \operatorname{Hom}_{\widehat{\mathcal O}_X}(\mathcal E,\mathcal L)
        \xrightarrow{\ \sim\ }
        \operatorname{Hom}_{\widehat{\mathcal O}_Y}(\mathrm{pr}^*\mathcal E,\mathrm{pr}^*\mathcal L).
    \]
\end{lemma}

\begin{proof}
    The maps $\mathrm{pr}_n$ are proper birational maps to normal spaces, so they are
    surjective with geometrically connected fibers. Thus $\mathrm{pr}$ is quasicompact,
    quasiseparated and surjective \cite[Lemmas~2.11 and~11.22]{scholze-diamonds},
    hence a $v$-cover \cite[Lemma~12.11]{scholze-diamonds}.

    At finite level, we have almost isomorphisms
    \[
        \mathcal O^+_{X_n}/p^a
        \longrightarrow \mathrm{pr}_{n,*}(\mathcal O^+_{Y_n}/p^a)
    \]
    on the \'etale site for each $a\ge 1$, where
    $Y_n=\Sad_{K^pK_{p,n},\Sigma_n}^{\mathrm{tor}}$. Indeed, $\mathrm{pr}_{n,*}\Fp=\Fp$
    since the fibers of $\mathrm{pr}_n$ are geometrically connected, so the case $a=1$
    is the relative primitive comparison theorem for proper maps of
    varieties \cite[Theorem~3.13]{scholze-survey}, and the general case
    follows by induction on $a$. The argument of
    \cite[\S2.6 and (4.5.2) in the proof of Lemma~4.5.2]{caraiani-scholze-2},
    which only uses that $X$ and $Y$ are inverse limits of spatial diamonds,
    carries this over to the diamonds at infinite level, and by
    \cite[Proposition~16.6]{scholze-diamonds} to the quasi-pro-\'etale sites.
    Taking the limit over $a$ and inverting $p$ gives the
    isomorphism.
    The final assertion is the projection formula for
    $\mathcal E^\vee\otimes\mathcal L$.
\end{proof}

\begin{theorem}[The Hodge--Tate period map]\label{thm:hodge-tate-period-map}
    There exists a $G(\Qp)$-equivariant map of spatial diamonds
    \[
        \pi_{\mathrm{HT}}^{\mathrm{tor}} \colon \Sad_{K^p,\Sigma}^{\mathrm{tor},\diamond} \longrightarrow \mathscr{F}\!\ell_{\G,\mu}^{\diamond}.
    \]
    It factors uniquely through a $G(\Qp)$-equivariant map on the infinite-level minimal compactification:
    \[
        \begin{tikzcd}
            \Sad_{K^p,\Sigma}^{\mathrm{tor},\diamond} \arrow[rr,"\pi_{\mathrm{HT}}^{\mathrm{tor}}"] \arrow[dr,"\mathrm{pr}"'] && \mathscr{F}\!\ell_{\G,\mu}^{\diamond} \\
            & \Sad_{K^p}^{*,\diamond} \arrow[ur,"\pi_{\mathrm{HT}}^*"']
        \end{tikzcd}
    \]
\end{theorem}

\begin{proof}
    The map $\pi_{\mathrm{HT}}^{\mathrm{tor}}$ is that of
    \cref{lem:toroidal-period-map}. Choose $(\chi,m)$ as in
    \cref{lem:positive-character-for-minimal}. The comparison isomorphism
    of \cref{rem:hodge-tate-filtration}, pulled back to infinite level, gives
    \[
        (\pi_{\mathrm{HT}}^{\mathrm{tor}})^*\mathscr A_\chi
        \simeq \mathrm{pr}^*\mathcal L,
        \qquad
        \mathcal L=\eta_m^*\omega^*_{\chi,m}
        \otimes\widehat{\mathcal O}_X(n_\chi),
        \quad X=\Sad_{K^p}^{*,\diamond}.
    \]
    Put $V=\HH^0(\mathscr{F}\!\ell_{\G,\mu},\mathscr A_\chi)$.
    The projective embedding defined by $\mathscr A_\chi$ gives a quotient
    \[
        V\otimes_{E_v}\widehat{\mathcal O}_Y
        \twoheadrightarrow \mathrm{pr}^*\mathcal L,
        \qquad Y=\Sad_{K^p,\Sigma}^{\mathrm{tor},\diamond}.
    \]
    By \cref{lem:infinite-level-Stein}, it is the pullback of a unique map
    $V\otimes\widehat{\mathcal O}_X\to\mathcal L$, which is surjective since
    $\mathrm{pr}$ is.
    Such a quotient defines a morphism $X\to\mathbb P(V)^\diamond$,
    where $\mathbb P(V)$ parametrizes one-dimensional quotients of $V$.
    Its pullback along $\mathrm{pr}$ is the composite of $\pi_{\mathrm{HT}}^{\mathrm{tor}}$
    with the projective embedding, so, as $\mathrm{pr}$ is a $v$-cover, it
    factors through $\mathscr{F}\!\ell_{\G,\mu}^\diamond$.
    Uniqueness follows from $v$-descent, and gives
    $G(\Qp)$-equivariance after passing to common refinements of cone decompositions.
\end{proof}

\subsection{The \texorpdfstring{$\mu$}{mu}-ordinary locus at the boundary}\label{subsec:boundary-ordinary-rational}

In order to spread perfectoidness from the anticanonical neighbourhood to the whole minimal compactification, we need to know which points the Hodge--Tate period map sends to the subset $\mathscr{F}\!\ell^{\mu\text{-}\ord}_{\G,\mu}$ of the flag variety defined in \cref{not:mu-ordinary-flags}.
If the reduction of a point lies in $\mathscr S_{\G(\Zp)}$, this is a question about the aperture coming from the syntomic realization.
In general, however, a point of the toroidal compactification may reduce to the boundary, even if it lies in the open Shimura variety, and then there is no universal aperture to pull back.

\begin{notation}\label{not:mu-ordinary-flags}
    Let $\P^{c,-}_\nu=\P^{c,+}_{-\nu}\subset\G^c$ be the parabolic subgroup attached to $-\nu$; it is defined over $\Zp$ and contained in $\P^{c,-}_\mu$.
    We write $\mathscr{F}\!\ell^{\mu\text{-}\ord}_{\G,\mu}\subset\mathscr{F}\!\ell_{\G,\mu}(C)$ for the image of $(\G^c/\P^{c,-}_\nu)(\Qp)$ under the projection $\G^c/\P^{c,-}_\nu\to\G^c/\P^{c,-}_\mu$.
    It is a single compact $\G^c(\Qp)$-orbit of $E_v$-rational points. When $f=1$, it is $\mathscr{F}\!\ell_{\G,\mu}(\Qp)$.
\end{notation}

\begin{notation}\label{not:boundary-comparison}
    Maintain \cref{assump:boundary-codimension}.
    We fix a smooth toroidal compactification $\mathscr S^{\mathrm{tor}}_{\G(\Zp),\Sigma}$ of $\mathscr S_{\G(\Zp)}$ whose boundary $D$ is a relative normal crossings divisor (this may require enlarging $p$ and refining the cone decomposition), and we write
    \[
        \mathrm{pr}_\Sigma\colon\mathscr S^{\mathrm{tor}}_{\G(\Zp),\Sigma}
        \longrightarrow\mathscr S^*_{\G(\Zp)}
    \]
    for the map to the minimal compactification.
    We let the tower of \cref{conv:compatible-toroidal-tower} start at its generic fiber.
    Let $x$ be a $(C,\OO_C)$-point of $\Sad_{K^p,\Sigma}^{\mathrm{tor},\diamond}$, where $C/\Qp$ is complete and algebraically closed with residue field $\kappa_C$.
    By properness, the image of $x$ at level $\G(\Zp)$ extends to an $\OO_C$-point $x^\sharp$ of $\mathscr S^{\mathrm{tor}}_{\G(\Zp),\Sigma}$, and we write $\bar x$ for the reduction of $x^\sharp$.
    We also fix compatible log geometric points above the images of $x$ at finite level, at which we take fibers of Kummer \'etale local systems.
\end{notation}

\begin{proposition}\label{prop:boundary-ordinary-rational}
    For sufficiently large $p$, we have
    \[
        \pi^{\mathrm{tor}}_{\mathrm{HT}}(x)\in\mathscr{F}\!\ell^{\mu\text{-}\ord}_{\G,\mu}
        \quad\Longleftrightarrow\quad
        (\mathrm{pr}_\Sigma^*\Ha)(\bar x)\ne0.
    \]
\end{proposition}

The idea of the proof is to attach an aperture $Q_x$ over $\OO_C$ to $x$ even when $\bar x$ lies on the boundary.
By \cite[Theorem~7.1]{pste}, the canonical local system is log-crystalline up to a Tate twist for $p$ large, and $Q_x$ is obtained by evaluating the corresponding Fontaine--Laffaille module at $x$.
We will show that $Q_x$ is $\mu$-ordinary exactly when $(\mathrm{pr}_\Sigma^*\Ha)(\bar x)\neq0$, and that its \'etale realization, with its Hodge--Tate filtration, is the fiber of the canonical local system at $x$.
Since an aperture over $\OO_C$ is $\mu$-ordinary if and only if its Hodge--Tate flag lies in $\mathscr{F}\!\ell^{\mu\text{-}\ord}_{\G,\mu}$ (\cref{lem:ordinary-aperture-rational-flag}), this will prove the proposition.

\begin{recollection}[Logarithmic Fontaine--Laffaille modules]\label{rem:log-fl}
    Let us recall the logarithmic version of Fontaine--Laffaille theory, which is due to Faltings \cite{faltings-crystalline-cohomology}; we follow the presentation of \cite[\S2.1]{liu-yang-zuo-log}.
    Let $k$ be a perfect field of characteristic $p>2$, and let $\mf X$ be a smooth $p$-adic formal scheme over $W(k)$ with a relative normal crossings divisor $D$.
    A \textbf{logarithmic Fontaine--Laffaille module} on $(\mf X,D)$ is a finite locally free $\OO_{\mf X}$-module $M$ together with a locally split decreasing filtration $\Fil^\bullet M$, an integrable connection with logarithmic poles along $D$ satisfying Griffiths transversality, and a Frobenius structure.
    The filtration has to be concentrated in degrees $[a,b]$ with $b-a\le p-2$.
    The Frobenius structure is defined locally.
    On an affine open $\Spf R$ admitting a Frobenius lift $\varphi$ that preserves $D$, it is a horizontal isomorphism $F_\varphi\colon\varphi^*M[1/p]\isoto M[1/p]$ satisfying
    \begin{equation}\label{eq:fl-divisibility}
        F_\varphi(\varphi^*\Fil^iM)\subset p^iM,
        \qquad
        \sum_i p^{-i}F_\varphi(\varphi^*\Fil^iM)=M.
    \end{equation}
    In other words, $F_\varphi$ maps $\varphi^*\widetilde M$ isomorphically onto $M$, where $\widetilde M=\sum_i p^{-i}\Fil^iM$.
    As usual, the maps $F_\varphi$ for different Frobenius lifts are related by Taylor's formula; see \cite[Theorem~2.3]{liu-yang-zuo-log} in the log setting.

    Faltings works with filtrations concentrated in $[0,p-2]$.
    The local systems we are interested in are only log-crystalline up to a Tate twist, so we also allow negative filtration indices, in which case the first condition in \eqref{eq:fl-divisibility} is to be read in $M[1/p]$.
    To apply Faltings's results, one twists the filtration into $[0,p-2]$ and twists back afterwards.
\end{recollection}

\begin{construction}[The Fontaine--Laffaille module of the canonical local system]\label{cons:integral-log-input}
    Fix a faithful representation $V$ of $G^c$ over $\QQ$, together with finitely many tensors $s_\alpha\in V^\otimes$ whose stabilizer is $G^c$.
    For all but finitely many $p$ there is a $\Zp$-lattice $\Lambda\subset V_{\Qp}$ such that the $s_\alpha$ lie in $\Lambda^\otimes$ and $\G^c\subset\GL(\Lambda)$ is their stabilizer.
    Let $L$ be the $\Zp$-local system obtained from $\mathbf{Et}_{K,p}$ and $\Lambda$, which we regard as a Kummer \'etale local system on the generic fiber of the toroidal compactification.
    By \cite[Theorem~7.1 and Remark~2.2]{pste}, after enlarging $p$ the local system $L$ is log-crystalline up to a Tate twist.
    Allowing negative filtration indices as above, we therefore get a Fontaine--Laffaille module $M$ on the $p$-adic completion of $\mathscr S^{\mathrm{tor}}_{\G(\Zp),\Sigma}$ corresponding to $L$.
    Rationally, the filtered bundle with connection underlying $M$ is the canonical extension of the filtered flat bundle attached to $V$; see \cite[Theorem~2.9]{pste}, \cite[Theorem~5.3.1]{DLLZ23} and \cite[proof of Theorem~D]{my}.
    We also take $p$ large enough for the tensor constructions involving the $s_\alpha$ to stay in the Fontaine--Laffaille range, and we allow ourselves to replace $\Zp$ by a finite unramified extension $W(k)$.
    Since the toroidal compactification is proper, $M$ and its filtration algebraize by formal GAGA.

    Next we put a $\G^c$-structure on $M$.
    Let $\mathscr F$ be the $\GL(\Lambda)$-torsor of frames of $M$, and let
    \[
        U=\mathscr S_{\G(\Zp)}\cup\bigl(\mathscr S^{\mathrm{tor}}_{\G(\Zp),\Sigma}\otimes\Qp\bigr).
    \]
    Over $\mathscr S_{\G(\Zp)}$, the full faithfulness of the Fontaine--Laffaille functor identifies $M$ with the crystalline realization \cite[Remark~2.5.3 and Construction~3.7.2]{my} of the universal aperture, and this provides a reduction of $\mathscr F$ to $\G^c$ there.
    Over the generic fiber, the canonical extension provides another one.
    Both of them are cut out by the tensors of $M$ corresponding to the $s_\alpha$, and so they glue to a section of $\mathscr F/\G^c$ over $U$.
    The complement of $U$ is the special fiber of $D$, which has codimension $2$ in the regular scheme $\mathscr S^{\mathrm{tor}}_{\G(\Zp),\Sigma}$, and $\GL(\Lambda)/\G^c$ is affine.
    By Hartogs's lemma, the section therefore extends uniquely to the whole toroidal compactification.
    That the Hodge filtration, the connection and the divided Frobenius respect this $\G^c$-structure can be checked over $U$, where it holds by construction.

    In this way we obtain a $\G^c$-torsor $\mathscr T$ with a connection with log poles along $D$ and a Hodge reduction $\mathscr T^-$ to $\P^{c,+}_\mu=\P^{c,-}_{-\mu}$.
    In terms of representations, its Frobenius structure is given by the isomorphism
    \begin{equation}\label{eq:strong}
        \varphi^*\Bigl(\sum_i p^{-i}\Fil^iM\Bigr)\isoto M
    \end{equation}
    which expresses strong divisibility as in \cite[Remarks~3.2.14 and~3.7.6]{my}.
\end{construction}

\begin{construction}[The aperture attached to $x$]\label{cons:boundary-aperture}
    To define $Q_x$, we restrict $\mathscr T$ to a chart around $\bar x$ and pass to the perfection of its special fiber, where \eqref{eq:strong} defines an aperture.
    We then lift this aperture to the Witt vectors and pull it back along $x$.

    Choose an affine \'etale neighbourhood $\Spf R$ of $\bar x$ in the $p$-adic completion of $\mathscr S^{\mathrm{tor}}_{\G(\Zp),\Sigma}$, together with an \'etale map
    \[
        W(k)[t_1,\ldots,t_r,t_{r+1}^{\pm1},\ldots,t_d^{\pm1}]^\wedge_p\longrightarrow R
    \]
    under which $D=V(t_1\cdots t_r)$.
    By Hensel's lemma, $x^\sharp$ lifts uniquely to $\Spf R$, and we still write $x^\sharp\colon R\to\OO_C$ for the lift.
    We use the Frobenius lift $\varphi_R$ with $\varphi_R(t_i)=t_i^p$, and put
    \[
        S=(R/pR)^{\mathrm{perf}},\qquad
        A=\Bigl(\varinjlim_{\varphi_R}R\Bigr)^\wedge_p=W(S).
    \]
    Pulling back \eqref{eq:strong} to $A$ gives a window over the Witt frame of $S$ in the sense of \cite[Definition~5.5.3]{gm} (see also \cite[Example~5.4.8 and Remark~5.4.19]{gm}).
    Since $-\mu$ is minuscule, this window comes from an aperture $Q_0$ over $S$ by \cite[Remark~9.1.3 and Lemma~9.2.3]{gm}.
    The crystalline realization of $Q_0$ on $A$ is $\mathscr T_A$, and its Hodge reduction is $\mathscr T^-_S$; see \cite[Remarks~3.7.4 and~3.7.5]{my}.

    Now $\mathscr T^-_A$ lifts the Hodge reduction of $Q_0$ to $A$, and as $p>2$, the divided powers on $pA/p^mA$ are nilpotent.
    The Grothendieck--Messing theorem \cite[Theorem~9.3.2]{gm} therefore lifts $Q_0$ to an aperture over each $A/p^mA$ with Hodge reduction $\mathscr T^-_A$.
    Taking the limit over $m$ (and over the truncation level), we get an aperture
    \[
        Q_A\in\BT_\infty^{\G^c,-\mu}(A)
    \]
    lifting $Q_0$.

    It remains to pull $Q_A$ back to $\OO_C$.
    The log geometric point fixed in \cref{not:boundary-comparison} provides compatible $p$-power roots of the $x^\sharp(t_i)$, that is, elements $t_i^\flat\in\OO_C^\flat$ with $(t_i^\flat)^\sharp=x^\sharp(t_i)$.
    Of course, $t_i^\flat=0$ whenever $x^\sharp(t_i)=0$.
    Since the $t_i$ are \'etale coordinates on $R$, there is a unique map $\beta\colon R\to\Ainf(\OO_C)$ with $\beta(t_i)=[t_i^\flat]$ and $\theta\circ\beta=x^\sharp$, and it commutes with Frobenius.
    Since Frobenius is bijective on $\Ainf(\OO_C)$, the map $\beta$ extends to $A$, and we define
    \[
        Q_x=(\theta\circ\beta)^*Q_A\in\BT_\infty^{\G^c,-\mu}(\OO_C).
    \]
\end{construction}

\begin{lemma}\label{lem:boundary-crystalline-realization}
    Let $D_x=M\otimes_{R,\beta}A_{\cris}$, where $A_{\cris}=A_{\cris}(\OO_C)$.
    Then $D_x$, with the Frobenius induced by \eqref{eq:strong}, is the crystalline realization of $Q_x$ in the representation $\Lambda$, and the Hodge reduction of $Q_x$ is the pullback of $\mathscr T^-$ along $x^\sharp$.
    Moreover, $Q_x$ is $\mu$-ordinary if and only if $(\mathrm{pr}_\Sigma^*\Ha)(\bar x)\ne0$.
\end{lemma}

\begin{proof}
    Modulo $p$, the aperture $Q_x$ is the pullback of $Q_0$ along $S\to\OO_C/p$.
    Since the crystalline realization is a crystal, the first claim follows by evaluating it on the morphism of divided power thickenings
    \[\begin{tikzcd}
            A \arrow[r, "\beta"] \arrow[d] & A_{\cris} \arrow[d] \\
            S \arrow[r] & \OO_C/p
        \end{tikzcd}\]
    (see \cite[Lemma~6.8.1 and Remarks~6.8.2 and~6.9.6]{gm}).
    The claim about the Hodge reduction is clear from the construction of $Q_A$.

    For the last claim, we use the window over the frame $(R,pR)$ defined by $\mathscr T|_{\Spf R}$ and the Frobenius lift $\varphi_R$.
    By \cref{rem:hasse-invariant-of-windows-over-frames}, it has a Hasse invariant, which is a section over $R/pR$ of the line bundle $\omega^{\mathrm{tor}}_\chi$ attached to $\mathscr T^-$ and the weight $\chi$ of $\Ha$.
    We want to compare it with $\mathrm{pr}_\Sigma^*\Ha$.
    Over $\mathscr S_{\G(\Zp)}$, the syntomic realization identifies $\omega^{\mathrm{tor}}_\chi$ with $\mathrm{pr}_\Sigma^*\omega^\chi$.
    Over the generic fiber, the two line bundles agree because $\chi$ is a multiple of $\chi_{\mathrm{can}}$, so that the canonical extension of the automorphic line bundle is pulled back from the minimal compactification (\cref{rem:automorphic-vector-bundles}).
    These two identifications agree on the overlap, and the resulting isomorphism over $U$ extends to the whole toroidal compactification by Hartogs's lemma.
    The two Hasse invariants agree over the special fiber of $\mathscr S_{\G(\Zp)}$, which is dense in the smooth special fiber of the toroidal compactification, and hence they agree everywhere.
    Finally, since $Q_0$ is the base change of our window along $R\to A$, the $\G^c$-zip of $Q_x\otimes\kappa_C$ is the fiber at $\bar x$ of the $\G^c$-zip of the window, and the last claim follows.
\end{proof}

Before comparing $Q_x$ with the period map, we should say what we mean by the Hodge--Tate flag of an aperture $Q$ over $\OO_C$.
Let $T=T_{\et}(Q)$.
In any representation, the Breuil--Kisin--Fargues module of $Q$ determines a $B_{\dR}^+$-lattice $\Xi(Q)$ in $T\otimes_{\Zp}B_{\dR}$ by \cite[Theorem~4.28]{bms-integral}.
The formula of \cref{rem:hodge-tate-filtration}, applied to the pair $(T\otimes_{\Zp}B_{\dR}^+,\Xi(Q))$, gives a filtration of $T\otimes_{\Zp}C$.
Once $T$ is trivialized, this filtration is a point of $\mathscr{F}\!\ell_{\G,\mu}(C)$, the \textbf{Hodge--Tate flag} of $Q$.

To compare $T_{\et}(Q_x)$ with the fiber of the canonical local system at $x$, we compare both with the crystalline realization $D_x$ of \cref{lem:boundary-crystalline-realization}, working in the representation $\Lambda$; this is enough, as all the comparison maps below are compatible with tensors.
Let $L_x$ be the fiber of $L$ at the chosen log geometric point, and let $T=T_{\et}(Q_x)$.
Inside $D_x\otimes_{A_{\cris}}B_{\dR}$ we have the two lattices
\[
    \Xi_x=D_x\otimes_{A_{\cris}}B_{\dR}^+
    \qquad\text{and}\qquad
    \Xi_x'=\sum_i\Fil^iM\otimes_{R,\beta}t^{-i}B_{\dR}^+,
\]
the second being the modification of the first along the Hodge filtration.

\begin{lemma}\label{lem:boundary-faltings-comparison}
    Faltings's comparison isomorphism induces an isomorphism
    \[
        c_{\log}\colon D_x\otimes_{A_{\cris}}B_{\cris}
        \isoto L_x\otimes_{\Zp}B_{\cris},
    \]
    compatible with Frobenius and filtrations, which maps $\Xi'_x$ onto $L_x\otimes_{\Zp}B_{\dR}^+$ and $\Xi_x$ onto $\mathbb M_0|_x$.
\end{lemma}

\begin{proof}
    Let $\overline R_{\log}$ be the normalization of $R$ in a maximal \'etale extension of $R[1/(pt_1\cdots t_r)]$.
    Our log geometric point defines a map $\overline R_{\log}\to\OO_C$ that is compatible with the chosen roots of the coordinates.
    Faltings's ring $A_{\cris,\log}(R)$ is built out of $\overline R_{\log}$ functorially, using the inverse limit along Frobenius, Witt vectors, and a completed divided power envelope \cite[\S2.3.1 and proof of Theorem~2.9]{pste}.
    We therefore get a filtered map
    \begin{equation}\label{eq:evaluation}
        A_{\cris,\log}(R)\longrightarrow A_{\cris}
    \end{equation}
    compatible with Frobenius, which sends $\beta_{\log}$ to $\beta$ and the element $t$ of $A_{\cris,\log}(R)$ to $t$.
    Faltings's comparison \cite[proof of Theorem~2.9]{pste} is a map
    \[
        \Psi\colon M\otimes_{R,\beta_{\log}}A_{\cris,\log}(R)
        \longrightarrow L\otimes_{\Zp}A_{\cris,\log}(R)
    \]
    which becomes an isomorphism once $t$ is inverted.
    Specializing along \eqref{eq:evaluation}, we get an isomorphism
    \[
        c_{\log}\colon D_x\otimes_{A_{\cris}}B_{\cris}
        \isoto L_x\otimes_{\Zp}B_{\cris}
    \]
    compatible with Frobenius and filtrations.
    In particular, $c_{\log}$ maps $\Xi'_x=\Fil^0(D_x\otimes_{A_{\cris}}B_{\dR})$ onto $L_x\otimes_{\Zp}B_{\dR}^+$.

    It remains to check that $c_{\log}(\Xi_x)=\mathbb M_0|_x$.
    On the pro-Kummer \'etale cover obtained by adjoining all roots of the $t_i$, we also write $\beta_{\log}$ for the map $R\to\mathbb B^+_{\dR}$.
    According to the proof of \cite[Theorem~2.9]{pste}, the de Rham comparison isomorphism is obtained from $\Psi$ by means of Tsuji's explicit formula, which identifies $M\otimes_R\mathcal O\mathbb B^+_{\dR,\log}$ with $M\otimes_{R,\beta_{\log}}\mathcal O\mathbb B^+_{\dR,\log}$, on which the connection acts only through $\mathcal O\mathbb B^+_{\dR,\log}$.
    Locally, $\mathcal O\mathbb B^+_{\dR,\log}$ is a ring of formal power series over $\mathbb B^+_{\dR}$ in the variables $e_i-1$, where $t_i=[t_i^\flat]e_i$ \cite[Proposition~2.3.15]{DLLZ23}.
    By the Poincar\'e lemma \cite[Corollary~2.4.2]{DLLZ23}, a horizontal section is therefore determined by its value at $e_i=1$, and taking horizontal sections and then the fiber at $x$ leaves us with $M\otimes_{R,\beta}B_{\dR}^+=\Xi_x$.
    This also works on the boundary: if $t_i(x)=0$, then $t_i^\flat=0$, and the relation $t_i=[t_i^\flat]e_i$ puts no constraint on $e_i$ at $x$ (see the discussion before \cite[(2.3.14)]{DLLZ23}).
\end{proof}

\begin{lemma}\label{lem:boundary-aperture-comparison}
    There is a Frobenius-equivariant isomorphism
    \[
        c_{\mathrm{ap}}\colon D_x\otimes_{A_{\cris}}B_{\cris}\isoto T\otimes_{\Zp}B_{\cris}
    \]
    which maps $\Xi'_x$ onto $T\otimes_{\Zp}B_{\dR}^+$. Moreover, $\Xi_x=\Xi(Q_x)$.
\end{lemma}

\begin{proof}
    Let $\Ainf=\Ainf(\OO_C)$, and let $\xi$ be a generator of $\ker\theta$.
    By \cref{prop:apertures-over-perfectoid-rings,rem:alternate-description-via-modifications}, the aperture $Q_x$ corresponds, in the representation $\Lambda$, to a finite free $\Ainf$-module $H$ with an isomorphism $m\colon\varphi^*H[1/\xi]\isoto H[1/\xi]$.
    If $\Fil^\bullet H$ is the filtration attached to a lift of the Hodge reduction of $Q_x$ along $\theta\circ\varphi\colon\Ainf\to\OO_C$, then $m$ restricts to an isomorphism
    \[
        \alpha\colon\varphi^*H'\isoto H,
        \qquad
        H'=\sum_i \varphi^{-1}(\xi)^{-i}\Fil^iH;
    \]
    see \cite[Remark~6.11.5 and Lemmas~6.11.6 and~9.2.3]{gm} and \cite[Remark~3.2.14]{my}.
    The crystalline realization is then $D_x=\varphi^*H\otimes_{\Ainf}A_{\cris}$, and $\varphi^*H$ is the Breuil--Kisin--Fargues module of $Q_x$ in the normalization of \cite{bms-integral}.
    In particular, $\Xi_x=\Xi(Q_x)$.

    Let $\eta=[\varepsilon]-1$.
    By \cite[Lemma~4.26]{bms-integral}, we have a Frobenius-equivariant isomorphism
    \[
        c_1\colon(\varphi^*H)[1/\eta]\isoto T\otimes_{\Zp}\Ainf[1/\eta],
    \]
    and pulling it back along $\varphi^{-1}$ gives
    \[
        c_2\colon H[1/\varphi^{-1}(\eta)]\isoto T\otimes_{\Zp}\Ainf[1/\varphi^{-1}(\eta)].
    \]
    Let $c_{\mathrm{ap}}\colon D_x\otimes_{A_{\cris}}B_{\cris}\isoto T\otimes_{\Zp}B_{\cris}$ be the isomorphism induced by $c_1$.
    As $\theta(\varphi^{-1}(\eta))=\zeta_p-1$ is nonzero, $\varphi^{-1}(\eta)$ is invertible in $B_{\dR}^+$, and $c_2$ identifies $H\otimes_{\Ainf}B_{\dR}^+$ with $T\otimes_{\Zp}B_{\dR}^+$.
    On the other hand, unwinding the Frobenius equivariance of $c_1$ shows that $c_1=c_2\circ m$.
    Putting these together, and using that $m(\varphi^*H')=H$, we find
    \[
        c_{\mathrm{ap}}\bigl(\varphi^*H'\otimes_{\Ainf}B_{\dR}^+\bigr)
        =T\otimes_{\Zp}B_{\dR}^+.
    \]
    Finally, $\varphi^*H'\otimes_{\Ainf}B_{\dR}^+$ is nothing but $\Xi'_x$.
    Indeed, since $\xi$ and $t$ generate the same ideal of $B_{\dR}^+$, each lattice is a modification of $\Xi_x$ along a lift of the same Hodge reduction (\cref{lem:boundary-crystalline-realization}), and since $-\mu$ is minuscule, such a modification depends only on the reduction modulo $t$ \cite[Remark~3.2.14]{my}.
\end{proof}

\begin{lemma}\label{lem:boundary-period-comparison}
    There is an isomorphism between $T_{\et}(Q_x)[1/p]$ and the fiber at $x$ of the canonical local system with $\Qp$-coefficients, compatible with tensors and with Hodge--Tate filtrations.
\end{lemma}

\begin{proof}
    By \cref{lem:boundary-faltings-comparison,lem:boundary-aperture-comparison}, $c_{\log}\circ c_{\mathrm{ap}}^{-1}$ maps $T\otimes_{\Zp}B_{\dR}^+$ onto $L_x\otimes_{\Zp}B_{\dR}^+$.
    Since it also commutes with Frobenius, the matrices of it and of its inverse have entries in $B_{\cris}^{\varphi=1}\cap B_{\dR}^+=\Qp$.
    This gives an isomorphism $T[1/p]\simeq L_x[1/p]$, and since it carries $\Xi_x$ to $\mathbb M_0|_x$, it identifies the two Hodge--Tate filtrations.
\end{proof}

\begin{lemma}\label{lem:ordinary-aperture-rational-flag}
    Let $Q$ be a $(\G^c,-\mu)$-aperture over $\OO_C$, and trivialize its \'etale realization.
    Then the Hodge--Tate flag of $Q$ lies in $\mathscr{F}\!\ell^{\mu\text{-}\ord}_{\G,\mu}$ if and only if $Q$ is $\mu$-ordinary.
\end{lemma}

\begin{proof}
    Suppose first that $Q$ is $\mu$-ordinary.
    By \cref{prop:mu-ordinary-apertures-parabolic}, $Q$ then has a canonical reduction to $\P^{c,+}_{-\nu}=\P^{c,-}_\nu$, and the \'etale realization of this reduction is a point of $(\G^c/\P^{c,-}_\nu)(\Qp)$.
    The window $(H,m)$ of $Q$ and the isomorphisms $c_1=c_2\circ m$ in the proof of \cref{lem:boundary-aperture-comparison}, formed for $Q$, are compatible with this reduction.
    Therefore, in trivializations adapted to it, we obtain $m\in\P^{c,-}_\nu(\Ainf)\,\mu(\xi)\,\P^{c,-}_\nu(\Ainf)$ and $c_2\in\P^{c,-}_\nu(B_{\dR}^+)$, and thus $\Xi(Q)=b\,\mu(\xi)\bigl(T_{\et}(Q)\otimes_{\Zp}B_{\dR}^+\bigr)$ for some $b\in\P^{c,-}_\nu(B_{\dR}^+)$.
    As $\P^{c,-}_\nu\subset\P^{c,-}_\mu$, the element $b$ respects the increasing filtration on $T_{\et}(Q)\otimes_{\Zp}B_{\dR}^+$ given by $\mu$-weights, and so the Hodge--Tate filtration is the reduction of this filtration modulo $\xi$.
    The Hodge--Tate flag of $Q$ is therefore the image of this point in $\mathscr{F}\!\ell_{\G,\mu}$.

    Conversely, suppose that the Hodge--Tate flag of $Q$ lies in $\mathscr{F}\!\ell^{\mu\text{-}\ord}_{\G,\mu}$.
    As $\G^c(\Zp)$ acts transitively on $(\G^c/\P^{c,-}_\nu)(\Qp)$ (Iwasawa decomposition), we may change the trivialization so that the Hodge--Tate flag of $Q$ is the base point of $\G^c/\P^{c,-}_\mu$.
    Let $Q_1$ be any $\mu$-ordinary aperture over $\OO_C$, for instance the one attached by \cref{prop:apertures-over-perfectoid-rings} to the window $m=\mu(\xi)$ on the trivial torsor, whose $\G^c$-zip lies in the $\mu$-ordinary stratum.
    By the first part and the same change of trivialization, we may assume that the Hodge--Tate flag of $Q_1$ is the base point as well.
    Because the relative position of $T_{\et}(Q)\otimes_{\Zp}B_{\dR}^+$ and $\Xi(Q)$ is minuscule, the Hodge--Tate flag determines $\Xi(Q)$.
    Thus, in every representation, $Q$ and $Q_1$ give the same pair $(T,\Xi)$ in Fargues's classification \cite[Theorem~4.28]{bms-integral}, and so their Breuil--Kisin--Fargues modules are isomorphic, compatibly with tensors.
    Since $-\mu$ is minuscule, the window of an aperture over $\OO_C$ is determined by its Breuil--Kisin--Fargues module with tensors (\cref{rem:alternate-description-via-modifications}), so \cref{prop:apertures-over-perfectoid-rings} gives $Q\simeq Q_1$.
    In particular, $Q$ is $\mu$-ordinary.
\end{proof}

\begin{proof}[Proof of \cref{prop:boundary-ordinary-rational}]
    By \cref{lem:boundary-period-comparison}, the Hodge--Tate flag of $Q_x$ and $\pi^{\mathrm{tor}}_{\mathrm{HT}}(x)$ differ by an element of $\G^c(\Qp)$, so one of them lies in $\mathscr{F}\!\ell^{\mu\text{-}\ord}_{\G,\mu}$ if and only if the other one does, as this set is $\G^c(\Qp)$-stable.
    We conclude by \cref{lem:ordinary-aperture-rational-flag,lem:boundary-crystalline-realization}.
\end{proof}

\subsection{Perfectoidness of the minimal compactification}
Starting from the anticanonical neighbourhood of radius $\e$, and using the $G(\Qp)$-equivariance of the Hodge--Tate period map, we now show that the whole
minimal compactification at infinite level is perfectoid. Maintain
\cref{assump:boundary-codimension}.

\begin{notation}
    Since the principal congruence subgroups are cofinal among the open subgroups
    of $\G(\Zp)$, we also write
    \[
        \Sad_{\Gamma(p^\infty)}^{*,\diamond}
        =
        \Sad_{K^p}^{*,\diamond}.
    \]
    For $\e\in\frac1{p-1}\ZZ[1/p]$ with $0\le\e<1$, define $\Sad_{\Gamma(p^\infty)}^*(\e)$ to be the inverse image in this diamond of $\Sad_{\G(\Zp)}^*(\e)$; for $\e=0$, this is the inverse image of the $\mu$-ordinary locus at hyperspecial level.
\end{notation}

\begin{lemma}
    \label{lem:mu-ordinary-preimage}
    The preimage of
    $\mathscr{F}\!\ell^{\mu\text{-}\ord}_{\G,\mu} \subset|\mathscr{F}\!\ell_{\G,\mu}^\diamond|$
    under $|\pi_{\mathrm{HT}}^*|$ is the closure of
    $\Sad_{\Gamma(p^\infty)}^*(0)$.
\end{lemma}

\begin{proof}
    Put $X=|\Sad_{\Gamma(p^\infty)}^{*,\diamond}|$ and
    $V=|\Sad_{\Gamma(p^\infty)}^*(0)|$.
    Since $V$ is a quasicompact open subset of the spectral space $X$, its closure consists
    of the specializations of its points.
    Thus if $y\in X$ is represented by $\Spa(C,C^+)$, and $\widetilde y$ is its rank-one
    generalization $\Spa(C,\OO_C)$, then $y\in\overline V$ if and only if $\widetilde y\in V$.
    The two points have the same image in $\mathscr{F}\!\ell_{\G,\mu}(C)$; compare \cite[Lemma~III.3.6]{torsion}.

    By \cref{lem:infinite-level-Stein}, after extending $C$ we may lift
    $\widetilde y$ to a rank-one geometric point $x$ of the toroidal
    tower, and \cref{prop:boundary-ordinary-rational} gives
    \[
        \pi_{\mathrm{HT}}^*(\widetilde y) \in\mathscr{F}\!\ell^{\mu\text{-}\ord}_{\G,\mu}
        \quad\Longleftrightarrow\quad
        (\mathrm{pr}_\Sigma^*\Ha)(\bar x)\ne0
        \quad\Longleftrightarrow\quad\widetilde y\in V.
    \]
\end{proof}

\begin{lemma} \label{lem:mu-ordinary-neighborhood}
    Fix $\e\in\frac1{p-1}\ZZ[1/p]$ with $0 < \e < 1$. There is a quasicompact open subset $U \subset \mathscr{F}\!\ell_{\G, \mu}^\diamond$ containing $\mathscr{F}\!\ell^{\mu\text{-}\ord}_{\G,\mu}$ such that
    \[ |\pi_{\mathrm{HT}}^*|^{-1}(U) \subset |\Sad^{*}_{\Gamma(p^\infty)}(\e)|. \]
\end{lemma}

\begin{proof}
    Write $X=|\Sad_{K^p}^{*,\diamond}|$,
    $X(\e)=|\Sad_{\Gamma(p^\infty)}^*(\e)|$, and
    $Z=\mathscr{F}\!\ell^{\mu\text{-}\ord}_{\G,\mu}$.
    By \cref{lem:mu-ordinary-preimage} and its proof, the inverse image of $Z$ is
    the closure of $\Sad^*_{\Gamma(p^\infty)}(0)$, which lies in $X(\e)$: if $|\Ha|=1$ at the rank-one generalization, then
    $|\Ha|\ge|p|^\e$ at every specialization.

    As $Z$ is compact and consists of rank-one points, it is
    the intersection of its quasicompact open neighbourhoods in
    $|\mathscr{F}\!\ell_{\G,\mu}^\diamond|$. Their inverse images under
    the spectral map $|\pi_{\mathrm{HT}}^*|$ are constructible, and
    $X\setminus X(\e)$ is compact in the constructible topology and disjoint from their intersection,
    so one of these neighbourhoods works.
\end{proof}

\begin{lemma} \label{lem:flag-variety-orbit}
    For any open subset $U\subset\mathscr{F}\!\ell_{\G,\mu}$ containing a point of $\mathscr{F}\!\ell^{\mu\text{-}\ord}_{\G,\mu}$, we have
    \[
        \G(\Qp)\cdot U=\mathscr{F}\!\ell_{\G,\mu}.
    \]
\end{lemma}

\begin{proof}
    Let $\P^-_\mu\subset\G_\O$ and $\P^-_\nu\subset\G$ be the inverse images of $\P^{c,-}_\mu$ and $\P^{c,-}_\nu$, so that the projection $\G\to\G^c$ identifies $\mathscr{F}\!\ell_{\G,\mu}$ with $\G_{E_v}/\P^-_\mu$.
    As $\G(\Zp)$ acts transitively on $(\G/\P^-_\nu)(\Qp)$, hence on $\mathscr{F}\!\ell^{\mu\text{-}\ord}_{\G,\mu}$, we may assume that $U$ contains $x=e\P^-_\mu$.
    Let $\mathcal C=(\U^+_{\mu,E_v}\cdot x)^\an$ be the analytic big cell. Since $\mu$ is minuscule, $\U^+_\mu$ is a vector group, and choosing coordinates on it identifies $\mathcal C$ with $(\mathbb A_{E_v}^d)^\an$, so that $\gamma=\nu(p)\in\G(\Qp)$ acts by
    \[
        (T_\alpha)_\alpha\longmapsto(p^{\langle\alpha,\nu\rangle}T_\alpha)_\alpha,
    \]
    where $\alpha$ runs over the roots with $\langle\alpha,\mu\rangle=1$. For such $\alpha$, all the pairings $\langle\alpha,\varphi^i(\mu)\rangle$ are nonnegative, so $\langle\alpha,\nu\rangle\ge1$.
    For some $r\geq0$, the polydisc $D_r=\{\lvert T_\alpha\rvert\leq\lvert p\rvert^r\text{ for all }\alpha\}$ lies in $U\cap\mathcal C$. Since
    \[
        \mathcal C=\bigcup_{n\geq0}\gamma^{-n}D_r,
    \]
    we have $\mathcal C\subset\G(\Qp)\cdot U$.
    Finally, as $\G(\Qp)$ is Zariski dense in $\G$, the $\G(\Qp)$-translates of $\mathcal C$ cover $\mathscr{F}\!\ell_{\G,\mu}$.
\end{proof}

\begin{theorem}\label{thm:global-perfectoidness}
    The
    infinite-level minimal compactification
    $\Sad^{*}_{\Gamma(p^\infty)}$ is a perfectoid space.
\end{theorem}

\begin{proof}
    Fix an admissible radius $\e>0$, and let $U \subset \mathscr{F}\!\ell_{\G, \mu}^\diamond$ be as in \cref{lem:mu-ordinary-neighborhood}, so that
    \[ |\pi_{\mathrm{HT}}^*|^{-1}(U) \subset |\Sad^{*}_{\Gamma(p^\infty)}(\e)|. \]
    By \cref{lem:flag-variety-orbit} and quasicompactness, there are $\gamma_1, \dots, \gamma_k \in \G(\Qp)$ such that
    \[ \mathscr{F}\!\ell_{\G, \mu}^\diamond = \bigcup_{i=1}^k \gamma_i \cdot U. \]
    By $\G(\Qp)$-equivariance of $\pi_{\mathrm{HT}}^*$, we get
    \[ |\Sad^{*}_{\Gamma(p^\infty)}| = \bigcup_{i=1}^k \gamma_i \cdot |\Sad^{*}_{\Gamma(p^\infty)}(\e)|. \]
    It remains to check that $\Sad^{*}_{\Gamma(p^\infty)}(\e)=\G(\Zp)\cdot \Sad^{*,\anti}_{\Gamma(p^\infty)}(\e)$; the result then follows from \cref{thm:perfectoid-anticanonical-locus-full-level}. By \cref{thm:overconvergent-anticanonical-tower}(b), for all $m\ge1$, the anticanonical locus of level $\Gamma_0(p^m)$ is the preimage of that of level $\Gamma_0(p)$, so $\Sad^{*,\anti}_{\Gamma(p^\infty)}(\e)$ is the preimage of $\Sad^{*,\anti}_{\Gamma(p^f)}(\e)$. By part (c) of that theorem, every point of $\Sad^*_{\G(\Zp)}(\e)$ is the image of a point of $\Sad^{*,\anti}_{\Gamma(p^f)}(\e)$, and $\G(\Zp)$ acts transitively on the fibers of $\Sad^*_{\Gamma(p^f)}\to\Sad^*_{\G(\Zp)}$, since $\Sh^*_{\G(\Zp)}$ is the quotient of the normal variety $\Sh^*_{\Gamma(p^f)}$ by the finite group $\G(\Zp)/\Gamma(p^f)$.
\end{proof}

\begin{proof}[Proof of \cref{thm:perfectoid-shimura-varieties}]
    We can now dispense with \cref{assump:boundary-codimension}, with the assumption $G=G^c$ of \cref{set:shimura}, and with the choice of tame level in \cref{not:shimura-varieties}. The conditions on $p$ that we impose depend only on $(G,X)$ and on auxiliary choices made once and for all, not on $K^p$.

    Assume first that $G$ is adjoint, so that $G=G^c$, and that the boundary has codimension at least $2$.
    Let $K_0=\prod_\ell K_{0,\ell}$ be a compact open subgroup of $G(\AA_f)$ such that $K_{0,\ell_0}$ is neat for some prime $\ell_0$.
    Then, for $p$ sufficiently large, we have $K_{0,p}=\G(\Zp)$ for a reductive model $\G$ of $G$, the tame level $K_0^p$ is neat, and for every place of $E$ above $p$, \cref{thm:syntomic-realization} provides the integral model and the syntomic realization, the codimension condition holds on the special fiber after spreading out, and the other conditions on $p$ imposed in \cref{sec:shimura,sec:perfectoid-shimura-varieties} hold.
    We can then apply the results of these sections with tame level $K_0^p$, and conclude by \cref{thm:global-perfectoidness} that $\Sad^*_{K_0^p}$ is perfectoid.

    Moreover, the tower $(\Sad^*_{K_0^pK_p})_{K_p}$, with $K_p$ ranging over the compact open subgroups of $G(\Qp)$, is a good tower in the sense of \cite[Definition~5.12]{hansen-johansson}.
    Indeed, let $0<\e<\e'$ be admissible radii.
    By the proof of \cref{thm:global-perfectoidness}, the $G(\Qp)$-translates of $\Sad^{*,\anti}_{\Gamma(p^\infty)}(\e)$ cover $\Sad^*_{K_0^p}$, and only finitely many translates $\gamma_j\cdot\Sad^{*,\anti}_{\Gamma(p^\infty)}(\e)$ are needed, since $\Sad^{*,\anti}_{\Gamma(p^\infty)}(\e)$ is the preimage of $\Sad^{*,\anti}_{\Gamma(p^f)}(\e)$ and hence stable under $\Gamma(p^f)$.
    These translates and the $\gamma_j\cdot\Sad^{*,\anti}_{\Gamma(p^\infty)}(\e')$ are affinoid perfectoid and are preimages of open affinoids at finite level (\cref{thm:perfectoid-anticanonical-locus-full-level,lem:affinoidness}).
    We have $\Sad^{*,\anti}_{\Gamma(p^\infty)}(\e)\subset\Sad^{*,\anti}_{\Gamma(p^\infty)}(\e')$, as the canonical quasi-isogenies are independent of the radius (\cref{def:overconvergent-canonical-quasi-isogeny}), and the closure of $\Sad^*_{\Gamma(p^\infty)}(\e)$ is contained in $\Sad^*_{\Gamma(p^\infty)}(\e')$, as in the proof of \cref{lem:mu-ordinary-neighborhood}.
    As $\Sad^{*,\anti}_{\Gamma(p^\infty)}(\e')$ is closed in $\Sad^*_{\Gamma(p^\infty)}(\e')$ (\cref{def:anticanonical-loci-full-level}), it contains the closure of $\Sad^{*,\anti}_{\Gamma(p^\infty)}(\e)$.

    To remove the codimension condition, still for adjoint $G$, fix a real quadratic field $F$ and use the diagonal embedding of Shimura data
    \[
        (G,X)\lhook\joinrel\longrightarrow
        (H,Y),\qquad H=\operatorname{Res}_{F/\QQ}G_F,
    \]
    where $Y$ is the $H(\RR)$-conjugacy class of the diagonal image of $h\in X$.
    The datum $(H,Y)$ has the same reflex field $E$, and the group $H$ is adjoint, and unramified at $p$ when $G$ is and $p$ is unramified in $F$.
    The group $H$ has no $\QQ$-quotient isomorphic to $\PGL_2$: the two commuting factors of $H_{\ol\QQ}\simeq G_{\ol\QQ}\times G_{\ol\QQ}$ are exchanged by Galois, whereas a surjection to $\PGL_2$ would be nontrivial on exactly one of them.
    Thus the boundary for $(H,Y)$ has codimension at least $2$ by \cite[Remark~3.13(b)]{MilneSVIntro}.
    Hence the previous case applies to $(H,Y)$ and a compact open subgroup $K_{H,0}\subset H(\AA_f)$ as above. Put $K_0=K_{H,0}\cap G(\AA_f)$.
    At compatible levels the diagonal embedding induces finite maps of minimal compactifications \cite[Proposition~3.4]{lan-closed-immersions}, and the induced compact open subgroups of $G(\Qp)$ are cofinal, so the tower $(\Sad^*_{K_0^pK_p})_{K_p}$ of $(G,X)$ is a good tower by \cite[Proposition~5.13(1)]{hansen-johansson}.

    Still for adjoint $G$, let $K^p\subset G(\AA_f^p)$ be arbitrary, and choose an open subgroup $K_1^p\subset K^p\cap K_0^p$ which is normal in $K^p$.
    The tower for $K_1^p$ maps to the tower for $K_0^p$ by finite maps, so it is a good tower as well \cite[Proposition~5.13(1)]{hansen-johansson}, and $\Sad^*_{K^pK_p}$ is the quotient of $\Sad^*_{K_1^pK_p}$ by the finite group $K^p/K_1^p$.
    Hence, by \cite[Proposition~5.13(2)]{hansen-johansson}, the quotient $\Sad^*_{K^p}$ of $\Sad^*_{K_1^p}$ by $K^p/K_1^p$ is a perfectoid space, and $\Sad^*_{K^p}\sim\varprojlim_{K_p}\Sad^*_{K^pK_p}$.

    Now let $(G,X)$ and $K^p$ be arbitrary, let $\pi\colon G\to G^{\mathrm{ad}}$ be the projection, and let $K'^p\subset G^{\mathrm{ad}}(\AA_f^p)$ be a compact open subgroup containing $\pi(K^p)$.
    Since the reflex field of $(G^{\mathrm{ad}},X^{\mathrm{ad}})$ is contained in $E$, the above applies to $(G^{\mathrm{ad}},X^{\mathrm{ad}})$ and $K'^p$ over $C$.
    For compact open subgroups $K_p\subset G(\Qp)$, the images $\pi(K_p)$ are compact open in $G^{\mathrm{ad}}(\Qp)$ and cofinal among such subgroups, and the maps $\Sad^*_{K^pK_p}(G,X)\to\Sad^*_{K'^p\pi(K_p)}(G^{\mathrm{ad}},X^{\mathrm{ad}})$ are finite, as in the proof of \cite[Proposition~5.18]{hansen-johansson}.
    Hence $\Sad^*_{K^p}(G,X)$ is perfectoid by \cref{lem:hansen-johansson-5-9}.

    It remains to construct the period map.
    If $G$ is adjoint and $K^p$ is neat, the map of diamonds $\pi_{\mathrm{HT}}^*$ of \cref{thm:hodge-tate-period-map}, whose construction only uses the generic fiber, is a morphism of adic spaces because its source is perfectoid, and its construction gives $G(\Qp)$-equivariance and functoriality in the tame level.
    For general $K^p$, the group $K_1^p$ above is neat, and the map for $K_1^p$ is invariant under $K^p/K_1^p$, being compatible with Hecke correspondences (\cref{lem:toroidal-period-map}); so it descends to the quotient above. For general $G$ we compose with the map to $\Sad^*_{K'^p}(G^{\mathrm{ad}},X^{\mathrm{ad}})$; note that $G$ and $G^{\mathrm{ad}}$ have the same flag variety.
    Finally, the boundary is the inverse image of the Zariski-closed boundary at any finite level, and is therefore Zariski-closed \cite[Lemma~5.7]{hansen-johansson}.
\end{proof}

\end{document}